\documentclass[11pt]{article}
\usepackage[a4paper,margin=28mm]{geometry}
\usepackage{amsmath,amssymb,amsthm,mathtools,esint}
\usepackage[T1]{fontenc}
\usepackage{lmodern,microtype}
\usepackage[hidelinks]{hyperref}
\numberwithin{equation}{section}

\newtheorem{theorem}{Theorem}[section]
\newtheorem{lemma}[theorem]{Lemma}
\newtheorem{proposition}[theorem]{Proposition}
\newtheorem{corollary}[theorem]{Corollary}
\newtheorem{remark}[theorem]{Remark}
\newcommand{\R}{\mathbb R}
\newcommand{\HH}{\mathcal H}
\newcommand{\LL}{\mathcal L}
\newcommand{\ind}{\mathbf1}
\DeclareMathOperator{\tr}{tr}
\DeclareMathOperator{\rank}{rank}

\hypersetup{pdftitle={Generic regularity for the classical obstacle problem in dimension six},
 pdfauthor={Yuanyang Hu},bookmarksdepth=2}
\title{Generic regularity for the classical obstacle problem\\
in dimension six}
\author{Yuanyang Hu\\[5pt]
\normalsize School of Mathematics and Statistics, Henan University\\
\normalsize 475004 Kaifeng, China}
\date{}

\begin{document}
\maketitle
\begin{abstract}
We prove Schaeffer's generic regularity conjecture for the classical
obstacle problem in dimension six. For continuous increasing families
of solutions whose boundary data increase at least linearly on compact
subsets of their positivity sets, the interior free boundary is locally
real analytic for almost every parameter.
\end{abstract}


\medskip
\pdfbookmark[1]{Contents}{contents}
{\small
 \let\originaltocspace\addvspace
 \renewcommand{\addvspace}[1]{\originaltocspace{0.62em}}
 \tableofcontents}
\clearpage

\section{Introduction and main results}\label{sec:intro}

Given an increasing family of solutions of the classical obstacle
problem, for which parameters can an interior singular point occur?
In the increasing-family formulation, Schaeffer's conjecture
\cite{Sch74,FRS20} asks whether the set of such parameters has
Lebesgue measure zero. Monneau \cite{Mon03} settled the
planar case for increasing Dirichlet data. Figalli, Ros-Oton and Serra
\cite[Theorem 1.1]{FRS20} proved generic regularity through
dimension four. Kim \cite{Kim26} announced the result in dimension
five. We consider dimension six.

\subsection{The increasing family}

For $x\in\R^6$ and $r>0$, let $B_r(x)$ be the open Euclidean ball
of radius $r$ centred at $x$, and write $B_r=B_r(0)$.
For each integer $k\ge1$, let $B_r^k$ denote the ball of radius $r$
centred at the origin in $\R^k$, and set $\mathbb S^{k-1}=\partial B_1^k$.
We use $\fint$ for the mean with respect to the indicated measure.
The constants $C_1,C_2,\ldots$ are positive and local to each argument
unless otherwise specified.
In a polynomial expansion we allow a homogeneous term to vanish
identically unless it is specified to be nonzero.
By a solution of the classical obstacle problem in $B_1$ we mean
a function $u\in C^{1,1}_{\mathrm{loc}}(B_1)$ satisfying
\begin{equation}\label{eq:obstacle}
 \Delta u=\ind_{\{u>0\}},\qquad u\ge0
 \quad\text{in }B_1
\end{equation}
with the equation understood in distributions. Its contact set is
$K=\{x\in B_1:u(x)=0\}$. For a real-valued function $f$ we write
$f_+=\max\{f,0\}$ and $f_-=\max\{-f,0\}$.

Let $I=(-1,1)$. Given $u\in C(\overline{B_1}\times I)$, write
$u^t(x)=u(x,t)$ for $x\in\overline{B_1}$ and $t\in I$.
We assume that $u^t$ solves \eqref{eq:obstacle} for each $t\in I$
and that $u^s\le u^t$ on $\overline{B_1}$ whenever $s<t$ in $I$.
For each $s\in I$ and each compact set
$F\subset\partial B_1\cap\{u^s>0\}$, we require a constant
$c_{s,F}>0$ such that
\begin{equation}\label{eq:boundary-increase}
 \inf_F(u^t-u^s)\ge c_{s,F}(t-s)
 \quad\text{for }s<t<1.
\end{equation}
For $t\in I$ let $K_t=\{x\in B_1:u^t(x)=0\}$ and
$\Gamma^t=\partial\{u^t>0\}\cap B_1$. A point $x_0\in\Gamma^t$ is
singular if $r^{-2}u^t(x_0+r\,\cdot)$ converges locally uniformly
in $\R^6$ as $r\downarrow0$ to a nonnegative homogeneous quadratic
polynomial with Laplacian one. Denote the set of singular points
by $\Sigma^t$. For $(x,t)\in B_1\times I$ write
$\pi_t(x,t)=t$ and $\pi_x(x,t)=x$.
Write $\LL^1$ for Lebesgue outer measure on $I$ and $\HH^k$ for
$k$-dimensional Hausdorff measure. We denote Hausdorff dimension by $\dim_{\HH}$.

We call $p=(x,s)$ a singular pair if $s\in I$ and $x\in\Sigma^s$.
Let $P_p$ be the quadratic blow-up of $u^s$ at $x$. We write
$L_p=\ker D^2P_p$ and call $k_p=\rank D^2P_p$ the rank of $p$.

\begin{theorem}\label{thm:main}
Let $u\in C(\overline{B_1}\times I)$ and suppose that each
$u^t\in C^{1,1}_{\mathrm{loc}}(B_1)$ solves \eqref{eq:obstacle}.
Assume that $u^s\le u^t$ whenever $s<t$ in $I$ and that
\eqref{eq:boundary-increase} holds. Then
\[
 \LL^1\bigl(\{s\in I:\Sigma^s\ne\varnothing\}\bigr)=0.
\]
In particular, for almost every $s\in I$, the set $\Gamma^s$ is
locally a real analytic hypersurface at each of its points.
\end{theorem}

To estimate the exceptional set in Theorem~\ref{thm:main}, we first
show that the spatial coordinate of a singular pair determines its
parameter. Suppose $x\in\Sigma^s\cap\Sigma^t$ with $s<t$.
By \cite[Lemma 6.2(c)]{FRS20}, $u^\tau=u^s$ near $x$ for
$s\le\tau\le t$. On each component $D$ of $B_1\cap\{u^s>0\}$,
the function $u^t-u^s$ is nonnegative and harmonic by
\eqref{eq:obstacle}. Since $u^s$ is positive and subharmonic in $D$,
its maximum on $\overline D$ is positive and is attained at a point
of $\overline D\cap\partial B_1$. By continuity and
\eqref{eq:boundary-increase}, $u^t-u^s>0$ on a boundary patch of $D$.
The strong maximum principle gives $u^t>u^s$ throughout $D$.
Every neighbourhood of $x\in\Gamma^s$ meets $\{u^s>0\}$, contradicting
the equality of $u^t$ and $u^s$ near $x$.
In fact, for each $K'\Subset B_1\cap\{u^s>0\}$ there is
$c_{s,K'}>0$ such that $u^t-u^s\ge c_{s,K'}(t-s)$ on $K'$
for every $t\in(s,1)$. To see this, fix a component $D$ meeting
$\overline{K'}$ and choose $\xi\in\overline D\cap\partial B_1$
with $u^s(\xi)>0$. Choose $\rho>0$ so small that
$G=B_\rho(\xi)\cap B_1\subset D$. Fix a compact patch
$F\subset B_\rho(\xi)\cap\partial B_1\cap\{u^s>0\}$ with nonempty
relative interior in $\partial B_1$. Take $g\in C(\partial G)$
supported in $F$ with $0\le g\le c_{s,F}$ and $g\not\equiv0$.
Let $h$ solve $\Delta h=0$ in $G$ with $h=g$ on $\partial G$.
The harmonic function $(u^t-u^s)/(t-s)$ dominates $g$ on $F$
by \eqref{eq:boundary-increase} and is nonnegative on the rest of
$\partial G$. Thus $(u^t-u^s)/(t-s)\ge h>0$ in $G$.
Starting at a fixed point of $G$, Harnack's inequality gives
a positive lower bound for the quotient on $\overline{K'}\cap D$,
independent of $t\in(s,1)$.
A finite cover of $\overline{K'}$ by balls in the positive set
shows that only finitely many components occur.

Let $X$ parametrize a Lipschitz graph over a $d$-plane, with
coordinates $y$ on the plane. Let $E$ consist of the $y$ for
which $X(y)\in\Sigma^t$ for some $t\in I$. For $y\in E$, denote
the unique such parameter by $T(y)$.
For $d\ge2$, \cite[Theorem 2]{AC25} gives $\LL^1(T(E))=0$ if
$|T(y)-T(y')|\le\omega(|y-y'|)$ for $y,y'\in E$ sufficiently close,
where $\omega(r)=C_1r^d(\log(1/r))^\beta$ with $0\le\beta\le d$.
Kim \cite[Section 2.1]{Kim26} uses this criterion for the obstacle problem.
Indeed, $\omega$ is increasing and convex near zero, and
$\int_0^\rho\omega(r)^{-1/d}\,dr=\infty$ for every sufficiently
small $\rho>0$, since $\beta/d\le1$. After restricting the graph
domain to small pieces, one can continue $\omega$ by its tangent
line at $\rho$. This preserves convexity and keeps
$\omega(r)/r^d$ nonincreasing.

\subsection{The rank of the quadratic blow-up}

Define
\[
 \mathcal S=\{p=(x,s):x\in\Sigma^s,\ k_p\ge2\}.
\]
Let $\mathcal R_4$ consist of the rank-one singular pairs $p=(x,s)$
for which there is a homogeneous harmonic cubic $q$, possibly zero,
with $q|_{L_p}=0$ and
\begin{equation}\label{eq:R4}
 \sup_{X\in B_r}|u^s(x+X)-P_p(X)-q(X)|
       \le C_p r^4
 \quad\text{for }0<r<r_p
\end{equation}
for some $C_p,r_p>0$.

Let $\mathcal N$ consist of the rank-one singular pairs $p=(x,s)$
for which $r^{-3}(u^s(x+r\,\cdot)-r^2P_p)$ converges locally
uniformly as $r\downarrow0$ to a nonharmonic homogeneous function of degree three.

Consider a rank-one pair $p=(x,s)$. In coordinates $X=(y,z)$
with $L_p=\{z=0\}$, suppose that
$r^{-3}(u^s(x+r\,\cdot)-r^2P_p)$ converges locally uniformly and
strongly in $H^1_{\rm loc}(\R^6)$ to a homogeneous harmonic cubic
$p_3$ vanishing on $L_p$. Let $P_3=P_p+p_3+J_4$, where $J_4$ is
the homogeneous harmonic quartic even in $z$ with trace
$\tfrac12(\partial_zp_3)^2$ on $L_p$. The recursion in
\eqref{eq:odd-square} gives $J_4$.
For $v(X)=u^s(x+X)-P_3(X)$, put
$h_v(r)^2=\int_{\mathbb S^5}v(r\theta)^2\,d\theta$ and
$D_v(r)=r^{-4}\int_{B_r}|\nabla v|^2$.
The frequency $\lambda_3(p)$ is the supremum over $3\le\gamma<5$
of the limits of $(D_v(r)+\gamma r^{2\gamma})/(h_v(r)^2+r^{2\gamma})$
as $r\downarrow0$.

Suppose $3<\lambda_3(p)<4$. As $r\downarrow0$, the functions
$v(r\,\cdot)/h_v(r)$ have subsequential limits $q$ locally uniformly
and strongly in $H^1_{\rm loc}(\R^6)$ by \eqref{eq:mixed-compact}
with the pair fixed. Each $q$ is even in $z$, is homogeneous
of degree $\lambda_3(p)$ and solves the zero thin obstacle problem
in $\R^6$ with thin space $L_p$. Thus $q\ge0$ on $L_p$,
$\Delta q\le0$ in distributions in $\R^6$, and $\Delta q=0$ in
$\R^6\setminus(L_p\cap\{q=0\})$.

At radii $R$ and $R/2$ we compare tangential derivatives of the
even thin obstacle solutions approximating the even part of $v$
in \eqref{eq:mixed-replacement}. The associated eigenvalue problem
for the negative Laplace--Beltrami operator on the upper unit
hemisphere has zero Dirichlet data on
$L_p\cap\mathbb S^5\cap\{q=0\}$ and zero Neumann data on the
rest of the equator. Both portions contain relatively open
patches by the reflection argument preceding
Lemma~\ref{lem:mixed-spectrum}.
Counting multiplicities, the $j$th
mixed eigenvalue lies strictly between the $j$th Neumann and $j$th
Dirichlet eigenvalues. The latter two correspond to consecutive integer
degrees, as shown in Lemma~\ref{lem:mixed-spectrum}. Hence every
nonzero homogeneous solution of \eqref{eq:mixed-weak} in $B_1$
has nonintegral degree.
By Lemma~\ref{lem:mixed-transfer}, the exclusion of integer degrees
controls the tangential derivatives at smaller and larger dyadic radii.
Proposition~\ref{prop:mixed-pairs} covers the pairs under consideration
by countably many sets. On each piece,
$\sup_{B_r(x)}(u^t-u^s)\le C_1r^4$ for $(x,s),(x',t)$ in that piece
with $s\le t$ and $r=|x'-x|$ positive and sufficiently small.
Fix $p=(x,s)$ in one piece and consider the directions
$(x'-x)/|x'-x|$ for pairs $(x',t)$ on that piece with $x'\ne x$ and $x'\to x$.
If the limits of these directions span a four-dimensional subspace,
averaging along it gives a two-dimensional expansion of degree $7/2$
for the part of $v$ even in $z$.

Generic regularity for the thin obstacle problem was studied in
\cite{FRO21,FRTL}. For the fractional Laplacian, Carducci
and Colombo \cite{CC24} proved generic regularity through dimension
three for every fractional exponent in $(0,1)$. For the thin
obstacle problem, Savin and Yu studied contact points of integral
frequency \cite{SYodd} and half-space solutions of frequency $7/2$
in three variables \cite{SYhalf}. Franceschini and Serra \cite{FSthin}
proved higher-order approximation away from a set of codimension
three. Homogeneous solutions of the thin obstacle problem in three
variables with degrees between consecutive integers are constructed
in \cite{FScones}.

At a rank-two pair $p$, the kernel $L_p$ has dimension four.
For the ordinary rank-two pairs defined below, we distinguish
a fourth-order expansion from a logarithmic correction to the cubic term.

\subsection{The local problem at rank two}

Fix a solution $u$ of \eqref{eq:obstacle} in $B_1$ and write
$K=\{u=0\}\cap B_1$. Suppose that the origin is a singular point
of rank two. Choose orthonormal coordinates
$x=(y,z)\in\R^4\times\R^2$ so that the kernel of the quadratic
blow-up $p_2$ is the $y$-plane. The Hessian of $p_2$ on the normal
plane is a symmetric positive definite matrix $A\in\R^{2\times2}$
with $\tr A=1$. In these coordinates we have
\begin{equation}\label{eq:quadratic}
 p_2(y,z)=\frac12 z^{\mathsf T}Az,\qquad
 L=\R^4\times\{0\},\qquad
 \kappa=\frac12\lambda_{\min}(A)>0.
\end{equation}
Thus $p_2\ge\kappa|z|^2$ and $\Delta p_2=1$.
Let $p_3$ be a harmonic homogeneous polynomial of degree three
whose restriction to $L$ is zero. Set
\begin{equation}\label{eq:remainder}
 P=p_2+p_3,\qquad R=u-P,\qquad w=u-p_2.
\end{equation}
For the local estimates we use two bounds. We derive them for
ordinary rank-two points from the cubic expansion in
Section~\ref{sec:potential} and the frequency formula below.
Specifically, we require
\begin{equation}\label{eq:cubic}
 \sup_{B_r}|R|=o(r^3)
 \quad\text{as }r\downarrow0,
\end{equation}
and, for all sufficiently small $r>0$,
\begin{equation}\label{eq:ordinary}
 r^{-4}\int_{B_r}|\nabla w|^2
 \ge 3r^{-5}\int_{\partial B_r}w^2.
\end{equation}
Surface integrals use Euclidean surface measure.
A rank-two singular point with quadratic blow-up $p_2$ is
ordinary if either $w$ vanishes near zero or
$\lim_{r\downarrow0}\Phi_w(r)\ge3$, where
\[
 \Phi_w(r)=
 \frac{r\int_{B_r}|\nabla w|^2}
      {\int_{\partial B_r}w^2}
 \quad\text{for radii with positive denominator}.
\]
At every radius with zero denominator, \eqref{eq:ordinary} follows
from nonnegativity of the Dirichlet integral. This covers all
small radii if $w$ vanishes near zero. Otherwise, at an ordinary
point, monotonicity of $\Phi_w$
by \cite[Proposition 3.4]{FRS20} gives \eqref{eq:ordinary} at all
sufficiently small radii with positive denominator.
By the observation following \cite[Definition 3.11]{FRS20}, the
ordinary rank-two points are precisely the rank-two points in the
third-order stratum. The cubic term exists and is unique by
\cite[Lemma 4.1 and Proposition 4.5]{FS19}, as recalled in
\cite[Lemmas 3.12--3.13]{FRS20}. In Section~\ref{sec:potential}
we verify that $r^{-3}R(r\,\cdot)\to0$ locally uniformly in $\R^6$
as $r\downarrow0$.

At an ordinary rank-two point, when does the cubic approximation
\eqref{eq:cubic} give $\inf_{B_r}R\ge-C_1r^4$ for all sufficiently
small $r$? Can $r^{-3-\alpha}\sup_{B_r}R_-$ be unbounded near zero
for every $\alpha>0$?

For the remainder $R$ in \eqref{eq:remainder} define
\begin{equation}\label{eq:HD}
 H(r)=r^{-5}\int_{\partial B_r}R^2,\qquad
 D(r)=r^{-4}\int_{B_r}|\nabla R|^2.
\end{equation}
For $0<r<e^{-2}$, put
\begin{equation}\label{eq:logfrequency}
 \begin{aligned}
 \ell(r)&=\log(1/r),\qquad a(r)=r^8\ell(r)^3,\\
 \gamma(r)&=4-\frac{3}{2\ell(r)},\qquad M(r)=H(r)+a(r),\\
 N(r)&=\frac{D(r)+\gamma(r)a(r)}{M(r)}.
 \end{aligned}
\end{equation}
Since $H(r)\ge0$ and $a(r)>0$, we have $M(r)>0$ for $0<r<e^{-2}$.

Put $h(r)=H(r)^{1/2}$ and $\mu(r)=|K\cap B_r|$.
Let $\mathcal H_3$ be the finite-dimensional space of harmonic homogeneous
cubic polynomials on $\R^6$, equipped with the $L^2(\partial B_1)$ inner
product, and put
\[
 \mathcal V(L)=\{Q\in\mathcal H_3:Q|_L=0\}.
\]
We take $\mathcal V(L)^\perp$ inside $\mathcal H_3$.

For a family as in Theorem~\ref{thm:main}, let
$\mathcal E_{\mathrm{ord},2}$ denote the set of ordinary rank-two
singular pairs $(x_0,t)$. At such a pair we use the function
$X\mapsto u^t(x_0+X)$ on $B_{1-|x_0|}$. It satisfies
\eqref{eq:obstacle} on this ball by translation. After an orthogonal
change of coordinates, \eqref{eq:quadratic}--\eqref{eq:ordinary}
hold at the origin. For $j=3,4$, let $\mathcal E_j$
consist of those pairs in $\mathcal E_{\mathrm{ord},2}$ for which
the frequency $N$ in \eqref{eq:logfrequency}, computed at
$(x_0,t)$, satisfies $\lim_{r\downarrow0}N(r)=j$.

\begin{theorem}\label{thm:matching}
The set $\pi_x(\mathcal E_3)$ is contained in a countable union of
three-dimensional Lipschitz graphs. Moreover,
\[
 \LL^1\bigl(\pi_t(\mathcal E_{\mathrm{ord},2})\bigr)=0.
\]
\end{theorem}

For a fixed pair in $\mathcal E_3$, Theorem~\ref{thm:dichotomy}
gives $r^{-3}\ell(r)R(r\,\cdot)\to q_*$ strongly in
$H^1_{\rm loc}(\R^6)$ as $r\downarrow0$, with $q_*$ a nonzero
harmonic cubic. The proof of Theorem~\ref{thm:matching} compares
the remainders at two nearby centres, each divided by its own
spherical $L^2$ norm at a common radius.
For context, \cite[Theorem 1.1]{FRS20} gives
$\HH^2(\Sigma^t)=0$ for almost every $t$ in dimension six.
The decomposition in \cite[Theorem 1.2]{FZ25} gives a set of
singular pairs with zero-dimensional parameter projection and a
remaining set whose spatial projection has dimension at most four.
For two pairs $(x,s),(x',t)$ in $\mathcal E_{\mathrm{ord},2}$ with
$s\le t$ we use the codimension-two barrier of \cite[Lemma 2.3]{Kim26}
to bound $t-s$ in terms of $|x'-x|$.

\subsection{The two possible limits of the frequency}

In the local results below we use the coordinates and polynomials
of \eqref{eq:quadratic} and \eqref{eq:remainder}. In particular,
$p_3$ is a homogeneous harmonic cubic with $p_3|_L=0$.

\begin{theorem}\label{thm:frequency}
Suppose that \eqref{eq:obstacle} and \eqref{eq:quadratic}--\eqref{eq:ordinary} hold.
The limit
\[
 \lambda=\lim_{r\downarrow0}N(r)
\]
exists and belongs to $[3,4]$. If $\lambda=4$, there exist
$C_{1},r_2>0$ such that
\begin{equation}\label{eq:log-conclusion}
 H(r)\le C_{1}r^8\ell(r)^3,\qquad
 R(x)\ge-C_{1}r^4\ell(r)^{3/2}
 \quad\text{for }x\in B_r,\quad 0<r<r_2.
\end{equation}
\end{theorem}

\begin{theorem}\label{thm:dichotomy}
Under \eqref{eq:obstacle} and \eqref{eq:quadratic}--\eqref{eq:ordinary}, the limit in
Theorem~\ref{thm:frequency} belongs to $\{3,4\}$.
If $\lambda=3$, then $h(r)>0$ for all sufficiently small $r$, and every
sequence $r_j\downarrow0$ has a subsequence such that
\begin{equation}\label{eq:cubic-limit}
 \frac{R(r_j\,\cdot)}{h(r_j)}\to q
 \quad\text{strongly in }H^1_{\mathrm{loc}}(\R^6).
\end{equation}
The limit satisfies $\int_{\partial B_1}q^2=1$, belongs to
$\mathcal V(L)^\perp$, and has the form
\begin{equation}\label{eq:trace-form}
 q(y,z)=Q_0(y)-\frac{|z|^2}{4}\Delta_yQ_0(y)
 \quad\text{for }(y,z)\in\R^4\times\R^2,
\end{equation}
where $Q_0$ is a nonzero homogeneous cubic polynomial on $\R^4$.
Moreover, $\mu(r)>0$ for small $r$ and
\begin{equation}\label{eq:volume-exponent}
 \lim_{r\downarrow0}\frac{\log\mu(r)}{\log r}=7.
\end{equation}
The sharper logarithmic limits are
\begin{equation}\label{eq:exact-log-rates}
 \lim_{r\downarrow0}\frac{\log(h(r)/r^3)}{\log\ell(r)}=-1,
 \qquad
 \lim_{r\downarrow0}\frac{\log(\mu(r)/r^7)}{\log\ell(r)}=-2.
\end{equation}
There is a nonzero $q_*\in\mathcal V(L)^\perp$ such that, for each $T>0$,
\begin{equation}\label{eq:unique-cubic-main}
 \left\|\frac{\ell(r)}{r^3}R(r\,\cdot)-q_*\right\|_{H^1(B_T)}
 \le C_{2}(T)\ell(r)^{-1/6}
 \quad\text{for all sufficiently small }r>0.
\end{equation}
In particular, the normalized limit in \eqref{eq:cubic-limit} is unique,
and
\begin{equation}\label{eq:volume-constant-main}
 \lim_{r\downarrow0}\frac{\ell(r)^2\mu(r)}{r^7}
 =4\pi\int_{B_1^4}(-q_*(y,0))_+\,dy>0.
\end{equation}

Under the hypotheses of this theorem the following conditions are equivalent.
\begin{enumerate}
\item The limit is $\lambda=4$.
\item There exist $\alpha,C_{3},r_8>0$ such that
$R(x)\ge-C_{3}r^{3+\alpha}$ for $x\in B_r$ and $0<r<r_8$.
\item For every $\delta>0$, there exist $C_{4},r_9>0$ such that
\begin{equation}\label{eq:improved-log}
 \|R\|_{L^\infty(B_r)}\le C_{4}r^4\ell(r)^{1+\delta}
 \quad\text{for }0<r<r_9.
\end{equation}
\end{enumerate}
In particular, the bound $\mu(r)\le C_{5}r^{7+\alpha}$ for some
$\alpha>0$ and all small $r>0$ implies these equivalent conditions.
\end{theorem}

A sufficient condition for $\|R\|_{L^\infty(B_r)}=O(r^4)$ is the
finiteness of the following integral for some $\rho\in(0,1)$.
\begin{equation}\label{eq:moment}
 \mathcal M_4(\rho)=\int_{K\cap B_\rho}|\xi|^{-8}\,d\xi
 \quad\text{for }0<\rho<1.
\end{equation}

\begin{theorem}\label{thm:moment}
Suppose that \eqref{eq:obstacle} and \eqref{eq:quadratic}--\eqref{eq:cubic} hold and
$\mathcal M_4(\rho)<\infty$ for some $0<\rho<1$.
Then there exist $C_{6},r_1>0$ such that
\[
 \|R\|_{L^\infty(B_r)}\le C_{6}r^4
 \quad\text{for }0<r<r_1.
\]
\end{theorem}

Define
\[
 b(y)=\nabla_zp_3(y,0),\qquad
 S(y)=\frac12 b(y)^{\mathsf T}A^{-1}b(y).
\]
\begin{theorem}\label{prop:quartic-endpoint}
At an ordinary rank-two point the following conditions are equivalent.
\begin{enumerate}
\item The frequency $N$ in \eqref{eq:logfrequency} satisfies
$\lim_{r\downarrow0}N(r)=4$.
\item $\mathcal M_4(\rho)<\infty$ for some $\rho>0$.
\item There is a harmonic homogeneous quartic $Q_*$ such that
\[
 \|R-Q_*\|_{L^\infty(B_r)}=o(r^4)
 \quad\text{as }r\downarrow0.
\]
\end{enumerate}
When these conditions hold, $Q_*$ is unique and satisfies
$Q_*(y,0)\ge S(y)$ for every $y\in\R^4$. Moreover,
$r^{-4}R(r\,\cdot)\to Q_*$ strongly in $H^1_{\mathrm{loc}}(\R^6)$
as $r\downarrow0$.
\end{theorem}

In particular, at an ordinary rank-two point,
$\inf_{B_r}R\ge-C_1r^4$ for all sufficiently small $r$ is equivalent
to $\mathcal M_4(\rho)<\infty$ for some $\rho>0$. Indeed, the lower
bound gives Theorem~\ref{thm:dichotomy}(ii) with $\alpha=1$,
so $N(r)\to4$ and Theorem~\ref{prop:quartic-endpoint} gives the
moment condition. The converse follows from Theorem~\ref{thm:moment}.

The limit $\lim_{r\downarrow0}N(r)=3$ can occur even when
$p_2$ is rotationally symmetric in the two normal variables.

\begin{theorem}\label{thm:example}
There exists a solution of \eqref{eq:obstacle} with an ordinary
rank-two point at zero, $p_2=|z|^2/4$, $p_3=0$ and
$\lim_{r\downarrow0}N(r)=3$. At this point,
\[
 \limsup_{r\downarrow0}r^{-3-\alpha}\sup_{B_r} R_-=+\infty
 \quad\text{for every }\alpha>0 .
\]
\end{theorem}

For the pairs in $\mathcal E_4$, the proof of
Theorem~\ref{thm:parameter} below bounds $|t-s|$ by a constant
times $r^4\ell(r)$ on each of countably many pieces, where
$r=|x'-x|$ for two pairs $(x,s),(x',t)$ in the same piece and
$r>0$ is sufficiently small.

\begin{theorem}\label{thm:parameter}
For every family satisfying the hypotheses of Theorem~\ref{thm:main},
\[
 \LL^1\bigl(\pi_t(\mathcal E_4)\bigr)=0.
\]
\end{theorem}

\section{Potential and polynomial estimates}\label{sec:potential}

Let $u$ solve \eqref{eq:obstacle} in $B_1$, let $K$ be its contact
set and take $p_2,p_3,P,R$ as in \eqref{eq:quadratic} and
\eqref{eq:remainder}. Since the homogeneous cubic $p_3$ vanishes
on $L=\{z=0\}$, we have
\begin{equation}\label{eq:p3-bound}
 |p_3(y,z)|\le C_{7}r^2|z|
 \quad\text{for }(y,z)\in B_r,\quad 0<r<1,
\end{equation}
where $C_{7}$ depends on $p_3$.
Young's inequality and \eqref{eq:quadratic} therefore imply
\begin{equation}\label{eq:polynomial-lower}
 P(y,z)\ge\frac{\kappa}{2}|z|^2-C_{8}r^4
 \quad\text{for }(y,z)\in B_r,\quad 0<r<1.
\end{equation}

At an ordinary rank-two point, take $p_3$ to be the cubic term
of $u$ at that point. By \cite[Lemma 3.13]{FRS20},
$r^{-3}R(r\,\cdot)\to0$ in $L^2_{\mathrm{loc}}(\R^6)$ as
$r\downarrow0$. In particular, $\|R\|_{L^2(B_r)}=o(r^6)$. To pass from this bound
to \eqref{eq:cubic}, we use \eqref{eq:polynomial-lower}.
Since $R=-P\le C_{8}r^4$ on $K\cap B_r$,
the functions $R_-$ and $(R-C_{8}r^4)_+$ are subharmonic in $B_r$.
Indeed, $\Delta(-R)=\ind_K$, and $R$ is harmonic in
$\{R>C_{8}r^4\}\cap B_r\subset\{u>0\}$. Applying the mean-value
inequality to both functions gives
\[
 \|R\|_{L^\infty(B_{r/2})}
 \le C_{9}r^{-3}\|R\|_{L^2(B_r)}+C_{10}r^4=o(r^3).
\]
Replacing $r$ by $2r$ proves \eqref{eq:cubic}.

\begin{proof}[Proof of Theorem \ref{thm:moment}]
Let $\omega_5$ denote the surface measure of the unit sphere
$\mathbb S^5$, and define
\[
 \Gamma(x)=\frac{1}{4\omega_5}|x|^{-4}
 \quad\text{for }x\in\R^6\setminus\{0\}.
\]
Thus $-\Delta\Gamma=\delta_0$, where $\delta_0$ is the
Dirac mass at the origin. Set
\[
 V(x)=\int_{K\cap B_\rho}\Gamma(x-\xi)\,d\xi,
 \qquad f_0=R-V.
\]
Since $-\Delta V=\ind_{K\cap B_\rho}$ in $\R^6$ and
$-\Delta R=\ind_K$ in $B_1$ by \eqref{eq:obstacle} and
\eqref{eq:remainder}, we have $\Delta f_0=0$ in $B_\rho$.

For a multi-index $\alpha\in\mathbb N_0^6$, write
$|\alpha|=\alpha_1+\cdots+\alpha_6$,
$\alpha!=\alpha_1!\cdots\alpha_6!$, and
$x^\alpha=x_1^{\alpha_1}\cdots x_6^{\alpha_6}$.
Define the polynomial
\begin{equation}\label{eq:formal-polynomial}
 Q_3(x)=\sum_{|\alpha|\le3}\frac{x^\alpha}{\alpha!}
       \int_{K\cap B_\rho}D^\alpha\Gamma(-\xi)\,d\xi.
\end{equation}
The coefficients in \eqref{eq:formal-polynomial} are well defined.
Indeed, for $|\alpha|\le3$ and $0<|\xi|<\rho<1$,
$|D^\alpha\Gamma(-\xi)|\le C_{11}|\xi|^{-4-|\alpha|}
\le C_{11}|\xi|^{-8}$, and $\mathcal M_4(\rho)$ in
\eqref{eq:moment} is finite.

Fix $0<r<\rho/4$ and $x\in B_r$.
For $|\xi|>2r$, Taylor's formula yields
\begin{equation}\label{eq:far}
 \left|\Gamma(x-\xi)-
 \sum_{|\alpha|\le3}\frac{x^\alpha}{\alpha!}
 D^\alpha\Gamma(-\xi)\right|
 \le C_{12}r^4|\xi|^{-8}.
\end{equation}
For $|\xi|\le2r$, use $\Gamma(x-\xi)\ge0$ and
\[
 r^k|\xi|^{-4-k}
 \le 2^{4-k}r^4|\xi|^{-8}
 \quad\text{for }k=0,1,2,3.
\]
Integrating the near-field bound over $K\cap B_{2r}$ and
\eqref{eq:far} over $K\cap(B_\rho\setminus B_{2r})$ gives
\begin{equation}\label{eq:V-lower}
 V(x)-Q_3(x)\ge-C_{13}\mathcal M_4(\rho)r^4
 \quad\text{for }x\in B_r.
\end{equation}

To identify $-Q_3$ as the Taylor polynomial of $f_0$ through degree
three, we estimate the mean of $|V-Q_3|$. For $\xi\in B_{2r}$,
the inclusion $B_r-\xi\subset B_{3r}$ gives
$\int_{B_r}\Gamma(x-\xi)\,dx\le\int_{B_{3r}}\Gamma(x)\,dx=C_{14}r^2$.
Moreover,
$|K\cap B_{2r}|\le(2r)^8\mathcal M_4(\rho)$.
Consequently,
\[
 \frac{1}{|B_r|}
 \int_{B_r}\int_{K\cap B_{2r}}\Gamma(x-\xi)\,d\xi\,dx
 \le C_{15}\mathcal M_4(\rho)r^4.
\]
On $K\cap B_{2r}$ the preceding double integral controls the contribution
of $\Gamma$, while $r^k|\xi|^{-4-k}\le 2^{4-k}r^4|\xi|^{-8}$ controls
each Taylor term. Using \eqref{eq:far} on $K\cap(B_\rho\setminus B_{2r})$
as well, we obtain
\begin{equation}\label{eq:V-average}
 \frac{1}{|B_r|}\int_{B_r}|V-Q_3|
 \le C_{16}\mathcal M_4(\rho)r^4.
\end{equation}

Let $T_3f_0$ be the Taylor polynomial of $f_0$ at zero through
degree three. Harmonicity gives
\[
 |f_0(x)-T_3f_0(x)|\le C_{17}r^4
 \quad\text{for }x\in B_r,\quad 0<r<\rho/4.
\]
In view of \eqref{eq:cubic} and \eqref{eq:V-average},
\[
 \frac{1}{|B_r|}\int_{B_r}|T_3f_0+Q_3|=o(r^3)
 \quad\text{as }r\downarrow0.
\]
If $P_k$ were the lowest nonzero homogeneous term of $T_3f_0+Q_3$,
then $k\le3$ and $r^{-k}\fint_{B_r}|T_3f_0+Q_3|\to\fint_{B_1}|P_k|>0$
as $r\downarrow0$. The preceding mean estimate rules this out.
Substituting $T_3f_0=-Q_3$ into $R=f_0+V$ and using \eqref{eq:V-lower}
gives
\[
 R=(f_0-T_3f_0)+(V-Q_3)\ge-C_{18}r^4
 \quad\text{in }B_r
\]
for all sufficiently small $r$.
In fact, \eqref{eq:V-average} and the harmonic Taylor estimate give
\[
 \frac1{|B_r|}\int_{B_r}|R|\le C_{19}r^4.
\]
Since $R=-P\le C_{8}(2r)^4$ on $K\cap B_{2r}$, both $R_-$ and
$(R-C_{8}(2r)^4)_+$ are subharmonic on $B_{2r}$. For $x\in B_r$,
apply the mean-value inequality on $B_r(x)\subset B_{2r}$ to
each truncation. The bound for the mean of $|R|$ on $B_{2r}$ gives
$\|R\|_{L^\infty(B_r)}\le C_{20}r^4$ for all sufficiently small $r$.
\end{proof}

\begin{remark}
Under the hypotheses of Theorem~\ref{thm:moment} we have
$H(r)+D(r)\le C_{21}r^8$ for small $r$. For the energy bound
take $0\le\eta\le1$ in $C_c^\infty(B_{2r})$ with $\eta=1$ on $B_r$
and $|\nabla\eta|\le 2/r$.
Testing $\Delta R=-\ind_K$ with $\eta^2 R$ and using Young's inequality gives
\[
 \int_{B_r}|\nabla R|^2
 \le C_{22}r^{-2}\int_{B_{2r}}R^2
       +C_{23}\int_{K\cap B_{2r}}|R|
 \le C_{24}r^{12}.
\]
Indeed, Theorem~\ref{thm:moment} bounds $|R|$ by $C_6(2r)^4$ on
$B_{2r}$. The two terms are then $O(r^{12})$ since
$|B_{2r}|=O(r^6)$ and $|K\cap B_{2r}|\le(2r)^8\mathcal M_4(\rho)$.
By \eqref{eq:logfrequency},
$N(r)-\gamma(r)=(D(r)-\gamma(r)H(r))/M(r)$.
Since $M(r)\ge r^8\ell(r)^3$, we obtain
$N(r)=\gamma(r)+O(\ell(r)^{-3})\to4$ as $r\downarrow0$.
Thus each ordinary rank-two pair satisfying the moment condition
belongs to $\mathcal E_4$ in Theorem~\ref{thm:parameter}.
\end{remark}

Recall that $\mu(r)=|K\cap B_r|$. Integrating
$|\xi|^{-8}=\rho^{-8}+8\int_{|\xi|}^{\rho}s^{-9}\,ds$
over $K\cap B_\rho$ and reversing the order of integration by
Tonelli's theorem gives
\begin{equation}\label{eq:moment-volume}
 \mathcal M_4(\rho)
 =\rho^{-8}\mu(\rho)+8\int_0^\rho\frac{\mu(s)}{s^9}\,ds.
\end{equation}
In particular, fix $\alpha>0$. Each of the bounds
\[
 \mu(r)\le C_{25}r^{8+\alpha},
 \qquad
 \mu(r)\le\frac{C_{26}r^8}{(\log(1/r))^{1+\alpha}}
\]
implies $\mathcal M_4(\rho)<\infty$ in Theorem~\ref{thm:moment}
when it holds for all small $r>0$. Indeed, the corresponding
integrands in \eqref{eq:moment-volume} are bounded near zero by
multiples of $s^{\alpha-1}$ and $1/(s\ell(s)^{1+\alpha})$, respectively.

We next construct a harmonic quartic correction to $P$. With $b$ and $S$ as in Section~\ref{sec:intro}, set
\begin{equation}\label{eq:quartic-polynomial}
 p_4(y,z)=S(y)-\frac{|z|^2}{4}\Delta_yS(y)
                   +\frac{|z|^4}{64}\Delta_y^2S,\qquad
 P_4=p_2+p_3+p_4.
\end{equation}

\begin{lemma}\label{lem:quartic-polynomial}
The polynomial $p_4$ is harmonic and homogeneous of degree four.
There exist $C_{27},r_3>0$ such that
\[
 \Delta P_4=1,\qquad
 P_4(y,z)\ge
 \frac{\lambda_{\min}(A)}4
 |z+A^{-1}b(y)|^2-C_{27}r^5
 \quad\text{for }(y,z)\in B_r,\quad 0<r<r_3.
\]
\end{lemma}

\begin{proof}
The polynomial $b$ is quadratic and $S$ is quartic.
Since the normal dimension is two,
$\Delta_z|z|^2=4$ and $\Delta_z|z|^4=16|z|^2$.
The terms in $\Delta p_4$ therefore cancel in
\eqref{eq:quartic-polynomial}.

For $(y,z)\in B_r$, polynomial expansion gives
\[
 |p_3-z\cdot b|\le C_{28}r|z|^2,\qquad
 |p_4-S|\le C_{29}r^2|z|^2,\qquad
 |b(y)|\le C_{30}r^2.
\]
Completing the square in the normal variable $z$ gives
\[
 p_2+z\cdot b+S
 =\frac12(z+A^{-1}b)^{\mathsf T}
 A(z+A^{-1}b).
\]
Since $|z|^2\le2|z+A^{-1}b|^2+C_{31}r^4$, we have
$|p_3-z\cdot b|+|p_4-S|\le C_{32}r|z+A^{-1}b|^2+C_{33}r^5$.
Choose $r$ so small that $C_{32}r\le\lambda_{\min}(A)/4$ and
absorb the term in $|z+A^{-1}b|^2$ into the completed square.
The Laplacian identity follows from
$\Delta p_2=1$ and harmonicity of $p_3,p_4$.
\end{proof}

\begin{remark}
For $(x_0,t)\in\mathcal E_4$, Theorem~\ref{prop:quartic-endpoint}
gives $u^t(x_0+X)-P_4(X)=Q_*(X)-p_4(X)+o(|X|^4)$ as $X\to0$
in the coordinates at $x_0$. On $L$ we have
$(Q_*-p_4)(y,0)=Q_*(y,0)-S(y)\ge0$.
\end{remark}

\section{Frequency estimates and parameter projection}

Let $u$ solve \eqref{eq:obstacle} and assume
\eqref{eq:quadratic}--\eqref{eq:ordinary}. Then $R=u-p_2-p_3$
satisfies $-\Delta R=\ind_K$ in $B_1$, where $K=\{u=0\}\cap B_1$.
To prove Theorem~\ref{thm:frequency}, we differentiate the height
and energy in \eqref{eq:HD}. Define
\begin{equation}\label{eq:IBJ}
 I(r)=r^{-4}\int_{B_r}R\Delta R,\qquad
 J(r)=r^{-4}\int_{B_r}(x\cdot\nabla R)\Delta R,\qquad
 \mathcal B_\nu(r)=r^{-3}\int_{\partial B_r}(\partial_\nu R)^2,
\end{equation}
where $\nu=x/r$ is the outward unit normal on $\partial B_r$.
Since $R\in C^{1,1}_{\mathrm{loc}}(B_1)$, the functions
$H,D,I,J$ and $\mathcal B_\nu$ are locally absolutely continuous
for $0<r<1$. We understand identities involving their derivatives
to hold for almost every radius in the indicated range.

\begin{lemma}\label{lem:frequency-identities}
For all sufficiently small $r>0$,
\[
 D(r)\ge3H(r).
\]
Furthermore,
\begin{equation}\label{eq:radial-identities}
 H'=\frac2r(D+I),\qquad
 D'=\frac2r(\mathcal B_\nu-J),\qquad
 \mathcal B_\nu H\ge(D+I)^2.
\end{equation}
The modified frequency satisfies
\begin{equation}\label{eq:Nprime}
 N'\ge
 \frac{2}{rM}\left(NI-J+\frac{I^2}{M}\right)
 +\gamma'\frac{a}{M}.
\end{equation}
\end{lemma}

\begin{proof}
Because $p_3$ is harmonic and homogeneous of degree three,
integration by parts gives
\[
 r^{-4}\int_{B_r}\nabla w\cdot\nabla p_3
 =3r^{-5}\int_{\partial B_r}wp_3,
 \qquad
 r^{-4}\int_{B_r}|\nabla p_3|^2
 =3r^{-5}\int_{\partial B_r}p_3^2.
\]
Cancelling the cross terms gives
\[
 D(r)-3H(r)
 =r^{-4}\int_{B_r}|\nabla w|^2
  -3r^{-5}\int_{\partial B_r}w^2\ge0
\]
by \eqref{eq:ordinary}.

Integration by parts gives
$D+I=r^{-4}\int_{\partial B_r}R\partial_\nu R$.
Differentiating $H(r)=\int_{\partial B_1}R(r\theta)^2\,d\theta$
therefore gives $rH'=2(D+I)$, while Cauchy--Schwarz on
$\partial B_r$ yields $(D+I)^2\le H\mathcal B_\nu$.
For the formula for $D'$ in \eqref{eq:radial-identities}, integrate
the divergence of $x|\nabla R|^2-2(x\cdot\nabla R)\nabla R$ over
$B_r$. The weak divergence theorem applies since $R$ is locally
$C^{1,1}$.

By \eqref{eq:logfrequency}, $ra'=2\gamma a$.
Thus
\[
 M'=\frac2r(D+\gamma a+I),\qquad
 (D+\gamma a)'=\frac2r(\mathcal B_\nu+\gamma^2a-J)+\gamma'a.
\]
Applying Cauchy--Schwarz to the boundary terms together with
the scalar components $\gamma\sqrt a$ and $\sqrt a$ gives
\[
 (\mathcal B_\nu+\gamma^2a)(H+a)
 \ge(D+I+\gamma a)^2.
\]
Substitution in the derivative of
$N=(D+\gamma a)/M$ gives \eqref{eq:Nprime}.
\end{proof}

\begin{lemma}\label{lem:negative-source}
There exist $C_{34},r_4>0$ such that
\begin{equation}\label{eq:source-estimates}
 I(r)\ge-C_{34}r^8,\qquad
 N(r)I(r)-J(r)\ge-C_{34}N(r)r^8
 \quad\text{for }0<r<r_4.
\end{equation}
\end{lemma}

\begin{proof}
Since $\gamma(r)\ge3$ for sufficiently small $r$,
Lemma \ref{lem:frequency-identities} gives $N(r)\ge3$.
On $K$, nonnegativity and differentiability of $u$ imply
$u=0$ and $\nabla u=0$. Hence
\[
 R=-p_2-p_3,\qquad
 x\cdot\nabla R=-2p_2-3p_3
 \quad\text{on }K.
\]
Using $\Delta R=-\ind_K$, we obtain
\begin{equation}\label{eq:source-polynomial}
 NI-J=r^{-4}\int_{K\cap B_r}
       \bigl((N-2)p_2+(N-3)p_3\bigr).
\end{equation}

For a number $n_0\ge3$, put
$S_{n_0}=(n_0-2)p_2+(n_0-3)p_3$.
If $S_{n_0}(y,z)<0$ in $B_r$, then
\eqref{eq:p3-bound} and
$(n_0-3)/(n_0-2)\le1$ imply
\[
 \kappa|z|^2<C_{7}r^2|z|.
\]
Consequently, $(S_{n_0})_-$ is supported in
$\{|z|\le C_{35}r^2\}\cap B_r$ and is bounded by
$C_{36}n_0r^4$.
This tube has six-dimensional volume at most $C_{37}r^8$.
Taking $n_0=N(r)$ in \eqref{eq:source-polynomial} proves
the second bound in \eqref{eq:source-estimates}.

Similarly, $P<0$ implies $|z|\le C_{38}r^2$, and
$P\ge-C_{8}r^4$ by \eqref{eq:polynomial-lower}.
Since $I=r^{-4}\int_{K\cap B_r}P$, the first bound follows.
\end{proof}

\begin{proof}[Proof of Theorem \ref{thm:frequency}]
By Lemmas \ref{lem:frequency-identities} and
\ref{lem:negative-source}, and by
$\gamma'=-3/(2r\ell^2)$, there exist $C_{39},r_5>0$ such that
\begin{equation}\label{eq:two-differential}
 N'\ge-\frac{C_{39}N}{r\ell^3}-\frac{3}{2r\ell^2},
 \qquad
 \frac{M'}M\ge\frac{2N}{r}-\frac{C_{39}}{r\ell^3}
 \quad\text{for }0<r<r_5.
\end{equation}
As $N\ge3$, the differential inequality for $N$ implies
\[
 N'\ge-
 \left(\frac{C_{39}}{r\ell^3}+\frac1{2r\ell^2}\right)N.
\]
Put $\xi(r)=C_{39}/(r\ell(r)^3)+1/(2r\ell(r)^2)$. Since $\xi$ is
integrable at zero, $\exp(\int_0^r \xi(s)\,ds)$ tends to one as
$r\downarrow0$. Its product with $N(r)$ is nonnegative and
nondecreasing in $r$. Thus $N$ is bounded near zero and has
a finite limit $\lambda\ge3$.
Integrating the first inequality in
\eqref{eq:two-differential}, now using boundedness of $N$,
gives
\begin{equation}\label{eq:N-lower}
 N(r)\ge\lambda-\frac{3}{2\ell(r)}
                    -\frac{C_{40}}{\ell(r)^2}.
\end{equation}

If $\lambda>4$, convergence implies $N(r)\ge4+\delta$
for some $\delta>0$ and all sufficiently small $r$.
The second inequality in \eqref{eq:two-differential}
then yields $M(r)\le C_{41}r^{8+\delta}$ after integration.
This contradicts $M(r)\ge a(r)=r^8\ell(r)^3$.
Thus $\lambda\le4$.

Suppose now that $\lambda=4$.
Combining \eqref{eq:N-lower} and
\eqref{eq:two-differential}, we find
\[
 \frac{d}{dr}\log\frac{M(r)}{r^8\ell(r)^3}
 \ge-\frac{C_{42}}{r\ell(r)^2}.
\]
The right-hand side is integrable at zero.
Integrating from $r$ to a fixed small radius proves
\begin{equation}\label{eq:H-bound}
 H(r)\le M(r)\le C_{43}r^8\ell(r)^3.
\end{equation}

Since $\Delta(-R)=\ind_K\ge0$, $R_-$ is subharmonic.
It is therefore bounded above in $B_{2r}$ by the harmonic
extension of $R_-|_{\partial B_{2r}}$. The Poisson formula
and Cauchy--Schwarz give
\[
 \sup_{B_r}R_-
 \le C_{44}
 \left((2r)^{-5}\int_{\partial B_{2r}}R^2\right)^{1/2}
 =C_{44}H(2r)^{1/2}.
\]
Applying \eqref{eq:H-bound} at $2r$ and using $\ell(2r)\le\ell(r)$
gives $\sup_{B_r}R_-\le C_{45}r^4\ell(r)^{3/2}$ for all sufficiently
small $r$, as required in \eqref{eq:log-conclusion}.
\end{proof}

\paragraph{General logarithmic cutoff.}
For a real number $\beta>1$, define
\[
 \begin{aligned}
 a_{\beta}(r)&=r^8\ell(r)^\beta,&
 \gamma_{\beta}(r)&=4-\frac{\beta}{2\ell(r)},\\
 M_{\beta}(r)&=H(r)+a_{\beta}(r),&
 N_{\beta}(r)&=\frac{D(r)+\gamma_{\beta}(r)a_{\beta}(r)}{M_{\beta}(r)}.
 \end{aligned}
\]
All radii below are sufficiently small that $\gamma_{\beta}\ge3$.
Using $I$ and $J$ from \eqref{eq:IBJ}, put
$F_{\beta}(r)=I(r)/M_{\beta}(r)$.
Lemmas~\ref{lem:frequency-identities} and \ref{lem:negative-source} give
$D\ge3H$, $I\ge-C_{46}r^8$, and
$N_{\beta}I-J\ge-C_{47}N_{\beta}r^8$. The frequency differentiation identity therefore yields
\begin{equation}\label{eq:new-frequency-error}
 N_{\beta}'(r)\ge \frac{2F_{\beta}(r)^2}{r}
 -\frac{C_{48}N_{\beta}(r)}{r\ell(r)^\beta}
 -\frac{\beta}{2r\ell(r)^2},
 \qquad
 \frac{M_{\beta}'(r)}{M_{\beta}(r)}=\frac{2}{r}\bigl(N_{\beta}(r)+F_{\beta}(r)\bigr).
\end{equation}
Since $\beta>1$, both $1/(r\ell(r)^\beta)$ and $1/(r\ell(r)^2)$
are integrable at zero. Using $N_\beta\ge3$ and the integrating
factor argument in the proof of Theorem~\ref{thm:frequency}, we obtain
a finite limit $\lambda_\beta=\lim_{r\downarrow0}N_\beta(r)\ge3$.
Here $N_3=N$ and $\lambda_3=\lambda$ refer to the choice $\beta=3$
in the rank-two calculation. If $\lambda_\beta>4$, the identity for
$M_\beta'/M_\beta$ and $F_\beta\ge-C_{46}\ell^{-\beta}$ would yield
$M_\beta(r)=O(r^{8+\delta})$ for some $\delta>0$, contrary to
$M_\beta\ge a_\beta$. Hence $\lambda_\beta\le4$.

\begin{lemma}\label{lem:new-doubling}
For every $\varepsilon>0$, there exist $C_{49},r_1>0$ such that
\[
 C_{49}^{-1}\left(\frac{R_0}{r}\right)^{2\lambda_{\beta}-\varepsilon}
 \le\frac{M_{\beta}(R_0)}{M_{\beta}(r)}
 \le C_{49}\left(\frac{R_0}{r}\right)^{2\lambda_{\beta}+\varepsilon}
 \quad\text{for }0<r\le R_0<r_1.
\]
\end{lemma}
\begin{proof}
Since $N_{\beta}$ is bounded, integration of \eqref{eq:new-frequency-error} gives
\[
 \int_0^{r_1}\frac{F_{\beta}(s)^2}{s}\,ds<\infty.
\]
Indeed, on $(r,r_1)$ the integral of $F_\beta(s)^2/s$ is bounded
by $(N_\beta(r_1)-N_\beta(r))/2$ plus a constant independent of $r$,
since the two error terms in \eqref{eq:new-frequency-error} are
integrable at zero.
After decreasing $r_1$, we have
$|N_{\beta}(s)-\lambda_{\beta}|\le\varepsilon/4$ for $s<r_1$.
By Cauchy--Schwarz and Young's inequality,
\[
 2\left|\int_r^{R_0}\frac{F_{\beta}(s)}s\,ds\right|
 \le\frac\varepsilon2\log(R_0/r)+C_{50}
 \quad\text{for }0<r\le R_0<r_1.
\]
Integrating the identity for $M_\beta'/M_\beta$ in
\eqref{eq:new-frequency-error} from $r$ to $R_0$ gives both bounds
for $M_\beta(R_0)/M_\beta(r)$.
\end{proof}

\begin{lemma}\label{lem:new-compactness}
Suppose $\lambda_\beta<4$. Then $\lambda_\beta=3$ and $h(r)>0$
for all sufficiently small $r>0$. For every sequence $r_k\downarrow0$,
a subsequence of the functions
\[
 q_k(x)=\frac{R(r_kx)}{h(r_k)}
 \quad\text{for }x\in B_{1/r_k},
\]
converges strongly in $H^1_{\mathrm{loc}}(\mathbb R^6)$ to a nonzero harmonic
homogeneous cubic polynomial $q$. The convergence also holds smoothly on
compact subsets of $\mathbb R^6\setminus L$, and
$\int_{\partial B_1}q^2=1$.
\end{lemma}
\begin{proof}
Fix $\varepsilon>0$ such that $2\lambda_{\beta}+\varepsilon<8$.
Lemma \ref{lem:new-doubling}, with $R_0$ fixed, gives
$M_{\beta}(r)\ge C_{51}^{-1}r^{2\lambda_{\beta}+\varepsilon}$.
Consequently $a_{\beta}(r)/M_{\beta}(r)\to0$, so $H(r)/M_{\beta}(r)\to1$ and
$h(r)>0$ for all sufficiently small $r$.
For $0<t\le1$, Lemma~\ref{lem:new-doubling} gives
$H(rt)/H(r)\le 2C_{49}t^{2\lambda_\beta-\varepsilon}$ for small $r$.
For $1\le t\le T$ it bounds the ratio by
$2C_{49}t^{2\lambda_\beta+\varepsilon}$ once $rT<r_1$ and $H(r)\ge M_\beta(r)/2$.
Since $D\le N_{\beta}M_{\beta}$, the scaling identities
\[
 \int_{B_T}|\nabla q_k|^2
 =T^4\frac{D(r_kT)}{H(r_k)},\qquad
 \int_{B_T}q_k^2
 =\int_0^T t^5\frac{H(r_kt)}{H(r_k)}\,dt
\]
therefore give uniform $H^1(B_T)$ bounds for each fixed $T>0$.
By a diagonal extraction, $q_k$ converges weakly in $H^1_{\mathrm{loc}}$
and strongly in $L^2_{\mathrm{loc}}$ to a function $q$.
Compactness of the trace map from $H^1(B_2)$ to $L^2(\partial B_1)$ gives
$\int_{\partial B_1}q^2=1$.

The polynomial bound $p_2+p_3\ge(\kappa/2)|z|^2-C_{52}r^4$ gives
$R\le C_{52}r^4$ on $K\cap B_r$.
Thus $R_-$ and $(R-C_{52}r^4)_+$ are subharmonic in $B_r$.
Their interior mean-value estimates, the preceding $L^2$ bounds, and
$r_k^4/h(r_k)\to0$ show that $q_k$ is uniformly bounded on every fixed
compact subset of $\mathbb R^6$.
On $K\cap B_r$, \eqref{eq:polynomial-lower} and \eqref{eq:cubic}
give $(\kappa/2)|z|^2\le C_8r^4+|R|$, hence $|z|\le C_{53}r^{3/2}$.
It follows that $q_k$ is harmonic on every compact subset of
$\mathbb R^6\setminus L$ once $k$ is large.
Hence $q$ is harmonic there, and interior harmonic estimates give smooth
convergence away from $L$.

The plane $L$ has zero local $H^1$ capacity. For $0<\delta<1$,
truncate $\log(|z|/\delta^2)/\log(1/\delta)$ to $[0,1]$ and
set the value at $z=0$ to zero. These cutoffs tend to one off $L$,
and their Dirichlet integrals in $\R^2$ equal $2\pi/\log(1/\delta)$.
Testing the harmonic equation for $q$ off $L$ against a smooth test
function multiplied by these cutoffs, and using
$q\in H^1_{\mathrm{loc}}$, proves $\Delta q=0$ in all of $\mathbb R^6$.

We next prove $\nabla q_k\to\nabla q$ in $L^2_{\mathrm{loc}}(\R^6)$.
Let $\mu_k=-\Delta q_k$, a nonnegative measure.
Distributional convergence and $\Delta q=0$ imply
$\int\chi\,d\mu_k\to0$ for every nonnegative smooth compactly supported
function $\chi$. For any compact set $A'\subset\R^6$, choosing
$\chi\ge1$ on $A'$ gives $\mu_k(A')\to0$. In particular, for
$\eta\in C_c^\infty(\R^6)$ with $\eta\ge0$, the uniform bound on
$|q_k|$ on $\operatorname{supp}\eta$ gives $\int\eta q_k\,d\mu_k\to0$.
Integration by parts yields
\[
 \int\eta|\nabla q_k|^2
 =-\int q_k\nabla q_k\cdot\nabla\eta
   +\int\eta q_k\,d\mu_k.
\]
Since $q_k\nabla\eta\to q\nabla\eta$ strongly in $L^2$ and
$\nabla q_k\rightharpoonup\nabla q$ weakly in $L^2_{\rm loc}$,
the integrals $-\int q_k\nabla q_k\cdot\nabla\eta$ tend to
$-\int q\nabla q\cdot\nabla\eta=\int\eta|\nabla q|^2$.
Together with $\int\eta q_k\,d\mu_k\to0$, this proves convergence
of the norms of $\sqrt\eta\,\nabla q_k$ to that of their weak limit
$\sqrt\eta\,\nabla q$. Taking $\eta=1$ on any prescribed ball
gives strong convergence in $H^1_{\rm loc}$.

For every $t>0$, strong gradient convergence and compact trace convergence
now give
\[
 \frac{t\int_{B_t}|\nabla q|^2}{\int_{\partial B_t}q^2}
 =\lim_{k\to\infty}\frac{D(r_kt)}{H(r_kt)}
 =\lambda_{\beta}.
\]
Indeed, if $q$ vanished on $\partial B_t$, uniqueness for the
Dirichlet problem and analytic continuation would give $q\equiv0$,
contrary to $\int_{\partial B_1}q^2=1$. For the last equality, use
$D/H=N_\beta+(N_\beta-\gamma_\beta)a_\beta/H$ at $r=r_kt$
and $a_\beta(r)/H(r)\to0$ as $r\downarrow0$.
The equality case in the harmonic frequency identity implies that $q$
is homogeneous of degree $\lambda_{\beta}$. Analyticity then makes
$\lambda_{\beta}$ an integer. Since $3\le\lambda_{\beta}<4$, we obtain
$\lambda_{\beta}=3$.
\end{proof}

Write $V=\mathcal V(L)$ for the subspace defined in Section~\ref{sec:intro}.
\begin{lemma}\label{lem:new-cubic-form}
Every polynomial $q$ in Lemma \ref{lem:new-compactness} belongs to
$V^\perp$. There is a nonzero homogeneous cubic polynomial $Q_0$
on $\mathbb R^4$ such that
\[
 q(y,z)=Q_0(y)-\frac{|z|^2}{4}\Delta_yQ_0(y)
 \quad\text{for }(y,z)\in\mathbb R^4\times\mathbb R^2.
\]
\end{lemma}
\begin{proof}
Fix $Q\in V$ and define
$c_Q(r)=r^{-3}\int_{\partial B_1}R(r\theta)Q(\theta)\,d\theta$.
Green's identity and homogeneity give
\[
 c_Q'(r)=-r^{-11}\int_{K\cap B_r}Q(x)\,dx.
\]
Since $Q|_L=0$, we have $|Q(y,z)|\le C_{54}r^2|z|$ in $B_r$.
The contact inclusion $|z|\le C_{53}r^{3/2}$ therefore gives
$|\int_{K\cap B_r}Q|\le C_{55}r^{21/2}$.
Thus $|c_Q'(r)|\le C_{55}r^{-1/2}$.
Because $R=o(r^3)$, the limit of $c_Q$ at zero is zero, and integration
yields
\[
 \left|\int_{\partial B_1}R(r\theta)Q(\theta)\,d\theta\right|
 \le C_{56}r^{7/2}.
\]
By Lemma \ref{lem:new-doubling} with $\lambda_{\beta}=3$, for every
$\varepsilon>0$ we have $h(r)\ge C_{57}^{-1}r^{3+\varepsilon/2}$.
Choosing $\varepsilon<1$ and passing to the normalized limit proves
$q\perp V$.

The following argument applies to any $q\in V^\perp$.
For $O\in O(2)$ set $q_O(y,z)=q(y,Oz)$. Since $q_O=q$ on $L$,
we have $q_O-q\in V$. The map $q\mapsto q_O$ is an isometry
preserving $V$, so $q_O-q\in V^\perp$ as well. Thus $q_O=q$ for
all $O\in O(2)$. With $Q_0(y)=q(y,0)$, homogeneity gives
$q(y,z)=Q_0(y)+|z|^2\ell_0(y)$ for a linear function $\ell_0$.
The equation $\Delta q=0$ gives $\ell_0=-\Delta_yQ_0/4$.
Thus restriction to $L$ is injective on $V^\perp$ and $Q_0\ne0$
for $q\ne0$. Conversely, for any homogeneous cubic $Q_0$ on $L$,
$Q_0-|z|^2\Delta_yQ_0/4$ is harmonic and restricts to $Q_0$.
Projecting this polynomial onto $V^\perp$ preserves its trace
on $L$. Hence restriction identifies $V^\perp$ with the space
of homogeneous cubics in four variables, of dimension $\binom{6}{3}=20$.
\end{proof}

\begin{proof}[Proof of the dichotomy and equivalences in Theorem~\ref{thm:dichotomy}]
For $\beta=3$, Lemma~\ref{lem:new-compactness} gives
$\lambda\in\{3,4\}$ and \eqref{eq:cubic-limit} when $\lambda=3$.
Lemma~\ref{lem:new-cubic-form} gives \eqref{eq:trace-form}.
If $\lambda_\beta=4$, Lemma~\ref{lem:new-doubling} gives
$H(r)\le C_{58}r^{8-\varepsilon}$ for each $\varepsilon>0$, with $C_{58}$ depending on $\varepsilon$.
Taking $\varepsilon=1$ in this bound and using
$\sup_{B_r}R_-\le C_{44}H(2r)^{1/2}$ gives (ii) with $\alpha=1/2$.
Conversely, assume (ii) and $\lambda_\beta=3$. Choose
$0<\varepsilon<2\alpha$ so that
$h(r)\ge C_{59}^{-1}r^{3+\varepsilon/2}$ at small radii.
For each fixed $T>0$, (ii) at radius $Tr$ gives
$\sup_{B_T}R_-(r\,\cdot)/h(r)\le
C_3C_{59}T^{3+\alpha}r^{\alpha-\varepsilon/2}\to0$.
Every limit in Lemma~\ref{lem:new-compactness} is therefore
nonnegative almost everywhere, hence everywhere by continuity.
This contradicts the oddness of a nonzero homogeneous cubic.
Thus (ii) implies $\lambda_{\beta}=4$ for every $\beta>1$.

Fix now $\beta>2$ and suppose $\lambda_{\beta}=4$.
Integrating \eqref{eq:new-frequency-error} without its nonnegative term
and using boundedness of $N_{\beta}$ gives
\[
 N_{\beta}(r)\ge4-\frac{\beta}{2\ell(r)}-C_{60}\ell(r)^{1-\beta}.
\]
Together with $I\ge-C_{46}r^8$, this yields
\[
 \frac{d}{dr}\log\frac{M_{\beta}(r)}{r^8\ell(r)^\beta}
 \ge-\frac{C_{61}}{r\ell(r)^{\beta-1}}
      -\frac{C_{62}}{r\ell(r)^\beta}.
\]
Both terms are integrable at zero because $\beta>2$.
Hence $H(r)\le M_{\beta}(r)\le C_{63}r^8\ell(r)^\beta$.
On $B_{2r}$ the functions $R_-$ and $(R-C_{52}(2r)^4)_+$ are
subharmonic. Their Poisson majorants on $B_{2r}$ and the bound
for $H(2r)$ give $\|R\|_{L^\infty(B_r)}\le C_{64}r^4\ell(r)^{\beta/2}$.
Taking $\beta=2+2\delta$ proves (iii). Conversely, (iii) with
$\delta=1$ implies (ii) with $\alpha=1/2$, since
$r^{1/2}\ell(r)^2\to0$ as $r\downarrow0$.
\end{proof}

\paragraph{Contact volume in the cubic case.}
For $0<r<1/4$, let $g_r$ be the harmonic function in $B_{2r}$
with boundary trace $R$, and let $G_{2r}$ be the positive Dirichlet
Green function for $-\Delta$ in $B_{2r}$.
\begin{lemma}\label{lem:trace-green}
For $0<r<1/4$, 
\[
 \int_{L\cap B_r}(g_r)_-\,d\mathcal H^4
 \le C_{65}\mu(2r)
 \left[1+\log\frac{C_{66}r^6}{\mu(2r)}\right].
\]
The right-hand side is defined to be zero if $\mu(2r)=0$.
The positive constants $C_{65},C_{66}$ depend only on the dimension,
and $C_{66}$ can be chosen so that the logarithm is nonnegative.
\end{lemma}

\begin{proof}
Put $V_r=R-g_r$. Then $V_r\in H^1_0(B_{2r})$ solves
$-\Delta V_r=\ind_K$ weakly in $B_{2r}$. Green's formula gives
\[
 V_r(x)=\int_{K\cap B_{2r}}G_{2r}(x,\xi)\,d\xi\ge0
 \quad\text{for }x\in B_{2r}.
\]
Since $R\ge0$ on $L$, this identity gives $(g_r)_-\le V_r$ on $L$.
The estimate $G_{2r}(x,\xi)\le C_{67}|x-\xi|^{-4}$ therefore yields
\[
 \int_{L\cap B_r}(g_r)_-\,d\mathcal H^4
 \le C_{67}\int_{K\cap B_{2r}}
 \int_{|y|<r}(|y-\xi_y|^2+|\xi_z|^2)^{-2}\,dy\,d\xi.
\]
For $\xi\in B_{2r}$ with $\xi_z\ne0$, integration in four-dimensional
polar coordinates gives
\[
 \int_{|y|<r}(|y-\xi_y|^2+|\xi_z|^2)^{-2}\,dy
 \le C_{68}\left[1+\log_+\frac r{|\xi_z|}\right],
 \qquad \log_+a=\max\{\log a,0\}.
\]
The exceptional set $\{\xi_z=0\}$ has six-dimensional measure zero.
For every $t\ge0$, the elementary volume estimate
\[
 |K\cap B_{2r}\cap\{|z|<re^{-t}\}|
 \le\min\{\mu(2r),C_{69}r^6e^{-2t}\}
\]
and the layer-cake formula imply
\[
 \int_{K\cap B_{2r}}\log_+\frac r{|\xi_z|}\,d\xi
 \le\frac{\mu(2r)}2
 \left[1+\log\frac{C_{69}r^6}{\mu(2r)}\right],
\]
after increasing $C_{69}$ to dominate $|B_2|$.
Combining these inequalities proves the assertion.
\end{proof}

\begin{proof}[Proof of the contact-volume assertions in Theorem~\ref{thm:dichotomy}]
Suppose that $\lambda=3$. The unit sphere of $\mathcal V(L)^\perp$ is
compact. Every polynomial on this sphere has a nonzero odd restriction
to $L$, by Lemma~\ref{lem:new-cubic-form}. Consequently,
\[
 \inf_{Q\in\mathcal V(L)^\perp,\ \|Q\|_{L^2(\partial B_1)}=1}
 \int_{L\cap B_1}Q_-\,d\HH^4>0.
\]
Given $r_j\downarrow0$, pass by Lemma~\ref{lem:new-compactness}
to a subsequence on which $R(r_j\,\cdot)/h(r_j)\to Q$ strongly in
$H^1(B_2)$ for a polynomial $Q$ in the infimum above. The map
taking $f\in H^1(B_2)$ to the harmonic function with trace
$f|_{\partial B_2}$ is bounded on $H^1(B_2)$ and fixes $Q$.
Its value at $R(r_j\,\cdot)/h(r_j)$ is $g_{r_j}(r_j\,\cdot)/h(r_j)$.
By interior estimates, these functions converge uniformly to $Q$
on $\overline B_1$. Hence
$(r_j^4h(r_j))^{-1}\int_{L\cap B_{r_j}}(g_{r_j})_-\,d\HH^4$
tends to $\int_{L\cap B_1}Q_-\,d\HH^4$ as $j\to\infty$.
Since these limits have a common positive lower bound and we
started with an arbitrary sequence, there exists $C_{70}>0$ such that
\[
 h(r)r^4\le C_{70}\int_{L\cap B_r}(g_r)_-\,d\HH^4
 \quad\text{for all sufficiently small }r>0.
\]
Lemma~\ref{lem:trace-green} now yields
\begin{equation}\label{eq:cubic-mass-lower}
 h(r)r^4\le C_{71}\mu(2r)
 \left[1+\log\frac{C_{66}r^6}{\mu(2r)}\right].
\end{equation}
In particular, $\mu(r)>0$ for every sufficiently small $r>0$.

The contact inclusion $|z|\le C_{53}r^{3/2}$ gives
$\mu(r)\le C_{72}r^7$, so
$\liminf_{r\downarrow0}\log\mu(r)/\log r\ge7$.
By Lemma~\ref{lem:new-doubling} and $H/M\to1$,
\[
 \lim_{r\downarrow0}\frac{\log h(r)}{\log r}=3.
\]
Fix $\varepsilon>0$. If $\mu(2r_j)\le r_j^{7+\varepsilon}$ along a
sequence tending to zero, the increasing function
$s\mapsto s[1+\log(C_{66}r_j^6/s)]$, for $0<s<C_{66}r_j^6$, and
\eqref{eq:cubic-mass-lower} would give
\[
 h(r_j)r_j^4\le C_{73}r_j^{7+\varepsilon}\ell(r_j).
\]
Since $\log h(r)/\log r\to3$, we have
$h(r_j)\ge r_j^{3+\varepsilon/2}$ for large $j$. Dividing by
$r_j^{7+\varepsilon/2}$ would give
$1\le C_{73}r_j^{\varepsilon/2}\ell(r_j)\to0$.
This proves \eqref{eq:volume-exponent}.
Finally, a contact-volume bound $\mu(r)\le C_{5}r^{7+\alpha}$ with
$\alpha>0$ excludes \eqref{eq:volume-exponent}. The frequency dichotomy
therefore gives $\lambda=4$ and the equivalent conclusions already proved.
\end{proof}

\paragraph{Capacity and the contact source.}
\begin{lemma}\label{lem:capacity-volume}
Assume \eqref{eq:obstacle} and
\eqref{eq:quadratic}--\eqref{eq:ordinary}. Suppose that
$N$ in \eqref{eq:logfrequency} is bounded near zero. Then
\[
 |K\cap B_r|\le
 C_{74}\frac{r^4\sqrt{M(r)}}{\log(1/r)}
 \quad\text{for all sufficiently small }r>0.
\]
If in addition $N(r)\to3$ as $r\downarrow0$, then for $h(r)=\sqrt{H(r)}$,
\[
 |K\cap B_{2r}|\le
 C_{75}\frac{r^4h(r)}{\log(1/r)}
 \quad\text{for all sufficiently small }r>0.
\]
\end{lemma}

\begin{proof}
By Lemma~\ref{lem:new-doubling}, with the fixed ratio eight,
$M(8r)\le C_{76}M(r)$ for all sufficiently small $r>0$.

The functions $R_-$ and $(R-C_{77}r^4)_+$ are subharmonic on $B_r$,
because $R=-P\le C_{77}r^4$ on $K\cap B_r$.
Applying the Poisson estimates on $B_{8r}$ to $R_-$ and
$(R-C_{77}(8r)^4)_+$ and using $M(8r)\le C_{76}M(r)$, we obtain
\[
 \|R\|_{L^\infty(B_{4r})}\le C_{78}\sqrt{M(r)}.
\]
Let $k_r$ be harmonic on $B_{4r}$ with boundary values $R$, and put
$W_r=R-k_r$. Then
\[
 -\Delta W_r=\mathbf1_K\quad\text{in }B_{4r},\qquad
 W_r=0\quad\text{on }\partial B_{4r},\qquad
 0\le W_r\le C_{79}\sqrt{M(r)}.
\]

For a compact set $E\subset B_{4r}$, define its relative capacity by
\[
 \operatorname{cap}_{B_{4r}}(E)
 =\inf\left\{\int_{B_{4r}}|\nabla\eta|^2:
       \eta\in H_0^1(B_{4r}),\ \eta\ge1
       \text{ quasi-everywhere on }E\right\}.
\]
Here quasi-everywhere means outside a set of zero Sobolev capacity.
Let $\phi_E\in H^1_0(B_{4r})$ be the unique minimizer in the
definition of $\operatorname{cap}_{B_{4r}}(E)$. Its equilibrium
measure is $\nu_E=-\Delta\phi_E$ in $B_{4r}$.
Thus $0\le\phi_E\le1$, $\phi_E=1$ quasi-everywhere on $E$,
$\nu_E$ is supported on $E$, and
$\nu_E(E)=\operatorname{cap}_{B_{4r}}(E)$.
Green reciprocity and positivity give
\[
 |K\cap E|
 \le\int_{K\cap B_{4r}}\phi_E\,dx
 =\int_E W_r\,d\nu_E
 \le C_{79}\sqrt{M(r)}\operatorname{cap}_{B_{4r}}(E).
\]
The first inequality uses the fact that Lebesgue measure charges no
set of zero Sobolev capacity.

On $K\cap B_r$, \eqref{eq:cubic} gives
$\kappa|z|^2\le p_2=-p_3-R=O(r^3)$.
Hence $K\cap B_r\subset\{|z|\le C_{80}r^{3/2}\}$.
Put $d_r=C_{80}r^{3/2}$ and take a smooth function
$\chi_r(y)$ equal to one for $|y|\le r$, supported in $|y|<3r$,
with $|\nabla\chi_r|\le C_{81}/r$.
Define
\[
 \psi_r(z)=
 \begin{cases}
 1,&|z|\le d_r,\\
 \dfrac{\log(r/|z|)}{\log(r/d_r)},&d_r<|z|<r,\\
 0,&|z|\ge r.
 \end{cases}
\]
The function $\chi_r\psi_r$ belongs to $H_0^1(B_{4r})$ and is one
on $K\cap\overline B_r$.
Direct integration in the two normal variables gives
\[
 \int_{\mathbb R^2}|\nabla\psi_r|^2
 =\frac{2\pi}{\log(r/d_r)},\qquad
 \int_{\mathbb R^2}\psi_r^2
 \le\frac{C_{82}r^2}{\log(r/d_r)^2}.
\]
Consequently,
\[
 \operatorname{cap}_{B_{4r}}(K\cap\overline B_r)
 \le C_{83}\frac{r^4}{\log(1/r)}.
\]
Taking $E=K\cap\overline B_r$ in the inequality
$|K\cap E|\le C_{79}\sqrt{M(r)}\operatorname{cap}_{B_{4r}}(E)$
gives the bound for $|K\cap B_r|$.

When $N(r)\to3$, we have $\log M(r)/\log r\to6$ as $r\downarrow0$,
so $a(r)/M(r)\to0$. Since $M=h^2+a$, it follows that
$\sqrt{M(r)}\le2h(r)$ for small $r$. By Lemma~\ref{lem:new-doubling}
with radius ratio two, $M(2r)\le C_1M(r)$. Applying the volume
estimate at $2r$ and using $\ell(2r)=\ell(r)-\log 2$ gives the
bound for $|K\cap B_{2r}|$.
\end{proof}

\paragraph{The fourth-order expansion.}
For a fixed sufficiently small $\rho>0$, write $\Gamma(x)=|x|^{-4}/(4|\mathbb S^5|)$
for $x\ne0$ and put
\[
 V(x)=\int_{K\cap B_\rho}\Gamma(x-\xi)\,d\xi,\qquad
 f=R-V\quad\text{in } B_\rho.
\]
Then $f$ is harmonic. Let $\mathcal T_j f$ denote its Taylor polynomial
through degree $j$ at the origin. For $\xi\ne0$ define
\[
 T_{j,\xi}(x)=\sum_{|\alpha|=j}
 \frac{D^\alpha\Gamma(-\xi)}{\alpha!}x^\alpha
 \quad\text{for }j\in\{0,\ldots,4\}.
\]
Each $T_{j,\xi}$ is harmonic and homogeneous of degree $j$.
Let $\mathcal H_4$ be the space of harmonic homogeneous polynomials
of degree four on $\R^6$, with inner product $\langle\cdot,\cdot\rangle$
and norm $\|\cdot\|$ from $L^2(\mathbb S^5)$.
For $t>\log(1/\rho)$ set $r=e^{-t}$ and
\begin{equation}\label{eq:quartic-truncation}
 Q_t=\mathcal T_4 f-\mathcal T_3 f
       +\int_{K\cap(B_\rho\setminus B_r)}T_{4,\xi}\,d\xi
       \in\mathcal H_4.
\end{equation}

\begin{lemma}\label{lem:quartic-improvement}
Suppose that \eqref{eq:obstacle} and \eqref{eq:quadratic}--\eqref{eq:cubic} hold and that
\begin{equation}\label{eq:quartic-mass-input}
 \mu(r)\le C_{201}r^8\ell(r)^\sigma
 \quad\text{for }0<r<\rho
\end{equation}
for some $\sigma\ge0$. Then for all sufficiently small $r=e^{-t}$,
\begin{equation}\label{eq:quartic-improvement}
 \|Q_t\|+r^{-4}\|R\|_{L^\infty(B_r)}
 \le C_{202}t^\sigma,\qquad
 \mu(r)\le C_{203}r^8t^{\sigma-1}.
\end{equation}
If $\sigma=0$, then $\mathcal M_4(\rho)<\infty$.
\end{lemma}

\begin{proof}
By \eqref{eq:quartic-mass-input}, the integrals of $T_{j,\xi}$
over $K\cap B_\rho$ converge absolutely coefficientwise for $j\le3$.
Put
\[
 B=\mathcal T_3 f+\sum_{j=0}^3\int_{K\cap B_\rho}T_{j,\xi}\,d\xi,
 \qquad
 U_r(x)=\int_{K\cap B_{2r}}\Gamma(x-\xi)\,d\xi.
\]
We claim that
\begin{equation}\label{eq:quartic-taylor-splitting}
 \sup_{\overline B_r}|R-B-Q_t-U_r|+\fint_{B_r}U_r
 \le C_{204}r^4t^\sigma
 \quad\text{for }0<r<\rho/4.
\end{equation}
Indeed, for $0\le j\le3$ the annuli
$2^{-k}r<|\xi|\le2^{1-k}r$, $k\ge0$, give
\[
 r^j\int_{K\cap B_{2r}}|\xi|^{-4-j}\,d\xi
 \le C_{205}r^4\sum_{k=0}^{\infty}2^{-(4-j)k}(t+k)^\sigma
 \le C_{206}r^4t^\sigma.
\]
For the fourth-order term we use
$r^4\int_{K\cap(B_{2r}\setminus B_r)}|\xi|^{-8}\,d\xi
\le r^{-4}\mu(2r)=O(r^4t^\sigma)$
by \eqref{eq:quartic-mass-input}. On $B_\rho\setminus B_{2r}$,
Taylor's formula through degree four bounds the remainder by
$C_{207}r^5|\xi|^{-9}$ for $|x|\le r$.
Summing on the annuli $2^kr<|\xi|\le2^{k+1}r$ gives
\[
 r^5\int_{K\cap(B_\rho\setminus B_{2r})}|\xi|^{-9}\,d\xi
 \le C_{208}r^4t^\sigma\sum_{k\ge1}2^{-k}.
\]
Here the last annulus can be truncated at $\rho$.
Finally, $f-\mathcal T_4f=O(r^5)$ on $B_r$, and averaging the kernel
over $B_r$ gives $\fint_{B_r}U_r\le C_{209}r^{-4}\mu(2r)$.
These estimates prove \eqref{eq:quartic-taylor-splitting}.

At first, \eqref{eq:quartic-truncation} and
\eqref{eq:quartic-mass-input} give $\|Q_t\|\le C_{210}t^{1+\sigma}$.
Thus \eqref{eq:quartic-taylor-splitting} and $R=o(r^3)$ imply
$\fint_{B_r}|B|=o(r^3)$. Since $B$ has degree at most three,
$B=0$. By positivity of $U_r$ and the bound $R=-P\le C_{8}r^4$ on
$K\cap\overline B_r$, we obtain
\begin{equation}\label{eq:contact-upper-quartic}
 Q_t(\theta)\le C_{211}t^\sigma
 \quad\text{for }\theta\in\mathbb S^5\text{ with }r\theta\in K.
\end{equation}

For $A_4\in\mathcal H_4$ one has
\begin{equation}\label{eq:quartic-reproducing}
 \langle T_{4,\xi},A_4\rangle
 =\frac{A_4(\xi)}{12|\xi|^{12}}
 \quad\text{for }\xi\ne0.
\end{equation}
To see this, take the continuous function equal to $A_4$ in $B_1$
and to $|x|^{-12}A_4(x)$ outside $\overline B_1$.
The exterior expression $|x|^{-12}A_4(x)$ is the Kelvin transform
of $A_4$. The interior and exterior radial derivatives on the
unit sphere are $4A_4$ and $-8A_4$, respectively. Thus the
negative distributional Laplacian of the piecewise harmonic function is
$12 A_4\,\HH^5\lfloor\mathbb S^5$. The function tends to zero at infinity
and hence equals the Newtonian potential of that measure.
Evaluating the potential at $\xi/s$ and rescaling gives, for $0<s<|\xi|$,
\[
 \int_{\mathbb S^5}\Gamma(s\theta-\xi)A_4(\theta)\,d\theta
 =\frac{s^4A_4(\xi)}{12|\xi|^{12}}.
\]
Equating the terms of degree four in $s$ proves
\eqref{eq:quartic-reproducing}. Consequently, $Q_t$ is locally
absolutely continuous and
\begin{equation}\label{eq:quartic-shell}
 \langle Q'_t,A_4\rangle
 =\frac{r^{-2}}{12}\int_{\mathbb S^5}
          \ind_K(r\theta)A_4(\theta)\,d\theta
 \quad\text{for a.e. }t>\log(1/\rho).
\end{equation}
Intersecting the full-measure sets in \eqref{eq:quartic-shell}
for a basis of $\mathcal H_4$, we obtain a set of times $t$ at
which the identity holds for all $A_4\in\mathcal H_4$, including $A_4=Q_t$.

Choose $\Psi\in\mathcal H_4$ with trace $|y|^4$ on $L$ by the
formula for $p_4$ in \eqref{eq:quartic-polynomial}, with $|y|^4$
in place of $S$. The contact inclusion $|z|\le C_{212}r^{3/2}$
in $K\cap B_r$ gives $\Psi(\theta)\ge1/2$ for every contact
direction $r\theta\in K$ when $r$ is small. Put
$F(t)=\langle Q_t,\Psi\rangle$. By \eqref{eq:quartic-shell}
and \eqref{eq:contact-upper-quartic}, for a.e. $t\ge t_0$,
\begin{equation}\label{eq:quartic-monotonicity}
 F'(t)\ge0,\qquad
 \frac{d}{dt}\|Q_t\|^2
 =2\langle Q'_t,Q_t\rangle
 \le C_{213}t^\sigma F'(t).
\end{equation}
Integrating and applying Cauchy--Schwarz gives
\[
 \|Q_t\|^2
 \le \|Q_{t_0}\|^2+C_{213}t^\sigma\bigl(F(t)-F(t_0)\bigr)
 \le C_{214}t^\sigma(1+\|Q_t\|)
 \quad\text{for }t\ge t_0.
\]
The quadratic inequality gives $\|Q_t\|\le C_{215}t^\sigma$.
By homogeneity and equivalence of norms on $\mathcal H_4$,
$\sup_{B_r}|Q_t|=O(r^4t^\sigma)$. Since $B=0$ and $U_r\ge0$,
\eqref{eq:quartic-taylor-splitting} gives
$\fint_{B_r}|R|\le C_{216}r^4t^\sigma$.
The mean-value inequality for $R_-$ and $(R-C_8r^4)_+$ in $B_r$
bounds $|R|$ on $B_{r/2}$. Replacing $r$ by $2r$ gives the
first estimate in \eqref{eq:quartic-improvement}.

Let $g$ be harmonic in $B_{4r}$ with boundary values $R$.
Since $-\Delta(R-g)=\ind_K$, we have $R-g\ge0$ in $B_{4r}$.
The bound for $R$ at radius $4r$ and the maximum principle for
$g$ give $R-g\le C_{217}r^4t^\sigma$ there. The equilibrium potential
calculation in Lemma~\ref{lem:capacity-volume} therefore gives
\[
 \mu(r)\le \|R-g\|_{L^\infty(B_{4r})}
            \operatorname{cap}_{B_{4r}}(K\cap\overline B_r)
 \le C_{203}r^8t^{\sigma-1}.
\]
If $\sigma=0$, the bound for $\|Q_t\|$ makes $F$ bounded.
By \eqref{eq:quartic-shell} and $\Psi(\theta)\ge1/2$
on the directions with $e^{-t}\theta\in K$, we obtain
\[
 \int_{K\cap(B_{e^{-t_0}}\setminus B_{e^{-t}})}
                |\xi|^{-8}\,d\xi
 \le24\bigl(F(t)-F(t_0)\bigr)
 \quad\text{for }t\ge t_0.
\]
Monotone convergence proves $\mathcal M_4(\rho)<\infty$.
\end{proof}

\begin{proof}[Proof of Theorem~\ref{prop:quartic-endpoint}]
If $N(r)\to4$ as $r\downarrow0$, \eqref{eq:log-conclusion} and
Lemma~\ref{lem:capacity-volume} imply
$\mu(r)\le C_{218}r^8\ell(r)^{1/2}$. Applying
Lemma~\ref{lem:quartic-improvement} with $\sigma=1/2$ gives
$\mu(r)\le C_{219}r^8\ell(r)^{-1/2}$. A second application with
$\sigma=0$ proves the moment condition.

Suppose next that $\mathcal M_4(\rho)<\infty$.
Then $\mu(r)=o(r^8)$, and the integral in
\eqref{eq:quartic-truncation} converges absolutely coefficientwise as
$t\to\infty$. Denote the limit of $Q_t$ by $Q_*$ and put
$U_r(x)=\int_{K\cap B_{2r}}\Gamma(x-\xi)\,d\xi$.
The proof of \eqref{eq:quartic-taylor-splitting} gives
\begin{equation}\label{eq:quartic-small-error}
 \sup_{\overline B_r}|R-Q_*-U_r|+\fint_{B_r}U_r=o(r^4).
\end{equation}
Indeed, the near terms after division by $r^4$ are bounded by
$C_{220}\int_{K\cap B_{2r}}|\xi|^{-8}\,d\xi$. For the far
remainder, dominated convergence applies to
$r|\xi|^{-9}\ind_{\{|\xi|>2r\}}$ on $K\cap B_\rho$ with majorant
$|\xi|^{-8}$.

We claim that $Q_*(y,0)\ge S(y)$ for $y\in\R^4$.
Set $d(y)=-A^{-1}b(y)$. Since $d$ is quadratic, we have
\[
 (P+Q_*)(ry,d(ry))=
 r^4\bigl(Q_*(y,0)-S(y)\bigr)+O(r^5)
 \quad\text{uniformly for }|y|\le1/2.
\]
If $Q_*(y,0)<S(y)$ at some point, homogeneity and continuity yield
an open ball $E\Subset B_{1/2}^4$ and a number $c_2>0$ for which
$Q_*(y,0)-S(y)\le-2c_2$ on $E$.
By $u\ge0$ and \eqref{eq:quartic-small-error},
$U_r(ry,d(ry))\ge c_2r^4$ for $y\in E$ and small $r$.
Integrating over $rE$ yields
\begin{equation}\label{eq:quartic-trace-lower}
 c_2|E|r^8\le\int_{rE}U_r(y,d(y))\,dy.
\end{equation}

Write $\xi=(\xi_y,\xi_z)$ and $\zeta=\xi_z-d(\xi_y)$.
The map $(y,z)\mapsto(y,z-d(y))$ is uniformly bi-Lipschitz
on $B_{2r}$ and has determinant one. In particular,
\[
 |(y,d(y))-\xi|^{-4}
 \le C_{221}\bigl(|y-\xi_y|^2+|\zeta|^2\bigr)^{-2}
 \quad\text{for }y\in rE,\quad \xi\in B_{2r}.
\]
Integration in $y$ and then in $\xi$ gives
\begin{equation}\label{eq:quartic-trace-upper}
 \int_{rE}U_r(y,d(y))\,dy
 \le C_{222}\mu(2r)
          \left(1+\log\frac{C_{223}r^6}{\mu(2r)}\right).
\end{equation}
In fact, the integral of the kernel in $y$ is at most
$C_{224}(1+\log_+(r/|\zeta|))$, and the set in $K\cap B_{2r}$
where $|\zeta|<r e^{-s}$ has measure at most
$\min\{\mu(2r),C_{225}r^6e^{-2s}\}$ for $s>0$. Integrating this
bound in $s$ proves \eqref{eq:quartic-trace-upper}.

The right-hand side of \eqref{eq:quartic-trace-upper} increases
with $\mu(2r)$ in its range after $C_{223}$ is enlarged.
At $\mu(2r)=c_3r^8/\ell(r)$, its ratio to $r^8$ tends to $2C_{222}c_3$.
Choose $c_3>0$ with $2C_{222}c_3<c_2|E|$. By
\eqref{eq:quartic-trace-lower}--\eqref{eq:quartic-trace-upper},
$\mu(2r)\ge c_3r^8/\ell(r)$ for all sufficiently small $r$.
The integral in \eqref{eq:moment-volume} would then dominate a
positive multiple of $\int_0^{r_0}dr/(r\ell(r))=\infty$ for small
$r_0>0$. We conclude that
$Q_*(y,0)\ge S(y)$ throughout $\R^4$.

For $x=(y,z)\in B_r$, the polynomial estimates
$|Q_*(y,z)-Q_*(y,0)|\le C_{226}r^3|z|$ and
$|p_3(y,z)-z\cdot b(y)|\le C_{227}r|z|^2$ give
\begin{equation}\label{eq:quartic-completed}
 (P+Q_*)(y,z)\ge
 \frac{\lambda_{\min}(A)}4|z-d(y)|^2
 + Q_*(y,0)-S(y)-C_{228}r^5.
\end{equation}
Indeed, complete the square as in Lemma~\ref{lem:quartic-polynomial}
and use $|d(y)|\le C_{229}r^2$ to absorb the terms containing
$|z-d(y)|$. Consequently $R-Q_*\le C_{228}r^5$ on $K\cap B_r$.
Applying the mean-value inequality in $B_{2r}$ to $(R-Q_*)_-$ and
$(R-Q_*-C_{228}(2r)^5)_+$, using \eqref{eq:quartic-small-error}
at radius $2r$, gives $\|R-Q_*\|_{L^\infty(B_r)}=o(r^4)$.
The difference of two such quartics has supremum norm $o(r^4)$
on $B_r$. By homogeneity it vanishes on $B_1$, proving uniqueness.
Take $\eta\in C_c^\infty(B_{2r})$ with $0\le\eta\le1$, $\eta=1$
on $B_r$ and $|\nabla\eta|\le 2/r$. Testing
$-\Delta(R-Q_*)=\ind_K$ against $\eta^2(R-Q_*)$ and applying
Young's inequality to the term containing $\nabla\eta$ gives
\[
 \int_{B_r}|\nabla(R-Q_*)|^2
 \le C_{230}r^{-2}\int_{B_{2r}}|R-Q_*|^2
       + C_{231}\mu(2r)\|R-Q_*\|_{L^\infty(B_{2r})}
 =o(r^{12}).
\]
For each fixed $T>0$, the estimate at radius $Tr$, divided by $r^{12}$,
gives $r^{-3}\nabla R(r\,\cdot)\to\nabla Q_*$ in $L^2(B_T)$ as
$r\downarrow0$. Together with $\sup_{B_{Tr}}|R-Q_*|=o(r^4)$, this yields
$r^{-4}R(r\,\cdot)\to Q_*$ in $H^1(B_T)$. Finally, the fourth-order
expansion bounds $r^{-4}\sup_{B_r}R_-$ for small $r$,
so Theorem~\ref{thm:dichotomy} gives $N(r)\to4$ as $r\downarrow0$.
\end{proof}

\paragraph{The rescaled contact source.}
Write $x=(y,z)\in\mathbb R^4\times\mathbb R^2$. Let $p_2(z)$ be
a positive definite quadratic form with $\Delta p_2=1$, and let
$p_3$ be a homogeneous harmonic cubic vanishing on $\{z=0\}$.
Suppose $r_j,\varepsilon_j\downarrow0$ and
$r_j/\sqrt{\varepsilon_j}\to0$. Set $\Lambda_j=\log(1/\varepsilon_j)$.
Let $w_j\in H^1(B_2)\cap C(\overline B_2)$ satisfy the following
relations in $B_2$, with the equation understood in distributions.
\[
 p_2+r_jp_3+\varepsilon_jw_j\ge0,\qquad
 -\Delta w_j=\nu_j:=\varepsilon_j^{-1}\mathbf1_{K_j},\qquad
 K_j=\{p_2+r_jp_3+\varepsilon_jw_j=0\}.
\]
Thus $U_j=p_2+r_jp_3+\varepsilon_jw_j$ satisfies
$\Delta U_j=\ind_{\{U_j>0\}}$ in $B_2$ and $K_j=\{U_j=0\}\cap B_2$.
We identify $\nu_j$ with the measure of density
$\varepsilon_j^{-1}\ind_{K_j}$ with respect to Lebesgue measure.
Let $h_j$ solve $\Delta h_j=0$ in $B_2$ with $h_j=w_j$ on
$\partial B_2$. Assume that $\|w_j\|_{L^\infty(B_2)}\le C_{84}$,
$\nu_j(B_2)\le C_{84}/\Lambda_j$ and $h_j\to q$ locally uniformly
in $B_2$ for a harmonic function $q$.
\begin{lemma}\label{lem:source-limit}
Then, as measures locally on $B_2$,
\[
 \Lambda_j\nu_j\rightharpoonup
 4\pi\bigl(-q(y,0)\bigr)_+\,\mathcal H^4\lfloor\{z=0\}.
\]
\end{lemma}

\begin{proof}
For a ball $B$ write $G_B\nu$ for the Dirichlet Green potential
of a measure $\nu$ for $-\Delta$ in $B$. The function $V_j=w_j-h_j$
belongs to $H^1_0(B_2)$ and solves $-\Delta V_j=\nu_j$ weakly in
$B_2$. Thus $V_j=G_{B_2}\nu_j\ge0$ and $\|V_j\|_\infty\le2C_{84}$.
Fix $1<p<3/2$. Since the six-dimensional Newtonian kernel belongs
locally to $L^p$, Minkowski's inequality gives
\[
 \|V_j\|_{L^p(B_2)}\le C_{85}/\Lambda_j
 \quad\text{for }1<p<3/2.
\]
Consequently,
\[
 \Lambda_j\|V_j\|_{L^2(B_2)}^2
 \le C_{86}\Lambda_j\|V_j\|_{L^p(B_2)}^p\to0.
\]
The defining equality on $K_j$, the positivity of $p_2$, and
$|p_3(y,z)|\le C_{87}|z|$ in $B_2$ imply
$K_j\subset\{|z|\le C_{88}\sqrt{\varepsilon_j}\}$ for all large $j$.
Fix $C_{88}$ sufficiently large and put
$\delta_j=C_{88}\sqrt{\varepsilon_j}$.

For a smooth compactly supported function $\eta$ in $B_2$, testing
$-\Delta V_j=\nu_j$ against $\eta^2V_j$ yields
\[
 \int\eta^2|\nabla V_j|^2
 =\int\eta^2V_j\,d\nu_j
   +\frac12\int V_j^2\Delta(\eta^2).
\]
It follows that $\Lambda_j\int\eta^2|\nabla V_j|^2$ is bounded.

Choose an open set $\Omega\Subset\mathbb R^4$ and $b>0$ so that
$\overline\Omega\times\overline B_b^2\Subset B_2$.
Define the circular average
\[
 m_j(y,s)=\frac1{2\pi}\int_0^{2\pi}
 V_j(y,s(\cos\theta,\sin\theta))\,d\theta.
\]
For each fixed $0<s\le b$, take $j$ so large that $\delta_j<s/2$.
The circle then has distance at least $s/2$ from $K_j$, so Green
representation gives $\sup_{y\in\Omega}m_j(y,s)\le C_s/\Lambda_j$.
By Cauchy--Schwarz along each normal ray, followed by Jensen's inequality,
\[
 \int_{\delta_j<|z|<s}|\nabla_zV_j(y,z)|^2\,dz
 \ge\frac{2\pi}{\log(s/\delta_j)}
       |m_j(y,\delta_j)-m_j(y,s)|^2.
\]
Thus $v_j(y)=m_j(y,\delta_j)$ is bounded in $L^2_{\rm loc}(\Omega)$.
After passing to a subsequence, write $v_j\rightharpoonup v$ weakly in
that space and $\Lambda_j\nu_j\rightharpoonup\sigma$ weakly as measures.

Let $\varphi_j(z)$ equal one for $|z|\le\delta_j$, equal
$\log(b/|z|)/\log(b/\delta_j)$ for $\delta_j<|z|<b$, and equal zero
for $|z|\ge b$. For $\zeta\in C_c^\infty(\Omega)$, testing
$-\Delta V_j=\nu_j$ with $\zeta\varphi_j\in H^1_0(B_2)$ gives
\[
 \int\zeta\,d\nu_j
 =\frac{2\pi}{\log(b/\delta_j)}
   \int_\Omega\zeta(y)[v_j(y)-m_j(y,b)]\,dy
   -\int V_j\varphi_j\Delta_y\zeta.
\]
The integral on the left is over $B_2$ with integrand $\zeta(y)$,
since $\varphi_j=1$ on the support of $\nu_j$ for large $j$.
For $p'=p/(p-1)$ we have
$\|\varphi_j\|_{L^{p'}(\Omega\times B_b^2)}\le C_{89}/\Lambda_j$.
By H\"older's inequality and $\|V_j\|_{L^p(B_2)}\le C_{85}/\Lambda_j$,
we get $\big|\int V_j\varphi_j\Delta_y\zeta\big|
\le C_{85}C_{89}\|\Delta_y\zeta\|_\infty/\Lambda_j^2$.
Since $\Lambda_j/\log(b/\delta_j)\to2$, we conclude that
\[
 \sigma=4\pi v(y)\,dy\otimes\delta_{\{z=0\}}
 \quad\text{on }\Omega\times B_b^2.
\]

Put $a(y)=(-q(y,0))_+$. For each fixed $0<c<C_{88}$, the obstacle constraint,
the locally uniform convergence of $h_j$, and
$r_j/\sqrt{\varepsilon_j}\to0$ imply
\[
 m_j(y,c\sqrt{\varepsilon_j})\ge a(y)-C_{90}c^2-o(1)
\]
uniformly on compact subsets of $\Omega$.
For fixed $c$, the normal-ray estimate between radii
$c\sqrt{\varepsilon_j}$ and $\delta_j$ has logarithmic factor
$\log(C_{88}/c)$. The local energy bound therefore gives
$\|m_j(\cdot,c\sqrt{\varepsilon_j})-v_j\|_{L^2(\Omega')}^2
=O_{c,\Omega'}(\Lambda_j^{-1})$ for every $\Omega'\Subset\Omega$.
Passing to the weak limit gives $v\ge a-C_{90}c^2$ almost
everywhere. Letting $c\downarrow0$ along a sequence yields $v\ge a$.

On $K_j$ over a compact subset of $\Omega$, the contact equality gives
\[
 V_j=-\varepsilon_j^{-1}(p_2+r_jp_3)-h_j
 \le a(y)+o(1).
\]
Indeed, the quadratic contribution is nonpositive, whereas the cubic
contribution has absolute value at most
$C_{91}r_j/\sqrt{\varepsilon_j}=o(1)$.
Take $\zeta\in C_c^\infty(\Omega)$ and a smooth normal cutoff $\theta$
supported in $B_b^2$ and equal to one on $B_{b/2}^2$.
The weighted energy identity with $\eta(y,z)=\zeta(y)\theta(z)$ gives
\[
 \limsup_{j\to\infty}\Lambda_j\int\zeta^2\theta^2|\nabla V_j|^2
 \le\int\zeta^2a\,d\sigma
 =4\pi\int\zeta^2av.
\]
The error involving $V_j^2\Delta(\eta^2)$ tends to zero by the earlier
$L^2$ estimate. Applying the normal-ray lower bound with $s=b/2$ and
using weak lower semicontinuity gives
\[
 4\pi\int\zeta^2v^2
 \le\liminf_{j\to\infty}\Lambda_j\int\zeta^2\theta^2|\nabla V_j|^2.
\]
Thus $\int\zeta^2v(v-a)\le0$ for all $\zeta\in C_c^\infty(\Omega)$.
Since $v\ge a\ge0$, we have $v=a$ almost everywhere on $\Omega$.
Every subsequential limit of $\Lambda_j\nu_j$ is supported on
$\{z=0\}$ and has density $4\pi a$ there in each such cylinder.
This proves convergence of the full sequence in $B_2$.
\end{proof}

\paragraph{An identity for cubic polynomials.}
\begin{lemma}\label{lem:cubic-trace-isometry-new}
Let $Q_0,Q_1$ be homogeneous cubic polynomials on $\mathbb R^4$, and set
\[
 q_j(y,z)=Q_j(y)-\frac{|z|^2}{4}\Delta_yQ_j(y)
 \quad\text{for }(y,z)\in\mathbb R^4\times\mathbb R^2,
 \quad j\in\{0,1\}.
\]
Then
\[
 \int_{\mathbb S^5}q_0q_1\,d\sigma
 =\frac{\pi}{5}\int_{\mathbb S^3}Q_0Q_1\,d\sigma.
\]
Moreover,
\[
 \int_{\mathbb S^3}(-Q_0)_+Q_1\,d\sigma
 =-\frac12\int_{\mathbb S^3}Q_0Q_1\,d\sigma.
\]
\end{lemma}
\begin{proof}
Write $Q_j=h_{3,j}+|y|^2h_{1,j}$, where $h_{3,j}$ and $h_{1,j}$ are
harmonic homogeneous polynomials of degrees three and one, respectively.
Since $\Delta_y(|y|^2h_{1,j})=12h_{1,j}$, it follows that
\[
 q_j=h_{3,j}+(|y|^2-3|z|^2)h_{1,j}.
\]
The two angular degrees are orthogonal on $\mathbb S^3$. If
$s=|y|^2$ on $\mathbb S^5$, its normalized distribution has density
$2s$ on $(0,1)$. Consequently, the two radial factors have the same
squared integral, since
\[
 \int_0^1s^3(2s)\,ds
 =\int_0^1s(4s-3)^2(2s)\,ds=\frac25.
\]
Together with $|\mathbb S^5|/|\mathbb S^3|=\pi/2$, these identities
prove the first formula by polarization. For the second formula,
$(-Q_0)_+=(|Q_0|-Q_0)/2$, while $|Q_0|Q_1$ is odd under
$y\mapsto-y$. Its integral on $\mathbb S^3$ is therefore zero.
\end{proof}

\begin{proof}[Proof of the logarithmic asymptotics in Theorem~\ref{thm:dichotomy}]
Assume $\lambda=3$.
Fix an orthonormal basis
$Q_1,\ldots,Q_{20}$ of $\mathcal V(L)^\perp$. Define
\[
 c_i(r)=r^{-3}\int_{\mathbb S^5}R(r\theta)Q_i(\theta)\,d\theta,
 \qquad c(r)=(c_1(r),\ldots,c_{20}(r)),\qquad b(r)=|c(r)|.
\]
Lemmas~\ref{lem:new-compactness} and \ref{lem:new-cubic-form},
together with compactness of the trace map, imply
\[
 \frac{r^3b(r)}{h(r)}\to1.
\]
Indeed, every sequence of radii decreasing to zero admits a subsequence
along which $R(r\,\cdot)/h(r)$ converges in $L^2(\mathbb S^5)$ to a
unit vector in $\mathcal V(L)^\perp$. The norm of the projection
of $R(r\,\cdot)/h(r)$ onto $\mathcal V(L)^\perp$ is $r^3b(r)/h(r)$,
so this ratio tends to one
as $r\downarrow0$. In particular $b(r)>0$ for small $r$. Put
\[
 v(r)=\frac{c(r)}{b(r)},\qquad q_r=\sum_{i=1}^{20}v_i(r)Q_i.
\]

For small $r>0$, put $\Lambda(r)=\log(r^2/h(r))$.
For a sequence $r_j\downarrow0$, set
\[
 \varepsilon_j=\frac{h(r_j)}{r_j^2},\qquad
 \Lambda_j=\log(1/\varepsilon_j),\qquad
 w_j(\xi)=\frac{R(r_j\xi)}{h(r_j)},\qquad
 \nu_j=\varepsilon_j^{-1}\mathbf1_{r_j^{-1}K}\,d\xi.
\]
The growth exponent $\log h(r)/\log r\to3$ gives
\[
 \varepsilon_j\to0,\qquad
 \frac{\Lambda_j}{\log(1/r_j)}\to1,\qquad
 \frac{r_j}{\sqrt{\varepsilon_j}}\to0.
\]
For large $j$ we have $p_2+r_jp_3+\varepsilon_jw_j
=r_j^{-2}u(r_j\,\cdot)$ on $B_4$. By \eqref{eq:obstacle},
\[
 p_2+r_jp_3+\varepsilon_jw_j\ge0,
 \qquad -\Delta w_j=\nu_j
 \quad\text{in }B_4.
\]
The zero set of $r_j^{-2}u(r_j\,\cdot)$ in $B_4$ is $r_j^{-1}K\cap B_4$.
The subharmonic estimates in the proof of Lemma~\ref{lem:new-compactness},
applied on $B_8$ in the rescaled variables, bound $\|w_j\|_{L^\infty(B_4)}$
uniformly in $j$. Lemmas~\ref{lem:capacity-volume} and
\ref{lem:new-doubling} yield
\[
 \nu_j(B_4)=\frac{\mu(4r_j)}{r_j^4h(r_j)}
 \le\frac{C_{92}}{\log(1/r_j)}\le\frac{C_{93}}{\Lambda_j}.
\]

Pass to a subsequence along which $\varepsilon_j\downarrow0$,
$w_j\to q$ strongly in $H^1_{\mathrm{loc}}$ and $q_{r_j}\to q$
in the polynomial space, where $q\in\mathcal V(L)^\perp$ has unit
spherical norm. Let $g_j$ solve $\Delta g_j=0$ in $B_4$ with
$g_j=w_j$ on $\partial B_4$. Then $w_j-g_j=G_{B_4}(\nu_j\lfloor B_4)\ge0$.
For fixed $1<p<3/2$, local $L^p$ integrability of the
six-dimensional Newtonian kernel gives
\[
 \|w_j-g_j\|_{L^p(B_4)}\le C_{94}\nu_j(B_4)\to0.
\]
Thus $g_j\to q$ in $L^p_{\mathrm{loc}}(B_4)$ and, by the interior
estimates for harmonic functions, locally uniformly in $B_4$.
The proof of Lemma~\ref{lem:source-limit} applies on $B_4$ in
place of $B_2$. Restricting the resulting measure convergence to
$B_2$ gives
\[
 \Lambda_j\nu_j\rightharpoonup
 4\pi(-q(y,0))_+\,\mathcal H^4\lfloor L
 \quad\text{locally in }B_2.
\]
The limiting measure assigns zero mass to $\partial B_1$, since its
restriction to $L$ has a continuous density and
$\mathcal H^4(L\cap\partial B_1)=0$. Hence the integrals over $B_1$
converge for every test function continuous on $\overline B_1$.

Lemma~\ref{lem:cubic-trace-isometry-new} and oddness of cubic
polynomials give, for every $i\in\{1,\ldots,20\}$,
\[
 4\pi\int_{B_1^4}Q_i(y,0)(-q(y,0))_+\,dy
 =-\int_{\mathbb S^5}Q_iq\,d\sigma.
\]
Indeed, integration in the radial variable on $B_1^4$ contributes
$1/10$, oddness contributes $-1/2$, and the trace isometry contributes
$5/\pi$. Therefore,
\[
 \Lambda_j\int_{B_1}Q_i\,d\nu_j
 \to-\int_{\mathbb S^5}Q_iq\,d\sigma.
\]
Green's identity gives
\[
 c_i'(r)=-r^{-11}\int_{K\cap B_r}Q_i(x)\,dx
       =-h(r)r^{-4}\int_{B_1}Q_i\,d\nu_r,
\]
where $\nu_r=(h(r)/r^2)^{-1}\mathbf1_{r^{-1}K}\,d\xi$.
Combining these formulas with $h(r)/(r^3b(r))\to1$ and
$\Lambda(r)/\log(1/r)\to1$ proves
\[
 \left|\frac{r\log(1/r)}{b(r)}c'(r)-\frac{c(r)}{b(r)}\right|
 \to0.
\]
If the norm on the left stayed bounded away from zero along a
sequence of radii, the preceding extraction would give a subsequence
along which the same norm tends to zero.
Equivalently,
\[
 rc'(r)=\frac{c(r)}{\log(1/r)}
       +o\left(\frac{b(r)}{\log(1/r)}\right)
 \quad\text{as }r\downarrow0.
\]
Taking the scalar product with $c(r)/b(r)$ yields
$r\log(1/r)b'(r)/b(r)\to1$. Integration gives
\[
 h(r)=r^3\bigl(\log(1/r)\bigr)^{-1+o(1)}.
\]
The source convergence with the constant test function gives
\[
 \mu(r)\asymp\frac{h(r)r^4}{\log(1/r)},
\]
because $\int_{B_1^4}(-q(y,0))_+\,dy$ has a positive minimum on the
compact unit sphere of $\mathcal V(L)^\perp$. Consequently,
\[
 \mu(r)=r^7\bigl(\log(1/r)\bigr)^{-2+o(1)}.
\]

\end{proof}

\paragraph{Quantitative approximation and uniqueness.}
In this paragraph we assume $\lambda=3$.
Identify each polynomial in $\mathcal H_3$ with its restriction to
$\mathbb S^5$. For $\mathcal A\subset\mathcal H_3$ a linear subspace,
let $\Pi_{\mathcal A}$ denote the orthogonal projection from
$L^2(\mathbb S^5)$ onto $\mathcal A$. Set $\mathcal W=\mathcal V(L)^\perp$
and, for sufficiently small $r>0$, define
\[
 \mathcal P_r=\Pi_{\mathcal W}\bigl[R(r\,\cdot)\bigr],\qquad
 A_r=\|\mathcal P_r\|_{L^2(\mathbb S^5)},\qquad q_r=\mathcal P_r/A_r.
\]
Lemma~\ref{lem:new-compactness} and Lemma~\ref{lem:new-cubic-form} give $A_r/h(r)\to1$, so
$A_r>0$ for all sufficiently small $r$.
Let $g_r$ be harmonic in $B_{2r}$ with boundary values $R$.
In the basis $Q_1,\ldots,Q_{20}$ we have
$\mathcal P_r=r^3\sum_i c_i(r)Q_i$ and $A_r=r^3b(r)$.
Thus $\mathcal P_r/A_r=\sum_i v_i(r)Q_i$, in agreement with the earlier
definition of $q_r$.

\begin{proposition}\label{prop:quantitative-harmonic-replacement}
Suppose that $N(r)\to3$ as $r\downarrow0$ and that
\begin{equation}\label{eq:sharp-mass-input}
 \mu(s)\le C_{95}\frac{s^4h(s)}{\ell(s)}
 \quad\text{for }0<s<\rho,
 \qquad \ell(s)=\log(1/s).
\end{equation}
Then there exist $C_{96},r_1>0$ such that
\begin{align}
 \left|\frac{A_r}{h(r)}-1\right|&\le\frac{C_{96}}{\ell(r)},
 \label{eq:quantitative-norm}\\
 \left\|\frac{g_r(r\,\cdot)}{h(r)}-q_r\right\|_{L^\infty(B_{3/2})}
 &\le\frac{C_{96}}{\ell(r)},\label{eq:quantitative-harmonic}\\
 \left\|\frac{R(r\,\cdot)}{h(r)}-q_r\right\|_{H^1(B_1)}
 &\le\frac{C_{96}}{\ell(r)^{1/2}}
 \label{eq:quantitative-H1}
\end{align}
for $0<r<r_1$.
\end{proposition}

\begin{proof}
Fix $\varepsilon\in(0,1/2)$. Applying Lemma~\ref{lem:new-doubling}
with exponent error $2\varepsilon$ and using $H/M\to1$, we obtain,
after reducing $\rho$,
\begin{equation}\label{eq:height-ratios-for-potential}
 \begin{aligned}
 h(s)&\le C_{97}h(r)(s/r)^{3-\varepsilon}
 &&\text{for }0<s\le r<\rho,\\
 h(s)&\le C_{97}h(r)(s/r)^{3+\varepsilon}
 &&\text{for }0<r\le s<\rho.
 \end{aligned}
\end{equation}
Fixing $s\in(0,\rho)$ with $h(s)>0$ in the second inequality of
\eqref{eq:height-ratios-for-potential} gives $r^4=o(h(r)/\ell(r))$
since $3+\varepsilon<4$. Applying the mean-value inequality to the
subharmonic truncations of $R$ gives
\begin{equation}\label{eq:local-uniform-height}
 \sup_{B_{4r}}|R|\le C_{98}h(r)
 \quad\text{for all sufficiently small }r>0.
\end{equation}

Let $\Gamma(x)=(4|\mathbb S^5|)^{-1}|x|^{-4}$ for $x\ne0$, and put
\[
 V(x)=\int_{K\cap B_\rho}\Gamma(x-\xi)\,d\xi,
 \qquad f=R-V.
\]
Since $\Delta R=-\mathbf1_K$, the function $f$ is harmonic in $B_\rho$.
For $j\in\{0,1,2,3\}$ and $\xi\ne0$, define
\[
 T_{j,\xi}(x)=\sum_{|\alpha|=j}
 \frac{D^\alpha\Gamma(-\xi)}{\alpha!}x^\alpha.
\]
Each $T_{j,\xi}$ is a harmonic homogeneous polynomial of degree $j$.
The ordinary contact estimate $\mu(s)\le C_{99}s^7$ makes the integrals
\[
 Q_{\le2}(x)=\sum_{j=0}^2\int_{K\cap B_\rho}T_{j,\xi}(x)\,d\xi
\]
absolutely convergent. Let $\mathcal T_jf$ denote the Taylor polynomial
of $f$ at zero through degree $j$.

We first identify the lower-order terms. Splitting the potential at
$|\xi|=2r$, averaging over $B_r$, and using $\mu(s)\le C_{99}s^7$ gives
\[
 \fint_{B_r}|V-Q_{\le2}|\le C_{100}r^3\ell(r).
\]
Indeed, the averaged near potential and its Taylor terms through degree
two are bounded by $C_{101}r^3$. On the far region the third-order Taylor
remainder is bounded by $C_{102}r^3|\xi|^{-7}$, whose integral is at most
$C_{103}r^3\ell(r)$. Since $R=o(r^3)$ and
$f-\mathcal T_2f=O(r^3)$, it follows that
\[
 \fint_{B_r}|\mathcal T_2f+Q_{\le2}|=o(r^2).
\]
A polynomial of degree at most two satisfying this estimate is zero.
Thus $\mathcal T_2f+Q_{\le2}=0$.

For $0<r<\rho/8$, define the harmonic homogeneous cubic polynomial
\[
 P_r(x)=\mathcal T_3f(x)-\mathcal T_2f(x)
       +\int_{K\cap(B_\rho\setminus B_{4r})}T_{3,\xi}(x)\,d\xi.
\]
The preceding cancellation gives the exact decomposition
\begin{align*}
 R(x)-P_r(x)
 &=f(x)-\mathcal T_3f(x)
   +\int_{K\cap B_{4r}}\Gamma(x-\xi)\,d\xi\\
 &\quad-\sum_{j=0}^2\int_{K\cap B_{4r}}T_{j,\xi}(x)\,d\xi\\
 &\quad+\int_{K\cap(B_\rho\setminus B_{4r})}
 \left[\Gamma(x-\xi)-\sum_{j=0}^3T_{j,\xi}(x)\right]d\xi
 \quad\text{for }x\in B_{2r}.
\end{align*}
We estimate its spherical means on both $\partial B_r$ and
$\partial B_{2r}$. For $s\in\{r,2r\}$ and every $\xi\in\mathbb R^6$,
\[
 \fint_{\partial B_s}|x-\xi|^{-4}\,d\mathcal H^5(x)
 \le C_{104}s^{-4}.
\]
Indeed, on the unit sphere the measure of the part within distance
$t$ of any pole is at most a dimensional constant times $t^5$ for
$0<t<1$. Summing over dyadic annuli and rescaling gives the bound.
Thus the mean over $\partial B_s$ of the potential of $K\cap B_{4r}$
is bounded by
\[
 C_{105}r^{-4}\mu(4r)\le C_{106}h(r)/\ell(r).
\]

For $j\in\{0,1,2\}$, integration in the radial variable gives
\begin{align*}
 \int_{K\cap B_{4r}}|\xi|^{-4-j}\,d\xi
 &=(4r)^{-4-j}\mu(4r)
 +(4+j)\int_0^{4r}\mu(s)s^{-5-j}\,ds\\
 &\le C_{107}\frac{h(r)}{r^j\ell(r)}.
\end{align*}
Indeed, \eqref{eq:sharp-mass-input} gives
$\mu(s)s^{-5-j}\le C_{95}h(s)s^{-1-j}/\ell(s)$.
For $0<s\le r$, apply \eqref{eq:height-ratios-for-potential}
and $\ell(s)\ge\ell(r)$. The resulting power of $s$ is
$2-j-\varepsilon>-1$. For $r\le s\le4r$, use
$h(s)\le C_{97}4^{3+\varepsilon}h(r)$ and
$\ell(s)\ge\ell(r)-\log4$.
Multiplying by $|x|^j\le(2r)^j$ bounds each near Taylor
term by $C_{108}h(r)/\ell(r)$.

On the far region, the fourth-order Taylor remainder is at most
$C_{109}r^4|\xi|^{-8}$. Thus its integral is bounded by
\[
 C_{110}r^4\left(1+\int_{4r}^\rho
                 \frac{h(s)}{s^5\ell(s)}\,ds\right)
 \le C_{111}\frac{h(r)}{\ell(r)}.
\]
For the last inequality, use the second inequality in
\eqref{eq:height-ratios-for-potential} and
\[
 \int_{4r}^\rho\frac{s^{-2+\varepsilon}}{\ell(s)}\,ds
 \le C_{112}\frac{r^{-1+\varepsilon}}{\ell(r)}.
\]
For $4r\le s\le\sqrt r$ we have $\ell(s)\ge\ell(r)/2$.
The integral from $\sqrt r$ to $\rho$ is
$O(r^{-(1-\varepsilon)/2})=o(r^{-1+\varepsilon}/\ell(r))$.
The Taylor remainder $f-\mathcal T_3 f=O(r^4)$ is also $o(h(r)/\ell(r))$.
Consequently,
\begin{equation}\label{eq:spherical-L1-cubic-error}
 \fint_{\partial B_s}|R-P_r|
 \le C_{113}\frac{h(r)}{\ell(r)}
 \quad\text{for }s\in\{r,2r\}.
\end{equation}

Put $\widehat P_r(\theta)=P_r(r\theta)$. Each element of a fixed
orthonormal basis of $\mathcal H_3$ is bounded on $\mathbb S^5$.
Testing $R(r\,\cdot)-\widehat P_r$ against this basis and using
\eqref{eq:spherical-L1-cubic-error} at $s=r$ gives
\[
 \left\|\Pi_{\mathcal H_3}[R(r\,\cdot)]-\widehat P_r\right\|_{L^2(\mathbb S^5)}
 \le C_{114}\frac{h(r)}{\ell(r)}.
\]
Green's identity in the proof of Lemma~\ref{lem:new-cubic-form},
applied to an orthonormal basis of $\mathcal V(L)$, gives
$\|\Pi_{\mathcal V(L)}[R(r\,\cdot)]\|_{L^2(\mathbb S^5)}
\le C_{115}r^{7/2}$.
Since $r^{7/2}=o(h(r)/\ell(r))$, it follows that
\begin{equation}\label{eq:polynomial-W-comparison}
 \|\widehat P_r-\mathcal P_r\|_{L^\infty(B_2)}
 \le C_{116}\frac{h(r)}{\ell(r)}.
\end{equation}
The boundary estimate on $\partial B_{2r}$ and the Poisson formula
likewise give
\[
 \|g_r(r\,\cdot)-\widehat P_r\|_{L^\infty(B_{3/2})}
 \le C_{117}\frac{h(r)}{\ell(r)}.
\]
By \eqref{eq:polynomial-W-comparison} and the triangle inequality,
$\|g_r(r\,\cdot)-\mathcal P_r\|_{L^\infty(B_{3/2})}
\le(C_{116}+C_{117})h(r)/\ell(r)$.

We next control the normalization. By
\eqref{eq:local-uniform-height}, \eqref{eq:spherical-L1-cubic-error},
and polynomial norm equivalence, both $R(r\,\cdot)$ and
$\widehat P_r$ are bounded by $C_{118}h(r)$ on $\mathbb S^5$.
Hence \eqref{eq:spherical-L1-cubic-error} implies
\[
 \|R(r\,\cdot)-\widehat P_r\|_{L^2(\mathbb S^5)}^2
 \le C_{119}\frac{h(r)^2}{\ell(r)}.
\]
By \eqref{eq:polynomial-W-comparison}, the same bound holds with
$\mathcal P_r$ in place of $\widehat P_r$. Since $\mathcal P_r$ is the orthogonal
projection of $R(r\,\cdot)$ onto $\mathcal W$, Pythagoras gives
\[
 0\le h(r)^2-A_r^2
 =\|R(r\,\cdot)-\mathcal P_r\|_{L^2(\mathbb S^5)}^2
 \le C_{120}\frac{h(r)^2}{\ell(r)}.
\]
This proves \eqref{eq:quantitative-norm}. Divide the bound for
$g_r(r\,\cdot)-\mathcal P_r$ obtained from
\eqref{eq:polynomial-W-comparison} and the Poisson formula by $h(r)$.
Since $\mathcal P_r/h(r)=(A_r/h(r))q_r$ and the unit cubics $q_r$
are uniformly bounded on $B_{3/2}$, \eqref{eq:quantitative-norm}
gives \eqref{eq:quantitative-harmonic}.

Finally, put
$w_r(x)=[R(rx)-g_r(rx)]/h(r)$ for $x\in B_2$.
Then $w_r\in H^1_0(B_2)$, $w_r\ge0$, and
\[
 -\Delta w_r=\frac{r^2}{h(r)}\mathbf1_{r^{-1}K}
 \quad\text{in }B_2.
\]
The total mass of the right-hand side is
$r^{-4}\mu(2r)/h(r)\le C_{121}/\ell(r)$.
Moreover, \eqref{eq:local-uniform-height} and the maximum principle
for $g_r$ give $\|w_r\|_{L^\infty(B_2)}\le C_{122}$.
Testing the equation with $w_r$ therefore yields
\[
 \int_{B_2}|\nabla w_r|^2\le C_{123}/\ell(r).
\]
By Poincar\'e's inequality, $\|w_r\|_{L^2(B_2)}^2=O(1/\ell(r))$.
By \eqref{eq:quantitative-harmonic}, the harmonic difference
$g_r(r\,\cdot)/h(r)-q_r$ is bounded by $C_{124}/\ell(r)$ on $B_{3/2}$.
The interior gradient estimate bounds its gradient by $C_{125}/\ell(r)$ on
$B_1$. Combining these bounds with the estimate for $w_r$ proves
\eqref{eq:quantitative-H1}.
\end{proof}

\begin{lemma}\label{lem:quantitative-source}
Assume the setting of Lemma~\ref{lem:source-limit}. Suppose in addition
that $r_j/\sqrt{\varepsilon_j}\le C_{126}/\Lambda_j$ and there are harmonic
cubic polynomials $q_j$ with uniformly bounded coefficients such that
\[
 \|h_j-q_j\|_{L^\infty(B_{3/2})}\le C_{126}/\Lambda_j.
\]
For every harmonic cubic polynomial $Q$ we have, with $C_{127}$
uniform for $Q$ in bounded coefficient sets,
\[
 \left|\Lambda_j\int_{B_1}Q(x)\,d\nu_j(x)
 -4\pi\int_{B_1^4}Q(y,0)(-q_j(y,0))_+\,dy\right|
 \le C_{127}\Lambda_j^{-1/6}.
\]
\end{lemma}

\begin{proof}
Write $\Lambda=\Lambda_j$, $\varepsilon=\varepsilon_j$,
$q=q_j$, $a(y)=(-q(y,0))_+$ and $V=w_j-h_j$. In this proof we
also suppress $j$ in $r_j$, $\nu_j$ and $h_j$.
Work in the fixed cylinder $B_{5/4}^4\times B_{1/2}^2$, which is
compactly contained in $B_{3/2}$.
Set $\delta=C_{128}\sqrt\varepsilon$ so that the source lies in
$|z|\le\delta$, and let $v(y)$ be the circular average of $V$ at
normal radius $\delta$.
All constants below are independent of $j$.

The Green representation and the mass bound give
$\|V\|_{L^{4/3}(B_2)}\le C_{129}/\Lambda$, while $\|V\|_\infty\le C_{129}$.
Consequently,
\[
 \Lambda\int_{B_2}V^2\le C_{130}\Lambda^{-1/3}.
\]
The weighted energy identity in Lemma~\ref{lem:source-limit} gives
$\Lambda\int|\nabla V|^2\le C_{131}$ on every fixed smaller cylinder.
In particular, $v$ is uniformly bounded in $L^2(B_{9/8}^4)$.
Test $-\Delta V=\nu$ with $f(y)\varphi_j(z)$ as in
Lemma~\ref{lem:source-limit}, taking $b=1/2$ and inner radius
$\delta$. With the first integral over $B_2$ and the second over
$B_{9/8}^4$, we obtain
\[
 \left|\Lambda\int f(y)\,d\nu-4\pi\int f(y)v(y)\,dy\right|
 \le\frac{C_{132}}{\Lambda}\|f\|_{C^2}
 \quad\text{for }f\in C_c^\infty(B_{9/8}^4).
\]
Indeed, $\Lambda/\log(b/\delta)=2+O(\Lambda^{-1})$ for fixed $b$, the outer
circular average is $O(\Lambda^{-1})$, and the tangential error is
$O(\Lambda^{-1}\|\Delta f\|_\infty)$ after multiplication by $\Lambda$.

Choose $c=\Lambda^{-1/4}$. The obstacle inequality on
$|z|=c\sqrt\varepsilon$ gives
\[
 \frac1{2\pi}\int_0^{2\pi}
 V(y,c\sqrt\varepsilon(\cos\theta,\sin\theta))\,d\theta
 \ge a(y)-C_{133}\Lambda^{-1/2}.
\]
Here the errors from $h-q$ and the cubic term are $O(\Lambda^{-1})$.
The normal annular energy estimate therefore yields
\[
 \|(a-v)_+\|_{L^2(B_{9/8}^4)}
 \le C_{134}\sqrt{\frac{\log \Lambda}{\Lambda}}.
\]

Let $\zeta$ be a fixed smooth tangential cutoff supported in
$B_{9/8}^4$ and equal to one on $B_{17/16}^4$.
Choose a fixed normal cutoff $\theta$ supported in $B_{1/2}^2$
and equal to one on $B_{1/4}^2$.
On $K_j\cap\operatorname{supp}(\zeta\theta)$ we have
$V=-(p_2+r_jp_3)/\varepsilon-h$. Here $|z|\le\delta$,
$p_2\ge0$ and $|p_3|\le C_{87}|z|$. The bounds on
$r_j/\sqrt\varepsilon$ and $h-q$ in $B_{3/2}$, together with
$|q(y,z)-q(y,0)|=O(\delta)$, give $V\le a+C_{135}/\Lambda$.
The weighted energy identity thus gives
\[
 \Lambda\int\zeta^2\theta^2|\nabla V|^2
 \le \Lambda\int\zeta^2a\,d\nu+C_{136}\Lambda^{-1/3}.
\]
To use the preceding logarithmic test with $\zeta^2a$, mollify $a$
at scale $\Lambda^{-1/2}$. Since $a$ has a uniform Lipschitz bound,
the uniform error is $O(\Lambda^{-1/2})$ and the second derivatives of
its mollification are $O(\Lambda^{1/2})$.
It follows that
\[
 \Lambda\int\zeta^2a\,d\nu
 =4\pi\int\zeta^2av+O(\Lambda^{-1/2}).
\]
The normal-ray Cauchy--Schwarz estimate, with outer radius $1/4$,
gives the complementary lower bound
\[
 \Lambda\int\zeta^2\theta^2|\nabla V|^2
 \ge4\pi\int\zeta^2v^2-C_{137}/\Lambda.
\]
Write $(v-a)^2=v(v-a)+a(a-v)$. The two energy bounds give
$\int\zeta^2v(v-a)\le C_1\Lambda^{-1/3}$.
Since $a\ge0$, Cauchy--Schwarz bounds $\int\zeta^2a(a-v)$ from above
by $\|\zeta a\|_2\|\zeta(a-v)_+\|_2$. Adding the two estimates
and using the bound for $(a-v)_+$ yields
\[
 \int\zeta^2(v-a)^2
 \le C_{138}\left(\Lambda^{-1/3}+
             \sqrt{\frac{\log \Lambda}{\Lambda}}\right)
 \le C_{139}\Lambda^{-1/3}.
\]
Hence $\|v-a\|_{L^2(B_{17/16}^4)}\le C_{140}\Lambda^{-1/6}$.

We pass from smooth tangential tests to integration over $B_1$
by estimating the $\Lambda\nu$-mass near $|y|=1$.
For $0<t<1/32$, a tangential cutoff supported in
$\{||y|-1|<2t\}$, equal to one on $\{||y|-1|<t\}$,
has squared gradient integral at most $C_{141}/t$ and squared
function integral at most $C_{141}t$.
Multiplying it by the normal logarithmic cutoff gives a function
whose Dirichlet energy is at most
\[
 C_{142}\left(\frac{t}{\Lambda}+\frac1{t\Lambda^2}\right).
\]
Since $V$ is the positive Green potential of $\nu$ and is bounded,
equilibrium-potential reciprocity implies
\[
 \Lambda\nu\{||y|-1|<t\}
 \le C_{143}\left(t+\frac1{t\Lambda}\right).
\]
Apply the logarithmic test to smooth cutoffs of $B_1^4$, multiplied
by $Q(y,0)$, with transition width $t=\Lambda^{-1/6}$.
The test error is $O(1/(\Lambda t^2))$, the annular error is
$O(t+1/(t\Lambda))$, and replacing $v$ by $a$ costs $O(\Lambda^{-1/6})$.
Finally, the source is supported in $|z|\le C_{128}\sqrt\varepsilon$,
so $Q(y,z)-Q(y,0)=O(\sqrt\varepsilon)$ on the support of $\nu$
in $B_2$. There, $|y|<1$ and $|(y,z)|\ge1$ imply
$1-|y|\le |z|^2\le C_{128}^2\varepsilon<t$ for large $j$.
These estimates prove the asserted $O(\Lambda^{-1/6})$ bound.
\end{proof}

In the next lemma the frequency is $N$ from \eqref{eq:logfrequency},
computed for $R=u-p_2-p_3$.

\begin{lemma}\label{lem:coefficient-limit-final}
At every ordinary rank-two point with frequency limit three, there is a
nonzero polynomial $q_*\in \mathcal V(L)^\perp$ such that, for every $T>0$,
\[
 \left\|\frac{\ell(r)}{r^3}R(r\,\cdot)-q_*\right\|_{H^1(B_T)}
 \le C_{144}(T)\ell(r)^{-1/6}
 \quad\text{for all sufficiently small }r>0.
\]
Moreover,
\[
 h(r)=\frac{r^3}{\ell(r)}
 \left(\|q_*\|_{L^2(\mathbb S^5)}+O(\ell(r)^{-1/6})\right)
\]
and
\[
 \lim_{r\downarrow0}\frac{\ell(r)^2\mu(r)}{r^7}
 =4\pi\int_{B_1^4}(-q_*(y,0))_+\,dy>0.
\]
\end{lemma}
\begin{proof}
Fix an orthonormal basis $Q_1,\ldots,Q_{20}$ of $\mathcal V(L)^\perp$.
Recall that $c(r)$ has components
$c_i(r)=r^{-3}\int_{\mathbb S^5}R(r\theta)Q_i(\theta)\,d\theta$,
that $b(r)=|c(r)|$ and that $q_r=\sum_i(c_i(r)/b(r))Q_i$. Put
\[
 \varepsilon(r)=h(r)/r^2,\qquad
 \Lambda(r)=\log(1/\varepsilon(r)),\qquad
 \nu_r=\varepsilon(r)^{-1}\mathbf1_{r^{-1}K}\,d\xi.
\]
Proposition~\ref{prop:quantitative-harmonic-replacement} gives
\[
 \frac{h(r)}{r^3b(r)}=1+O(\ell(r)^{-1}).
\]
Equation~\eqref{eq:exact-log-rates} gives
$\Lambda(r)=\ell(r)+O(\log\ell(r))$. Since $h(r)=r^3\ell(r)^{-1+o(1)}$, we also have
\[
 \frac{r}{\sqrt{\varepsilon(r)}}
 =r^{1/2}\ell(r)^{1/2+o(1)}=o(\ell(r)^{-1}).
\]
By \eqref{eq:local-uniform-height} and Lemma~\ref{lem:capacity-volume},
$\|R(r\,\cdot)/h(r)\|_{L^\infty(B_2)}\le C_{98}$ and
$\nu_r(B_2)\le C_{75}/\ell(r)$. In $B_2$ the harmonic extension
of the boundary trace of $R(r\,\cdot)/h(r)$ is $g_r(r\,\cdot)/h(r)$.
By Proposition~\ref{prop:quantitative-harmonic-replacement},
$\|g_r(r\,\cdot)/h(r)-q_r\|_{L^\infty(B_{3/2})}=O(1/\ell(r))$.
From any sequence $r_j\downarrow0$ we can select a subsequence
with $\varepsilon(r_j)\downarrow0$ on which these harmonic
functions converge locally uniformly in $B_2$, by the maximum
principle and interior estimates. The hypotheses of
Lemma~\ref{lem:quantitative-source} thus hold along this subsequence
with uniform bounds, since $\Lambda(r)/\ell(r)\to1$ and
$\|q_r\|_{L^2(\mathbb S^5)}=1$. A sequence violating the estimate
of that lemma would give a contradiction. Applying the estimate to
each $Q_i$ and using Lemma~\ref{lem:cubic-trace-isometry-new} yields
\[
 \Lambda(r)\int_{B_1}Q_i\,d\nu_r
 =-\frac{c_i(r)}{b(r)}+O(\ell(r)^{-1/6})
 \quad\text{for }i\in\{1,\ldots,20\}.
\]
All twenty errors have a common bound after increasing the constant.
Green's identity and homogeneity give
\[
 c_i'(r)=-h(r)r^{-4}\int_{B_1}Q_i\,d\nu_r.
\]
Combining these identities, and using
$\ell(r)/\Lambda(r)=1+O(\log\ell(r)/\ell(r))$, proves
\[
 \left|rc'(r)-\frac{c(r)}{\ell(r)}\right|
 \le C_{145}\frac{b(r)}{\ell(r)^{7/6}}
 \quad\text{for almost every sufficiently small }r>0.
\]
The coefficient functions are locally absolutely continuous, which
suffices for all differential identities and integrations below.

Set $\tau=\ell(r)$, $d(\tau)=c(e^{-\tau})$, and
$Z(\tau)=\tau d(\tau)$. The preceding estimate gives
\[
 |Z'(\tau)|\le C_{145}\tau^{-7/6}|Z(\tau)|
 \quad\text{for almost every sufficiently large }\tau.
\]
Since $|Z(\tau)|=\tau b(e^{-\tau})>0$ for large $\tau$, we have
$|(\log|Z|)'|\le C_{145}\tau^{-7/6}$ almost everywhere there.
Integration bounds $|Z|$ above and away from zero. Thus $Z'$ is
integrable and $Z$ tends to some $Z_*\in\mathbb R^{20}\setminus\{0\}$.
Integrating the bound for $|Z'|$ from $\tau$ to infinity gives
\[
 |Z(\tau)-Z_*|\le C_{146}\tau^{-1/6}
 \quad\text{for all sufficiently large }\tau.
\]
Set $q_*=\sum_{i=1}^{20}(Z_*)_iQ_i$. By \eqref{eq:quantitative-norm}
and $A_r=r^3b(r)$, we have
$r^{-3}\ell(r)h(r)=|Z(\ell(r))|(1+O(\ell(r)^{-1}))$.
Since $|Z_*|=\|q_*\|_{L^2(\mathbb S^5)}$, this gives the asserted
asymptotic formula for $h$. The coefficient vector of $q_r$ is
$Z(\ell(r))/|Z(\ell(r))|$, so equivalence of norms gives
\[
 \left\|q_r-\frac{q_*}{\|q_*\|_{L^2(\mathbb S^5)}}\right\|_{H^1(B_T)}
 \le C_{147}(T)\ell(r)^{-1/6}
 \quad\text{for each fixed }T>0.
\]

By \eqref{eq:quantitative-H1}, the last estimate and the asymptotic
formula for $h$, we obtain \eqref{eq:unique-cubic-main} on $B_1$.
For a fixed $T>0$ apply this estimate at radius $Tr$ and change
variables from $\xi$ to $\xi/T$. Since $q_*$ is homogeneous of
degree three and $\ell(Tr)=\ell(r)-\log T$, multiplication by
$\ell(r)/\ell(Tr)=1+O_T(\ell(r)^{-1})$ gives the same estimate
on $B_T$ with a constant depending on $T$.

Taking $T=2$ and using the formula for $h$ gives
$R(r\,\cdot)/h(r)\to q_*/\|q_*\|_{L^2(\mathbb S^5)}$
strongly in $H^1(B_2)$. Harmonic replacement in $B_2$ is bounded
on $H^1(B_2)$ and fixes the limiting polynomial. Interior estimates
therefore give $g_r(r\,\cdot)/h(r)\to q_*/\|q_*\|_{L^2(\mathbb S^5)}$
locally uniformly in $B_2$.
By Lemma~\ref{lem:source-limit}, the limiting measure is absolutely
continuous with respect to $\mathcal H^4$ on $L$.
Since $\mathcal H^4(L\cap\partial B_1)=0$, the masses
$\Lambda(r)\nu_r(B_1)=\Lambda(r)\mu(r)/(h(r)r^4)$ converge. Thus
\[
 \frac{\Lambda(r)\mu(r)}{h(r)r^4}
 \to
 \frac{4\pi}{\|q_*\|_{L^2(\mathbb S^5)}}
       \int_{B_1^4}(-q_*(y,0))_+\,dy.
\]
The formulas for $h$ and $\Lambda$ give the asserted volume limit.
Its positivity follows from the nonzero odd cubic trace of $q_*$.
\end{proof}

We return to a family satisfying the hypotheses of
Theorem~\ref{thm:main}. For a singular pair $(x_0,s)$, write
$x-x_0=(y,z)$ in an orthogonal splitting $\R^4\times\R^2$.
The codimension-two
estimate in \cite[Lemma 2.3]{Kim26} states that the inclusion
\[
 K_s\cap B_\rho(x_0)
 \subset\{|z|\le C_{154}|x-x_0|^{1+\eta}\},
 \qquad \eta>0,
\]
gives, for each fixed $0<\theta<1$,
$u^t(x)-u^s(x)\ge c(t-s)(\log(1/r))^{-1/\eta}$ whenever
$|x-x_0|=r$, $|z|\ge\theta r$, $r$ is sufficiently small and $s<t<1$.
The constant and radius may depend on the base pair and $\theta$.
The comparison on a fixed outer sphere uses the interior lower bound
deduced from \eqref{eq:boundary-increase} in Section~\ref{sec:intro}.
Altaf--Cs\"ornyei's theorem \cite[Theorem 2]{AC25}
implies that a function on a subset of $\R^4$ with local modulus
$C_{155}r^4\log(1/r)$ has image of Lebesgue outer measure zero.
Indeed, the relevant integral is
\[
 \int_0^{r_0}
 \bigl(r^4\log(1/r)\bigr)^{-1/4}\,dr
 =\int_{\log(1/r_0)}^\infty s^{-1/4}\,ds=\infty.
\]
The modulus is increasing and convex near zero and its ratio to
$r^4$ decreases as $r$ increases. On a sufficiently small coordinate
cube, extend the modulus affinely beyond its local radius. Its convexity,
monotonicity and decreasing quotient by $r^4$ are preserved.

\begin{proof}[Proof of Theorem \ref{thm:parameter}]
Fix $(x_0,s)\in\mathcal E_4$. Until \eqref{eq:clearing} we write
$u^\tau$ and $K_\tau$ for $x\mapsto u^\tau(x_0+x)$ and
$K_\tau-x_0$, respectively. The polynomials $P,Q_*$ and the
remainder $R$ refer to the slice at $s$.
Recall that $d(y)=-A^{-1}b(y)$. By Theorem~\ref{prop:quartic-endpoint}
and \eqref{eq:quartic-completed}, $|z-d(y)|=o(r^2)$ on $K_s\cap B_r$.
For a nonzero contact point $x=(y,z)$ near the origin, take $r=2|x|$
and use $|d(y)|\le C_{156}r^2$ to obtain
\begin{equation}\label{eq:tube-log}
 K_s\subset\{|z|\le C_{157}|x|^2\}
 \quad\text{near }0 .
\end{equation}
By \eqref{eq:tube-log} we can take $\eta=1$ in the codimension-two
estimate. Fix $s<t<1$, choose the sixth coordinate along a normal
direction to $L$, and put
\[
 \psi_r(x)=\frac12+\frac{6x_6^2-|x|^2}{r^2},\qquad
 D_r=\{x\in\partial B_r:\psi_r(x)>0\},\qquad
 m_r=\inf_{D_r}(u^t-u^s).
\]
On $D_r$, $|z|\ge|x_6|>r/\sqrt{12}$. Hence \cite[Lemma 2.3]{Kim26} gives
\begin{equation}\label{eq:cap}
 m_r\ge c_{x_0,s}(t-s)\ell(r)^{-1}
\end{equation}
for sufficiently small $r$ and positive $t-s$.

Set $e_r=\|R-Q_*\|_{L^\infty(B_r)}=o(r^4)$ and
$b_r=P+Q_*+(2m_r/11)\psi_r-e_r$.
On $\partial B_r\setminus D_r$, one has
$b_r\le u^s\le u^t$. On $D_r$, use
$\psi_r\le11/2$ to obtain $b_r\le u^s+m_r\le u^t$.
Moreover,
\[
 \Delta(b_r-u^t)=1-\ind_{\{u^t>0\}}\ge0
 \quad\text{in }B_r.
\]
By \eqref{eq:quartic-completed}, the maximum principle and
$\psi_r\ge1/4$ on $B_{r/2}$ consequently give
\[
 u^t\ge \frac{m_r}{22}-C_{228}r^5-e_r
 \quad\text{in }B_{r/2}.
\]
Together with \eqref{eq:cap}, this yields constants
$C_{159},r_7,h_7>0$, depending on $(x_0,s)$, such that
\begin{equation}\label{eq:clearing}
 \begin{split}
 0<r<r_7,\quad 0<t-s<h_7,\quad
 t-s>C_{159}r^4\ell(r)\\
 {}\Longrightarrow\quad u^t>0\text{ in }B_{r/2}.
 \end{split}
\end{equation}

First, \eqref{eq:clearing} shows that at most one pair in
$\mathcal E_4$ can have any prescribed spatial coordinate.
Indeed, if the later parameter is outside the range $h_7$,
apply \eqref{eq:clearing} at an intermediate parameter and then
use monotonicity. We can therefore write
$\mathcal E_4=\{(x,T(x)):x\in X_4\}$, where
$X_4=\pi_x(\mathcal E_4)$.

By \cite[Proposition 8.1(c)]{FRS20}, the spatial union of ordinary
rank-two points is covered locally by four-dimensional $C^{1,1}$
manifolds. Here and below, when applying the results of
\cite{FRS20} for families on a closed parameter interval, we exhaust
$I$ by compact intervals and reparametrise each by an increasing
affine map. The bound in \eqref{eq:boundary-increase} changes only
by the slope of that map. We also exhaust $B_1$ by smaller balls.
Cover $X_4$ by its intersections with the images of countably many
compact coordinate cubes contained in chart domains, and split it
further according to an integer upper bound for $C_{159}$
and positive reciprocal-integer lower bounds for $r_7,h_7$.
Split the parameter interval into intervals shorter than the
corresponding bound for $h_7$, and split the chart domains into
sufficiently small cubes.
On one piece take distinct $x,y$ with $T(x)<T(y)$ and set
$r=3|x-y|$. The first two conditions in \eqref{eq:clearing} hold
by the choice of the piece. Indeed, $r<r_7$ and
$T(y)-T(x)<h_7$ at $(x,T(x))$. Since $y\in B_{r/2}(x)$ and
$u^{T(y)}(y)=0$, \eqref{eq:clearing} implies
$T(y)-T(x)\le C_{159}r^4\ell(r)$. Interchanging $x$ and $y$
if necessary, and including the case $T(x)=T(y)$, we obtain
\[
 |T(x)-T(y)|
 \le C_{160}|x-y|^4
       \left(\log\frac1{|x-y|}\right).
\]
Bi-Lipschitz chart coordinates preserve this modulus up to a
constant at small distances. Altaf--Cs\"ornyei's theorem therefore
gives a null image on every piece. Their countable union is
$\pi_t(\mathcal E_4)$, which proves the assertion.
\end{proof}

\paragraph{The zero set of the quartic trace.}
For a pair $p=(x,s)\in\mathcal E_4$, let $L_p$ be the kernel of its
quadratic blow-up. In the orthogonal decomposition
$\R^6=L_p\oplus L_p^\perp$, write $Q_{*,p}$ and $S_p^{(4)}$ for the
polynomials $Q_*$ and $S$ from Theorem~\ref{prop:quartic-endpoint}
at $p$. Define
\[
 D_p(y)=Q_{*,p}(y,0)-S_p^{(4)}(y)
 \quad\text{for }y\in L_p,\qquad
 \mathcal E_4^+=\{p\in\mathcal E_4:D_p\not\equiv0\}.
\]
By Theorem~\ref{prop:quartic-endpoint}, $D_p$ is nonnegative.

\begin{proposition}\label{prop:trace-geometry}
The spatial projection of $\mathcal E_4^+$ is covered by countably many
three-dimensional Lipschitz graphs. Its parameter projection has
Hausdorff dimension at most $3/4$.
\end{proposition}

\begin{proof}
For $p=(x,s)\in\mathcal E_4$ write $K_s=\{u^s=0\}$. In the centred
coordinates at $p$, \eqref{eq:quartic-completed} and the uniform
fourth-order expansion give
\begin{equation}\label{eq:quartic-contact-geometry}
 |z-d_p(y)|^2+D_p(y)=o(|(y,z)|^4)
 \quad\text{as }(y,z)\to0,\quad x+(y,z)\in K_s,
\end{equation}
where $d_p(y)=-A_p^{-1}\nabla_zp_{3,p}(y,0)$, with $A_p$ and
$p_{3,p}$ respectively the normal Hessian of the quadratic blow-up
and the cubic polynomial at $p$. In particular, every accumulation
point of the unit directions from $x$ to other points of $K_s$
belongs to $L_p\cap\mathbb S^5$ and is a zero of $D_p$.

For $p\in\mathcal E_4^+$ choose a unit vector $e_p\in L_p$ with
$D_p(e_p)>0$ and put $W_p=L_p\cap e_p^\perp$. The only unit vectors
in $L_p$ with zero projection onto $W_p$ are $\pm e_p$. Since
$D_p(-e_p)=D_p(e_p)>0$, neither can occur as a limiting direction
of $K_s$ at $x$. Compactness of the unit sphere gives $a_p,\rho_p>0$
such that
\[
 |\operatorname{proj}_{W_p}(x'-x)|\ge a_p|x'-x|
 \quad\text{for }x'\in K_s\cap B_{\rho_p}(x).
\]
For $(x',s')\in\mathcal E_4^+$ with $s'\ge s$, monotonicity gives
$x'\in K_s$. Partition $\mathcal E_4^+$ by lower bounds
$a_p\ge 1/j$, $\rho_p\ge1/k$ with $j,k\in\mathbb N$, by spatial cubes
of diameter less than $1/k$, and by a finite cover of the Grassmannian
of three-planes by balls of radius $1/(2j)$ in the norm of the
difference of orthogonal projections. For two pairs in the same
piece, order them so that $s\le s'$. Apply the projection bound
at $p=(x,s)$ and use $\|\operatorname{proj}_{W_p}-
\operatorname{proj}_{W}\|\le1/(2j)$ to obtain
\[
 |\operatorname{proj}_{W}(x'-x)|\ge (2j)^{-1}|x'-x|,
\]
where $W$ is the centre of the chosen Grassmannian ball. Thus the
projection onto $W$ has a Lipschitz inverse on its image. Extending
the three normal components of that inverse separately proves the
graph covering.

Intersect each graph with the spatial pieces from the proof of
Theorem~\ref{thm:parameter}. On each intersection the bound
$|T(x)-T(y)|\le C_{160}|x-y|^4\ell(|x-y|)$ makes $T$ H\"older
continuous for every exponent $0<\alpha<4$. Since each graph has
Hausdorff dimension three, it follows that
$\dim_{\HH}\pi_t(\mathcal E_4^+)\le 3/\alpha$ for all such
$\alpha$. Taking $\alpha\uparrow4$ completes the proof.
\end{proof}

\section{Comparison of cubic limits and spatial dimension}

For $p=(x,t)\in\mathcal E_{\mathrm{ord},2}$ set
$U_p(\xi)=u^t(x+\xi)$ for $\xi\in B_1-x$. By \eqref{eq:obstacle},
$\Delta U_p=\ind_{\{U_p>0\}}$ in $B_1-x$. Let $p_{2,p}=P_p$ and
$p_{3,p}$ be the quadratic and cubic terms of $U_p$ at zero as in
Section~\ref{sec:intro}. Put $w_p=U_p-p_{2,p}$,
$L_p=\ker D^2p_{2,p}$ and
\[
 R_p(\xi)=u^t(x+\xi)-p_{2,p}(\xi)-p_{3,p}(\xi),\qquad
 h_p(r)=\left(\int_{\mathbb S^5}R_p(r\theta)^2\,d\theta\right)^{1/2}.
\]
Since $\Delta p_{2,p}=1$ and $\Delta p_{3,p}=0$, we have
$-\Delta w_p=-\Delta R_p=\ind_{K_t-x}$ in $B_1-x$.
The subspace $\mathcal V(L_p)$ consists of the homogeneous harmonic
cubics vanishing on $L_p$, as in Section~\ref{sec:intro}. All statements below are
local in a compact spatial ball and a compact parameter interval. We
also restrict the smaller positive eigenvalue of $D^2p_{2,p}$ to be at
least a fixed positive number. Such restrictions give a countable cover
of $\mathcal E_{\mathrm{ord},2}$.

\begin{lemma}\label{lem:cubic-continuity-new}
The map $p\mapsto p_{3,p}$ is continuous on $\mathcal E_{\mathrm{ord},2}$.
On each of the local sets above, for all sufficiently small $r>0$,
\[
 \left\|\Pi_{\mathcal V(L_p)}[r^{-3}w_p(r\,\cdot)]-p_{3,p}
        \right\|_{L^2(\mathbb S^5)}\le C_{161}r^{1/2}.
\]
\end{lemma}
\begin{proof}
Write $H_{w_p}(r)=r^{-5}\int_{\partial B_r}w_p^2$.
On $K_t-x$ we have $w_p=-p_{2,p}$, so $w_p\Delta w_p\ge0$.
Thus $w_p^2$ is subharmonic. If $H_{w_p}(r)=0$ at an interior
radius, the maximum principle gives $w_p=0$ in $B_r$. In that
case $U_p=p_{2,p}$ throughout the fixed interior ball. Indeed,
at every limit point of this equality off $L_p$ we have
$U_p=p_{2,p}>0$. Hence $w_p$ is harmonic nearby, and unique
continuation along paths off $L_p$ gives the equality on the
connected complement of $L_p$, then everywhere by continuity.
Otherwise $H_{w_p}$ is positive at every interior radius and
monotonicity of $\Phi_{w_p}$ gives \eqref{eq:ordinary} up to the
common radius. If $w_p=0$, then \eqref{eq:ordinary} holds with equality.
The height identity now gives $H_{w_p}'(r)\ge6H_{w_p}(r)/r$.
Integration up to the common radius yields $H_{w_p}(r)\le C_{161}r^6$
uniformly in $p$. Both $(w_p)_+$ and $(w_p)_-$ are subharmonic,
since $w_p$ is harmonic wherever it is positive and $\Delta w_p\le0$.
The mean-value inequality now gives
\[
 \sup_{B_r}|u^t(x+\cdot)-p_{2,p}|\le C_{162}r^3
 \quad\text{for all ordinary }p\text{ and }0<r<r_0.
\]
At a point $x+\xi\in B_r(x)$ where $u^t=0$ we obtain
$p_{2,p}(\xi)\le C_{162}r^3$. The uniform lower bound on the two
positive eigenvalues of $D^2p_{2,p}$ therefore gives
$\operatorname{dist}(\xi,L_p)\le C_{163}r^{3/2}$.

For $Q\in \mathcal V(L_p)$ with $\|Q\|_{L^2(\mathbb S^5)}=1$, Green's identity gives
\[
 \frac{d}{dr}\left[r^{-3}\int_{\mathbb S^5}
 R_p(r\theta)Q(\theta)\,d\theta\right]
 =-r^{-11}\int_{\{u^t(x+\cdot)=0\}\cap B_r}Q(\xi)\,d\xi.
\]
Since $Q$ vanishes on $L_p$, polynomial norm equivalence gives
$|Q(\xi)|\le C_{164}r^2\operatorname{dist}(\xi,L_p)$ on $B_r$.
The tube inside $B_r(x)$ has volume $O(r^4(r^{3/2})^2)=O(r^7)$.
On the contact set in this ball we have $|Q(\xi)|=O(r^{7/2})$.
Thus the derivative of the normalized coefficient of $Q$ is
$O(r^{-11}r^7r^{7/2})$ and has absolute value at most $C_{165}r^{-1/2}$.
The coefficient tends to zero by the cubic expansion. Integration gives
\[
 \left|\int_{\mathbb S^5}R_p(r\theta)Q(\theta)\,d\theta\right|
 \le C_{166}r^{7/2}.
\]
Since $w_p=p_{3,p}+R_p$ and $p_{3,p}\in\mathcal V(L_p)$,
the projection error is $\Pi_{\mathcal V(L_p)}[r^{-3}R_p(r\,\cdot)]$.
Taking the supremum over unit $Q\in\mathcal V(L_p)$ gives the
claimed $O(r^{1/2})$ bound. The quadratic polynomial $p_{2,p}$
varies continuously by \cite[Lemma 6.2(a)]{FRS20}, hence $L_p$ and the
orthogonal projection onto $\mathcal V(L_p)$ vary continuously.
For fixed small $r>0$, the map
$p\mapsto\Pi_{\mathcal V(L_p)}[r^{-3}w_p(r\,\cdot)]$ is therefore
continuous. It converges uniformly to $p\mapsto p_{3,p}$ on each
local set as $r\downarrow0$. By continuity of the smaller positive
eigenvalue, every pair has a relative neighbourhood contained in
one such set. This proves continuity on $\mathcal E_{\mathrm{ord},2}$.
\end{proof}

\begin{lemma}\label{lem:moving-compactness-new}
Suppose that $p_k=(x_k,t_k)\in\mathcal E_3$ converges to
$p_0=(x_0,t_0)\in\mathcal E_3$, and let $r_k\downarrow0$.
After passage to a subsequence,
\[
 \frac{R_{p_k}(r_k\,\cdot)}{h_{p_k}(r_k)}\to Q
 \quad\text{strongly in }H^1_{\mathrm{loc}}(\mathbb R^6),
\]
where $Q$ is a harmonic homogeneous cubic polynomial satisfying
$\|Q\|_{L^2(\mathbb S^5)}=1$ and $Q\perp \mathcal V(L_{p_0})$.
Moreover, $h_{p_k}(r_k)/r_k^{7/2}\to\infty$.
\end{lemma}
\begin{proof}
Let $M_p,N_p,I_p$ denote $M,N,I$ computed at the pair $p$ and put
$F_p=I_p/M_p$. Applying Lemmas~\ref{lem:frequency-identities}
and \ref{lem:negative-source} at $p$ gives
\[
 N_p'(r)\ge\frac{2F_p(r)^2}{r}
 -\frac{C_{167}N_p(r)}{r\ell(r)^3}-\frac{C_{168}}{r\ell(r)^2},
 \qquad
 \frac{M_p'(r)}{M_p(r)}=\frac{2(N_p(r)+F_p(r))}{r}.
\]
Letting $r\downarrow0$ in the uniform bound for $r^{-3}w_p(r\,\cdot)$
gives $\|p_{3,p}\|_{L^\infty(B_1)}\le C_{162}$. Together with
the lower eigenvalue bound this makes the constants in the two
inequalities uniform on the chosen local set. By Lemma~\ref{lem:cubic-continuity-new}, $N_p(\rho)$ depends
continuously on $p$ for fixed small $\rho>0$. For the energy term,
$|\Delta u^t|\le1$ and local boundedness of $u$ give uniform
interior $W^{2,q}$ bounds for any fixed $q>6$. Compactness in
$C^1$ on smaller balls and continuity of $u$ give locally uniform
convergence of $\nabla u^{t_k}$ to $\nabla u^{t_0}$.
For each $s>0$, compare $N_{p_k}(sr_k)$ with $N_{p_k}(\rho)$ by
almost monotonicity once $sr_k<\rho$. Letting first $k\to\infty$
and then $\rho\downarrow0$, we obtain from $N_{p_k}\ge3$ and
$N_{p_0}(\rho)\to3$ that
\[
 N_{p_k}(sr_k)\to3
 \quad\text{for each fixed }s>0.
\]
The same almost monotonicity bound at a fixed small outer radius
bounds $N_{p_k}(s)$ uniformly in $k$ at smaller radii. Integration
of the inequality for $N_{p_k}'$ now yields
\[
 \int_r^\rho F_{p_k}(s)^2\,\frac{ds}{s}
 \le\frac{N_{p_k}(\rho)-3}{2}+\frac{C_{169}}{\ell(\rho)}
 \quad\text{for }0<r<\rho.
\]
Taking the supremum over $0<r<\rho$ and then the upper limit
as $k\to\infty$ bounds the integrals by
$(N_{p_0}(\rho)-3)/2+C_{169}/\ell(\rho)$.
This bound tends to zero as $\rho\downarrow0$.

Fix $\delta\in(0,1/4)$. Choose $\rho$ so that
$N_{p_k}(s)\le3+\delta$ for $s\le\rho$ and all sufficiently large $k$.
Integrating the identity for $M_{p_k}'/M_{p_k}$ and applying
Cauchy--Schwarz to $\int_r^\rho F_{p_k}(s)\,ds/s$ gives
\[
 \log\frac{M_{p_k}(\rho)}{M_{p_k}(r)}
 \le(6+2\delta)\log\frac{\rho}{r}
       +C_{170}\sqrt{\log\frac{\rho}{r}}
 \quad\text{for }0<r<\rho.
\]
At the fixed radius $\rho$ we have $M_{p_k}(\rho)\ge a(\rho)>0$.
Since $6+2\delta<7$, the preceding bound at $r=r_k$ gives
$M_{p_k}(r_k)/r_k^7\to\infty$. Thus $a(r_k)/M_{p_k}(r_k)\to0$
and $h_{p_k}(r_k)/r_k^{7/2}\to\infty$. Write $H_p=h_p^2$ as in
\eqref{eq:HD}. For fixed $s>0$, the same argument at $sr_k$ gives $H_{p_k}(sr_k)/M_{p_k}(sr_k)\to1$.
By Cauchy--Schwarz and the integral bound for $F_{p_k}^2$,
$\int_{r_k}^{sr_k}F_{p_k}(v)\,dv/v\to0$. Since
$N_{p_k}(vr_k)\to3$ and the frequencies are uniformly bounded,
integration of $M_{p_k}'/M_{p_k}$ now gives
\[
 \frac{H_{p_k}(sr_k)}{H_{p_k}(r_k)}\to s^6
 \quad\text{for each fixed }s>0.
\]

Put $Q_k=R_{p_k}(r_k\,\cdot)/h_{p_k}(r_k)$. For fixed $T>0$,
we rescale the energy in \eqref{eq:HD} and use \eqref{eq:logfrequency}
to obtain $\int_{B_T}|\nabla Q_k|^2\le
T^4N_{p_k}(Tr_k)M_{p_k}(Tr_k)/H_{p_k}(r_k)$.
The right-hand side is bounded since $N_{p_k}(Tr_k)\to3$ and
$M_{p_k}(Tr_k)/H_{p_k}(r_k)\to T^6$.
The squared boundary norm on $\partial B_T$ is
$T^5H_{p_k}(Tr_k)/H_{p_k}(r_k)$. Thus the Poincar\'e inequality
with boundary trace gives a uniform $H^1(B_T)$ bound.
Local $L^\infty$ bounds follow
from subharmonicity of $(R_p)_-$ and of $(R_p-C_{171}r^4)_+$ in $B_r$.
Indeed, on the contact set inside $B_r$ we have $R_p=-p_{2,p}-p_{3,p}\le C_{171}r^4$,
so $(R_p-C_{171}r^4)_+$ vanishes there. In any fixed ball
$B_T$, the rescaled contact set lies within distance
$C_{163}T^{3/2}r_k^{1/2}$ of $L_{p_k}$. Pass to a subsequence of
the normalized remainders converging weakly in $H^1_{\mathrm{loc}}$
and strongly in $L^2_{\mathrm{loc}}$ to $Q$. Since $L_{p_k}\to L_{p_0}$,
$Q$ is harmonic off $L_{p_0}$ and hence on $\mathbb R^6$ by the zero
local $H^1$ capacity of $L_{p_0}$.

On $(B_1-x_k)/r_k$ the measure $\mu_k=-\Delta Q_k$ has density
$r_k^2\ind_{(K_{t_k}-x_k)/r_k}/h_{p_k}(r_k)$. Since $Q$ is harmonic,
$\mu_k\to0$ in distributions. Nonnegativity gives $\mu_k(E)\to0$
for each compact $E\subset\R^6$.
For $\eta\in C_c^\infty(\R^6)$, it follows that
$\big|\int\eta Q_k\,d\mu_k\big|
\le\|\eta Q_k\|_\infty\mu_k(\operatorname{supp}\eta)\to0$.
The energy identity in the proof of Lemma~\ref{lem:new-compactness}
now gives strong $H^1_{\mathrm{loc}}$ convergence. The limiting
frequency and height ratios identify $Q$ as a homogeneous cubic
with unit spherical norm. By Lemma~\ref{lem:cubic-continuity-new},
the norm of the projection of $R_{p_k}(r_k\,\cdot)/h_{p_k}(r_k)$
onto $\mathcal V(L_{p_k})$ is at most
$C_{161}r_k^{7/2}/h_{p_k}(r_k)\to0$.
Continuity of the projections now gives $Q\perp\mathcal V(L_{p_0})$.
\end{proof}

\begin{lemma}\label{lem:cubic-matching-new}
Let $p_0=(0,0)\in\mathcal E_3$, let $p_k=(x_k,t_k)\in\mathcal E_3$
converge to $p_0$, and suppose that $|x_k|\le r_k\downarrow0$.
Assume that
\[
 \frac{x_k}{r_k}\to y,\qquad
 \frac{R_{p_0}(r_k\,\cdot)}{h_{p_0}(r_k)}\to q
 \quad\text{strongly in }H^1_{\mathrm{loc}}(\mathbb R^6).
\]
Then $y\in L_{p_0}$ and $\partial_yq=0$ throughout $\mathbb R^6$.
\end{lemma}
\begin{proof}
Put $L=L_{p_0}$ and $P_p^{(3)}=p_{2,p}+p_{3,p}$. The quadratic Whitney
estimates in \cite[(8.3) and the proof of Proposition 8.1(c)]{FRS20}
imply
\[
 |\operatorname{proj}_{L^\perp}x_k|\le C_{172}|x_k|^2,
 \qquad
 \|\operatorname{proj}_{L_{p_k}}-\operatorname{proj}_L\|
 \le C_{173}|x_k|.
\]
For a direct verification let $d=|x_k|>0$ and order $p_0,p_k$ as
$p_-=(x_-,t_-)$ and $p_+=(x_+,t_+)$ with $t_-\le t_+$.
The difference
$p_{2,p_+}(X-x_+)-p_{2,p_-}(X-x_-)$ is harmonic.
On $B_{2d}(x_+)$ it is bounded below by $-C_{172}d^3$ by
$u^{t_+}\ge u^{t_-}$ and the uniform cubic bounds in the proof of
Lemma~\ref{lem:cubic-continuity-new}. Its value at $x_+$ is
nonpositive. Adding $C_{172}d^3$ and applying Harnack's inequality
and the interior derivative estimates bounds its Hessian by
$C_{173}d$ and its gradient at the later centre by $C_{172}d^2$.
The uniform lower bound on the positive eigenvalues gives the
projection estimate by restricting each Hessian to the kernel of
the other. The gradient bound gives the displacement estimate
relative to the earlier kernel, hence also relative to $L$ by the
projection estimate. If $d=0$, the pairs coincide. Thus $y\in L$.
Define the harmonic polynomial
\[
 J_k(\xi)=P_{p_0}^{(3)}(x_k+r_k\xi)-P_{p_k}^{(3)}(r_k\xi)
 \quad\text{for }\xi\in\mathbb R^6.
\]
Its degree is at most three. The two preceding estimates, the bounded
cubic coefficients, and $p_{3,p}|_{L_p}=0$ give
\[
 \sup_{\xi\in L\cap B_R}|J_k(\xi)|\le C_{174}(R)r_k^4
 \quad\text{for every fixed }R>0.
\]
Indeed, the two quadratic terms are of order $r_k^4$ on $L$, whereas
each cubic term has one normal factor of order $r_k^2$ and two factors
of order $r_k$.

Set $h_k=h_{p_k}(r_k)$, $h_k^0=h_{p_0}(r_k)$, and
\[
 \varepsilon_k=\max\{h_k,h_k^0,
                    \|J_k\|_{L^2(\mathbb S^5)}\}.
\]
By Lemma~\ref{lem:moving-compactness-new} and finite-dimensional
compactness for harmonic polynomials, pass to a subsequence for which
\[
 \frac{h_k}{\varepsilon_k}\to a,\quad
 \frac{h_k^0}{\varepsilon_k}\to b,\quad
 \frac{J_k}{\varepsilon_k}\to J,\quad
 \frac{R_{p_k}(r_k\,\cdot)}{h_k}\to Q.
\]
Then $\max\{a,b,\|J\|_{L^2(\mathbb S^5)}\}=1$. Since
$\varepsilon_k\ge h_k^0\gg r_k^4$, the estimate on $J_k|_L$ gives
$J|_L=0$.

After passage to a subsequence, either $t_k\ge0$ for all $k$
or $t_k\le0$ for all $k$. By continuity of translations in
$H^1_{\mathrm{loc}}$ and the definition of $J_k$, the functions
$[u^{t_k}(x_k+r_k\,\cdot)-u^0(x_k+r_k\,\cdot)]/\varepsilon_k$
have one sign and converge strongly in $H^1_{\mathrm{loc}}$ to
\[
 aQ-bq(y+\cdot)-J.
\]
The harmonic polynomial $aQ-bq(y+\cdot)-J$ has one sign on
$\R^6$, so Liouville's theorem gives a constant $c_\infty\in\R$ with
\[
 aQ=bq(y+\cdot)+J+c_\infty.
\]
Let $J_3$ be the homogeneous cubic part of $J$. Since $J|_L=0$, one has
$J_3\in\mathcal V(L)$. Both $Q$ and $q$ are orthogonal to $\mathcal V(L)$,
so comparison of the cubic terms gives $J_3=0$ and $aQ=bq$.
If $b=0$, then $a=0$ and $J+c_\infty=0$.
Restriction to $L$ gives $c_\infty=0$ and hence $J=0$,
contradicting the normalization. Hence $a,b>0$. The unit spherical
norms give $a=b$ and $Q=q$.

Since $a=b>0$, $Q=q$ and $J|_L=0$, we have
$q(\eta)-q(y+\eta)=c_\infty/a$ for $\eta\in L$.
The quadratic part in $\eta$ is $-\partial_y(q|_L)$, so
$\partial_y(q|_L)=0$. Every cubic in
$\mathcal V(L)^\perp$ has the representation
\[
 q(\eta,z)=Q_0(\eta)-\frac{|z|^2}{4}\Delta_\eta Q_0(\eta),
 \qquad \eta\in L,\quad z\in L^\perp,
\]
where $Q_0=q|_L$. Since $\partial_yQ_0=0$ and $\partial_y$ commutes
with $\Delta_\eta$, both terms have zero derivative in direction $y$.
Thus $\partial_yq=0$ throughout $\mathbb R^6$.
\end{proof}

As shown in Section~\ref{sec:intro} using \cite[Lemma 6.2(c)]{FRS20},
each spatial point is singular for at most one parameter.
On a compact spatial ball and compact
parameter interval, \cite[Lemma 6.2(a)]{FRS20} gives a closed singular
graph. The spatial projection is a continuous bijection from this
compact graph onto its image. Its inverse is continuous, so the
parameter depends continuously on the spatial coordinate.

\begin{lemma}\label{lem:ordinary-time-new}
At every ordinary rank-two pair $(x,s)$, there exist $C_{176},r_{10},h_{10}>0$
such that
\[
 u^t>0\text{ in }B_{r/2}(x)
 \quad\text{if }0<r<r_{10},\quad 0<t-s<h_{10},\quad
 t-s>C_{176}r^3\left(\log\frac1r\right)^2.
\]
Consequently, the parameter map on the ordinary rank-two singular graph
has modulus $C_{177}r^3(\log(1/r))^2$ on countably many local pieces.
\end{lemma}
\begin{proof}
Use coordinates $\xi=(y,z)$ centred at $x$ with the sixth axis
perpendicular to $L_{(x,s)}$. In the comparison below write
$u^\tau(\xi)$ for $u^\tau(x+\xi)$. The uniform cubic estimate
gives $|z|\le C_{178}|\xi|^{3/2}$ for $\xi\in K_s-x$ near zero,
where $K_s$ denotes the original contact set.
By \cite[Lemma 2.3]{Kim26} with $\eta=1/2$,
\[
 u^t-u^s\ge m_r,
 \qquad m_r=c_1(t-s)\left(\log\frac1r\right)^{-2},
\]
on the caps $\{\xi\in\partial B_r:|\xi_6|>r/\sqrt{12}\}$ for
sufficiently small $r>0$ and $t-s>0$.
Define
\[
 \psi_r(\xi)=\frac12+\frac{6\xi_6^2-|\xi|^2}{r^2},\qquad
 b_r=p_{2,(x,s)}+\frac{2m_r}{11}\psi_r-C_{179}r^3.
\]
The polynomial $\psi_r$ is harmonic, is bounded above by $11/2$ on
$\partial B_r$, and is at least $1/4$ on $B_{r/2}$. Its positive
spherical values occur on the preceding caps. Since
$p_{2,(x,s)}-u^s\le C_{179}r^3$, the cap estimate and monotonicity give
$b_r\le u^t$ on $\partial B_r$. Moreover,
$\Delta(b_r-u^t)=1-\mathbf1_{\{u^t>0\}}\ge0$ in distributions.
The maximum principle therefore gives
\[
 u^t\ge b_r\ge\frac{m_r}{22}-C_{179}r^3
 \quad\text{in }B_{r/2}.
\]
The lower bound is positive if $t-s>(22C_{179}/c_1)r^3(\log(1/r))^2$.
Return to the original coordinates. For two ordinary rank-two
singular pairs $(x,s),(x',t)$ with $s<t$, take $r=3|x'-x|$.
Since $x'\in B_{r/2}(x)$ and $u^t(x')=0$, we have
$t-s\le(22C_{179}/c_1)r^3(\log(1/r))^2$ for sufficiently small
$r$ and $t-s$. Partition the graph by upper bounds on $C_{176}$ and
positive lower bounds on $r_{10}$ and $h_{10}$. Subdivide each piece
so that its spatial diameter is less than one third of the bound for
$r_{10}$ and its parameter diameter is less than the bound for $h_{10}$.
The estimate then gives the stated modulus on each piece.
\end{proof}

\begin{proof}[Proof of Theorem~\ref{thm:matching}]
Throughout this proof restrict $\mathcal E_3$ to one compact
parameter interval, a closed interior ball and a positive lower bound
on the smaller nonzero eigenvalue, as at the start of this section.
A countable collection of such restrictions covers $\mathcal E_3$.
For $p=(x,t)\in\mathcal E_3$, let $q_{*,p}$ be the nonzero
polynomial of Lemma~\ref{lem:coefficient-limit-final}. The unique
limit after division by $h_p(r)$ is
$q_{*,p}/\|q_{*,p}\|_{L^2(\mathbb S^5)}$. Define
\[
 S_p=\{v\in L_p:\partial_vq_{*,p}\equiv0\}.
\]
Since $q_{*,p}|_{L_p}$ is nonzero, $\dim S_p\le3$.
Applying Lemma~\ref{lem:cubic-matching-new} in coordinates centred
at $p$ to each converging sequence of unit secants shows
that for every $\eta>0$ there is $\rho_p>0$ such that
\[
 \operatorname{dist}(x'-x,S_p)\le\eta|x'-x|
 \quad\text{for }x'\in\pi_x(\mathcal E_3)\cap B_{\rho_p}(x).
\]
Here $x'\to x$ on the localized singular graph implies $t'\to t$
for the associated pairs $(x',t')$ and $p=(x,t)$, by continuity of
the inverse spatial projection.

Fix $0<\eta<1/8$ and enlarge each $S_p$ to a three-dimensional
subspace. For $j=1,2,\ldots$, take the points with $\rho_p>1/j$.
Cover the Grassmannian by finitely many balls of radius $\eta$
in the operator norm distance between orthogonal projections.
Group the points by a ball containing the enlarged subspace and
intersect each group with cubes of diameter less than $1/j$.
Let $E$ be the resulting set of spatial points. The centre $S$
of the chosen Grassmannian ball satisfies
\[
 |\operatorname{proj}_{S^\perp}(x'-x)|
 \le2\eta|x'-x|\quad\text{for }x,x'\in E.
\]
It follows that $|\operatorname{proj}_S(x'-x)|\ge
\sqrt{1-4\eta^2}\,|x'-x|$ for $x,x'\in E$. Thus
$\operatorname{proj}_S|_E$ has a Lipschitz inverse on
$\operatorname{proj}_S E$. Write the inverse as $y\mapsto y+f(y)$
with $f(y)\in S^\perp$. Extending each coordinate of $f$ to $S$
by the scalar Lipschitz extension formula gives a graph containing
$E$. These graphs provide the countable cover.

For a piece $F$ of the singular graph in
Lemma~\ref{lem:ordinary-time-new}, put $E_F=E\cap\pi_x F$.
For $y\in\operatorname{proj}_S E_F$, let $T(y)$ be the unique
parameter for which $(y+f(y),T(y))\in\mathcal E_3$.
Since $y\mapsto y+f(y)$ is Lipschitz, $T$ has modulus
$C_{180}r^3(\log(1/r))^2$ after adjusting the constant.
By \cite[Theorem 2]{AC25}, the image of this coordinate set under
$T$ has Lebesgue measure zero, since
\[
 \int_0^{r_0}\frac{dr}{r(\log(1/r))^{2/3}}=\infty.
\]
Thus $\LL^1(\pi_t(\mathcal E_3))=0$, while Theorem~\ref{thm:parameter}
gives $\LL^1(\pi_t(\mathcal E_4))=0$. Since
$\mathcal E_{\mathrm{ord},2}=\mathcal E_3\cup\mathcal E_4$ by
Theorem~\ref{thm:dichotomy}, the parameter projection of
$\mathcal E_{\mathrm{ord},2}$ has measure zero.
\end{proof}

\section{An ordinary rank-two point with residual frequency three}

In the variables $X=(s,z)\in\R\times\R^2$ we first construct
$U\ge0$ satisfying $\Delta U=\ind_{\{U>0\}}$ in distributions
in $B_1^3$. Extending $U$ constantly in three further variables
will give a solution of \eqref{eq:obstacle} in $B_1$. Write $e=(1,0,0)$.
Set
\[
 p(X)=\frac14|z|^2,\qquad
 H_3(X)=s^3-\frac32s|z|^2,\qquad
 H_4(X)=s^4-3s^2|z|^2+\frac38|z|^4.
\]
Thus $\Delta p=1$. Each $H_j$, $j=3,4$, is harmonic and homogeneous
of degree $j$, with $H_j(e)=1$. We use the Newtonian kernel
$G(X)=(4\pi|X|)^{-1}$ for $X\ne0$. For $Y\ne0$ let
$T_{k,Y}(X)$ denote the term of degree $k$ in the Taylor expansion
of $G(X-Y)$ at $X=0$, and put
\[
 E_m(X,Y)=G(X-Y)-\sum_{k=0}^mT_{k,Y}(X)
 \quad\text{for }X\ne Y,\quad m=2,3.
\]
For $a>0$ let
\[
 \mathcal C_\pm(a)=\{X\ne0:|X/|X|\mp e|<a\}.
\]

\begin{lemma}\label{lem:axial-remainders}
There are $a\in(0,1/4)$ and $c_4>0$ with the following properties.
Write $\mathcal C_\pm=\mathcal C_\pm(a)$.
For $Y\in\mathcal C_-$ one has
\[
 c_4|Y|^{-4}\le -T_{3,Y}(e)\le c_4^{-1}|Y|^{-4}.
\]
If $Y\in\mathcal C_-$ and $X\in\mathcal C_+$, then $E_3(X,Y)>0$.
If $Y\in\mathcal C_-$, $X\in\mathcal C_+\cup\mathcal C_-$ and
$0<|X|\le|Y|$, $X\ne Y$, then
\[
 E_3(X,Y)\ge c_4 |X|^4|Y|^{-5}.
\]
Moreover, $H_4(X)\ge |X|^4/2$ on both cones,
$H_3(X)\ge |X|^3/2$ on $\mathcal C_+$, and
$H_3(X)\le-|X|^3/2$ on $\mathcal C_-$.
\end{lemma}

\begin{proof}
For $\tau=|X|/|Y|$ and $b=X\cdot Y/(|X||Y|)$, one has
\[
 4\pi|Y|E_3(X,Y)
 =(1-2b\tau+\tau^2)^{-1/2}
 -1-b\tau-\frac{3b^2-1}{2}\tau^2-\frac{5b^3-3b}{2}\tau^3.
\]
At $b=1$ the right-hand side is $\tau^4/(1-\tau)$ for $0<\tau<1$,
and at $b=-1$ it is $\tau^4/(1+\tau)$ for $\tau>0$.
After division by $\tau^4$, the expression extends continuously to
$\tau=0$ with value $(35b^4-30b^2+3)/8$. This value is one at
$b=\pm1$. Near $(b,\tau)=(1,1)$ the first term tends to infinity
and the remaining terms are bounded. Outside a small neighbourhood of
$(1,1)$ we can therefore use continuity on the compact portions of
$\{b=\pm1,\ 0\le\tau\le1\}$ to obtain a common positive lower bound
for the quotient when $0<\tau\le1$ and $b$ is close to either endpoint.
For $b$ close to $-1$, the quotient $4\pi|Y|E_3(X,Y)/\tau^3$
is bounded below by a positive constant for all large $\tau$,
since $-(5b^3-3b)/2$ is uniformly positive there. On the remaining
compact interval of $\tau\ge1$, positivity follows by continuity
from the formula at $b=-1$. Taking $X=e$ and $b=e\cdot Y/|Y|$
gives $T_{3,Y}(e)=(5b^3-3b)/(8\pi|Y|^4)$.
For $Y\in\mathcal C_-$ this yields the asserted bounds on
$-T_{3,Y}(e)$ after decreasing $a$. The bounds for $H_3,H_4$
follow by continuity on the sphere at $\pm e$.
\end{proof}

Put $D=\mathcal C_-\cap B_1^3$ and
$w(Y)=-T_{3,Y}(e)$ for $Y\in D$. For a density
$0\le f\le1$ on $D$ invariant under rotations of $z$, write
\[
 M_f(r)=\int_{D\setminus B_r^3} w(Y)f(Y)\,dY,\qquad
 m_f=\lim_{r\downarrow0}M_f(r).
\]
We extend $f$ by zero off $D$. Fix $\varepsilon>0$ and $B_0>0$,
to be chosen below. For $m_f<\infty$ and $X\in\R^3$ define
\begin{equation}\label{eq:axial-potential}
 U_f(X)=p(X)+\varepsilon H_3(X)+B_0\varepsilon H_4(X)
          +\int_D E_2(X,Y) f(Y)\,dY .
\end{equation}
By Lemma~\ref{lem:axial-remainders}, $m_f<\infty$ implies
$\int_D |Y|^{-4}f(Y)\,dY<\infty$. Since the coefficients of
$T_{k,Y}$ are $O(|Y|^{-1-k})$, their integrals against $f$ converge
absolutely for $0\le k\le3$. The Newtonian potential of $f$ belongs
to $W^{2,q}_{\rm loc}(\R^3)$ for every $1<q<\infty$ by interior
$L^q$ regularity. Thus $U_f\in W^{2,q}_{\rm loc}(\R^3)$ for
$1<q<\infty$ and $\Delta U_f=1-f$ in distributions in $\R^3$.
Taking $q>3$ gives $U_f\in C^1(\R^3)$ by local Sobolev embedding.
The rotational invariance of $f$ gives
\[
 \int_D T_{3,Y}(X)f(Y)\,dY=-m_f H_3(X).
\]
Indeed, the integral is an invariant harmonic homogeneous cubic.
Such a cubic has the form $a_1s^3+a_2s|z|^2$, with $6a_1+4a_2=0$,
and its value at $e$ is $-m_f$. Consequently,
\begin{equation}\label{eq:axial-rewritten}
 U_f=p+(\varepsilon-m_f)H_3+B_0\varepsilon H_4+
         \int_D E_3(\,\cdot\,,Y) f(Y)\,dY .
\end{equation}

\begin{lemma}\label{lem:axial-positivity}
One can choose $B_0>0$ and then $\varepsilon>0$ so that for every
such $f$ with $m_f\le\varepsilon$,
\[
 U_f(X)>0
 \quad\text{for } X\in\overline B_1^3\setminus(D\cup\{0\}).
\]
If $0<r<1$ and $M_f(r)=\varepsilon$, then
$U_f(X)>0$ also for all $X\in D$ with $|X|\le r$.
\end{lemma}
\begin{proof}
For $0<|X|\le1$ and $|Y|>2|X|$ we have
$|E_2(X,Y)|\le C_{232}|X|^3|Y|^{-4}$.
For $|Y|\le2|X|$, positivity of $G$ and the bounds
$|T_{k,Y}(X)|\le C_{233}|X|^k|Y|^{-1-k}$ for $0\le k\le2$
give $E_2(X,Y)\ge-C_{234}|X|^3|Y|^{-4}$ for $X\ne Y$. By
Lemma~\ref{lem:axial-remainders},
\begin{equation}\label{eq:axial-coarse}
 \int_D E_2(X,Y)f(Y)\,dY\ge-C_{234}\varepsilon|X|^3
 \quad\text{for }0<|X|\le1.
\end{equation}
Take $B_0>2(C_{234}+\max_{\mathbb S^2}|H_3|+1)$.
On either cone at $|X|=1$, \eqref{eq:axial-coarse} gives $U_f(X)>0$.
Outside both cones $p(X)\ge c_5|X|^2$ for a fixed $c_5>0$.
Hence \eqref{eq:axial-coarse} gives strict positivity there on
$0<|X|\le1$ if $\varepsilon>0$ is sufficiently small.
On $\mathcal C_+$ we have $\varepsilon-m_f\ge0$, $H_3>0$ and
$E_3(X,Y)>0$ for $Y\in D$. Thus \eqref{eq:axial-rewritten} gives
$U_f\ge B_0\varepsilon H_4>0$ there.
Finally, if $M_f(r)=\varepsilon$, then $m_f=\varepsilon$ and
$f=0$ almost everywhere in $B_r^3$ since $w>0$.
For $X\in D$ with $|X|\le r$, the term in $H_3$ vanishes and
$E_3(X,Y)\ge0$ for almost every $Y$ with $f(Y)>0$.
Hence $U_f(X)\ge B_0\varepsilon |X|^4/2>0$ for $X\in D$ with $|X|\le r$.
\end{proof}

\begin{lemma}\label{lem:axial-fixed-point}
For $B_0,\varepsilon$ as in Lemma~\ref{lem:axial-positivity} there
exists a rotationally invariant density $0\le f\le1$ on $D$ with
$m_f\le\varepsilon$ such that $U=U_f$ satisfies
\[
 U\ge0,\qquad \Delta U=\ind_{\{U>0\}}\quad\text{in }B_1^3,
 \qquad f=\ind_{\{U=0\}}\quad\text{a.e. in }B_1^3.
\]
\end{lemma}
\begin{proof}
For an integer $j\ge2$ set
$D_j=D\setminus\overline B_{1/j}^3$ and
$\chi_j(v)=\min\{1,j\max\{v,0\}\}$ for $v\in\R$.
Let $\mathcal A_j$ be the set of rotationally invariant functions
$f\in L^\infty(B_1^3)$ with $0\le f\le1$ and $f=0$ a.e. outside $D_j$.
The set $\mathcal A_j$ contains zero, is convex and is weak-star closed
in the unit ball of $L^\infty(B_1^3)$. It is therefore weak-star compact
and metrizable, since $L^1(B_1^3)$ is separable. For each
$f\in\mathcal A_j$ the restriction $|Y|>1/j$ on $D_j$ gives $m_f<\infty$. Define
\[
 (\mathcal F_jf)(X)=\ind_{D_j}(X)\chi_j(-U_f(X))
                   \chi_j\bigl(\varepsilon-M_f(|X|)\bigr)
 \quad\text{for a.e. }X\in B_1^3.
\]
Then $\mathcal F_j$ maps $\mathcal A_j$ into itself.
If $f_i\rightharpoonup^* f$ in $\mathcal A_j$ with $j$ fixed, then
$U_{f_i}(X)\to U_f(X)$ and $M_{f_i}(|X|)\to M_f(|X|)$ for $X\ne0$.
Indeed, $E_2(X,\cdot)$ and $w\ind_{\{|Y|\ge|X|\}}$ are integrable
on $D_j$ since $|Y|>1/j$ and the Newtonian singularity is locally
integrable. The two cutoff factors thus converge pointwise for
$X\ne0$. Testing against any $L^1(B_1^3)$ function and applying
dominated convergence proves weak-star continuity of $\mathcal F_j$.
The Schauder--Tychonoff fixed point theorem gives
$f_j=\mathcal F_j f_j$.

For $0<r<1$, the function $M_{f_j}(r)$ is nonincreasing in $r$,
continuous and locally absolutely continuous. Wherever
$M_{f_j}(|X|)\ge\varepsilon$, the factor
$\chi_j(\varepsilon-M_{f_j}(|X|))$ vanishes. Polar integration
therefore gives $M_{f_j}'(r)=0$ for a.e. $r$ with
$M_{f_j}(r)\ge\varepsilon$.
Since $M_{f_j}(1)=0$, the positive part of $M_{f_j}-\varepsilon$
vanishes identically, whence $m_{f_j}\le\varepsilon$.

Pass to a subsequence with $f_j\rightharpoonup^* f$ in
$L^\infty(B_1^3)$. The conditions $0\le f_j\le1$, vanishing
almost everywhere off $D$ and invariance under rotations of $z$
are weak-star closed, so $f$ satisfies all three. For fixed $r>0$ we have
$M_f(r)=\lim_{j\to\infty}M_{f_j}(r)\le\varepsilon$, so letting
$r\downarrow0$ gives $m_f\le\varepsilon$. We also have
$U_{f_j}(X)\to U_f(X)$ for each fixed $X$. The term involving
$G(X-\cdot)$ converges because $G(X-\cdot)\in L^1(D)$.
For the Taylor terms with $0\le k\le2$, one has uniformly in $j$
\[
 \int_{D\cap B_\delta^3}|Y|^{-1-k}f_j(Y)\,dY
 \le C_{235}\varepsilon\delta^{3-k}
 \quad\text{for }0<\delta<1.
\]
The bound for $f$ follows from $m_f\le\varepsilon$. At fixed
$\delta>0$, $T_{k,Y}(X)\ind_{D\setminus B_\delta^3}(Y)$ is
integrable in $Y$, so weak-star convergence applies. Letting
$\delta\downarrow0$ then gives convergence of all three Taylor
integrals in \eqref{eq:axial-potential}.

Set $U=U_f$. At each $X\in\{U>0\}$ we have $U_{f_j}(X)>0$ for
all large $j$, so $\chi_j(-U_{f_j}(X))=0$. At any point $X$ of
$\{U<0\}\cap B_1^3$, Lemma~\ref{lem:axial-positivity} gives
$X\in D$ and $M_f(|X|)<\varepsilon$, since $U(0)=0$.
Here $\chi_j(-U_{f_j}(X))$ and $\chi_j(\varepsilon-M_{f_j}(|X|))$
both tend to one, and $X\in D_j$ for large $j$.
By dominated convergence in $f_j=\mathcal F_j f_j$, the weak-star
limit $f$ is zero a.e. on $\{U>0\}$ and one a.e. on $\{U<0\}\cap B_1^3$.
Since $U>0$ on $\partial B_1^3$, each component of
$\{U<0\}\cap B_1^3$ is relatively compact in $B_1^3$.
On such a component $\Delta U=1-f=0$ and $U$ vanishes on its
boundary. The minimum principle gives $U\ge0$ in $B_1^3$.
Finally, the first and second weak derivatives of $U$ vanish
a.e. on $\{U=0\}$ by the Sobolev level-set property applied first to
$U$ and then to each component of its gradient. As $\Delta U=1-f$,
we obtain $f=\ind_{\{U=0\}}$ almost everywhere in $B_1^3$.
\end{proof}

Fix a density $f$ given by Lemma~\ref{lem:axial-fixed-point}
and write $U=U_f$. Since $U\ge0$ and $f=\ind_{\{U=0\}}$ almost
everywhere in $B_1^3$, we have $\Delta U=\ind_{\{U>0\}}$ there.
To prove $U\in C^{1,1}_{\rm loc}(B_1^3)$, fix $Y\in B_1^3\cap\{U=0\}$
and take $\overline B_{2r}^3(Y)\subset B_1^3$. Let $H$ solve
$\Delta H=0$ in $B_{2r}^3(Y)$ with $H=U$ on $\partial B_{2r}^3(Y)$.
Since $0\le\Delta U\le1$, comparison gives
\[
 0\le H(X)-U(X)\le (4r^2-|X-Y|^2)/6
 \quad\text{for }X\in B_{2r}^3(Y).
\]
Thus $H(Y)\le 2r^2/3$, and Harnack's inequality gives
$\sup_{B_r^3(Y)}U\le C_{240}r^2$. For $X$ in a fixed compact subset
of $B_1^3$ with $U(X)>0$, put $d=\operatorname{dist}(X,\{U=0\})$.
If $d$ is sufficiently small, a nearest zero $Y$ satisfies
$\overline B_{4d}^3(Y)\subset B_1^3$. Taking $r=2d$ bounds $U$
on $B_{d/2}^3(X)$ by $4C_{240}d^2$. The interior Hessian estimate
for $\Delta U=1$ bounds $|D^2U(X)|$ by a constant times
$1+d^{-2}\sup_{B_{d/2}^3(X)}U$, uniformly in $d$.
Away from the contact set we use a fixed interior radius.
Since $U\in W^{2,q}_{\rm loc}$ for $1<q<\infty$ and $D^2U=0$
almost everywhere on $\{U=0\}$, we obtain $D^2U\in L^\infty_{\rm loc}$
and hence $U\in C^{1,1}_{\rm loc}(B_1^3)$.

\begin{lemma}\label{lem:axial-saturation}
The density in Lemma~\ref{lem:axial-fixed-point} satisfies
$m_f=\varepsilon$. In addition, for every $r\in(0,1)$ one has
$\int_{B_r^3}f>0$, and
\[
 \|U-p\|_{L^\infty(B_r^3)}=o(r^3)\quad\text{as } r\downarrow0.
\]
\end{lemma}
\begin{proof}
Put $\beta=\varepsilon-m_f\ge0$ and
$\mu_3(r)=\int_{B_r^3}f$. By integrability of $|Y|^{-4}f(Y)$,
$r^{-4}\mu_3(r)\le\int_{D\cap B_r^3}|Y|^{-4}f(Y)\,dY\to0$.
Write
$V_r(X)=\int_{D\cap B_{2r}^3}G(X-Y)f(Y)\,dY$. We claim that
\begin{equation}\label{eq:axial-small}
 \sup_{\overline B_r^3}|U-p-\beta H_3-V_r|
       +\fint_{B_r^3}V_r=o(r^3).
\end{equation}
In \eqref{eq:axial-rewritten}, the Taylor terms through degree
three over $|Y|\le2r$ are bounded by
\[
 C_{236}r^3\int_{D\cap B_{2r}^3}|Y|^{-4}f(Y)\,dY=o(r^3)
 \quad\text{as }r\downarrow0 .
\]
Over $|Y|>2r$ the remainder is bounded by $C_{237}r^4|Y|^{-5}$.
After division by $r^3$, dominated convergence applies with majorant
$C_{237}|Y|^{-4}f(Y)$. Finally,
$\fint_{B_r^3}V_r\le C_{238}r^{-1}\mu_3(2r)=o(r^3)$, proving the claim.

Suppose $\beta>0$. For $-r/2<s<-r/4$ one has
$p(se)=0$ and $\beta H_3(se)\le-\beta r^3/64$.
By $U\ge0$ and \eqref{eq:axial-small}, $V_r(se)\ge\beta r^3/128$
throughout this segment for small $r$. In particular, $\mu_3(2r)>0$.
We obtain
\[
 c_6 r^4\le\int_{-r/2}^{-r/4}V_r(se)\,ds
 \le C_{239}\mu_3(2r)
           \left(1+\log\frac{C_{240}r^3}{\mu_3(2r)}\right)
\]
for all sufficiently small $r>0$, with $c_6>0$.
The second bound follows by integrating $|se-Y|^{-1}$ over the
segment. For $Y=(s',z')$ the integral is at most
$C_{241}(1+\log_+(r/|z'|))$, and the mass where $|z'|<r e^{-v}$
is at most $\min\{\mu_3(2r),C_{242}r^3e^{-2v}\}$ for $v>0$.
Increase $C_{242}$ if necessary and split the layer-cake integral
at $v=\tfrac12\log(C_{242}r^3/\mu_3(2r))$. Integrating the constant
bound below this value and the exponential bound above it gives
the upper estimate.
Increasing $C_{240}$ makes the right side increasing in $\mu_3(2r)$.
At $\mu_3(2r)=c_7 r^4/\ell(r)$ its ratio to $r^4$ tends to
$C_{239}c_7$. Taking $C_{239}c_7<c_6$ therefore gives
$\mu_3(2r)\ge c_7 r^4/\ell(r)$ for all small $r$.
Putting $s=2r$, we see that $\mu_3(s)s^{-5}$ is bounded below
near zero by a positive multiple of $1/(s\ell(s))$. The integral
of this lower bound diverges, contradicting
\[
 4\int_0^1\frac{\mu_3(s)}{s^5}\,ds
 \le\int_D |Y|^{-4}f(Y)\,dY<\infty.
\]
Hence $\beta=0$. By \eqref{eq:axial-small},
$\fint_{B_r^3}|U-p|=o(r^3)$. Both $(U-p)_+$ and $(U-p)_-$ are
subharmonic since $\Delta(U-p)=-f\le0$ and $\{U>p\}\subset\{U>0\}$.
Applying the mean-value inequality on $B_{2r}^3$ gives
$\sup_{B_r^3}|U-p|=o(r^3)$ as $r\downarrow0$.

If $\mu_3(r)=0$ for some $r>0$, let $r_*>0$ be the infimum
of $|Y|$ on the closed support of the nonzero measure $f(Y)\,dY$
in $\R^3$. Since $f=\ind_{\{U=0\}}$ a.e. in $B_1^3$ and $U$ is
continuous and positive on $\partial B_1^3$, the support lies in
$\{U=0\}\cap B_1^3$. Thus $r_*<1$. A point $X_*$ in the support with
$|X_*|=r_*$ belongs to $D$ by Lemma~\ref{lem:axial-positivity}.
Since $M_f(r_*)=\varepsilon$, Lemma~\ref{lem:axial-positivity}
gives $U(X_*)>0$, a contradiction.
\end{proof}

\begin{proof}[Proof of Theorem~\ref{thm:example}]
For $x=(s,y',z)\in\R\times\R^3\times\R^2$ with $|x|<1$, set
$u(x)=U(s,z)$ and $p_2(x)=|z|^2/4$.
By Lemmas~\ref{lem:axial-fixed-point} and \ref{lem:axial-saturation},
$u$ solves \eqref{eq:obstacle} and the origin is a rank-two singular
point with $u-p_2=o(r^3)$ uniformly on $B_r$.
We first verify that the origin is ordinary. Put $w_0=u-p_2$,
$\Phi_0=\Phi_{w_0}$, $H_0(r)=r^{-5}\int_{\partial B_r}w_0^2$ and
$I_0(r)=r^{-4}\int_{B_r}w_0\Delta w_0$.
Since $U(re)>0$ and $p(re)=0$ for $0<r<1$, we have $H_0(r)>0$.
By \cite[Proposition 3.4 and Lemma 3.5]{FRS20}, $\Phi_0\ge2$ for small $r$
and $\Phi_0$ is nondecreasing. The integration by parts giving
\eqref{eq:radial-identities} in Lemma~\ref{lem:frequency-identities}
uses only the regularity of $w_0$ here. Applying those identities
directly to the quotient $\Phi_0$ with $p_3=0$ and $a=0$ gives
\[
 \Phi_0'(r)\ge\frac2r\left(\frac{I_0(r)}{H_0(r)}\right)^2,\qquad
 \frac{H_0'(r)}{H_0(r)}
 =\frac2r\left(\Phi_0(r)+\frac{I_0(r)}{H_0(r)}\right).
\]
On the contact set $x\cdot\nabla w_0=-2p_2=2w_0$, so the source
contribution is $(\Phi_0-2)I_0\ge0$. Integrating the inequality
for $\Phi_0'$ gives $\int_0^{r_0}(I_0/H_0)^2\,dr/r<\infty$.
Integrating the identity for $H_0'/H_0$ from $r$ to $r_0$, we see
by Cauchy--Schwarz that $\int_r^{r_0}(I_0(s)/H_0(s))\,ds/s=O(\sqrt{\ell(r)})$.
Dividing the integrated height identity by $\log(r_0/r)$ and using
$\Phi_0(r)\to\Phi_0(0+)$ gives
$\lim_{r\downarrow0}\log H_0(r)/\log r=2\Phi_0(0+)$.
Since $H_0=o(r^6)$, it follows that $\Phi_0(0+)\ge3$.
The ordinary cubic is zero by Lemma~\ref{lem:axial-saturation}.

In fact the failure of a one-sided quartic bound can be seen directly
in three dimensions. Put $W=U-p$. If $W\ge-C_{243}r^4$ in $B_r^3$
for every small $r$, then superharmonicity of $W$ and $W(0)=0$
give $\fint_{B_r^3}W_+\le \fint_{B_r^3}W_-\le C_{243}r^4$.
As $W_+$ is subharmonic, this yields
$\sup_{B_r^3}|W|\le C_{244}r^4$ upon using twice the radius.
By \eqref{eq:axial-rewritten}, $m_f=\varepsilon$ and
Lemma~\ref{lem:axial-remainders},
\[
 C_{244}r^4\ge W(re)\ge B_0\varepsilon r^4+
       c_4r^4\int_{D\setminus B_r^3}|Y|^{-5}f(Y)\,dY .
\]
Consequently $\int_D|Y|^{-5} f(Y)\,dY<\infty$.
For $X\in D$ with $|X|=r$, the integral of $E_3(X,Y)$ over
$D\setminus B_r^3$ is nonnegative by
Lemma~\ref{lem:axial-remainders}. Over $D\cap B_r^3$, positivity
of $G$ and the estimates for the Taylor terms give
\[
 \int_{D\cap B_r^3} E_3(X,Y)f(Y)\,dY
 \ge -C_{245}r^4\int_{D\cap B_r^3}|Y|^{-5} f(Y)\,dY
 =-o(r^4).
\]
Thus $U(X)\ge B_0\varepsilon r^4/2-o(r^4)>0$ throughout $D$
near the origin. Since $f=\ind_{\{U=0\}}$ almost everywhere in
$B_1^3$ and vanishes off $D$, we would have $\int_{B_r^3}f=0$
for small $r$, contrary to Lemma~\ref{lem:axial-saturation}.
For the six-dimensional extension we have $R(s,y',z)=W(s,z)$.
A limit of four for $N$ would give $R=O(|x|^4)$ by
Theorem~\ref{prop:quartic-endpoint}, contrary to the failure of the
lower bound for $W$. Hence $N(r)\to3$ by Theorem~\ref{thm:dichotomy}.

If $r^{-3-\alpha}\sup_{B_r}R_-$ had finite limsup as $r\downarrow0$
for some $\alpha>0$, Theorem~\ref{thm:dichotomy} would give
$\lim_{r\downarrow0}N(r)=4$, a contradiction.
\end{proof}

We now embed the solution of Theorem~\ref{thm:example}, after
rescaling, in a family satisfying the hypotheses of
Theorem~\ref{thm:main}.

\begin{corollary}\label{cor:graph-sharp}
There is a family satisfying \eqref{eq:boundary-increase} for which
$\pi_x(\mathcal E_3)$ contains an open three-dimensional disk.
\end{corollary}
\begin{proof}
Let $u$ be the six-dimensional solution of \eqref{eq:obstacle}
constructed in the proof of Theorem~\ref{thm:example}. Put
$u_0(x)=4u(x/2)$ for $x\in\overline B_1$. For each $t\in I$,
let $u^t\in C(\overline B_1)\cap C^{1,1}_{\rm loc}(B_1)$ solve
\eqref{eq:obstacle} in $B_1$ with $u^t=(u_0+t)_+$ on $\partial B_1$.
Classical obstacle theory gives existence and interior
$C^{1,1}$ regularity. By comparison,
$0\le u^t-u^s\le t-s$ on $\overline B_1$ for $s<t$.
Indeed, $u^s+(t-s)$ is nonnegative, has Laplacian at most one
and dominates $(u_0+t)_+$ on $\partial B_1$ since
$(u_0+s)_++(t-s)\ge(u_0+t)_+$. Comparison gives the upper bound,
and the ordering of the boundary data gives the lower bound.
The uniform Lipschitz bound in $t$ and continuity of each $u^t$
give joint continuity. At every boundary
point where $u^s>0$ the increment equals $t-s$, which verifies
\eqref{eq:boundary-increase}. Quadratic rescaling preserves
\eqref{eq:obstacle}, so $u_0$ and $u^0$ solve the same equation
with the same boundary values. By comparison, $u^0=u_0$.
For $x_0=(0,y',0)$ with $|y'|<1$ and $|\xi|<1-|y'|$,
$u_0(x_0+\xi)-p_2(\xi)=4(u(\xi/2)-p_2(\xi/2))$.
Hence $x_0$ is an ordinary rank-two point with zero cubic term.
For each $\alpha>0$, the quantity
$r^{-3-\alpha}\sup_{\xi\in B_r}(u_0(x_0+\xi)-p_2(\xi))_-$
is $2^{-1-\alpha}$ times the corresponding quantity for $u$ at
radius $r/2$, so its upper limit is infinite as $r\downarrow0$.
By Theorem~\ref{thm:dichotomy}, each such point belongs to
$\pi_x(\mathcal E_3)$.
\end{proof}

\section{Comparison at singular pairs of rank at least two}

Let $(u^t)_{t\in I}$ satisfy the hypotheses of Theorem~\ref{thm:main}.
To estimate $t-s$ for singular pairs $(x,s),(x',t)\in\mathcal S$
with $s<t$, we use the quadratic vanishing of $u^s$ at $x$ and of
$u^t$ at $x'$. For $p=(x,s)\in\mathcal S$ and $X\in B_1-x$ put
\[
 U_p(X)=u^s(x+X),\qquad K_p=\{X:U_p(X)=0\}.
\]
By translation, $U_p\ge0$ and $\Delta U_p=\ind_{\{U_p>0\}}$
in distributions in $B_1-x$. The original frequency at $p$ is
$\Phi_{U_p-P_p}$, defined by the quotient in
Section~\ref{sec:intro}. A normalized second blow-up is
a weak $H^1_{\mathrm{loc}}$ limit, along radii tending to zero, of
$(U_p-P_p)(r\,\cdot)$ divided by its $L^2(\mathbb S^5)$ norm.
For $2\le k\le6$ let $\mathcal O_k$ consist of the pairs of rank $k$
for which $U_p-P_p$ vanishes near zero or the original limiting
frequency is at least three. Let $\mathcal A_k$ consist of the
rank-$k$ pairs with original limiting frequency two. We call
these pairs anomalous. To see that the two cases exhaust
$\mathcal S$, put $w=U_p-P_p$ and suppose that $w$ is nonzero
in every neighbourhood of zero. Since $w\Delta w=P_p\ind_{K_p}\ge0$,
$w^2$ is subharmonic and its integral on every small sphere is
positive. By \cite[Proposition 3.4 and Lemma 3.5]{FRS20}, $\Phi_w$
is nondecreasing with limit at least two at zero.
For ranks two through five, \cite[Proposition 3.9(a)]{FRS20} gives
a nonzero homogeneous harmonic second blow-up of that degree.
If the degree exceeds two, it is an integer at least three.
In rank six the contact point
is isolated by the positive definiteness of $P_p$, so $U_p-P_p$
is harmonic and its Taylor polynomial through degree two vanishes.

All estimates in the next three lemmas are local in space and parameter.
We restrict the pairs to a closed subball and a compact subinterval of
$I$, and assume that the second largest eigenvalue of $D^2P_p$ is at
least $a>0$. These restrictions cover $\mathcal S$ by countably many
sets. For each $p$ fix two orthonormal eigenvectors of $D^2P_p$
corresponding to its two largest eigenvalues, counted with multiplicity.
Let $F_p$ be the orthogonal complement of their span.
By the interior $C^{1,1}$ estimate and the uniform convergence of
the quadratic rescalings at singular points
\cite[Lemma 3.1]{FRS20}, there are $r_0,C_1>0$ and a function
$\omega$ with $\omega(r)\to0$ as $r\downarrow0$ such that
\begin{equation}\label{eq:pair-tubes}
 \begin{aligned}
 \|U_p\|_{L^\infty(B_r)}+r\|\nabla U_p\|_{L^\infty(B_r)}
 &\le C_1r^2,\\
 K_p\cap B_r&\subset
 \{X:\operatorname{dist}(X,F_p)\le r\omega(r)\}
 \quad\text{for }0<r<r_0.
 \end{aligned}
\end{equation}
Indeed, $P_p(X)\ge(a/2)\operatorname{dist}(X,F_p)^2$,
while $P_p(X)\le\|U_p-P_p\|_{L^\infty(B_r)}=o(r^2)$
on $K_p\cap B_r$, uniformly on the chosen set.

For a real function $V$ locally square integrable near zero, put
\[
 A_V(r)=\left(\fint_{B_r}V^2\right)^{1/2}.
\]
Fix $p=(x,s)$ and $p'=(x',s')$ in the localized set and
$e\in\mathbb S^5$. We compare $U_p$ and $U_{p'}$ at their respective
centres. For the increment at the single centre $x$ we allow
any $t\in I$ with $t\ge s$. On $B_{r_0}$ put
\begin{equation}\label{eq:pair-functions}
 v_{p,e}=\partial_e U_p,\qquad
 H_{p,p'}=U_{p'}-U_p,\qquad
 f_{p,t}(X)=u^t(x+X)-u^s(x+X)\quad\text{for }t\ge s.
\end{equation}

\begin{lemma}\label{lem:pair-compactness}
For every function $V$ in \eqref{eq:pair-functions},
$V^2$ is subharmonic and
\[
 \int\eta^2|\nabla V|^2\le4\int V^2|\nabla\eta|^2
 \quad\text{for }\eta\in C_c^\infty(B_{r_0}).
\]
Let $V_j$ be functions from \eqref{eq:pair-functions}, with the
pairs and directions allowed to vary with $j$. Suppose $r_j\downarrow0$,
$b_j>0$, and $V_j(r_j\,\cdot)/b_j$ are locally bounded in $L^2$
on a ball centred at zero or on all of $\mathbb R^6$.
Then a subsequence converges strongly in
$L^2_{\mathrm{loc}}$ to a harmonic function on that domain.
\end{lemma}

\begin{proof}
For $V=H_{p,p'}$ put $U_*=U_{p'}$, and for $V=f_{p,t}$ put
$U_*=u^t(x+\cdot)$. In both cases $V=U_*-U_p$ and
$\Delta V=\ind_{\{U_*>0\}}-\ind_{\{U_p>0\}}$ almost everywhere
in $B_{r_0}$. Hence $V\Delta V\ge0$ and
$\Delta(V^2)\ge2|\nabla V|^2$. Testing with $\eta^2V$ in the
equation for $V$ gives the energy bound. Difference quotients of
spatial translates satisfy the
same inequalities. Since $U_p\in C^{1,1}_{\mathrm{loc}}$, these
quotients converge strongly in $H^1_{\mathrm{loc}}$ to $v_{p,e}$,
and the assertions follow by passage to the limit.
For the rescaled functions the energy estimate on nested balls
gives local $H^1$ bounds. Rellich compactness and a diagonal
extraction give strong $L^2_{\rm loc}$ and weak $H^1_{\rm loc}$
convergence along one subsequence.
The derivative $v_{p,e}$ is harmonic off $K_p$, and $H_{p,p'}$ is
harmonic off $K_p\cup K_{p'}$. Since $u^s\le u^t$, the function
$f_{p,t}$ is harmonic off $K_p$. Passing to a further subsequence,
we may assume that the planes in \eqref{eq:pair-tubes} converge.
The limit function is therefore harmonic outside the union of at
most two codimension-two planes. Each such
plane has locally zero Sobolev $2$-capacity, as follows from the
logarithmic normal cutoff in the proof of
Lemma~\ref{lem:capacity-volume}. By subadditivity, their union
has locally zero $2$-capacity. Testing off the union and passing
to the limit in the cutoffs gives harmonicity of the weak $H^1$
limit on the whole domain.
\end{proof}

\begin{lemma}\label{lem:pair-gap}
For any fixed $\beta\in(0,1)\cup(1,2)$, there is $r_\beta>0$ such
that, for all the functions $V$ in \eqref{eq:pair-functions},
\begin{equation}\label{eq:pair-gap}
 A_V(r/2)>2^{-\beta}A_V(r)
 \quad\Longrightarrow\quad
 A_V(r/4)>2^{-\beta}A_V(r/2)
 \quad\text{for }0<r<r_\beta.
\end{equation}
Consequently, for all sufficiently small radii,
\begin{equation}\label{eq:pair-vanish}
 A_{v_{p,e}}(r/2)\le 2^{-1/2}A_{v_{p,e}}(r),\qquad
 A_{H_{p,p'}}(r/2)\le 2^{-3/2}A_{H_{p,p'}}(r).
\end{equation}
\end{lemma}

\begin{proof}
If \eqref{eq:pair-gap} fails at $r_j\downarrow0$, normalize by
$A_{V_j}(r_j)>0$ and rescale to $B_1$. By
Lemma~\ref{lem:pair-compactness}, a subsequence converges in
$L^2_{\mathrm{loc}}(B_1)$ to a harmonic function $V_0$ satisfying
\[
 A_{V_0}(1)\le1,\qquad A_{V_0}(1/2)\ge2^{-\beta},\qquad
 A_{V_0}(1/4)\le2^{-\beta}A_{V_0}(1/2).
\]
For $0<s<1$, local convergence gives
$\int_{B_s}V_0^2\le |B_1|$ by normalization. Letting $s\uparrow1$
gives $A_{V_0}(1)\le1$. The bounds at $1/2$ and $1/4$ follow
directly from convergence on interior balls.
The spherical harmonic expansion gives
$A_{V_0}(r)^2=\sum_{k\ge0}a_kr^{2k}$ with $a_k\ge0$.
Cauchy--Schwarz therefore implies
\[
 A_{V_0}(1/2)^2\le A_{V_0}(1/4)A_{V_0}(1)
 \le 2^{-\beta}A_{V_0}(1/2).
\]
Equality holds throughout. Equality in Cauchy--Schwarz requires a
single nonzero degree $k$, and the ratio of the norms then gives
$k=\beta$, a contradiction.
If either inequality in \eqref{eq:pair-vanish} failed, iteration of
\eqref{eq:pair-gap} would contradict, respectively,
$A_{v_{p,e}}(r)=O(r)$ or $A_{H_{p,p'}}(r)=O(r^2)$ from
\eqref{eq:pair-tubes}.
\end{proof}

\begin{lemma}\label{lem:pair-carleson}
Let $\mathbf{n}_p$ be a unit vector orthogonal to $F_p$ and let
$Z_r=r\mathbf{n}_p$. For every $k>0$ there exist $C_2,r_1>0$, uniform on
the localized set, such that
\begin{equation}\label{eq:pair-carleson}
 \sup_{B_r} f_{p,t}\le C_2 f_{p,t}(Z_r)+C_2r^k
 \quad\text{for }0<r<r_1,\quad t\ge s.
\end{equation}
The upper bound for $t$ is the endpoint of the fixed compact
parameter interval.
\end{lemma}

\begin{proof}
Write $f=f_{p,t}$, $M(r)=\sup_{B_r} f$ and $m(r)=f(Z_r)$.
The nonnegative function $f$ is subharmonic by monotonicity, and
harmonic in $\{U_p>0\}$. By \eqref{eq:pair-tubes} and Harnack's
inequality applied along the normal ray,
$m(2r)\le C_3m(r)$ for all sufficiently small $r$, with $C_3$
independent of the pair and the vector. For a fixed
$\delta\in(0,1/4)$, the compact set
\[
 \{X:|X|\le3/2,\ \operatorname{dist}(X,F_p)\ge\delta\}
\]
can be joined to $\mathbf{n}_p$ by a bounded number of overlapping balls in
$B_2\cap\{\operatorname{dist}(X,F_p)>\delta/2\}$. The number
and radii of these balls can be chosen uniformly after rotation,
since the normal plane is two-dimensional. Thus, whenever
$2\omega(2r)<\delta/2$, Harnack's inequality gives
$f(X)\le C_4(\delta)m(r)$ for $|X|\le3r/2$ and
$\operatorname{dist}(X,F_p)\ge\delta r$.
For $X\in B_r$, apply the submean inequality on $B_{r/2}(X)$. The part where
$\operatorname{dist}(\cdot,F_p)<\delta r$ has relative volume
at most $C_5\delta^2$, since $F_p$ has codimension two. Thus
\[
 M(r)\le C_4(\delta)m(r)+C_5\delta^2 M(2r).
\]
Choose $\delta$ so that $C_5\delta^2<\min\{(2C_3)^{-1},2^{-k}\}$.
Fix $R_*>0$ so small that the preceding inequalities hold for
$r\le R_*$. Choose $j$ with $R_*/2<2^jr\le R_*$. Iteration bounds
the coefficient of $m(r)$ by
$C_4(\delta)\sum_{i=0}^{j-1}(C_3C_5\delta^2)^i\le2C_4(\delta)$.
The remaining term is bounded by $(2r/R_*)^k M(2^jr)=O(r^k)$,
since $f$ is uniformly bounded on $B_{R_*}$.
This proves \eqref{eq:pair-carleson}.
\end{proof}

\begin{proposition}\label{prop:pair-increment}
Given $0<\delta<1$, there exist $C_6,r_2>0$ such that for every
two localized singular pairs $p=(x,s)$ and $p'=(x',t)$ with $s\le t$
and $0<r=|x'-x|<r_2$, one has
\begin{equation}\label{eq:pair-increment}
 \sup_{B_r} f_{p,t}+rA_{v_{p,e}}(r)\le C_6r^{3-\delta},
 \qquad e=\frac{x'-x}{r}.
\end{equation}
\end{proposition}
\begin{proof}
Suppose the assertion fails. Choose a sequence of pairs violating
the estimate with constants tending to infinity and $r_j\downarrow0$.
Write $e_j=(x'_j-x_j)/r_j$, $v_j=v_{p_j,e_j}$, $f_j=f_{p_j,t_j}$,
and $H_j=H_{p_j,p'_j}$. By Lemma~\ref{lem:pair-carleson} with
$k=4$, we have
\[
 b_j=\max\{f_j(r_j \mathbf{n}_{p_j}),r_j A_{v_j}(r_j)\},
 \qquad b_j/r_j^{3-\delta}\to\infty.
\]
Pass to a subsequence with $e_j\to e$, $\mathbf{n}_{p_j}\to \mathbf{n}$ and
$F_{p_j}\to F$. For any fixed $R\ge1$, the Harnack chain along
the normal ray and \eqref{eq:pair-carleson} give
$\sup_{B_{Rr_j}} f_j\le C_7(R)b_j$. By
Lemma~\ref{lem:pair-compactness}, a subsequence of
$f_j(r_j\,\cdot)/b_j$ converges locally in $L^2$ to a nonnegative
entire harmonic function, hence to a constant $c\ge0$. Since
$\mathbf{n}\notin F$, the convergence around $\mathbf{n}$ is locally uniform by
interior harmonic estimates, so $f_j(r_j \mathbf{n}_{p_j})/b_j\to c$.

To estimate the derivatives, set $\beta=2-\delta/2$. We claim that
for all sufficiently large $j$ and all integers $l\ge0$ such that
$2^l r_j$ is smaller than a fixed radius $r_*<r_\beta/2$,
\begin{equation}\label{eq:pair-outward}
 A_{v_j}(2^l r_j)\le
 2^{l\beta} A_{v_j}(r_j)+C_8(2^l r_j)^\beta .
\end{equation}
If $A_{v_j}(2^i r_j)\le2^\beta A_{v_j}(2^{i-1}r_j)$ for every
$1\le i\le l$, iteration gives the first term in \eqref{eq:pair-outward}.
Otherwise let $m$ satisfy $2^m r_j\in[r_*/2,r_*)$. By the contrapositive
of \eqref{eq:pair-gap}, we have
$A_{v_j}(2^k r_j)\ge2^\beta A_{v_j}(2^{k-1}r_j)$ for $l<k\le m$.
Thus $A_{v_j}(2^l r_j)\le 2^{-(m-l)\beta}A_{v_j}(2^m r_j)$.
The uniform bound at $2^m r_j$ gives the second term in \eqref{eq:pair-outward}.

Since $r_j^{1+\beta}/b_j\to0$, Lemma~\ref{lem:pair-compactness}
now gives local strong $L^2$ convergence, along a subsequence, of
$r_jv_j(r_j\,\cdot)/b_j$ to an entire harmonic function $V$ with
$A_V(2^l)\le 2^{l\beta}$ for each $l\ge0$. As $\beta<2$, $V$ is
affine. By iterating the derivative bound in \eqref{eq:pair-vanish}
and passing to the limit, we get $A_V(2^{-l})\le2^{-l/2}A_V(1)$
for all $l\ge0$. Letting $l\to\infty$ gives $|V(0)|=0$,
so $V$ is linear.
The definition of $b_j$ yields $\max\{c,A_V(1)\}=1$.

On the other hand, the fundamental theorem of calculus gives
\[
 \frac{H_j(r_j X)}{b_j}
 =\frac{f_j(r_j(X+e_j))}{b_j}
 +\int_0^1\frac{r_jv_j(r_j(X+\theta e_j))}{b_j}\,d\theta.
\]
The local strong $L^2$ convergence and continuity of translations
in $L^2$ show that the right-hand side converges locally in $L^2$
to the affine function $Z(X)=c+V(X)+V(e)/2$. By the second
inequality in \eqref{eq:pair-vanish}, the root mean square of $Z$
on $B_{2^{-l}}$ satisfies $A_Z(2^{-l})\le 2^{-3l/2}A_Z(1)$.
Letting $l\to\infty$ gives $Z(0)=0$, so $Z=V$. Linearity now
gives $A_Z(2^{-l})=2^{-l}A_Z(1)$, which forces $V=0$.
Then $Z(0)=c=0$, contrary to $\max\{c,A_V(1)\}=1$.
\end{proof}

\begin{corollary}\label{cor:pair-time}
For every $0<\delta<1$, the parameter function on $\pi_x\mathcal S$
has modulus $C_9r^{3-\delta}$ on countably many pieces. Consequently,
if $E\subset\mathcal S$ and $\dim_{\HH}\pi_x E<3$, then
\[
 \dim_{\HH}\pi_t E\le\frac13\dim_{\HH}\pi_x E.
\]
\end{corollary}
\begin{proof}
Choose $\mathbf n_p$ to be the eigenvector for the largest eigenvalue
used to define $F_p$. By the cone comparison in \cite[Lemma 9.2(a)]{FRS20},
for each $p=(x,s)$ there exist $c_p,\rho_p>0$ such that
$f_{p,t}(r\mathbf{n}_p)\ge c_p(t-s)r^{\delta/2}$ for $0<r<\rho_p$ and
$s<t$ in the compact interval. To see the comparison, let
$\Omega_\epsilon=\{\theta\in\mathbb S^5:
\operatorname{dist}(\theta,F_p)>\epsilon\}$. On this connected
domain let $\phi_1>0$ be a first Dirichlet eigenfunction of
$-\Delta_{\mathbb S^5}$, with eigenvalue $\lambda_1$ and
$\max\phi_1=1$. A cutoff that increases linearly in the logarithm
of the distance to $F_p$ between $\epsilon^2$ and $\epsilon$
has energy $O(1/|\log\epsilon|)$ and tends to one in $L^2$.
Using it on $\Omega_{\epsilon^2}$ in the Rayleigh quotient shows
that the first eigenvalue tends to zero with the tube radius.
Choose $\epsilon$ so that the positive root $\alpha$ of
$\alpha(\alpha+4)=\lambda_1$ is less than $\delta/2$.
Then $r^\alpha\phi_1(\theta)$ is harmonic in the cone over
$\Omega_\epsilon$ and vanishes on its lateral boundary.
By \eqref{eq:pair-tubes}, the truncated cone lies in $\{U_p>0\}$
for a sufficiently small outer radius, and the closed outer cap
lies there as well. The compact-set comparison in
Section~\ref{sec:intro} bounds $f_{p,t}/(t-s)$ below on this
cap by a positive constant independent of $t>s$. Comparison with
a sufficiently small positive multiple of $r^\alpha\phi_1(\theta)$
in the cone gives the estimate along $r\mathbf n_p$.
If $(x,t)$ were also singular with $t>s$, the quadratic upper bound
at $x$ would give $f_{p,t}(r\mathbf{n}_p)=O(r^2)$, a contradiction. Hence the
spatial coordinate determines the parameter. Apply
Proposition~\ref{prop:pair-increment} with $\delta/2$ and use continuity
up to $\partial B_r$. Partition the set by positive lower bounds on
$c_p$ and $\rho_p$, and then by cubes of sufficiently small diameter.
For $r=|x'-x|>0$ with $s<t$ the bounds give
$c_p(t-s)r^{\delta/2}\le C_6r^{3-\delta/2}$,
so $t-s\le(C_6/c_p)r^{3-\delta}$. Applying the dimension estimate
for H\"older maps on each piece gives
$\dim_{\HH}\pi_t E\le\dim_{\HH}\pi_x E/(3-\delta)$.
Letting $\delta\downarrow0$ proves the corollary.
\end{proof}

\subsection{Directional derivatives and the dimension of the singular set}

For $p\in\mathcal S$ and $e\in\mathbb R^6$, put
$v_{p,e}=\partial_e U_p$, extending the notation in
\eqref{eq:pair-functions} by linearity. Define
\[
 T_p=\{e\in\mathbb R^6:A_{v_{p,e}}(r)=O(r^{3/2})
                       \text{ as }r\downarrow0\}.
\]
This is a linear subspace by the triangle inequality. For a linear
subspace $T$ let $\Pi_T$ denote orthogonal projection onto $T$.
We use the operator norm on linear maps.

\begin{lemma}\label{lem:directional-growth}
Let $0<\varepsilon<1/2$. At each $p\in\mathcal S$ there exist
$c_p,C_p,r_p>0$ such that for $0<r<r_p$,
\begin{equation}\label{eq:directional-growth}
 \begin{aligned}
 A_{v_{p,e}}(r)&\le C_p |e|r^{2-\varepsilon}
       &&\text{for } e\in T_p,\\
 A_{v_{p,e}}(r)&\ge c_p |e|r^{1+\varepsilon}
       &&\text{for } e\in T_p^\perp .
 \end{aligned}
\end{equation}
In addition, $T_p\subset L_p$. If $p$ has original limiting
frequency two, then $\partial_e q=0$ for every $e\in T_p$ and every
normalized second blow-up $q$ at $p$.
\end{lemma}

\begin{proof}
Fix a unit vector $e$, put $V=v_{p,e}$ and fix $1<\beta<2$.
Suppose there is a sufficiently small $R>0$ for which
$A_V(R/2)>2^{-\beta}A_V(R)$. Set $R_i=2^{-i}R$ for integers $i\ge0$.
By Lemma~\ref{lem:pair-gap}, all these norms are positive, and
\[
 A_V(R_i/2)>2^{-\beta}A_V(R_i)\quad\text{for }i\ge0.
\]
We claim that $A_V(R_i/2)/A_V(R_i)\to1/2$.
For every integer $l\ge0$ and $i\ge l$, iteration gives
$A_V(2^lR_i)\le2^{l\beta}A_V(R_i)$. Thus every subsequence of
$V(R_i\,\cdot)/A_V(R_i)$ has a further subsequence which converges
locally in $L^2$ to an entire harmonic function $V_0$, by
Lemma~\ref{lem:pair-compactness}. We have $A_{V_0}(1)=1$ and
$A_{V_0}(2^l)\le2^{l\beta}$ for every $l\ge0$. The harmonic
expansion and $\beta<2$ imply that $V_0$ is affine. Iterating the
first inequality in \eqref{eq:pair-vanish} towards zero gives
$A_{V_0}(2^{-l})\le2^{-l/2}$, whence $V_0(0)=0$. Every such
limit is linear and satisfies $A_{V_0}(1/2)=1/2$. The ratio
$A_V(R_i/2)/A_V(R_i)$ therefore tends to $1/2$ along the full sequence.

For $e\in T_p$, suppose that $A_V(R/2)>2^{-(2-\varepsilon)}A_V(R)$
at some sufficiently small $R$. The ratio limit gives
$A_V(R_{i+1})>2^{-5/4}A_V(R_i)$ for all large $i$. Iteration
would make $A_V(R_i)/R_i^{3/2}$ unbounded, contrary to $e\in T_p$.
Thus $A_V(R/2)\le2^{-(2-\varepsilon)}A_V(R)$ for all small $R$,
and iteration gives
$A_V(r)\le C_p r^{2-\varepsilon}$. To pass from dyadic to arbitrary
radii we use that $A_V(r)$ is nondecreasing, by subharmonicity of
$V^2$. Applying this argument to an orthonormal basis of $T_p$ gives
the first inequality in \eqref{eq:directional-growth}.

Take a unit vector $e\notin T_p$ and put $V=v_{p,e}$.
There are arbitrarily small $R$ for which
$A_V(R/2)>2^{-3/2}A_V(R)$, since otherwise iteration would give
$e\in T_p$. The ratio limit $1/2>2^{-(1+\varepsilon)}$ then gives
$R_e<r_{1+\varepsilon}$ with
$A_V(R_e/2)>2^{-(1+\varepsilon)}A_V(R_e)$.
By Lemma~\ref{lem:pair-gap} this inequality persists at smaller
dyadic radii. By continuity in the direction, the same
strict inequality holds throughout an open neighbourhood of $e$ on
the unit sphere, and $A_{v_{p,e'}}(R_e)$ has a positive lower bound
on a smaller neighbourhood. Iteration and monotonicity in $r$ give
the lower bound in \eqref{eq:directional-growth} uniformly on
that neighbourhood. A finite subcover of the unit sphere of
$T_p^\perp$ proves the assertion.

The rescalings $r^{-2}U_p(r\,\cdot)$ converge to $P_p$ locally
uniformly. For $e\in T_p$ their derivatives in direction $e$ tend
to zero in $L^2_{\rm loc}$ by \eqref{eq:directional-growth}.
Consequently $\partial_e P_p=0$. If the original limiting frequency
equals two, put
\[
 a_p(r)=r^{-2}\|U_p(r\,\cdot)-P_p(r\,\cdot)\|_{L^2(\mathbb S^5)}.
\]
For every $\gamma>0$, \cite[Lemma 3.6]{FRS20} applied at a
sufficiently small fixed outer radius gives
$a_p(r)\ge c_{p,\gamma}r^\gamma$ for small $r$.
For $e\in T_p$, we have $\partial_eP_p=0$. Hence the derivative
of $(U_p-P_p)(r\,\cdot)/(r^2a_p(r))$ in direction $e$ is
$v_{p,e}(r\,\cdot)/(ra_p(r))$. By \eqref{eq:directional-growth},
its $L^2$ norm on any fixed ball is $O(r^{1-\varepsilon-\gamma})$.
Taking $0<\gamma<1-\varepsilon$ gives $\partial_e q=0$ in the limit.
\end{proof}

For $0\le d\le4$, set
$\mathcal S_d=\{p\in\mathcal S:\dim T_p=d\}$.

\begin{proposition}\label{prop:directional-charts}
For every $0<\alpha<1$ and $0\le d\le4$, the set
$\pi_x(\mathcal S_d)$ is contained in countably many
$d$-dimensional $C^{1,\alpha}$ graphs. These can be chosen with
tangent plane $T_p$ at the points $x$ of the corresponding pieces
of the singular graph.
\end{proposition}
\begin{proof}
Fix $\varepsilon=(1-\alpha)/2$. Partition the localized pairs in
$\mathcal S_d$ according to positive lower bounds for $r_p,c_p$ and an upper bound
for $C_p$ in \eqref{eq:directional-growth}. On each such set we have
\begin{equation}\label{eq:directional-distance}
 c r^{1+\varepsilon}|\Pi_{T_p^\perp}e|
 \le A_{v_{p,e}}(r)+C_{211}r^{2-\varepsilon}|e|
 \quad\text{for all }e\in\mathbb R^6
\end{equation}
at small radii, by applying the lower bound to $\Pi_{T_p^\perp}e$
and the upper bound to $\Pi_{T_p}e$.

Take $p=(x,s)$ and $p'=(x',t)$ on one piece with $s\le t$, and
put $r=|x'-x|>0$, $b=(x'-x)/r$ and $f=f_{p,t}$. By
Proposition~\ref{prop:pair-increment} with $\delta=\varepsilon$,
\[
 A_{v_{p,b}}(r)\le C_{212}r^{2-\varepsilon},\qquad
 \sup_{B_r}f\le C_{212}r^{3-\varepsilon}.
\]
Harnack's inequality along the normal ray and
Lemma~\ref{lem:pair-carleson} with $k=4$ give
$\sup_{B_{4r}} f\le C_{213}r^{3-\varepsilon}$.
The energy estimate in Lemma~\ref{lem:pair-compactness} then gives
\begin{equation}\label{eq:directional-time-gradient}
 \left(\fint_{B_{2r}}|\nabla f|^2\right)^{1/2}
 \le C_{214}r^{2-\varepsilon}.
\end{equation}
In particular, for every unit $e\in T_p$, the identity
\[
 v_{p',e}(X)=v_{p,e}(X+rb)+\partial_e f(X+rb)
 \quad\text{for } X\in B_r
\]
and \eqref{eq:directional-growth} imply
$A_{v_{p',e}}(r)\le C_{215}r^{2-\varepsilon}$.
By \eqref{eq:directional-distance} at $p'$ this gives
$\|\Pi_{T_{p'}^\perp}\Pi_{T_p}\|\le C_{216}r^\alpha$.
The two spaces have equal dimension, so their largest principal
angle is symmetric. Equivalently,
$\|\Pi_{T_{p'}}-\Pi_{T_p}\|=\|\Pi_{T_{p'}^\perp}\Pi_{T_p}\|$.
Applying \eqref{eq:directional-distance} at $p$ to $b$ now yields
\begin{equation}\label{eq:directional-whitney}
 \begin{aligned}
 \|\Pi_{T_p}-\Pi_{T_{p'}}\|&\le C_{217} r^\alpha,\\
 |\Pi_{T_p^\perp}(x'-x)|+|\Pi_{T_{p'}^\perp}(x'-x)|
 &\le C_{217}r^{1+\alpha}.
 \end{aligned}
\end{equation}
These estimates are symmetric in the two pairs.

When $d=0$, \eqref{eq:directional-whitney} gives
$2r\le C_{217}r^{1+\alpha}$ for nearby distinct points on one
piece. Thus each piece is discrete and countable.
For $d\ge1$, subdivide the pieces into sets of sufficiently
small diameter and fix one plane $T=T_{p_0}$ on each nonempty
piece. By \eqref{eq:directional-whitney}, every $T_p$ on that piece
is the graph over $T$ of a linear map $B_p:T\to T^\perp$ with
$\|B_p\|\le1/4$. Also $\Pi_T$ is injective on the spatial set with
a Lipschitz inverse. In fact the second estimate and the closeness
of the planes give $|\Pi_{T^\perp}(x'-x)|\le|x'-x|/2$.
Write $Y=\Pi_Tx$, $Y'=\Pi_Tx'$ and $g(Y)=\Pi_{T^\perp}x$.
The linear map $Z\mapsto\Pi_{T^\perp}Z-B_p\Pi_T Z$ vanishes
on $T_p$ and has norm at most $2$. Applying it to $x'-x$
gives the first of the inequalities
\[
 \begin{aligned}
 |g(Y')-g(Y)-B_p(Y'-Y)|&\le C_{218}|Y'-Y|^{1+\alpha},\\
 \|B_{p'}-B_p\|&\le C_{219}|Y'-Y|^\alpha .
 \end{aligned}
\]
For $V\in T$ with $|V|=1$, the image of $Z=V+B_{p'}V$ under
$Z\mapsto\Pi_{T^\perp}Z-B_p\Pi_T Z$ is $(B_{p'}-B_p)V$.
Since $Z\in T_{p'}$ and $|Z|\le2$, we have
$\operatorname{dist}(Z,T_p)\le2\|\Pi_{T_{p'}}-\Pi_{T_p}\|$.
Taking the supremum over $V$ proves the second inequality.
The two bounds give continuous extensions of $g(Y)$ and $B_p$
to the closure of the projected set. By the
$C^{1,\alpha}$ Whitney extension theorem \cite[Chapter VI]{Stein},
$g$ extends to $T$ with derivative $B_p$ at $Y=\Pi_Tx$.
The graph of this extension has tangent plane $T_p$ at $x$.
\end{proof}

\begin{corollary}\label{cor:directional-anomalous}
All singular pairs of rank at least three and original frequency
two have null parameter projection. Among rank-two singular pairs of
original frequency two, those with $\dim T_p\le2$ also have null
parameter projection. For $p\in\mathcal A_2$ with $\dim T_p>2$,
one has $\dim T_p=3$. There is a unit vector
$e_p\in L_p\cap T_p^\perp$ such that every
normalized second blow-up equals
\[
 q_p(X)=\nu\bigl(|\Pi_{L_p^\perp}X|^2-2(e_p\cdot X)^2\bigr)
 \quad\text{for } X\in\mathbb R^6,
\]
where $\nu>0$ is determined by the unit spherical norm. Moreover,
for each $\varepsilon>0$ there are $C_{220},r_3>0$, depending
on $p$ and $\varepsilon$, such that
\[
 \sup_{B_r}|\Pi_{T_p}\nabla U_p|\le C_{220}r^{2-\varepsilon}
 \quad\text{for }0<r<r_3.
\]
\end{corollary}
\begin{proof}
For original frequency two, every normalized quadratic second
blow-up has the form
$q(y,z)=\nu |z|^2-y^{\mathsf T}By$ on $L_p\times L_p^\perp$,
where $B$ is symmetric and $\operatorname{tr} B=
(6-\dim L_p)\nu>0$. To see the form of the normal block, let
$M=D^2q$ and $D=D^2P_p$. By the variational inequality in
\cite[Lemma 2.11 and equation (2.13)]{FS19},
$\tr(MD)\ge\tr(ME)$ for every positive semidefinite symmetric $E$
of trace one. Here we used that spherical integration of the
product of two quadratic forms is a positive multiple of the trace
of the matrix product when one matrix has trace zero.
Taking $E$ to be projection onto a top eigenvector gives
$\tr((\lambda_{\max}(M)I-M)D)=0$. Both factors are positive
semidefinite, hence their product vanishes. Thus $M$ acts by its
largest eigenvalue $2\nu$ on $L_p^\perp$. Since $M$ is nonzero
and trace free, $\nu>0$ and $\tr B=(6-\dim L_p)\nu$.
By Lemma~\ref{lem:directional-growth},
$T_p\subset\ker B\subset L_p$, hence $\dim T_p\le\dim L_p-1$.
For pairs with $\dim T_p\le2$, Proposition~\ref{prop:directional-charts}
bounds the spatial dimension by two. Corollary~\ref{cor:pair-time}
therefore bounds the dimension of the parameter projection by $2/3$.
For rank two with $\dim T_p=3$, the symmetric map $B$ vanishes
on $T_p$ and has trace $2\nu$ on the four-dimensional space $L_p$.
Thus $By=2\nu(y\cdot e_p)e_p$ for $y\in L_p$. Compactness of the
trace on the unit sphere preserves the normalization of the
limit, which determines $\nu$. Finally the submean inequality for $v_{p,e}^2$
and \eqref{eq:directional-growth}, applied to an orthonormal basis of
$T_p$, give the asserted uniform derivative estimate.
\end{proof}

\begin{remark}
On $L_p$ the matrix of $D^2q$ is $-2B$. Thus the upper bound
$D^2q\le2\nu I$ proved above gives $B\ge-\nu I$.
For the argument at rank two we use this one-sided bound and
$\tr B=2\nu$. When $\dim T_p=3$, the eigenvalues of $B$ are
$2\nu,0,0,0$. In the example of \cite[Appendix A]{FS19}
with $n=6$ and $m=4$, invariance in three variables gives this spectrum.
\end{remark}

\subsection{Translations in three tangential directions}
Fix $p=(x,t)\in\mathcal A_2$ with $\dim T_p=3$ and translate $x$
to zero. Choose the first three axes in $T_p$, the fourth along
$e_p$ from Corollary~\ref{cor:directional-anomalous} and the last
two in $L_p^\perp$.
Write $X=(y,s,z)\in\mathbb R^3\times\mathbb R\times\mathbb R^2$,
$T=\mathbb R^3\times\{0\}\times\{0\}$ and let $A$ be the matrix of
$D^2P_p$ on $L_p^\perp$ in this basis. Thus $A$ is positive
definite, $\tr A=1$ and $P(X)=P_p(X)=\tfrac12z^{\mathsf T}Az$.
Put $U=U_p$, $K=K_p$, $w=U-P$ and
\[
 h(\rho)=\|w(\rho\,\cdot)\|_{L^2(\mathbb S^5)},\qquad
 \varepsilon(\rho)=h(\rho)/\rho^2 .
\]
By \cite[Proposition 3.9(a)]{FRS20}, every sequence of radii tending
to zero admits a subsequence along which $w(\rho\,\cdot)/h(\rho)$
converges weakly in $H^1_{\mathrm{loc}}$.
By Corollary~\ref{cor:directional-anomalous} every such limit
equals $q_p$, so the full family converges weakly as $\rho\downarrow0$.
Together with the tangential derivative bound in that corollary
with exponent $2-1/20$, this gives, for some $C_1,\nu>0$,
\begin{equation}\label{eq:prod-assumptions}
 \begin{aligned}
 \sup_{B_R}|\nabla_y U|&\le C_1 R^{2-1/20}
 &&\text{for all sufficiently small }R>0,\\
 \frac{w(\rho\,\cdot)}{h(\rho)}
 &\rightharpoonup q=\nu(|z|^2-2s^2)
 &&\text{in }H^1_{\mathrm{loc}}(\mathbb R^6)
 \text{ as }\rho\downarrow0 .
 \end{aligned}
\end{equation}
By the quadratic expansion and the frequency-two growth estimate
\cite[Lemma 3.6]{FRS20}, after reducing the range of radii we have
\begin{equation}\label{eq:prod-epsilon}
 \varepsilon(\rho)\to0,\qquad
 \varepsilon(\rho)\ge\rho^{1/20}.
\end{equation}
Indeed, for $0<\delta<1/20$ the growth estimate gives
$h(\rho)\ge c_{p,\delta}\rho^{2+\delta}$.
For small $\rho$, $c_{p,\delta}\rho^\delta\ge\rho^{1/20}$.

\begin{lemma}\label{lem:prod-contact}
There exist $C_2,R_0>0$ such that whenever $0<R<R_0$,
$X=(y,s,z)\in K\cap B_R$ and $|(s,z)|\ge R^{11/10}$,
\begin{equation}\label{eq:prod-contact}
 |\nabla_y U(X+d)|\le C_2 R^{5/2}
 \quad\text{for }d\in T,\quad |d|\le R .
\end{equation}
More precisely, writing $\sigma=\operatorname{sign}s$ and
$e_s=(0,1,0)$ in these coordinates, we have
\[
 X+d+\sigma R^{3/4}|d|e_s\in K
 \quad\text{for }d\in T,\quad |d|\le R .
\]
\end{lemma}

\begin{proof}
We first establish a directional inequality. In the following estimates
$R$ tends to zero and
\[
 \tfrac12 R^{11/10}\le\rho\le2R,\qquad
 |y|\le4R,\qquad \tfrac12\rho\le\sigma s\le2\rho,\qquad
 |z|\le\rho,\qquad \sigma\in\{-1,1\}.
\]
Write $\varepsilon=\varepsilon(\rho)$. In this region,
\begin{align}
 U(y,s,z)&=P(z)+o(\rho^2),\label{eq:prod-transfer-u}\\
 (\sigma\partial_s U(y,s,z))_+&=o(\rho\varepsilon),\label{eq:prod-transfer-v}\\
 \sigma\partial_s U(y,s,z)&\le-\nu\rho\varepsilon
 \quad\text{if }|z|\ge\eta\rho
 \label{eq:prod-transfer-strict}
\end{align}
for each fixed $\eta\in(0,1)$ and all sufficiently small $R$.

To prove these statements for $y=0$, use the quadratic expansion for
\eqref{eq:prod-transfer-u}. Since $\partial_s P=0$,
$\partial_s[w(\rho\,\cdot)/h(\rho)](X)
=(\partial_s U)(\rho X)/(\rho\varepsilon)$.
These derivatives are harmonic off $\rho^{-1}K$ in the rescaled
domain and vanish on $\rho^{-1}K$. Their local $L^2$ bounds
follow from \eqref{eq:prod-assumptions}, and the Caccioppoli estimate
of Lemma~\ref{lem:pair-compactness} gives local strong $L^2$
convergence to $\partial_s q=-4\nu s$. The positive part of each
signed derivative is subharmonic, by convex approximation of the
positive part, or by extension by zero from its positivity set.
The submean estimate in a slightly larger region where $\sigma s>0$
therefore gives \eqref{eq:prod-transfer-v}. Away from $z=0$,
interior harmonic estimates give \eqref{eq:prod-transfer-strict}
with $3\nu/2$ in place of $\nu$.

For $|y|\le4R$, the first bound in \eqref{eq:prod-assumptions} gives
\[
 |U(y,s,z)-U(0,s,z)|\le C_3R^{3-1/20}
 \quad\text{for }|(s,z)|\le6R.
\]
The uniform $C^{1,1}$ bound and the one-dimensional difference quotient
in $s$ at step $R^{(3-1/20)/2}$ give
\[
 |\partial_sU(y,s,z)-\partial_sU(0,s,z)|
 \le C_4R^{(3-1/20)/2}
 \quad\text{for }|(s,z)|\le5R.
\]
Since $3-1/20>22/10$, we have $U(y,s,z)-U(0,s,z)=o(\rho^2)$.
Moreover, $\rho\varepsilon\ge\rho^{21/20}\ge2^{-21/20}R^{231/200}$.
As $(3-1/20)/2>231/200$, the difference
$\partial_sU(y,s,z)-\partial_sU(0,s,z)$ is $o(\rho\varepsilon)$.
These two estimates give
\eqref{eq:prod-transfer-u}--\eqref{eq:prod-transfer-strict}
uniformly in the stated region.

For $e\in T\cap\mathbb S^5$ set
$D=\sigma\partial_s+R^{-3/4}\partial_e$.
Since $R^{-3/4}\sup_{B_{8R}}|\nabla_y U|\le C_5 R^{6/5}
=o(\rho\varepsilon)$, \eqref{eq:prod-transfer-v} and
\eqref{eq:prod-transfer-strict} hold for $DU$ with $\nu/2$
in the strict estimate. Let $Y=(y_0,s_0,z_0)$ satisfy
\[
 |y_0|\le3R,\qquad
 \tfrac34\rho\le\sigma s_0\le\tfrac54\rho,\qquad
 |z_0|\le\rho/4.
\]
On $B_{\rho/8}(Y)\cap\{U>0\}$ the function
\[
 W(X)=DU(X)+\frac{k\varepsilon}{\rho}U(X)
             -\frac{k\varepsilon}{12\rho}|X-Y|^2
\]
is harmonic for each $k>0$. By \eqref{eq:prod-transfer-u},
$U\le C_6\rho^2$ throughout the ball. Choose $k>0$ with
$kC_6<\nu/4$. On the spherical portion where $|z|\ge\eta\rho$,
the strict derivative bound gives $W\le0$. On the remaining
spherical portion, \eqref{eq:prod-transfer-u} gives
$U\le(\eta^2/2+o(1))\rho^2$. Choose $\eta$ with
$\eta^2/2<1/(24\cdot 8^2)$ and then reduce $R_0$.
By \eqref{eq:prod-transfer-v} the negative quadratic term gives
$W\le0$ there as well. On $K$ both $U$ and its gradient vanish,
so $W\le0$ on the rest of the boundary. If $U(Y)>0$, the maximum
principle gives $DU(Y)\le W(Y)\le0$. If $U(Y)=0$, then $DU(Y)=0$.
Taking all unit directions in $T$ yields
\begin{equation}\label{eq:prod-slope}
 |\nabla_yU(Y)|\le -R^{3/4}\sigma\partial_s U(Y).
\end{equation}

Now let $X$ satisfy the hypotheses of the lemma. Set
$\rho'=|(s,z)|$. The estimate for the difference of $U$ between
$y$ and $0$ and the quadratic expansion at radius $\rho'$ give
$P(z)=o((\rho')^2)$ since $U(X)=0$. Positive definiteness gives
$|z|=o(\rho')$. Therefore $\rho=|s|\ge\rho'/2$ and
$|z|\le\rho/4$ for small $R$. The segment
\[
 X+\theta(d+\sigma R^{3/4}|d|e_s)
 \quad\text{for }0\le\theta\le1
\]
lies in the region of \eqref{eq:prod-slope}, since
$R^{3/4}|d|\le R^{7/4}=o(\rho)$. By \eqref{eq:prod-slope}, $U$
is nonincreasing on this segment. As $U(X)=0$ and $U\ge0$,
its endpoint belongs to $K$. By the Lipschitz bound for $\nabla U$,
$|\partial_s U(X+d)|\le C_7R^{3/4}|d|$. Applying
\eqref{eq:prod-slope} at $X+d$ now gives \eqref{eq:prod-contact}.
\end{proof}

\paragraph{Second and third differences in tangential directions.}
Write $X=(y,s,z)$, $Z=(s,z)\in\mathbb R^3$ and fix a unit vector
$e\in T$. Set $v=\partial_e U$. For $h>0$ let
$\Delta_{h,e}f(X)=f(X+he)-f(X)$ and define
\[
 W_{m,h}=h^{-m}\Delta_{h,e}^m v
 \quad\text{for }m=0,1,2,3.
\]
In particular $W_{0,h}=v$. We use the exponents
$\epsilon_0=1/1000$ and $\gamma_0=1/100$.
By Corollary~\ref{cor:directional-anomalous}, after decreasing the
range of radii,
\begin{equation}\label{eq:fd-v}
 \sup_{B_{2R}}|v|\le C_{221}R^{2-\epsilon_0}.
\end{equation}

\begin{lemma}\label{lem:tangential-differences}
For all sufficiently small $R>0$ and
$R^{1+\gamma_0}/2\le h\le 8R^{1+\gamma_0}$, we have
\begin{equation}\label{eq:fd-means}
 \left(\fint_{B_{3R/4}} |W_{m,h}|^2\right)^{1/2}
 \le C_{222}R^{2-m-\epsilon_0}
 \quad\text{for }m=0,1,2,3.
\end{equation}
For $m=1,2,3$ set
\begin{equation}\label{eq:fd-error}
 E_{m,h}(X)=C_{223}h^{-m}\left(R^{5/2}+
 R^{2-\epsilon_0}\frac{R^{11/10}}{|Z|}\right)
 \quad\text{for } Z\ne0 .
\end{equation}
Then
\begin{equation}\label{eq:fd-sup}
 |W_{m,h}(X)|\le C_{224}R^{2-m-\epsilon_0}+E_{m,h}(X)
 \quad\text{for }X\in B_{2R/3},\ Z\ne0,\quad m=1,2,3 .
\end{equation}
In particular, for $R^{1+\gamma_0}/2\le h\le2R^{1+\gamma_0}$ and
$j\in\{2,4\}$,
\begin{equation}\label{eq:fd-dyadic}
 |W_{2,jh}(X)-W_{2,h}(X)|
 \le C_{225}\left(R^{9/1000}+
       R^{79/1000}\frac{R}{|Z|}\right)
 \quad\text{for } X\in B_{R/2},\ Z\ne0 .
\end{equation}
The constants are uniform over the unit vectors $e\in T$.
\end{lemma}
\begin{proof}
Choose $R$ so small that $3h<R/48$ for all the indicated steps.
For $m=1,2,3$, the function $W_{m,h}$ is harmonic in $B_R$
outside the relatively closed set
\[
 K_{m,h}=B_R\cap\bigcup_{i=0}^m(K-ihe).
\]
If $X\in K_{m,h}$, then $X+ihe\in K\cap B_{2R}$ for some
$i\in\{0,\ldots,m\}$. Each point $X+jhe$ in the difference has
the same $Z$ and differs from $X+ihe$ by a tangential vector of
length at most $3h$. When $|Z|\ge(2R)^{11/10}$,
Lemma~\ref{lem:prod-contact} at radius $2R$ therefore gives
$|v(X+jhe)|\le C_{226}R^{5/2}$ for all $0\le j\le m$.
When $0<|Z|<(2R)^{11/10}$, we use \eqref{eq:fd-v} instead.
In view of \eqref{eq:fd-error}, choosing $C_{223}$ sufficiently
large yields
\begin{equation}\label{eq:fd-contact}
 |W_{m,h}|\le E_{m,h}
 \quad\text{on } K_{m,h}\cap\{Z\ne0\}.
\end{equation}

Since $|Z|^{-1}$ is harmonic for $Z\ne0$ in the three transverse
variables, each of the functions
\[
 G_{m,h}^{\pm}=(\pm W_{m,h}-E_{m,h})_+
 \quad\text{in }B_R\cap\{Z\ne0\}
\]
is harmonic on its positivity set by \eqref{eq:fd-contact}.
Extend both functions by zero at $Z=0$. For fixed $R,h$ they vanish
in a neighbourhood of $\{Z=0\}$ by \eqref{eq:fd-v}, and they are
locally Lipschitz in $B_R$. They are subharmonic there and satisfy
\begin{equation}\label{eq:fd-caccioppoli}
 \int_{B_R}\eta^2|\nabla G_{m,h}^{\pm}|^2
 \le 4\int_{B_R}(G_{m,h}^{\pm})^2|\nabla\eta|^2
 \quad\text{for }\eta\in C_c^\infty(B_R).
\end{equation}
Indeed, testing the harmonic equation on the positivity set with
$\eta^2(G_{m,h}^{\pm}-b)_+$, $b>0$, and letting $b\downarrow0$
gives \eqref{eq:fd-caccioppoli} by Cauchy--Schwarz. Subharmonicity
follows by the subharmonic pasting lemma, since the functions vanish
continuously on the boundary of their positivity sets.

Let $G_{m,h}=G_{m,h}^+-G_{m,h}^-$ for $m=1,2,3$ and set
$G_{0,h}=v$, $E_{0,h}=0$. For $m=0$ the energy inequality follows
from Lemma~\ref{lem:pair-compactness}. At all four orders,
$|G_{m,h}|\le |W_{m,h}|$ and $|W_{m,h}-G_{m,h}|\le E_{m,h}$ almost
everywhere. For $1\le m\le3$ the integral of $|Z|^{-2}$ over
$B_R\subset\mathbb R^6$ is at most $C_{227}R^4$, by integration
first in $Z\in\mathbb R^3$. Thus
\begin{equation}\label{eq:fd-error-mean}
 \left(\fint_{B_R} E_{m,h}^2\right)^{1/2}
 \le C_{228}h^{-m}R^{2-\epsilon_0+1/10}.
\end{equation}

For $m=0,1,2,3$ put $b_m=1-m/12$ and
$M_m=(\fint_{B_{b_m R}} |W_{m,h}|^2)^{1/2}$.
When $0\le m\le2$ choose $b'_m=(b_m+b_{m+1})/2$.
By \eqref{eq:fd-caccioppoli} with a cutoff equal to one in
$B_{b'_m R}$ and supported in $B_{b_m R}$,
\[
 \left(\fint_{B_{b'_m R}}|\nabla G_{m,h}|^2\right)^{1/2}
 \le C_{229}R^{-1}M_m.
\]
For $X\in B_{b_{m+1} R}$ the segment from $X$ to $X+he$ lies
in $B_{b'_m R}$. The integral formula for first differences,
the preceding gradient estimate and \eqref{eq:fd-error-mean} give
\[
 \begin{aligned}
 M_{m+1}
 &\le\left(\fint_{B_{b_{m+1}R}}
    |h^{-1}\Delta_{h,e}G_{m,h}|^2\right)^{1/2}
    +\frac{C_{230}}{h}\left(\fint_{B_R}E_{m,h}^2\right)^{1/2}\\
 &\le C_{231}R^{-1}M_m
    +C_{232}R^{1-m-\epsilon_0+1/10-(m+1)\gamma_0}.
 \end{aligned}
\]
Here $1/10-(m+1)\gamma_0\ge7/100$. Starting with \eqref{eq:fd-v}
and iterating proves \eqref{eq:fd-means}. Applying the submean
inequality to $G_{m,h}^{\pm}$ in balls of radius $R/16$ centred
in $B_{2R/3}$ proves \eqref{eq:fd-sup}.

Finally the identity
\[
 W_{2,2h}(X)-W_{2,h}(X)
 =\frac{h}{4}\left(3 W_{3,h}(X)+W_{3,h}(X+he)\right)
\]
follows by expanding the differences. For $X\in B_{R/2}$ the points
on the right lie in $B_{2R/3}$ and have the same $Z$.
In view of \eqref{eq:fd-sup} at order three, the absolute value of
the difference is bounded by
\[
 C_{233}\left(hR^{-1-\epsilon_0}+
 h^{-2}R^{5/2}+h^{-2}R^{2-\epsilon_0}\frac{R^{11/10}}{|Z|}\right).
\]
The three powers of $R$, after factoring out $R/|Z|$ in the last
term, are $9/1000$, $12/25$ and $79/1000$, respectively.
The same estimate applies with $2h$ in place of $h$. Addition gives
\eqref{eq:fd-dyadic}.
\end{proof}

\begin{lemma}\label{lem:paired-contacts}
Fix $p=(x,t)\in\mathcal A_2$ with $\dim T_p=3$ and use the
coordinates $X=(y,s,z)$ at $p$, with $T=T_p$.
By Corollary~\ref{cor:directional-anomalous}, we may use
\eqref{eq:prod-assumptions} with exponent $2-1/1000$ at $p$.
Let $p'=(x',t')\in\mathcal A_2$ vary in the same localized set
with $t'>t$. Put $r=|x'-x|$, $U(X)=u^t(x+X)$,
$U'(X)=u^{t'}(x'+X)$, $K=\{U=0\}$ and $K'=\{U'=0\}$.
There are $C_1,r_0>0$, depending only on $p$ and the localization,
such that if $0<r<r_0$ and
\[
 X=(y,s,z)\in (K\cup K')\cap B_{4r},
 \qquad |(s,z)|\ge r^{11/10},
\]
then $s\ne0$. With $\sigma=\operatorname{sign}s$ and $d=r^{17/10}$,
\begin{equation}\label{eq:paired-contact-shifts}
 X\in K\ \Longrightarrow\ X+\sigma d e_s\in K',
 \qquad
 X\in K'\ \Longrightarrow\ X+\sigma d e_s\in K .
\end{equation}
Moreover,
\begin{equation}\label{eq:paired-contact-bounds}
 |\nabla U(X)|+|\nabla U'(X)|\le C_1r^{17/10},\qquad
 |\nabla_yU(X)|+|\nabla_yU'(X)|\le C_1r^{49/20}.
\end{equation}
\end{lemma}

\begin{proof}
Both $U=U_p$ and $U'=U_{p'}$ satisfy \eqref{eq:obstacle}
in $B_{32r}$ for small $r$. We verify the directional inequalities
of Lemma~\ref{lem:prod-contact} for $U$ and $U'$ in the same coordinates.
Write $\gamma=1/1000$. Proposition~\ref{prop:pair-increment}
and the fundamental theorem of calculus give
\begin{equation}\label{eq:paired-H-small}
 \|U'-U\|_{L^\infty(B_{32r})}\le C_2r^{3-\gamma}.
\end{equation}
The proof of \eqref{eq:pair-outward} uses only \eqref{eq:pair-gap}
and the uniform outer bound in \eqref{eq:pair-tubes}. It therefore
applies to $v_{p,e}$ with $e=(x'-x)/r$ for every sufficiently small
$r$. Apply it from $r$ to $128r$ with $\beta=2-\gamma/2$ and use
Proposition~\ref{prop:pair-increment} at $r$ to obtain
$A_{v_{p,e}}(128r)\le C_3 r^{2-\gamma}$. The mean-value inequality
for $v_{p,e}^2$ then gives $\sup_{B_{64r}}|v_{p,e}|\le C_3r^{2-\gamma}$
after increasing $C_3$.
For the increment $f_{p,t'}$, Harnack's inequality along the normal
ray and \eqref{eq:pair-carleson} give
$\sup_{B_{64r}}f_{p,t'}\le C_4r^{3-\gamma}$.
Thus in $U'(X)-U(X)$ the parameter increment at $X+x'-x$ and
the spatial difference $U(X+x'-x)-U(X)$ are both $O(r^{3-\gamma})$
for $X\in B_{32r}$.

By Lemma~\ref{lem:pair-compactness}, the centred difference satisfies
\[
 \left(\fint_{B_{16r}}|\nabla(U'-U)|^2\right)^{1/2}
 \le C_5r^{2-\gamma}.
\]
Each squared directional derivative of $U'$ is subharmonic. The last
estimate and the bound for $\nabla_yU$ therefore imply
\begin{equation}\label{eq:paired-y-small}
 \sup_{B_{12r}}|\nabla_yU'|\le C_6 r^{2-\gamma}.
\end{equation}
We also have
\begin{equation}\label{eq:paired-s-small}
 \sup_{B_{12r}}|\partial_s(U'-U)|\le C_7r^{(3-\gamma)/2},
\end{equation}
by \eqref{eq:paired-H-small} and the interior $C^{1,1}$ estimate,
using difference quotients at step $r^{(3-\gamma)/2}$.

Let $\rho$ satisfy $r^{11/10}/2\le\rho\le4r$, write
$\varepsilon=\varepsilon(\rho)$ and fix $\sigma\in\{-1,1\}$.
In the region
\[
 |y|\le6r,\qquad \rho/2\le\sigma s\le2\rho,\qquad |z|\le\rho,
\]
we have, for $V\in\{U,U'\}$ and every fixed $\eta\in(0,1)$,
\begin{equation}\label{eq:paired-common-est}
 \begin{aligned}
 V(X)&=P_p(z)+o(\rho^2),\\
 (\sigma\partial_s V(X))_+&=o(\rho\varepsilon),\\
 \sigma\partial_s V(X)&\le -c_1\rho\varepsilon
       &&\text{if }|z|\ge\eta\rho .
 \end{aligned}
\end{equation}
For $U$ these assertions follow by the proof of
\eqref{eq:prod-transfer-u}--\eqref{eq:prod-transfer-strict},
with the fixed upper bounds $6r$ and $4r$ on $|y|$ and $\rho$.
The transfer from $y=0$ now uses the estimate for $\nabla_yU$
on $B_{16r}$.
For $U'$ use \eqref{eq:paired-H-small}, \eqref{eq:paired-s-small}
and $\rho\varepsilon\ge 2^{-21/20}r^{231/200}$.
The constant $c_1>0$ is independent of $\eta$, while the range of
radii may depend on $\eta$. By \eqref{eq:paired-y-small},
$r^{-3/4}|\nabla_y V|=o(\rho\varepsilon)$ for each $V\in\{U,U'\}$.
The proof of \eqref{eq:prod-slope} thus gives
\begin{equation}\label{eq:paired-common-slope}
 |\nabla_yV|\le-r^{3/4}\sigma\partial_s V
 \quad\text{for }|y|\le5r,\quad
 3\rho/4\le\sigma s\le5\rho/4,\quad |z|\le\rho/4 .
\end{equation}

Fix $X_0=(y_0,s_0,z_0)$ as in the statement and put
$\rho'=|(s_0,z_0)|$. By \eqref{eq:paired-H-small} and the
bound on $\nabla_y U$,
\[
 0\le U(0,s_0,z_0)\le C_8 r^{3-\gamma}=o((\rho')^2).
\]
By the quadratic expansion at $p$, $P_p(z_0)=o((\rho')^2)$.
Since $p$ has rank two and the second largest eigenvalue is
at least $a$, we have $P_p(z_0)\ge a|z_0|^2/2$.
Hence $|z_0|=o(\rho')$ and $\rho=|s_0|\ge\rho'/2$,
$|z_0|\le\rho/4$ and \eqref{eq:paired-common-est} applies
with $\sigma=\operatorname{sign}s_0$.

Let $(V_1,V_2)$ be either ordering of $(U,U')$ for which $V_1(X_0)=0$,
and put $V_{2,d}(X)=V_2(X+\sigma d e_s)$.
As $d=o(\rho)$, the line segments of length $d$ starting in
$B_{\rho/8}(X_0)$ and directed along $\sigma e_s$ remain in the
region of \eqref{eq:paired-common-est}. Also,
\[
 r^{3-\gamma}=o(d\rho\varepsilon)
\]
because $17/10+231/200<3-\gamma$.
Integrating the derivative estimates in \eqref{eq:paired-common-est}
and using \eqref{eq:paired-H-small}, we obtain
\begin{equation}\label{eq:paired-shift-sign}
 \begin{aligned}
 V_{2,d}-V_1&\le o(d\rho\varepsilon)
       &&\text{in } B_{\rho/8}(X_0),\\
 V_{2,d}-V_1&\le -(c_1/2)d\rho\varepsilon
       &&\text{in } B_{\rho/8}(X_0)\cap\{|z|\ge\eta\rho\}.
 \end{aligned}
\end{equation}
For $k>0$ put $b=kd\varepsilon/\rho$ and define
\[
 W(X)=V_{2,d}(X)-V_1(X)
       +b\left(V_{2,d}(X)-\frac{|X-X_0|^2}{12}\right).
\]
In $B_{\rho/8}(X_0)\cap\{V_{2,d}>0\}$ we have
$\Delta W=1-\mathbf1_{\{V_1>0\}}\ge0$ in distributions.
On the relative boundary where $V_{2,d}=0$ we have $W\le0$.
By \eqref{eq:paired-common-est}, $V_{2,d}\le C_9\rho^2$ in the ball.
Choose $k>0$ with $kC_9<c_1/4$. The second inequality in
\eqref{eq:paired-shift-sign} gives $W\le0$ on the spherical portion
where $|z|\ge\eta\rho$. On the rest of the sphere,
$V_{2,d}\le(\eta^2/2+o(1))\rho^2$ by
\eqref{eq:paired-common-est}. Taking
$\eta^2/2<1/(24\cdot8^2)$ and then reducing $r_0$, the first
inequality in \eqref{eq:paired-shift-sign} gives $W\le0$ there.
The maximum principle now yields
$(1+b)V_{2,d}(X_0)=W(X_0)\le0$ if $V_{2,d}(X_0)>0$.
Consequently $V_{2,d}(X_0)=0$, proving both inclusions in
\eqref{eq:paired-contact-shifts}.

The Lipschitz bound for $\nabla V_2$ and its vanishing at the shifted
contact point give $|\nabla V_2(X_0)|\le C_{10}d$. Applying
\eqref{eq:paired-common-slope} at $X_0$ then gives
$|\nabla_yV_2(X_0)|\le C_{10}r^{3/4}d$. This proves
\eqref{eq:paired-contact-bounds}.
\end{proof}

\subsection{Comparison of tangential differences with the parameter increment}

Fix a pair $p=(x,s_0)$ of rank two and original frequency two with
$\dim T_p=3$. Use the preceding coordinates $X=(y,s,z)$ and
$Z=(s,z)$. For $s_0<t<1$ and $X\in B_{r_0}$ put
\[
 g(X)=\frac{u^t(x+X)-U_p(X)}{t-s_0}.
\]
Thus $g=f_{p,t}/(t-s_0)\ge0$ and $\Delta g=0$ in
$B_{r_0}\setminus K_p$, where both $u^t(x+\cdot)$ and $U_p$
are positive. Fix a unit vector $\mathbf n_p\in L_p^\perp$.
For every sufficiently small $\eta>0$, the cone comparison of
\cite[Lemma 9.2(a)]{FRS20} gives
\begin{equation}\label{eq:fixed-cap-g}
 g(X)\ge c_{p,\eta}R^{1/1000}
 \quad\text{if }|X|\le R,\quad |z|\ge\eta R,\quad 0<R<R_{p,\eta}.
\end{equation}
Indeed, the cone comparison in the proof of
Corollary~\ref{cor:pair-time} gives
$g(R\mathbf n_p)\ge c_pR^{1/1000}$ for small $R$, uniformly
for $s_0<t<1$ by the compact-set bound in Section~\ref{sec:intro}.
By the quadratic expansion, the connected compact set
$\{|X|\le1,\ |z|\ge\eta\}$ lies in $\{U_p(R\,\cdot)>0\}$ with
a fixed neighbourhood for small $R$. A Harnack chain in this
neighbourhood gives \eqref{eq:fixed-cap-g}.
All constants below are independent of $t$ and the unit vector $e\in T_p$.

\begin{lemma}\label{lem:compared-differences}
For $v=\partial_e U_p$, let $W_{2,h}$ be its second forward
difference in direction $e$ divided by $h^2$. Then
\begin{equation}\label{eq:diff-time-average}
 \fint_{B_{R/8}}|W_{2,h}|
 \le C_{301}\left(\fint_{B_{R/8}}g+R^{1/200}\right)
 \quad\text{for }\tfrac12R^{101/100}\le h\le2R^{101/100},
 \quad 0<R<R_p .
\end{equation}
\end{lemma}
\begin{proof}
For $Z\ne0$ put
\[
 B_R^*(X)=R^{1/20}\left(1+\frac{R}{|Z|}\right).
\]
Since $Z$ has three components, $B_R^*$ is harmonic off $\{Z=0\}$
and its mean on a concentric ball of radius comparable to $R$
is at most $C_{302}R^{1/20}$. For the steps in
\eqref{eq:diff-time-average}, the two terms in \eqref{eq:fd-error}
with $m=2$ are bounded by constant multiples of $R^{12/25}$
and $R^{79/1000}R/|Z|$, respectively.
Both exponents exceed $1/20$. Hence by \eqref{eq:fd-contact},
for $C_{303}$ sufficiently large the function
\begin{equation}\label{eq:excess-time}
 \bigl(|W_{2,h}|-C_{303} B_R^*-b g\bigr)_+
\end{equation}
is subharmonic in $B_{R/2}$ for every $b\ge0$. In fact, the barrier
dominates $|W_{2,h}|$ on the union of the three translated contact
sets there, including $K_p$. Off this union and $\{Z=0\}$, both
$W_{2,h}$ and $g$ are harmonic. Extension by zero across the
union preserves subharmonicity. For fixed $R,h$ the positive
part in \eqref{eq:excess-time} vanishes near $\{Z=0\}$.
The third difference estimate also gives
\begin{equation}\label{eq:diff-time-step}
 |W_{2,h}-W_{2,h'}|
 \le C_{304}\bigl(R^{9/1000}+ B_R^*\bigr)
 \quad\text{in }B_{R/4}\setminus\{Z=0\}
\end{equation}
when $h'\in\{h/2,h/4\}$ is admissible at scale $R/2$.
Indeed, apply \eqref{eq:fd-dyadic} at scale $R/2$ with the smaller
step $h'$ and multiplier $h/h'$.

Starting from the prescribed radius and step, double the radius
until it lies in a fixed small interval $[R_*/2,R_*]$.
If $h/R^{101/100}\ge1$, take step $2h$ at radius $2R$.
Otherwise take $4h$. Since $2<2^{101/100}<4$, the new ratio
still lies in $[1/2,2]$. Number the radii in decreasing order
as $R_j=2^{-j}R_0$ and set $W_j=W_{2,h_j}$.
At the initial scale $R_0$, $|W_0|$ is bounded by a constant independent
of the final scale, since $R_0\ge R_*/2$. Choose $b_0=0$ and $d_0$
equal to such a bound. Suppose
\[
 |W_j|\le b_jg+C_{303}B_{R_j}^*+d_j
 \quad\text{on }B_{R_j/8}\setminus\{Z=0\}.
\]
Put $b_{j+1}=b_j+c_{p,\eta}^{-1}R_j^{-1/1000}d_j$.
By \eqref{eq:fixed-cap-g}, $(b_{j+1}-b_j)g\ge d_j$ on
$B_{R_j/8}\cap\{|z|\ge\eta R_j\}$. Hence \eqref{eq:diff-time-step}
bounds \eqref{eq:excess-time} with $(R,h,b)=(R_{j+1},h_{j+1},b_{j+1})$
on $B_{R_j/8}$ by
\[
 d_j\mathbf1_{\{|z|<\eta R_j\}}
       +C_{305}\bigl(R_j^{9/1000}+B_{R_j}^*\bigr)
 \quad\text{almost everywhere}.
\]
Here and below take $R_*$ sufficiently small for the chosen $\eta$.
The submean inequality on $B_{R_j/8}$ gives an upper bound on
$B_{R_j/16}$ of
$C_{306}\eta^2 d_j+C_{307}R_j^{9/1000}$, where $C_{306}$ is
dimensional. Fix $\eta$ so that $C_{306}\eta^2\le1/4$ and take
$d_{j+1}=d_j/4+C_{307}R_j^{9/1000}$. This proves the bound for
$|W_{j+1}|$ on $B_{R_{j+1}/8}\setminus\{Z=0\}$. Since
$2^{9/1000}/4<1$, the recurrence gives $d_j\le C_{308}R_j^{9/1000}$.
Thus $b_{j+1}-b_j$ is bounded by a constant times $R_j^{8/1000}$,
and summation gives $\sup_j b_j\le C_{309}$.
At the final radius $R$ the averages of the last two terms are
$O(R^{1/20})$ and $O(R^{9/1000})$. Both are $O(R^{1/200})$,
which gives \eqref{eq:diff-time-average}.
\end{proof}

\begin{lemma}\label{lem:trapezoid}
Let $d\in\R^6$ satisfy $|d|=r$ and
$|\Pi_{T_p^\perp}d|\le C_{310}r^{2-2/1000}$.
Put $U=U_p$. For sufficiently small $r>0$ one has
\begin{equation}\label{eq:trapezoid}
 \begin{aligned}
 &\fint_{B_{2r}}\left|U(X+d)-U(X)
       -\frac12d\cdot\bigl(\nabla U(X+d)+\nabla U(X)\bigr)\right|\,dX\\
 &\hspace{18mm}\le C_{311} r^3
              \left(\fint_{B_{8r}}g+r^{1/200}\right).
 \end{aligned}
\end{equation}
\end{lemma}
\begin{proof}
Write $d=l e+b$ with $le=\Pi_{T_p}d$, $l=|\Pi_{T_p}d|$ and
$|e|=1$. Thus $r/2\le l\le r$ for small $r$. Take $R=64r$ and choose
an integer $N\ge2$ such that $h=l/N$ belongs to the range of
\eqref{eq:diff-time-average}. Such an integer exists for all sufficiently
small $r$ because $l/R^{101/100}\to\infty$.

First use the displacement $le$. With $v=\partial_e U$, the difference
of values is the integral of $v(X+ae)$ from $a=0$ to $a=l$.
Let $v_i=v(X+ihe)$ for $0\le i\le N$ and linearly interpolate the
$v_i$ on this interval. For almost every $X\in B_{2r}$, absolute
continuity on the segment bounds the error in the integral by
$2h\int_0^l|\nabla v(X+ae)|\,da$. By Caccioppoli and
Lemma~\ref{lem:directional-growth},
\begin{equation}\label{eq:gradient-fast}
 \left(\fint_{B_{5r}}|\nabla v|^2\right)^{1/2}
       \le C_{312} r^{1-1/1000}.
\end{equation}
The mean error over $B_{2r}$ is therefore at most
$C_{313}r^{3+9/1000}$. To compare the interpolant with the chord
joining its endpoints, subtract that chord from the $v_i$.
The new consecutive first differences sum to zero, so each is
bounded in absolute value by the sum of the absolute second
differences. The maximum deviation from the chord is therefore at most
\[
 N h^2\sum_{i=0}^{N-2}|W_{2,h}(X+ihe)|.
\]
Multiply by $l$ and average over $B_{2r}$. Each translated ball is in
$B_{8r}$, so \eqref{eq:diff-time-average} and $Nh=l$ give a bound of
$C_{314}r^3(\fint_{B_{8r}}g+r^{1/200})$.
The integral of the chord is $l(v_0+v_N)/2$, which proves
\eqref{eq:trapezoid} for $le$.

For the remaining displacement $b$, the $C^{1,1}$ estimate gives
\[
 U(X+d)-U(X+le)=b\cdot\nabla U(X+le)+O(|b|^2).
\]
After subtracting the two endpoint expressions, the additional
terms have mean bounded by
\[
 C_{315}|b|^2+
 C_{316}|b|l\left(\fint_{B_{5r}}|\nabla v|^2\right)^{1/2}.
\]
Indeed, integrate $D^2U\,e=\nabla v$ along the segment from $X$
to $X+le$ to estimate $\nabla U(X+le)-\nabla U(X)$, and integrate
$\nabla v$ along the segment from $X+le$ to $X+d$ to estimate
$v(X+d)-v(X+le)$. These identities hold for almost every $X$.
Since $|b|\le C_{310}r^{2-2/1000}$, the term $C_{315}|b|^2$ is
$O(r^{4-4/1000})$. By \eqref{eq:gradient-fast} the term containing
$\nabla v$ is $O(r^{4-3/1000})$. Both are $o(r^{3+1/200})$.
\end{proof}

\subsection{The cubic estimate for the parameter}

In the localization of \eqref{eq:pair-tubes}, fix
$p=(x,s_0)\in\mathcal A_2$ with $\dim T_p=3$, as in
Lemma~\ref{lem:compared-differences}. For a second pair
$p'=(x',t)$ in the same localization with $t>s_0$, set
$d=x'-x$, $r=|d|$, $U=U_p$ and $U'=U_{p'}$. Define
\[
 D_d(X)=U'(X)-U(X)-\tfrac12d\cdot(\nabla U'(X)+\nabla U(X)).
\]
The subscript in $D_d$ records the displacement, with the two
parameters understood. The next lemma controls the constant
term of a rescaled limit of $D_d$.

\begin{lemma}\label{lem:dd-gap}
Suppose that $p'$ is an anomalous rank-two pair as in
Lemma~\ref{lem:paired-contacts}. Then for all sufficiently small $r$,
\begin{equation}\label{eq:dd-small-mean}
 A_{D_d}(r)< r^{3+1/1000}
 \quad\text{or}\quad
 A_{D_d}(r/2)\le 2^{-1/4}A_{D_d}(r).
\end{equation}
\end{lemma}
\begin{proof}
The bounds of Proposition~\ref{prop:pair-increment} and
\eqref{eq:directional-distance} at $p$ yield
$|\Pi_{T_p^\perp}d|\le C_{317}r^{2-2/1000}$.
By \eqref{eq:paired-H-small}, \eqref{eq:paired-y-small} and the local
Lipschitz estimates on the gradients,
\[
 |U'-U|+|d\cdot\nabla U|+|d\cdot\nabla U'|
 \le C_{318}r^{3-3/1000}
 \quad\text{in } B_{4r}.
\]
On $(K_p\cup K_{p'})\cap B_{4r}$ with $|Z|\ge r^{11/10}$
we have $|D_d|\le C_{319}r^{3+1/5}$. Indeed, the shifts in
\eqref{eq:paired-contact-shifts} and quadratic growth from a zero
give $U+U'\le C_{320}r^{34/10}$ there. The two estimates in
\eqref{eq:paired-contact-bounds} bound the gradient terms by
$C_{321}(r^{1+49/20}+r^{2-2/1000+17/10})$.
It follows that the function
\[
 E(X)=C_{322}\left(r^{3+1/5}
            +r^{3-3/1000}\frac{r^{11/10}}{|Z|}\right)
 \quad\text{for }Z\ne0
\]
dominates $|D_d|$ on $(K_p\cup K_{p'})\cap B_{4r}$ for $Z\ne0$
if $C_{322}$ is sufficiently large. Off these contact sets and
$\{Z=0\}$, both $D_d$ and $E$ are harmonic. As in the proof of
\eqref{eq:fd-caccioppoli}, $(\pm D_d-E)_+$ extend by zero
across $\{Z=0\}$ and satisfy the energy inequality there in $B_{4r}$.
Since $Z$ has three components, the root mean square of $|Z|^{-1}$
on $B_\rho$ is a constant times $\rho^{-1}$. For
$\rho\ge r^{103/100}$ we have $r^{11/10}/\rho\le r^{7/100}$, so
\begin{equation}\label{eq:dd-error}
 A_E(\rho)\le C_{323} r^{3+67/1000}
 \quad\text{for } r^{103/100}\le\rho\le 2r.
\end{equation}

We claim that for all sufficiently small $r$ and every $\rho$
between $r^{103/100}$ and $r$, the conditions
\[
 A_{D_d}(\rho)\ge r^{3+1/50},\qquad
 A_{D_d}(\rho/2)>2^{-1/4}A_{D_d}(\rho)
\]
imply $A_{D_d}(\rho/4)>2^{-1/4}A_{D_d}(\rho/2)$.
To see this, assume failure along a sequence $r\downarrow0$.
Divide by $A_{D_d}(\rho)$ and rescale to $B_1$.
By \eqref{eq:dd-error}, the difference of the two normalized
truncations differs from the normalized $D_d$ by a quantity tending
to zero in $L^2(B_1)$. Their local energy bounds therefore give
strong local $L^2$ compactness, with a limit in $H^1_{\rm loc}$.
By \eqref{eq:pair-tubes} the limit is harmonic off at most two
codimension-two planes, hence harmonic in $B_1$ by removability.
The argument of Lemma~\ref{lem:pair-gap} would give a nonzero
homogeneous harmonic function of degree $1/4$ in $B_1$.
A harmonic function in $B_1$ is analytic at zero, so the lowest
nonzero term in its Taylor expansion has integral degree. This
excludes degree $1/4$ and proves the claim.

If \eqref{eq:dd-small-mean} fails, iterate the claim down to the
last radius $\rho=2^{-j}r\ge r^{103/100}$. At each of these radii
we would have
\[
 A_{D_d}(\rho)\ge(\rho/r)^{1/4}r^{3+1/1000}
        \ge r^{3+17/2000}>r^{3+1/50}.
\]
At the last radius we have $\rho<2r^{103/100}$.
Applying \eqref{eq:pair-vanish} separately to $U'-U$ and the two
directional derivatives along $d/r$ gives
\[
 A_{D_d}(\rho)\le C_{324}(\rho/r)^{1/2}r^{3-3/1000}
              \le C_{325} r^{3+12/1000}.
\]
Combining the lower and upper bounds at this $\rho$ would give
$1\le C_{325}r^{7/2000}$, which is impossible for small $r$.
\end{proof}

\begin{proposition}\label{prop:cubic-anomalous}
For every fixed $p=(x,s_0)\in\mathcal A_2$ with $\dim T_p=3$
in the given localization there exist $C_p,r_p>0$ such that
\begin{equation}\label{eq:cubic-time-anomalous}
 t-s_0\le C_p|x'-x|^3
 \quad\text{for } 0<|x'-x|<r_p,\quad t>s_0
\end{equation}
at the pairs $p'$ of Lemma~\ref{lem:dd-gap}.
\end{proposition}
\begin{proof}
Suppose otherwise. Choose $p_j'=(x'_j,t_j)\in\mathcal A_2$ in the
same localization with $t_j>s_0$, $d_j=x'_j-x$, $r_j=|d_j|\downarrow0$ and
$(t_j-s_0)/r_j^3\to\infty$. Set $f_j=f_{p,t_j}$ and
$m_j=f_j(r_j \mathbf{n}_p)$, where $\mathbf{n}_p$ is the unit normal in
Lemma~\ref{lem:pair-carleson}. By \eqref{eq:fixed-cap-g},
$m_j/r_j^{3+1/1000}\to\infty$. By Harnack's inequality on the normal
ray and Lemma~\ref{lem:pair-carleson} with $k=4$, the functions
\[
 F_j(X)=f_j(r_j X)/m_j
\]
are uniformly bounded on compact sets. By
Lemma~\ref{lem:pair-compactness} any subsequence admits a further
subsequence converging locally in $L^2$ to a nonnegative entire
harmonic function. Liouville's theorem makes this limit constant,
and smooth convergence near $\mathbf{n}_p$ together with
$F_j(\mathbf{n}_p)=1$ fixes the constant at one. Hence the entire
sequence converges to one in $L^2_{\rm loc}$. Since $F_j\ge0$ and
$\Delta F_j\ge0$, we have $2|\nabla F_j|^2\le\Delta(F_j^2)$ in
distributions. For $0\le\eta\in C_c^\infty(\R^6)$ this gives
$2\int\eta|\nabla F_j|^2\le\int(F_j^2-1)\Delta\eta\to0$
by local $L^1$ convergence of $F_j^2$ to one. Taking $\eta=1$
on any fixed ball yields $\nabla F_j\to0$ in $L^2_{\rm loc}$.

By the definition of $D_{d_j}$,
\[
 \begin{aligned}
 D_{d_j}(X)
 &= f_j(X+d_j)-\tfrac12d_j\cdot\nabla f_j(X+d_j)\\
 &\quad+U(X+d_j)-U(X)
       -\tfrac12 d_j\cdot\bigl(\nabla U(X+d_j)+\nabla U(X)\bigr).
 \end{aligned}
\]
After scaling by $r_j$ and dividing by $m_j$, the first line
tends to one in $L^2(B_2)$. The displacement estimate at the start
of the proof of Lemma~\ref{lem:dd-gap} gives
$|\Pi_{T_p^\perp}d_j|\le C_{317}r_j^{2-2/1000}$. Thus
\eqref{eq:trapezoid} with $g=f_j/(t_j-s_0)$ bounds the
$L^1(B_2)$ norm of the rescaled second line by
\[
 C_{326}\left(\frac{r_j^3}{t_j-s_0}\fint_{B_8}F_j
                +\frac{r_j^{3+1/200}}{m_j}\right)\to0 .
\]
Consequently $D_{d_j}(r_j\,\cdot)/m_j\to1$ in $L^1(B_2)$.
For the $L^2$ limit, write $G_j=D_{d_j}(r_j\,\cdot)/m_j$ and
$E_j=E(r_j\,\cdot)/m_j$ with $r=r_j$ in the definition of $E$.
By the proof of Lemma~\ref{lem:dd-gap}, $P_j^\pm=(\pm G_j-E_j)_+$ are subharmonic.
Since $P_j^\pm\le|G_j|$, their $L^1(B_2)$ bounds give uniform
bounds on $B_1$. We have $|G_j-(P_j^+-P_j^-)|\le E_j$ and
$\|E_j\|_{L^2(B_1)}\to0$ by \eqref{eq:dd-error}.
Thus $P_j^+-P_j^-\to1$ in $L^1(B_1)$ and, by uniform boundedness,
in $L^2(B_1)$. The error bound gives $G_j\to1$ in $L^2(B_1)$.
Thus $A_{D_{d_j}}(r_j)/m_j\to1$ and
$A_{D_{d_j}}(r_j/2)/m_j\to1$, contrary to \eqref{eq:dd-small-mean}.
\end{proof}

\subsection{The parameter projection for ranks two through six}

\begin{proposition}\label{prop:all-high}
For the family in Section~\ref{sec:intro}, $\LL^1(\pi_t\mathcal S)=0$.
\end{proposition}
\begin{proof}
By Corollary~\ref{cor:directional-anomalous}, it remains among
anomalous points to treat the pairs of rank two with $\dim T_p=3$.
Cover their spatial projection by the countably many graphs in
Proposition~\ref{prop:directional-charts}. On each graph take the
localizations of \eqref{eq:pair-tubes} and partition further according
to an integer upper bound for $C_p$ and a reciprocal-integer lower
bound for $r_p$ in Proposition~\ref{prop:cubic-anomalous}. Subdivide
into sets of diameter less than that lower bound. Applying
\eqref{eq:cubic-time-anomalous} at the earlier pair gives
$|t-s|\le C_{185}|x'-x|^3$ for $(x,s),(x',t)$ on the same piece,
with $C_{185}$ the chosen integer bound. In compact graph charts
the spatial distance is bounded by a constant times the distance
in $\mathbb R^3$. Since $\int_0^{r_0}dr/r=\infty$,
\cite[Theorem 2]{AC25} gives a null parameter image on each chart.

Theorem~\ref{thm:matching} treats $\mathcal O_2$.
For $3\le k\le6$, the ordinary set $\pi_x(\mathcal O_k)$ is
covered by countably many $C^{1,1}$ charts of dimension $6-k$, by
\cite[Proposition 8.1(c)]{FRS20}. For the measure estimate it
also suffices to use the graphs in
Proposition~\ref{prop:directional-charts}, since
Lemma~\ref{lem:directional-growth} gives $T_p\subset L_p$
and hence $\dim T_p\le6-k$. At such a point $p=(x,s)$,
we have $|u^s(x+\xi)-P_p(\xi)|\le C_{186}|\xi|^3$ near zero.
This is immediate if $U_p=P_p$ locally and follows from
\cite[Lemmas 3.6 and 3.7]{FRS20} otherwise.
The proof of Lemma~\ref{lem:ordinary-time-new} uses only this bound
and the two eigenvectors used to define $F_p$. Indeed, if $Z$ is
the orthogonal projection onto $F_p^\perp$, then
$|Z\xi|\le C_{187}|\xi|^{3/2}$ for $\xi\in K_p$ near zero,
since $P_p(\xi)\ge(a/2)|Z\xi|^2$. Applying the spherical cap
estimate and the comparison in $B_r(x)$ from the proof of
Lemma~\ref{lem:ordinary-time-new} gives the modulus
$C_{188}r^3\ell(r)^2$ on countably many pieces of the
parameter graph. Each local chart has dimension $d\le6-k\le3$.
Identify its domain in $\R^d$ with a subset of $\R^3$ by appending zero
coordinates. This preserves distances. By \cite[Theorem 2]{AC25}
and $\int_0^{r_0}r^{-1}\ell(r)^{-2/3}\,dr=\infty$, we obtain
$\LL^1(\pi_t\mathcal O_k)=0$ for $3\le k\le6$.

\end{proof}

\subsection{The anomalous points of rank three}

Fix $p=(x,s)\in\mathcal A_3$ and choose coordinates
$X=(y,z)\in L_p\times L_p^\perp$ centred at $x$, with three
coordinates in each factor. In this subsection $u^s$ denotes
$U_p$, so the contact set in these coordinates is $K_p$. Set
\[
 w=u^s-P_p,\qquad K=\{u^s=0\},\qquad
 a(r)=r^{-2}\|w(r\,\cdot)\|_{L^2(\mathbb S^5)},\qquad m(r)=r^{-6}|K\cap B_r|.
\]
Constants and radii in the local estimates may depend on $p$.
For positive functions $f,g$ we write $f\asymp g$ if their ratio
is bounded above and below by positive constants near the indicated
limit.

\begin{lemma}\label{lem:rank3-rate}
At each $p\in\mathcal A_3$ one has
\begin{equation}\label{eq:rank3-rates}
 a(r)\asymp\ell(r)^{-2},\qquad m(r)\asymp\ell(r)^{-3}
 \quad\text{as }r\downarrow0.
\end{equation}
\end{lemma}
\begin{proof}
Set $H_w(r)=r^{-5}\int_{\partial B_r}w^2$. Differentiating
$a(r)=r^{-2}\sqrt{H_w(r)}$ and using $w\Delta w=P_p\ind_K$ gives
$ra'(r)/a(r)=\Phi_w(r)-2+\frac{r^{-4}}{H_w(r)}\int_{K\cap B_r}P_p\,dX$.
Both $\Phi_w(r)-2$ and the integral term are nonnegative.
Thus $a$ is nondecreasing, and the quadratic expansion gives
$a(r)\to0$ as $r\downarrow0$.
By the doubling and interior estimates of
\cite[Lemmas 3.6--3.7]{FRS20}, we have
\begin{equation}\label{eq:r3-sup}
 \|w\|_{L^\infty(B_r)}\le C_{190}r^2a(r),\qquad
 r^{-1}(K\cap B_r)\subset\{|z|\le C_{191}\sqrt{a(r)}\}
 \quad\text{for }0<r<r_p .
\end{equation}
The second inclusion follows from the positive definiteness of
$P_p$ on $L_p^\perp$. Integrating in the three normal variables
gives $m(r)\le C_{192}a(r)^{3/2}$.

For the reverse bound let $g_r$ be harmonic in $B_1$ with trace
$r^{-2}w(r\,\cdot)$ on $\partial B_1$. Then
$V_r=r^{-2}w(r\,\cdot)-g_r\in H^1_0(B_1)$ solves
$-\Delta V_r=\ind_{r^{-1}K}$ weakly in $B_1$.
In particular, $V_r\ge0$. We claim that
\begin{equation}\label{eq:r3-green-lower}
 \int_{B_{1/2}^3} V_r(y,0)\,dy\ge c_p a(r)
 \quad\text{for all sufficiently small }r>0.
\end{equation}
In fact, along any sequence tending to zero, a subsequence of
the normalized remainder $w(r\,\cdot)/(r^2a(r))$ converges weakly in
$H^1_{\rm loc}$ to a quadratic $q$ by \cite[Proposition 3.9(a)]{FRS20}.
The proof of Corollary~\ref{cor:directional-anomalous} gives
$q(y,z)=\nu|z|^2-y^{\mathsf T}By$ with $\tr B=3\nu>0$.
Along this subsequence, compactness of the trace on $\partial B_1$
and the Poisson formula give $g_r/a(r)\to q$ uniformly on
$\overline B_{1/2}$.
Since $w(y,0)\ge0$, the integral in \eqref{eq:r3-green-lower}
divided by $a(r)$ has lower limit at least
$\int_{B_{1/2}^3}y^{\mathsf T}By\,dy>0$ on this subsequence.
If \eqref{eq:r3-green-lower} failed, we could choose radii
along which the quotient of the integral by $a(r)$ tends to zero,
contrary to the positive lower limit on the extracted subsequence.

The Green kernel in six dimensions is bounded above by a constant
times the inverse fourth power of the distance. For
$(\eta,\zeta)\in B_1$ with $\zeta\ne0$, scaling gives
\[
 \int_{B_{1/2}^3}(|y-\eta|^2+|\zeta|^2)^{-2}\,dy
 \le C_{193}|\zeta|^{-1}.
\]
By Tonelli's theorem and \eqref{eq:r3-green-lower},
\[
 c_p a(r)\le C_{194}\int_{r^{-1}K\cap B_1}|\zeta|^{-1}
                 \,d\eta\,d\zeta
 \le C_{195}m(r)^{2/3}.
\]
Indeed, the integral over $|\zeta|<b$ is bounded by $C_{196}b^2$,
and the remaining integral by $m(r)/b$. Take $b=m(r)^{1/3}$.
We have proved $m(r)\asymp a(r)^{3/2}$.

To determine the rate, set $Q(y,z)=|y|^2-|z|^2$, a harmonic
quadratic, and write
\[
 A(\tau)=-r^{-2}\int_{\mathbb S^5}w(r\theta)Q(\theta)\,d\theta,
 \quad r=e^{-\tau}.
\]
For each weak $H^1_{\rm loc}$ limit $q$ of $w(r\,\cdot)/(r^2a(r))$
along a sequence $r\downarrow0$, averaging over rotations in $L_p$ gives
$-\int_{\mathbb S^5}qQ=\nu\int_{\mathbb S^5}Q^2>0$.
By compactness of the traces, every sequence $\tau\to\infty$ admits
a subsequence on which $A(\tau)/a(e^{-\tau})$ tends to a positive
number. Hence this ratio is bounded below by a positive constant for
large $\tau$. The upper bound follows from Cauchy--Schwarz, so
$A(\tau)\asymp a(e^{-\tau})$.
Green's identity and $\Delta w=-\mathbf1_K$ give
\begin{equation}\label{eq:rank3-ode}
 -A'(\tau)=r^{-8}\int_{K\cap B_r} Q(\xi)\,d\xi
 \quad\text{for almost every sufficiently large }\tau.
\end{equation}
In view of \eqref{eq:r3-sup} at radius $2|\xi|$, we have
$Q(\xi)\ge|\xi|^2/2$ at all sufficiently small $\xi\in K$.
Also, for $0<d<1$, monotonicity of $a$ gives
\[
 |K\cap B_{dr}|\le C_{197}d^6r^6a(r)^{3/2}.
\]
Since $m(r)\asymp a(r)^{3/2}$, we can fix $d>0$ so small that
$|K\cap(B_r\setminus B_{dr})|\ge |K\cap B_r|/2$ for small $r$.
On this part of $K$ we have $Q\ge d^2r^2/2$, and throughout
$B_r$ we have $Q\le r^2$. Substitution in \eqref{eq:rank3-ode}
and $A(\tau)\asymp a(r)$ give
\[
 c'_p A(\tau)^{3/2}\le -A'(\tau)
           \le C_{198} A(\tau)^{3/2}
 \quad\text{for almost every sufficiently large }\tau.
\]
Since $(A^{-1/2})'=-A'/(2A^{3/2})$ is bounded above and below
by positive constants, $A(\tau)^{-1/2}\asymp\tau$ as $\tau\to\infty$.
Using $a(r)\asymp A(\ell(r))$ and $m(r)\asymp a(r)^{3/2}$
gives \eqref{eq:rank3-rates}.
\end{proof}

\section{Rank-one points with a harmonic cubic and fourth-order error}
\label{sec:odd-rank-one}

We use the polynomial expansion of Franceschini and Zato\'n
\cite[Sections 3 and 5]{FZ25}. The local argument works in
$\R^n$ for $n\ge2$. Near the origin let $u\in C^{1,1}_{\rm loc}$
be nonnegative and solve $\Delta u=\ind_{\{u>0\}}$ in distributions.
Suppose the origin is a rank-one singular point. Choose orthonormal
coordinates $x=(y,z)\in\R^{n-1}\times\R$ so that $p_2(x)=z^2/2$
is the quadratic blow-up. Put $K=\{u=0\}$ and $L=\{z=0\}$.
In dimension $n$ we use the definitions of a family and its singular
pairs from Section~\ref{sec:intro} with $B_1\subset\R^n$.
At a rank-one pair $(x_0,t)$ we take $u(x)=u^t(x_0+x)$ for
$x_0+x\in B_1$. In Theorem~\ref{thm:main} we have $n=6$.

We construct $A_j$ and $P_j$ recursively.
Start with $A_2=z$ and $P_2=p_2$. Given homogeneous harmonic
polynomials $p_i$ of degree $i$ vanishing on $L$ for $3\le i\le j$,
choose the homogeneous polynomial $R_{j-1}$ of degree $j-1$ so that
\[
 A_j=A_{j-1}+p_j/z+zR_{j-1},\qquad
 \Delta(A_j^2/2)=1+O(|x|^j).
\]
Since $p_j$ vanishes on $L$, the quotient $p_j/z$ is a polynomial.
Equating the terms of degree $j-1$ determines $\Delta(z^2R_{j-1})$.
On the space of homogeneous polynomials of degree $j-1$, the map
$R\mapsto\Delta(z^2R)$ is injective. Indeed, if $z^2R$ is harmonic,
its Cauchy data vanish on $L$, so $z^2R=0$. The space is finite
dimensional, hence the map is invertible. Let $P_j$ be the Taylor
polynomial of $A_j^2/2$ through degree $j+1$. Then
\begin{equation}\label{eq:odd-square}
 \Delta P_j=1,\quad A_j=z+O(|x|^2),\quad
 P_j=A_j^2/2+O(|x|^{j+2}),\quad
 P_j=P_{j-1}+p_j+O(|x|^{j+1})
\end{equation}
for $j\ge3$, by \cite[Lemma 3.1 and Proposition 3.3]{FZ25}.

Let $\mathcal T_2$ be the set of rank-one singular pairs. For $j\ge3$,
let $\mathcal T_j$ consist of the pairs in $\mathcal T_{j-1}$ for
which a homogeneous harmonic polynomial $p_j$ of degree $j$,
possibly zero, vanishes on $L$ and satisfies
\[
 r^{-j}(u-P_{j-1})(r\,\cdot)\to p_j
 \quad\text{in }H^1_{\rm loc}(\R^n)\cap C_{\rm loc}(\R^n)
 \text{ as }r\downarrow0.
\]
This defines the sets $\mathcal T_j$ of \cite[Definition 5.1]{FZ25}.
At a pair in $\mathcal T_j$ put $v=u-P_j$. Since $\Delta P_j=1$
also for $j=2$, we have $-\Delta v=\ind_K$ in distributions
near the origin. Define
\[
 h_v(r)^2=\int_{\partial B_1}v(r\theta)^2\,dS_\theta,\qquad
 D_v(r)=r^{2-n}\int_{B_r}|\nabla v|^2.
\]
For $u-P_j$ we use the frequency of \cite[Definition 5.5]{FZ25}
with the range of truncation exponents in
\cite[Remark 5.2(i) and Proposition 4.2]{FZ25}. Set
\[
 \lambda_j=\sup_{j\le\gamma<j+2}\lim_{r\downarrow0}
 \frac{D_v(r)+\gamma r^{2\gamma}}{h_v(r)^2+r^{2\gamma}}
 \quad\text{on }\mathcal T_j.
\]

Let $\Omega\subset\R^n$ be open and $L$ a hyperplane. A solution
of the Signorini problem in $\Omega$ with zero thin obstacle on
$L$ is a function $Q\in C(\Omega)\cap H^1_{\rm loc}(\Omega)$
satisfying $Q\ge0$ on $\Omega\cap L$, $\Delta Q\le0$ in
distributions in $\Omega$, and $\Delta Q=0$ in
$\Omega\setminus(L\cap\{Q=0\})$. Thus the measure $-\Delta Q$
is supported on $\Omega\cap L\cap\{Q=0\}$ relative to $\Omega$.
For entire solutions we take $\Omega=\R^n$. We specify evenness
across $L$ separately whenever it is required.

For each $b$ with $j\le b<j+2$ and $b\le\lambda_j$, we have
\begin{equation}\label{eq:odd-growth}
 \sup_{B_r}|v|\le C_{301}r^b
 \quad\text{for all sufficiently small }r>0.
\end{equation}
For clarity, put $G_\gamma(r)=h_v(r)^2+r^{2\gamma}$ and let
$\Phi_\gamma(r)=(D_v(r)+\gamma r^{2\gamma})/G_\gamma(r)$.
For $j\le\gamma<j+2$, \cite[Proposition 4.2]{FZ25} gives the limit
$d_\gamma=\Phi_\gamma(0+)\le\gamma$. At a pair in $\mathcal T_j$
we have $h_v(r)=o(r^j)$ by the defining expansion and
\eqref{eq:odd-square} for $j\ge3$, and by the quadratic blow-up
for $j=2$. Since $D_v\ge0$, we obtain
$\Phi_j(r)\ge jr^{2j}/(h_v(r)^2+r^{2j})$ and the right-hand
side tends to $j$ as $r\downarrow0$. Hence $d_j=j$ and $\lambda_j\ge j$.
With $v_r(X)=v(rX)$,
Green's identity gives
\[
 \frac r2(\log G_\gamma)'(r)=\Phi_\gamma(r)
 +\frac{\int_{B_1}v_r\Delta v_r}{G_\gamma(r)}.
\]
For the fixed dilation $\theta$ in \cite[Lemma 4.1]{FZ25}, put
$g^\gamma(r)=\|v_{\theta r}\|_{L^2(B_2\setminus B_{1/2})}^2/G_\gamma(r)$.
The unit-ball estimate at the end of the proof of that lemma gives
$\int_{B_1}|v_r\Delta v_r|\le C_1r^\varepsilon(1+g^\gamma(r))G_\gamma(r)$
for some $\varepsilon>0$. The proof of
\cite[Proposition 4.2]{FZ25} bounds $g^\gamma$ near zero.
Thus $(\log G_\gamma)'(r)-2\Phi_\gamma(r)/r=O(r^{\varepsilon-1})$.
Integrating and using $\Phi_\gamma(r)\to d_\gamma$ gives
$\log G_\gamma(r)/(2\log r)\to d_\gamma$ as $r\downarrow0$.
For $j\le\gamma<\tau<j+2$ and $0<r<1$,
$G_\gamma\le G_\tau+r^{2\gamma}\le2G_\gamma$.
The sum $G_\tau(r)+r^{2\gamma}$ lies between the larger summand
and twice that summand. Taking logarithms and dividing by
$2\log r<0$ gives $d_\gamma=\min\{\gamma,d_\tau\}$ in the limit.
Taking the supremum over $\gamma<\tau<j+2$ gives
$d_\gamma=\min\{\gamma,\lambda_j\}$, as in \cite[Lemma 5.6]{FZ25}.
Choose $b<\gamma<j+2$. Since $d_\gamma\ge b$,
\cite[Proposition 4.2 and Corollary 4.3]{FZ25} give
$G_\gamma(r)\le C_2r^{2b}$ for all small $r$.
Integrating this bound over a fixed rescaled annulus and applying
\cite[Lemma 3.5]{FZ25} gives \eqref{eq:odd-growth}.
If $\lambda_j=k$ with $j\le k<j+2$, then
\begin{equation}\label{eq:odd-low-growth}
 \lim_{r\downarrow0}\frac{r^{k+\delta}}{h_v(r)}=0
 \quad\text{for every }\delta>0.
\end{equation}
Fix $\delta>0$ and choose $k<\gamma<\min\{k+\delta,j+2\}$.
By the definition of $\lambda_j$, we have
$\Phi_\gamma(r)\to d_\gamma\le\lambda_j=k$. Since $D_v(r)\ge0$, we have
\[
 \gamma r^{2\gamma}\le \frac{k+\gamma}{2}
 \bigl(h_v(r)^2+r^{2\gamma}\bigr),\qquad
 h_v(r)^2\ge\frac{\gamma-k}{\gamma+k}r^{2\gamma}
 \quad\text{for all sufficiently small }r>0.
\]
Hence $r^{k+\delta}/h_v(r)=O(r^{k+\delta-\gamma})$, proving
\eqref{eq:odd-low-growth}. If in addition $k\le j+1$, then by
\cite[Proposition 5.9]{FZ25} each
sequence $r_i\downarrow0$ has a subsequence for which
$v(r_i\,\cdot)/h_v(r_i)$ converges locally uniformly and strongly
in $H^1_{\rm loc}(\R^n)$ to a homogeneous Signorini solution $Q$
of degree $k$ in $\R^n$ with thin space $L$ and
$\|Q\|_{L^2(\partial B_1)}=1$. If $j=k$, then $Q$ is even in $z$.

\subsection{Moments of odd degree on a smooth graph}

Fix an odd integer $k\ge5$ and let $\mathcal G$ be the space of
homogeneous polynomials of degree $k-1$ in $y$. For $g\in\mathcal G$ put
\begin{equation}\label{eq:odd-H}
 H_g(y,s)=-\sum_{i=0}^{(k-1)/2}
 \frac{(-1)^i|s|^{2i+1}}{(2i+1)!}\Delta_y^i g(y)
 \quad\text{for }(y,s)\in\R^{n-1}\times\R.
\end{equation}
The function $H_g$ is harmonic for $s\ne0$ and even in $s$, with
$\partial_s H_g(y,0+)=-g(y)$. Thus
$-\Delta H_g=2g(y)\,\HH^{n-1}\lfloor\{s=0\}$ in distributions.
By \cite[Proposition 2.4]{FZ25}, every homogeneous Signorini
solution of degree $k$ in $\R^n$ with thin space $L$ is the sum
of a harmonic polynomial odd in $z$ and $H_g(y,z)$ for some $g\ge0$.
Equip $\mathcal G$ with the norm $\|g\|_{\mathcal G}
=\|H_g\|_{L^2(\partial B_1)}$ and set $G(y)=|y|^{k-1}$.

Fix $j\in\{k-1,k\}$ and a pair in $\mathcal T_j$ at which
$\lambda_j=k$. In the centred coordinates put $v=u-P_j$, $A=A_j$,
$\Gamma=\{A=0\}$, $F_g(x)=H_g(y,A(x))$ and $d=n+2k-1$. Define
\[
 c_g(r)=r^{-d}\int_{\partial B_r}vF_g\,dS,\qquad
 M_g(r)=2r^{-d}\int_{\Gamma\cap B_r}u\,g(y)|\nabla A|\,d\HH^{n-1}
 \quad\text{for small }r>0.
\]

\begin{lemma}\label{lem:odd-graph-moment}
For every $g\in\mathcal G$, the function $r\mapsto c_g(r)$ is
locally absolutely continuous on some interval $(0,r_0)$ and satisfies
\begin{equation}\label{eq:odd-moment}
 |c_g'(r)-M_g(r)|\le C_{302}\|g\|_{\mathcal G}
 \quad\text{for almost every sufficiently small }r>0.
\end{equation}
For every $g\in\mathcal G$ the limit of $c_g$ at zero exists and
$M_g$ is absolutely integrable near zero.
\end{lemma}
\begin{proof}
It suffices to consider $\|g\|_{\mathcal G}=1$. By
\eqref{eq:odd-growth}, $|v|\le C_{303}r^k$ in $B_{2r}$. Testing
$-\Delta v=\ind_K$ against a smooth cutoff equal to one on $B_r$,
supported in $B_{2r}$ and with second derivatives bounded by
$C_{304}r^{-2}$, gives
\[
 |K\cap B_r|\le C_{305}r^{n+k-2}.
\]
In view of \eqref{eq:odd-square}, $|A|\le C_{306}r^{k/2}$ on
$K\cap B_r$. Therefore $|F_g|\le C_{307}r^{k+1}$ there.

The jump of the normal derivative across $\Gamma$ and the chain rule
give, in distributions,
\begin{equation}\label{eq:odd-jump}
 \Delta F_g=f_g\,dx-2g(y)|\nabla A|\,\HH^{n-1}\lfloor\Gamma,
 \qquad |f_g|\le C_{308}r^{k-1}\text{ in }B_r\setminus\Gamma.
\end{equation}
In fact, away from $\Gamma$ the terms left after harmonic cancellation
are $(|\nabla A|^2-1)\partial_{ss}H_g$,
$2\nabla_y A\cdot\nabla_y\partial_s H_g$ and
$(\Delta A)\partial_sH_g$, evaluated at $(y,A(x))$.
Also, Euler's identity and $x\cdot\nabla A-A=O(|x|^2)$ give
$|\partial_\nu F_g-kF_g/r|\le C_{309}r^k$ almost everywhere on
$\partial B_r$, with $\nu=x/r$.

Since $F_g$ is locally Lipschitz, differentiation of the spherical
integral followed by Green's formula gives
\[
 c_g'(r)=r^{-d}\left[
 \int_{B_r}(F_g\Delta v-v\Delta F_g)
 +2\int_{\partial B_r}v(\partial_\nu F_g-kF_g/r)\,dS\right]
\]
for almost every small $r$. One can apply Green's formula separately on
the two sides of the smooth graph $\Gamma$ to obtain this identity.
The volume term involving $\Delta v$ is bounded by
$C_{310}r^{k+1}|K\cap B_r|\le C_{311}r^d$ before multiplication
by $r^{-d}$. Since $|v|\le C_{303}r^k$, the bounds in
\eqref{eq:odd-jump} and the estimate for $\partial_\nu F_g-kF_g/r$
give $O(r^d)$ for both $\int_{B_r}vf_g$ and the boundary integral.
On $\Gamma\cap B_r$, \eqref{eq:odd-square} gives
$|v-u|=O(r^{k+1})$. Since $|g(y)||\nabla A|=O(r^{k-1})$ and
$\HH^{n-1}(\Gamma\cap B_r)=O(r^{n-1})$, replacing $v$ by $u$
in the surface integral before division by $r^d$ introduces
an error at most $C_{312}r^{k+1+k-1+n-1}=C_{312}r^d$.
This proves \eqref{eq:odd-moment}.

By \eqref{eq:odd-growth}, $c_G$ is bounded. Integrating
\eqref{eq:odd-moment} for $g=G$ and using $M_G\ge0$, we obtain
$\int_0^{r_0}M_G(r)\,dr<\infty$ for small $r_0$. Norm equivalence
gives $|g(y)|\le C_{313}\|g\|_{\mathcal G}G(y)$, hence
$|M_g(r)|\le C_{313}\|g\|_{\mathcal G}M_G(r)$.
By \eqref{eq:odd-moment}, $c_g'$ is integrable near zero, so $c_g(0+)$ exists.
\end{proof}

\subsection{Contact on the graph}

We give the barrier used below, following
\cite[proofs of Lemmas 6.3, 6.10 and 7.8]{FZ25}.
Let $B$ be a polynomial with $B(x)=z+O(|x|^2)$ and
$\Delta(B^2/2)=1+O(|x|^k)$. Let $r_i\downarrow0$, let $a_i>0$
satisfy $a_i=o(r_i^2)$ and $r_i^{k+2}=o(a_i)$, and suppose that
\begin{equation}\label{eq:odd-contact-convergence}
 \frac{u(r_iX)-B(r_iX)^2/2}{a_i}\to H_g(X)
 \quad\text{locally uniformly for }X\in\R^n
\end{equation}
for some $g\in\mathcal G$ with $g\ge0$.

\begin{lemma}\label{lem:odd-graph-contact}
If $Y=(y_0,0)$ and $g(y_0)>0$, there is a radius $\rho>0$ such that
\[
 \{X:B(r_iX)=0\}\cap B_\rho(Y)
 \subset\operatorname{int}\{X:u(r_iX)=0\}
 \quad\text{for all sufficiently large }i.
\]
\end{lemma}
\begin{proof}
Write $X=(X',X_n)$. By \eqref{eq:odd-H} we can choose $m>0$
and $0<\rho<m/10$ so that $H_g(X)\le-m|X_n|$ in $B_{3\rho}(Y)$.
For each $Z\in B_\rho(Y)$ with $B(r_i Z)=0$, put
\[
 \phi_Z(X)=\left(1-\frac{a_i}{r_i^2}\right)\frac{B(r_iX)^2}{2}
            +\frac{a_i}{4n}|X'-Z'|^2
 \quad\text{for }X\in B_\rho(Z).
\]
Then $\phi_Z\ge0$, $\phi_Z(Z)=0$ and
$\Delta\phi_Z\le r_i^2-a_i/2+O(r_i^{k+2})<r_i^2$ for large $i$.
By \eqref{eq:odd-contact-convergence}, on $\partial B_\rho(Z)$
we have
\[
 \frac{u(r_iX)-\phi_Z(X)}{a_i}
 \le -m|X_n|+\frac12X_n^2-\frac{|X'-Z'|^2}{4n}+o(1).
\]
The error is uniform in $Z$. Since $Z_n=O(r_i)$ and
$|X'-Z'|^2=\rho^2-|X_n-Z_n|^2$, the right-hand side is at most
$-\rho^2/(4n)+o(1)$. Since $\phi_Z\ge0$, on
$B_\rho(Z)\cap\{u(r_i\,\cdot)>\phi_Z\}$ we have
$\Delta_X(u(r_iX)-\phi_Z(X))=r_i^2-\Delta_X\phi_Z(X)>0$.
The maximum principle gives $u(r_i\,\cdot)\le\phi_Z$ throughout
the ball, hence $u(r_iZ)=0$.
Fix $i$ and $Z$. By compactness of $\partial B_\rho(Z)$ and the
strict boundary inequality, $u(r_iX)<\phi_Z(X-h)$ on
$\partial B_\rho(Z+h)$ for every sufficiently small $h$.
The translated function $\phi_Z(\cdot-h)$ is still nonnegative
and has Laplacian less than $r_i^2$ in $B_\rho(Z+h)$. The same
comparison gives $u(r_i(Z+h))\le\phi_Z(Z)=0$, proving the
interior inclusion.
\end{proof}

\begin{proposition}\label{prop:odd-strict}
For each odd $k\ge5$ the following assertions hold.
\begin{enumerate}
\item At every pair in $\mathcal T_k$ one has $\lambda_k>k$.
\item At every pair in $\mathcal T_{k-1}$ with $\lambda_{k-1}=k$,
there exist a homogeneous harmonic polynomial $p$ of degree $k$, odd
in $z$, and a polynomial $g\in\mathcal G$ with $g\ge0$ such that
\begin{equation}\label{eq:odd-unique-limit}
 r^{-k}(u-P_{k-1})(r\,\cdot)\to p+H_g
 \quad\text{in }H^1_{\rm loc}(\R^n)\cap C_{\rm loc}(\R^n)
 \text{ as }r\downarrow0.
\end{equation}
The limit is nonzero, and $g=0$ precisely at pairs in $\mathcal T_k$.
\end{enumerate}
\end{proposition}
\begin{proof}
First suppose that $j=k$ and $\lambda_k=k$. Let $g_1,\ldots,g_N$
be an orthonormal basis of $\mathcal G$ for the inner product induced
by \eqref{eq:odd-H}, and put
\[
 c(r)=(c_{g_1}(r),\ldots,c_{g_N}(r)),\qquad b(r)=|c(r)|.
\]
Since $v=u-P_k=o(r^k)$ uniformly in $B_r$, $c(r)\to0$. Also
\begin{equation}\label{eq:odd-approx-moment}
 c_f(r)=r^{-k}\int_{\partial B_1}v(r\theta)H_f(\theta)\,dS_\theta
 +O\!\left(\|f\|_{\mathcal G}r\frac{h_v(r)}{r^k}\right)
 \quad\text{for }f\in\mathcal G.
\end{equation}
Indeed, $A(r\theta)/r=\theta_n+O(r)$, and $H_f$ is Lipschitz on
bounded sets with constant proportional to $\|f\|_{\mathcal G}$.
By the compactness statement following \eqref{eq:odd-low-growth},
every sequence of normalized remainders has a subsequence converging
to an even profile $H_g$, with $g\ge0$ and $\|g\|_{\mathcal G}=1$.
Along that subsequence, \eqref{eq:odd-approx-moment} gives
$r^kc_{g_i}(r)/h_v(r)\to\langle g,g_i\rangle_{\mathcal G}$
for $1\le i\le N$. Since the vector on the right has norm one
for every such $g$, we obtain
\begin{equation}\label{eq:odd-norm}
 \frac{r^k b(r)}{h_v(r)}\to1.
\end{equation}
In particular, $b(r)>0$ at all sufficiently small radii. Define
$g_r=\sum_{i=1}^N c_{g_i}(r)g_i/b(r)$. Along every subsequence with
normalized limit $H_g$ we have $g_r\to g$ in $\mathcal G$.
By Lemma~\ref{lem:odd-graph-moment},
\begin{equation}\label{eq:odd-norm-der}
 b'(r)=M_{g_r}(r)+O(1)
 \quad\text{for almost every sufficiently small }r>0.
\end{equation}
Indeed, $b'=\sum_{i=1}^N c_{g_i}c'_{g_i}/b$ wherever the derivatives
exist, and $g\mapsto M_g(r)$ is linear for fixed $r$.

Fix $0<\sigma<1$ and $\delta>0$. We claim that, for all small $r$,
\begin{equation}\label{eq:odd-support}
 g_r(y)\le\delta G(y)
 \quad\text{for }x=(y,z)\in\Gamma\cap(B_r\setminus B_{\sigma r})
 \text{ with }u(x)>0.
\end{equation}
Otherwise choose $r_i\downarrow0$ and $x_i$ violating this assertion.
After passing to a subsequence, $x_i/r_i\to Y=(y_0,0)$ with
$|y_0|\ge\sigma$, the normalized remainders converge to $H_g$, and
$g_{r_i}\to g$. Homogeneity gives $g(y_0)\ge\delta G(y_0)>0$.
Take $B=A_k$ and $a_i=h_v(r_i)$. By \eqref{eq:odd-growth},
$a_i=O(r_i^k)=o(r_i^2)$, while \eqref{eq:odd-low-growth} gives
$r_i^{k+2}=o(a_i)$. Thus the error in replacing $P_k$ by $B^2/2$
in \eqref{eq:odd-square} is $o(a_i)$ on each rescaled compact set.
This proves \eqref{eq:odd-contact-convergence}.
Lemma~\ref{lem:odd-graph-contact} now contradicts $u(x_i)>0$.

It remains to bound the integral over $\Gamma\cap B_{\sigma r}$.
By $|g_r|\le C_{313}G$, the part of $M_{g_r}(r)$ over $B_{\sigma r}$
is bounded in absolute value by $C_{313}\sigma^d M_G(\sigma r)$.
Consequently, by \eqref{eq:odd-norm-der} and \eqref{eq:odd-support},
\[
 b'(r)\le\delta M_G(r)+C_{313}\sigma^d M_G(\sigma r)+C_{314}
 \quad\text{for almost every sufficiently small }r>0.
\]
The integrability proved in Lemma~\ref{lem:odd-graph-moment} permits
integration from zero. Since $c_G(0+)=0$ and $M_G\ge0$, we obtain
\[
 \begin{aligned}
 b(r)&\le (\delta+C_{313}\sigma^{d-1})\int_0^r M_G(s)\,ds+C_{314}r\\
 &\le(\delta+C_{313}\sigma^{d-1})\|G\|_{\mathcal G}b(r)+C_{315}r.
 \end{aligned}
\]
Choose $\sigma$ and then $\delta$ so that the factor multiplying
$b(r)$ is less than $1/2$. Then $b(r)=O(r)$ and
\eqref{eq:odd-norm} gives $h_v(r)=O(r^{k+1})$, contrary to
\eqref{eq:odd-low-growth} with $\delta=1$.
Since $\lambda_k\ge k$ by \cite[Definition 5.5]{FZ25}, we
conclude that $\lambda_k>k$ at every pair in $\mathcal T_k$.

Now let $j=k-1$ and $\lambda_{k-1}=k$, so that $v=u-P_{k-1}$.
By \eqref{eq:odd-growth}, $h_v(r)/r^k$ is bounded. Along a subsequence
on which this scalar converges, apply the compactness statement
following \eqref{eq:odd-low-growth} to $v(r\,\cdot)/h_v(r)$.
After a further extraction, $r^{-k}v(r\,\cdot)$ converges locally
uniformly and strongly in $H^1_{\rm loc}$ to $p+H_g$, possibly zero.
The proof of \eqref{eq:odd-approx-moment} applies here since
$A_{k-1}(r\theta)/r=\theta_n+O(r)$. By Lemma~\ref{lem:odd-graph-moment},
the inner product of $H_g$ with $H_f$ on $\partial B_1$ equals
$c_f(0+)$ for every $f\in\mathcal G$. This determines $H_g$.
For any harmonic homogeneous polynomial $Q$ of
degree $k$ odd in $z$, Green's identity gives
\[
 \frac{d}{dr}\left(r^{-k}\int_{\partial B_1}
 v(r\theta)Q(\theta)\,dS_\theta\right)
 =-r^{-d}\int_{K\cap B_r}Q\,dx .
\]
By \eqref{eq:odd-square}, $|z|\le |A|+C_{316}r^2\le C_{317}r^2$
on $K\cap B_r$. Thus $|Q|\le C_{318}(Q)r^{k+1}$ there.
The contact volume estimate in Lemma~\ref{lem:odd-graph-moment}
bounds the derivative of each of these moments uniformly for small
$r$. Each moment therefore has a limit as $r\downarrow0$. Testing
against all such $Q$ determines the odd polynomial $p$ uniquely,
so the entire family converges in \eqref{eq:odd-unique-limit}.
By the definition of $\mathcal T_k$, the pair belongs to
$\mathcal T_k$ exactly when $g=0$.

Finally, if $p=0$ and $g=0$, then the pair belongs to $\mathcal T_k$
with $p_k=0$. Since $\lambda_k>k$ on $\mathcal T_k$,
\eqref{eq:odd-growth} gives $u-P_k=O(r^{k+\eta})$ for some
$0<\eta<1$. By \eqref{eq:odd-square}, $P_k-P_{k-1}=O(r^{k+1})$.
Thus $v=u-P_{k-1}$ satisfies $h_v(r)=O(r^{k+\eta})$,
contrary to \eqref{eq:odd-low-growth} with $\delta=\eta/2$.
\end{proof}

\subsection{The parameter projection in dimension six}

Return to $n=6$. We first show that the spatial projection of
$\mathcal T_4\setminus\mathcal T_5$ lies in countably many
four-dimensional Lipschitz graphs. By \cite[Corollary 6.2]{FZ25},
$\lambda_4>4$ on $\mathcal T_4$. If $4<\lambda_4<5$,
\cite[Proposition 5.9]{FZ25} gives a subsequential limit $Q$ of
$(u-P_4)(r\,\cdot)/h_{u-P_4}(r)$ as $r\downarrow0$. It is a
nonzero homogeneous Signorini solution of degree $\lambda_4$ in
$\R^6$ with thin space $L$. Its odd part is harmonic by reflection
and vanishes by nonintegral homogeneity. For this even $Q$,
\cite[Theorem 1]{FSgap} excludes frequencies in $(4,5)$.
Thus $\lambda_4\ge5$. Moreover,
$\lambda_4>5$ implies membership in $\mathcal T_5$ by
\cite[Lemma 5.8]{FZ25}.

Fix a pair $(0,t)\in\mathcal T_4\setminus\mathcal T_5$ in translated
coordinates. By Proposition~\ref{prop:odd-strict}, the limit in
\eqref{eq:odd-unique-limit} for $k=5$ is $p+H_g$, where $g\ge0$ and
$g\not\equiv0$. Take $p_5=p$, the odd part of this limit, in the
recursion \eqref{eq:odd-square} and write $B=A_5$.
Then $B^2/2=P_4+p+O(|x|^6)$, and
\eqref{eq:odd-contact-convergence} holds for every sequence
$r_i\downarrow0$ with $a_i=r_i^5$.

Consider a sequence $(x_i,t_i)\in\mathcal T_4\setminus\mathcal T_5$
with $t_i\le t$ and $r_i=|x_i|\downarrow0$. For a countable
localization, restrict the pairs to a piece on which the constants
and radii in the estimates
\begin{equation}\label{eq:odd-old-jet}
 \left|u^{t_i}(x_i+X)-\frac12(\nu_i\cdot X)^2\right|
 \le C_{319}|X|^3
 \quad\text{for }|X|<r_0
\end{equation}
are uniform. Here $\nu_i$ is a unit normal to the kernel of the
quadratic blow-up. Such pieces cover the set since each point has a
third-order expansion. Taking subsequences, assume $x_i/r_i\to Y$
and $\nu_i\to\nu_\infty$. By monotonicity and the quadratic expansions,
\[
 (\nu_\infty\cdot(X-Y))^2\le X_n^2
 \quad\text{for every }X\in\R^6.
\]
Taking $X=0$ gives $\nu_\infty\cdot Y=0$. Taking $X\in L$
then gives $\nu_\infty\perp L$, so $\nu_\infty=\pm e_n$ and $Y\in L$.
If $Y=(y_0,0)$ and $g(y_0)>0$, Lemma~\ref{lem:odd-graph-contact}
places the graph $B=0$ in a neighbourhood of $r_iY$ of radius
$\rho r_i$ in the interior of $\{u^t=0\}$ for large $i$.
Let $X_i$ be the point on $\{B=0\}$ with the tangential coordinates
of $x_i$. Since $B=z+O(|x|^2)$, we have $X_i/r_i\to Y$.
Hence $X_i\in\operatorname{int}\{u^t=0\}$ for large $i$.
The inequality $0\le u^{t_i}\le u^t$ gives
$X_i\in\operatorname{int}\{u^{t_i}=0\}$ as well.
If $X_i\ne x_i$, \eqref{eq:odd-old-jet} gives
$|\nu_i\cdot e_n|^2/2\le C_{319}|X_i-x_i|$, a contradiction.
If $X_i=x_i$, the point $x_i$ lies in the interior of the contact set
at $t_i$, again a contradiction. Hence every such limiting secant
satisfies $g(y_0)=0$.

Choose a unit vector $e\in L$ with $g(e)>0$ and put
$V=\operatorname{span}\{e,e_n\}$. The only unit vectors in
$V\cap L$ are $\pm e$, and $g(-e)=g(e)>0$. If arbitrarily
short secants to pairs with $t_i\le t$ on the same piece had
directions approaching $V$, a subsequence would converge to one
of $\pm e$, contrary to $g(y_0)=0$. Thus a cone of positive
aperture about $V$ contains no such short secants. Partition each
piece according to positive lower bounds on the aperture and radius,
and approximate the planes by a countable dense family in the
Grassmannian. On pieces of diameter smaller than the radius bound,
use the later member of each pair of points as the base point.
Since the excluded cone is symmetric, projection onto the
four-dimensional orthogonal complement of the approximating plane
has a Lipschitz inverse on its image. Extending the two normal
components of the inverse gives a countable cover of
$\pi_x(\mathcal T_4\setminus\mathcal T_5)$ by Lipschitz graphs.

By \eqref{eq:odd-growth} and \eqref{eq:odd-square} we have
$\|u-P_4\|_{L^\infty(B_r)}\le C_{320}r^5$ and
$P_4\ge-C_{321}r^6$ in $B_r$ at each pair in $\mathcal T_4$.
Fix $(x,s)\in\mathcal T_4$ and choose $R,a>0$ with
$\overline{B_R(x)}\subset B_1$ and $[s-a,s+a]\subset I$.
For $-1\le\tau\le1$ define $U^\tau(X)=R^{-2}u^{s+a\tau}(x+RX)$
on $\overline B_1$. Each $U^\tau$ solves \eqref{eq:obstacle} in
$B_1$. For $\sigma<\tau$ the increment quotient on $\partial B_1$
is $a/R^2$ times the original quotient at $x+RX$ for parameters
$s+a\sigma,s+a\tau$. The interior lower bound following
Theorem~\ref{thm:main} therefore gives \eqref{eq:boundary-increase}
on the rescaled sphere.
By \cite[Lemmas 7.10 and 7.11]{FZ25} with $\Delta P_4=1$,
a zero of $u^t$ in $B_{r/4}(x)$ implies $t-s\le C_{322}r^4$
for sufficiently small $r>0$ and $t-s>0$. Now restrict to
$\mathcal T_4\setminus\mathcal T_5$ and group the pairs according
to the four-dimensional graphs covering their spatial projection.
Subdivide each group into countably many pieces with a common
upper bound for $C_{322}$ and common positive lower bounds for the
thresholds on $r$ and $t-s$. Subdivide further so that the spatial and
parameter diameters are smaller than one fifth of the radius bound
and the increment bound, respectively. Taking $r=5|x'-x|$ at the
earlier pair $(x,s)$ gives $t-s\le 5^4 C_{322}|x'-x|^4$ for the
later pair $(x',t)$. In a four-dimensional chart $x=X(y)$
on the piece, let $T(y)$ denote the parameter at $X(y)$.
Then $|T(y')-T(y)|\le 5^4 C_{322}\operatorname{Lip}(X)^4|y'-y|^4$.
By \cite[Theorem 2]{AC25},
\begin{equation}\label{eq:odd-T4minusT5}
 \LL^1(\pi_t(\mathcal T_4\setminus\mathcal T_5))=0.
\end{equation}

It remains to consider $\mathcal T_5$. Put
$\mathcal T_\infty=\bigcap_{j\ge2}\mathcal T_j$. By
\cite[Theorems 1.2 and 7.9]{FZ25}, the parameter projection of
$\mathcal T_\infty$ has Hausdorff dimension zero, and
$\dim_{\HH}\pi_x(\mathcal T_5\setminus\mathcal T_\infty)\le4$.
At every pair $(x,s)\in\mathcal T_5\setminus\mathcal T_\infty$,
Proposition~\ref{prop:odd-strict} gives $\lambda_5>5$. Choose a rational number
$5<b<\min\{6,\lambda_5\}$. By \eqref{eq:odd-growth},
$\|u-P_5\|_{L^\infty(B_r)}\le C_{323}r^b$, and by
\eqref{eq:odd-square}, $P_5\ge-C_{324}r^7$ there.
Since $\Delta P_5=1$, applying \cite[Lemma 7.10]{FZ25}
with $\kappa=b$ at $(x,s)$ gives, for some $c_1>0$,
$u^t(x+X)\ge P_5(X)+c_1r(t-s)-C_{323}r^b$
for $|X|<r/4$ and sufficiently small $r>0$ and $t-s>0$,
after increasing $C_{323}$ if necessary. As $r^7\le r^b$
for $0<r<1$, a zero in $B_{r/4}(x)$ implies
$t-s\le C_{325}r^{b-1}$. Take $r=5|x'-x|$ at the earlier pair
$(x,s)$. Partition by the rational exponent $b$, an upper bound
for $C_{325}$ and positive lower bounds for the admissible radius
and parameter range. On pieces of sufficiently small diameter,
the resulting H\"older exponent $b-1$ bounds the dimension of the
parameter image by $4/(b-1)<1$. Together with
\eqref{eq:odd-T4minusT5}, this proves
\[
 \LL^1(\pi_t(\mathcal T_4))=0.
\]

\subsection{Rank-one points of fourth frequency}
\label{sec:failed-four}

We retain the rank-one notation of this section and take $n=6$.
Set
\[
 \mathcal F=\{p\in\mathcal T_3:\lambda_3(p)\ge4\}\setminus\mathcal T_4.
\]
For $p=(x,s)\in\mathcal F$ write $U_p(X)=u^s(x+X)$ for $X\in B_1-x$,
$K_p=\{X\in B_1-x:U_p(X)=0\}$ and $L_p=\ker D^2P_p$.
At a fixed pair set $u=U_p$, $K=K_p$, $L=L_p$ and $p_2=P_p$.
In coordinates $X=(y,z)\in L\times\R$ we have $p_2=z^2/2$.
We use \eqref{eq:obstacle} on balls centred at zero and contained
in $B_1-x$.

\begin{lemma}\label{lem:failed-jet}
At each pair in $\mathcal F$ there is a unique homogeneous harmonic
quartic $Q$ such that
\[
 u=P_3+Q+o(|X|^4),\qquad Q|_L\ge0,\qquad Q|_L\not\equiv0.
\]
In addition, $\int_{K\cap B_\rho}|\xi|^{-8}\,d\xi<\infty$ for
all sufficiently small $\rho>0$.
\end{lemma}
\begin{proof}
We follow the moment argument in \cite[proof of Proposition 1.2]{Kim26}.
By \cite[Lemma 5.8]{FZ25}, $\lambda_3=4$ on $\mathcal F$.
Set $v=u-P_3$. By \eqref{eq:odd-growth} and
\cite[Proposition 5.9]{FZ25}, the functions $r^{-4}v(r\,\cdot)$
are precompact locally uniformly and in $H^1_{\rm loc}$.
The homogeneous Signorini limits of degree four are harmonic
quartics with nonnegative trace, by \cite[Proposition 2.4]{FZ25}.
The possible zero limit and every limit with identically zero trace
would give membership in $\mathcal T_4$ by \cite[Lemma 5.7]{FZ25}.

Since $P_3=A_3^2/2+O(|X|^5)$, on $K$ we have
$|z|\le C_{401}|X|^2$. Let $\Psi$ be the even harmonic quartic
whose trace on $L$ equals $|y|^4$. It is obtained by taking
$f(y)=|y|^4$ in $f-z^2\Delta_y f/2+z^4\Delta_y^2 f/24$.
Thus $\Psi(\xi)\ge|\xi|^4/2$ for all sufficiently small $\xi\in K$.
For a harmonic homogeneous quartic $H$, Green's formula gives
\[
 \frac{d}{dr}\left(r^{-4}\int_{\mathbb S^5}v(r\theta)H(\theta)\,dS_\theta\right)
 =-r^{-13}\int_{K\cap B_r}H(\xi)\,d\xi .
\]
For $H=\Psi$, the moment is bounded and nonincreasing at small
radii. Since $\Psi(\xi)\ge|\xi|^4/2$ on $K\cap B_\rho$ for small
$\rho$, integration of its derivative gives
$\int_0^\rho r^{-13}\int_{K\cap B_r}|\xi|^4\,d\xi\,dr<\infty$.
Tonelli's theorem yields
\[
 \int_{K\cap B_\rho}|\xi|^4\bigl(|\xi|^{-12}-\rho^{-12}\bigr)\,d\xi
 =12\int_0^\rho r^{-13}\int_{K\cap B_r}|\xi|^4\,d\xi\,dr<\infty.
\]
In particular, $\int_{K\cap B_\rho}|\xi|^{-8}\,d\xi<\infty$.
Since $|H(\xi)|\le\|H\|_{L^\infty(\mathbb S^5)}|\xi|^4$, the
derivative of each quartic moment is absolutely integrable.
Thus any two subsequential limits of $r^{-4}v(r\,\cdot)$ have the
same inner products with all homogeneous harmonic quartics on
$\mathbb S^5$. Their difference is itself such a quartic and hence
vanishes. Precompactness now gives $u-P_3=Q+o(|X|^4)$.
\end{proof}

Put $P=P_3+Q$, $w=u-P$, $D=Q|_L$ and $b(y)=\partial_zp_3(y,0)$.
Since $Q$ is harmonic and $\Delta P_3=1$, we have
$-\Delta w=\ind_K$ in the centred domain. Here $D$ denotes the
quartic trace.
Write $a(y)=-b(y)$. By \eqref{eq:odd-square}, for $|(y,z)|\le r$
and $|z|\le C_{402}r^2$ we have
\begin{equation}\label{eq:failed-square}
 \begin{aligned}
 P(y,z)&=\tfrac12(z-a(y))^2+D(y)+O(r^5),\\
 \partial_zP(y,z)&=z-a(y)+O(r^3),\qquad
 |\nabla_yP(y,z)|=O(r^3).
 \end{aligned}
\end{equation}
Indeed, $A_3=z+b(y)+O(r|z|+r^3)$ and the degree-four
part of $P_3$ restricted to $L$ equals $b^2/2$.
Also
\begin{equation}\label{eq:failed-P-lower}
 P(X)\ge -C_{403}r^5 \quad\text{for }X\in B_r .
\end{equation}
To see this, use $P_3=A_3^2/2+O(r^5)$, $Q(y,z)\ge-C_{404}r^3|z|$
and $|z|\le|A_3|+C_{405}r^2$, and absorb the term linear in $|A_3|$.

Set $Z=\{(y,0):D(y)=0\}$. Suppose that $X_i=(y_i,z_i)\in K\setminus\{0\}$,
$r_i=|X_i|\to0$ and $X_i/r_i\to Y$. By Lemma~\ref{lem:failed-jet}
and \eqref{eq:failed-square},
$z_i=O(r_i^2)$ and
$\tfrac12 r_i^{-4}(z_i-a(y_i))^2+D(y_i/r_i)=o(1)$.
Both terms are nonnegative, so $Y\in Z\cap\mathbb S^5$. Define
\[
 S=\{v\in L:\partial_vD\equiv0\text{ on }L\}.
\]
Then $\dim S\le4$. Equality holds exactly when $D$ is the fourth
power of a nonzero linear form on $L$. Indeed, $D$ is constant on
the cosets of $S$, so if $\dim S=4$ it is a nonnegative homogeneous
quartic in one variable. In this case $Z=S$.

\begin{lemma}\label{lem:failed-cone}
At any pair in $\mathcal F$, suppose $|w|\le C_{406}r^{4+\alpha}$
in $B_r$ for all small $r$, where $0\le\alpha\le1$.
Then for every $0<\eta<1$ there exist $c_4,\rho_1>0$ such that
\[
 u^t>0\ \text{in }B_{r/2}(x)
 \quad\text{for }0<r<\rho_1,\quad s<t<1,\quad
 t-s>c_4r^{4+\alpha-\eta}.
\]
\end{lemma}
\begin{proof}
The set $Z\cap\mathbb S^5$ has zero Sobolev $H^1$ capacity on
$\mathbb S^5$. To verify this, take a zero of $D$ on the equatorial
sphere. If the first nonvanishing derivative of $D$ has order $j$,
some derivative of order $j-1$ vanishes there and has nonzero
gradient. That gradient is tangent to the equatorial sphere by
Euler's identity. Group the zeros by $j$ and by the chosen derivative.
Each group lies in the regular zero set of that derivative on the
equator, hence in countably many smooth patches of codimension two
in $\mathbb S^5$. In local coordinates the logarithmic cutoff in
Lemma~\ref{lem:capacity-volume} gives zero capacity for each compact
patch, so countable subadditivity gives the claim.

The complement of $Z\cap\mathbb S^5$ is connected, since the two
open hemispheres communicate through an open subset of the equator
where $D>0$. Hence there is a smooth connected domain
$\Omega\Subset\mathbb S^5\setminus Z$ containing
$\{|\theta_6|\ge1/\sqrt{12}\}$ with first Dirichlet eigenvalue
less than $\eta(4+\eta)$. Indeed, exhaust this complement by smooth
connected domains. If $Z\cap\mathbb S^5$ is empty, first remove
a single point of the equator. The Rayleigh quotients of cutoffs tending to one
in $H^1(\mathbb S^5)$ and vanishing in neighbourhoods of
$Z\cap\mathbb S^5$ tend to zero.

Take a positive first Dirichlet eigenfunction $\varphi$ of
$-\Delta_{\mathbb S^5}$ on $\Omega$. It satisfies
$-\Delta_{\mathbb S^5}\varphi=\gamma(4+\gamma)\varphi$ in $\Omega$
and $\varphi=0$ on $\partial\Omega$, with $0<\gamma<\eta$.
Thus $|X|^\gamma\varphi(X/|X|)$ is harmonic in the cone over $\Omega$.
Since every limiting contact direction lies in $Z$, there is $R>0$
such that $U_p(\rho\theta)>0$ for $0<\rho\le R$ and
$\theta\in\overline\Omega$. The difference $u^t(x+\cdot)-U_p$
is nonnegative and harmonic in $\{U_p>0\}$. On the compact set
$R\overline\Omega$ it is at least $c_5(t-s)$ by the comparison
following Theorem~\ref{thm:main}, as in
\cite[proof of Lemma 9.2(a)]{FRS20}.
Comparison with a small multiple of
$(t-s)|X|^\gamma\varphi(X/|X|)$ gives a lower bound
$c_6(t-s)r^\eta$ on $\partial B_r\cap\{|z|\ge r/\sqrt{12}\}$.
As in the proof of Theorem~\ref{thm:parameter}, take
$\psi_r(X)=1/2+(6z^2-|X|^2)/r^2$ and $m=c_6(t-s)r^\eta$.
On $\partial B_r$ we have
$P+(2m/11)\psi_r-C_{406}r^{4+\alpha}\le u^t(x+\cdot)$.
Since $\Delta P=1$ and $\psi_r$ is harmonic, the inequality holds
throughout $B_r$. By \eqref{eq:failed-P-lower} and
$\psi_r\ge1/4$ on $B_{r/2}$,
\[
 u^t(x+X)\ge m/22-C_{403}r^5-C_{406}r^{4+\alpha}
 \quad\text{for }X\in B_{r/2}.
\]
As $\alpha\le1$, we may take $c_4>22(C_{403}+C_{406})/c_6$.
\end{proof}

We next compare the polynomials $P=P_3+Q$ at two pairs in $\mathcal F$.
Restrict to a compact spatial ball and a set of pairs on which
the coefficients of these centred polynomials are uniformly bounded.
Let $p=(0,s)$ and $p'=(X',s')$ be two such pairs with $|X'|\le r$.
Use the notation $P',w',D',L'$ at $p'$, and let $\Pi_{L'}$ denote
orthogonal projection onto $L'$. Write $X'/r=Y+Z'e_6$ with $Y\in L$.
Put
\[
 J(X)=P(X'+rX)-P'(rX),\qquad
 e=r+r^{-4}\bigl(\|w\|_{L^\infty(B_{4r})}
                  +\|w'\|_{L^\infty(B_{4r})}\bigr).
\]

\begin{lemma}\label{lem:failed-compare}
For sufficiently small $r$ and $e\le1$ we have
\begin{equation}\label{eq:failed-J}
 \|J\|_{L^\infty(B_2)}\le C_{407}r^4e,\qquad
 |Z'|+\|\Pi_{L'}-\Pi_L\|\le C_{408}r,
\end{equation}
and
\begin{equation}\label{eq:failed-restriction}
 r^{-4}J(v)=D(Y+v)-D'(\Pi_{L'}v)+O(r)
 \quad\text{for }v\in L\cap B_1 .
\end{equation}
Consequently $\|\partial_YD\|_{L^\infty(L\cap B_1)}\le C_{409}e$.
If $D$ and $D'$ are fourth powers of nonzero linear forms, then
\begin{equation}\label{eq:failed-pure}
 \sup_{v\in S\cap B_1}|r^{-4}J(v)|\le C_{410}(e^4+r),
\end{equation}
where the constant in \eqref{eq:failed-pure} may also depend on $D$.
\end{lemma}
\begin{proof}
The polynomial $J$ is harmonic because both Laplacians equal one
before scaling. When $s'\ge s$, ordering gives $J\le r^4e$ in $B_3$
and $J(0)=P(X')\ge-C_{403}r^5$. For $s'\le s$ we have
$J\ge-r^4e$ there and $J(-X'/r)=-P'(-X')\le C_{411}r^5$.
Harnack's inequality applied to $r^4e-J$ or $r^4e+J$ yields the
first estimate in \eqref{eq:failed-J}. By polynomial norm equivalence
the derivatives through order four obey the same bound on $B_2$.
The Hessian comparison at $X=0$, after division by $r^2$, gives
$\|\Pi_{L'}-\Pi_L\|\le C_{412}r$. The gradient comparison there
gives $|\nabla P(X')|\le C_{413}r^3e$. Since
$\partial_zP(X')=rZ'+O(r^2)$, this proves \eqref{eq:failed-J}.

For $v\in L\cap B_1$, put
$X_v=r(Y+v)+a(r(Y+v))e_6$ and $\Xi_v=(X_v-X')/r$.
By \eqref{eq:failed-J}, $\Xi_v=v+O(r)$ and the normal component
of $X_v-X'$ relative to $L'$ is $O(r^2)$.
By \eqref{eq:failed-square}, $|\nabla P(X_v)|\le C_{414}r^3$.
The derivative bound on $J$ gives
$|\nabla P'(X_v-X')|\le C_{415}r^3$. Applying
\eqref{eq:failed-square} at $p'$ shows that the square in the
expansion of $P'(X_v-X')$ is $O(r^6)$. At $p$ that square is zero.
Thus
\[
 r^{-4}J(\Xi_v)=D(Y+v)-D'(\Pi_{L'}v)+O(r).
\]
Replacing $\Xi_v$ by $v$ costs $O(re)$ by the derivative bound.
This proves \eqref{eq:failed-restriction}. Its degree-three and
degree-four coefficients in $v$ now give
\[
 \|\partial_YD\|_{L^\infty(L\cap B_1)}
 +\|D-D'\circ\Pi_{L'}\|_{L^\infty(L\cap B_1)}
 \le C_{416}e .
\]
Suppose $D=l^4$ and $D'=(l')^4$. Choose a unit $v_0\in L$ with
$l(v_0)>0$ and choose the sign of $l'$ so that
$l'(\Pi_{L'}v_0)\ge0$. Evaluating the degree-four estimate and its
gradient at $v_0$ gives
$\|l-l'\circ\Pi_{L'}\|_{L^*}\le C_{417}e$ for small $e$.
Here $L^*$ is the space of linear forms on $L$ with the operator norm.
Also $\partial_YD=4l(Y)l^3$, so $|l(Y)|\le C_{418}e$.
On $S=\ker l$ both quartics on the right-hand side of
\eqref{eq:failed-restriction} are therefore bounded by $C_{419}e^4$.
Increasing the constant for $e$ bounded away from zero proves
\eqref{eq:failed-pure}.
\end{proof}

We now consider the pairs with $\dim S=4$. Fix a dyadic radius
$r_0>0$ inside the centred domain, and put $r_j=2^{-j}r_0$ for
integers $j\ge0$. Define
\[
 d_j=\int_{K\cap(B_{r_j}\setminus B_{r_{j+1}})}|\xi|^{-8}\,d\xi,
 \qquad F_j=\sum_{i\ge j}d_i,\qquad
 E_j=r_j+\sum_{0\le i<j}2^{i-j}d_i .
\]
By Lemma~\ref{lem:failed-jet}, both $E_j$ and $F_j$ tend to zero.
Let $\mathcal H_4$ be the space of homogeneous harmonic quartics
with its spherical $L^2$ inner product and put
$\mathcal V_4(S)=\{H\in\mathcal H_4:H|_S=0\}$.

\begin{lemma}\label{lem:failed-dyadic}
At a pair with $\dim S=4$, one of the following assertions holds.
\begin{enumerate}
\item There exists $\alpha\in(0,1)$ such that
$\|w\|_{L^\infty(B_r)}=O(r^{4+\alpha})$ as $r\downarrow0$.
\item For all sufficiently large $j$ we have $F_j>0$,
$E_j/F_j\to0$ and $F_{j+1}/F_j\to1$. There are quartics
$q_j\in\mathcal H_4$ for which
\begin{equation}\label{eq:failed-rescaling}
 \left\|\frac{w(r_j\,\cdot)}{r_j^4F_j}-q_j\right\|_{L^1(B_8)}
 \to0,\qquad
 \sup_j\|q_j\|_{L^2(\mathbb S^5)}<\infty .
\end{equation}
Every limit of these polynomials belongs to
$\mathcal V_4(S)^\perp\setminus\{0\}$.
\end{enumerate}
\end{lemma}
\begin{proof}
Use $\Gamma$ and $T_{k,\xi}$ from \eqref{eq:quartic-truncation}
and its preceding definitions. Set
\[
 B_j=-\int_{K\cap B_{r_j}}T_{4,\xi}\,d\xi,\qquad
 C_j^*=\sum_{i\ge j}2^{j-i}d_i .
\]
For $j\ge1$ we claim that
\begin{equation}\label{eq:failed-potential}
 \fint_{B_{r_j}}|w-B_j|\le C_{420}r_j^4(E_j+C_j^*),
 \qquad \|B_j\|_{L^2(\mathbb S^5)}\le C_{421}F_j .
\end{equation}
Write $V(X)=\int_{K\cap B_{r_0}}\Gamma(X-\xi)\,d\xi$.
Since $-\Delta w=\ind_K$, the function $w-V$ is harmonic in
$B_{r_0}$. Let $P_*$ be the sum of its Taylor polynomial through
degree four and the integrals of $T_{k,\xi}$ over $K\cap B_{r_0}$
for $0\le k\le4$.
By the finite moment and the argument of \eqref{eq:quartic-small-error},
$\fint_{B_r}|w-P_*|=o(r^4)$. Since $w=o(r^4)$, we have
$\fint_{B_r}|P_*|=o(r^4)$. A lowest nonzero homogeneous term of
degree $m\le4$ would give a strictly positive limit for
$r^{-m}\fint_{B_r}|P_*|$. Thus $P_*=0$.

Write $r=r_j$. In the region $|\xi|<r$, keep the negative
quartic Taylor term $B_j$. The terms of degree $k\le3$ on the
$i$-th annulus for $i\ge j$ have absolute integral at most
$C_{422}r^4\,2^{(j-i)(4-k)}d_i$. The averaged potential of this
annulus is bounded by $C_{423}r^{-4}r_i^8d_i$.
On the annulus $r\le|\xi|<2r$, the averaged potential and the
Taylor terms through degree four together cost at most
$C_{424}r^4d_{j-1}$. For $i\le j-2$ the Taylor remainder contributes
at most $C_{425}r^5r_i^{-1}d_i$. The smooth harmonic remainder
contributes $O(r^5)$. Summation gives the first assertion of
\eqref{eq:failed-potential}, and the second follows from
$\|T_{4,\xi}\|_{L^2(\mathbb S^5)}\le C_{426}|\xi|^{-8}$.

The identities
\[
 F_{j+1}=F_j-d_j,\qquad E_{j+1}=(E_j+d_j)/2
\]
imply $F_{j+1}+E_{j+1}\ge(F_j+E_j)/2$.
For $j\ge4$, use \eqref{eq:failed-potential} at $8r_j=r_{j-3}$.
Since $C_{j-3}^*\le F_{j-3}$ and
$F_{j-3}+E_{j-3}\le8(F_j+E_j)$, the mean-value inequality for
$w_-$ and $(w-C_{403}(8r_j)^5)_+$ in $B_{8r_j}$ gives
\begin{equation}\label{eq:failed-sup}
 \|w\|_{L^\infty(B_{4r_j})}\le C_{427}r_j^4(F_j+E_j).
\end{equation}
Since the contact directions approach $S$, we can take
$\delta_j\downarrow0$ with
$\operatorname{dist}(\xi,S)\le\delta_jr_j$ for
$\xi\in K\cap\overline B_{r_j}$. Applying the logarithmic cutoff
of Lemma~\ref{lem:capacity-volume} to this tube gives
$\operatorname{cap}_{B_{4r_j}}(K\cap\overline B_{r_j})=o(r_j^4)$.
Let $h_j$ solve $\Delta h_j=0$ in $B_{4r_j}$ with $h_j=w$ on
$\partial B_{4r_j}$. Then $W=w-h_j\in H^1_0(B_{4r_j})$ solves
$-\Delta W=\ind_K$ weakly in $B_{4r_j}$. By the maximum principle
and \eqref{eq:failed-sup}, $0\le W\le2C_{427}r_j^4(F_j+E_j)$. For
$E=K\cap\overline B_{r_j}$, Green reciprocity as in the proof of
Lemma~\ref{lem:capacity-volume} gives
\[
 |E|\le\|W\|_{L^\infty(B_{4r_j})}\operatorname{cap}_{B_{4r_j}}(E)
 =o\bigl(r_j^8(F_j+E_j)\bigr).
\]
Consequently,
\begin{equation}\label{eq:failed-small-d}
 d_j\le 2^8r_j^{-8}|K\cap B_{r_j}|=o(F_j+E_j).
\end{equation}

For large $j$ we have $d_j\le(F_j+E_j)/10$. If $F_j<E_j$ for all
such $j$, then $E_{j+1}=(E_j+d_j)/2\le3E_j/5$.
Since $3/5<2^{-1/2}$, we have $E_j=O(r_j^{1/2})$.
Applying \eqref{eq:failed-sup} with $r_{j+1}<r\le r_j$ gives
$\|w\|_{L^\infty(B_r)}=O(r^{4+1/2})$, which proves (i).
If $F_j\ge E_j$ at one such index, then
$F_{j+1}\ge4F_j/5$ and $E_{j+1}\le3F_j/5$. Thus $F_i\ge E_i$
for every $i\ge j$. By \eqref{eq:failed-small-d}, $d_j/F_j\to0$
and $F_{j+1}/F_j\to1$. Taking an upper limit in
\[
 \frac{E_{j+1}}{F_{j+1}}
 =\frac{E_j/F_j+d_j/F_j}{2(1-d_j/F_j)}
\]
gives $\ell_*\le \ell_*/2$ for $\ell_*=\limsup_{j\to\infty}E_j/F_j\in[0,1]$.
Thus $E_j/F_j\to0$.
Moreover $C_j^*/F_j\to0$, since it is bounded by
$2\sup_{i\ge j}(d_i/F_i)$.

Assume now that $F_j\ge E_j$ for all sufficiently large $j$.
Set $q_j=B_j/F_j$. By
\eqref{eq:failed-potential} applied at $8r_j$ and
$\|B_{j-3}-B_j\|\le C_{421}(F_{j-3}-F_j)=o(F_j)$ we obtain
\eqref{eq:failed-rescaling}. For $H\in\mathcal H_4$ the reproducing
identity \eqref{eq:quartic-reproducing} gives
\[
 \langle q_j,H\rangle
 =-\frac1{12F_j}\int_{K\cap B_{r_j}}
       H(\xi/|\xi|)|\xi|^{-8}\,d\xi .
\]
Since the contact directions approach $S$ and $F_j$ is the total
mass of the weight $|\xi|^{-8}$ on $K\cap B_{r_j}$, the right-hand
side tends to zero for $H\in\mathcal V_4(S)$. For $H=\Psi$ from
Lemma~\ref{lem:failed-jet} it tends to $-1/12$, since $\Psi=1$
on the unit sphere of $S$. Thus every limit $q$ of the $q_j$
lies in $\mathcal V_4(S)^\perp$ and satisfies
$\langle q,\Psi\rangle=-1/12$, so $q\ne0$.
\end{proof}

The following consequence of \cite[Proposition 7.3]{FRS20}
will permit passage to nearby centres without a uniform rate of
convergence. Let $E\subset\mathbb R^6$ and let $f$ map $E$ into
a separable metric space $(Y_0,d)$. Suppose that at each $x\in E$,
whenever $r_i\downarrow0$ are dyadic radii and
$x_{i,a}\in E\cap B_{r_i}(x)$ satisfy
\[
 f(x_{i,a})\to f(x),\qquad
 (x_{i,a}-x)/r_i\to v_a\quad\text{for }a=1,\ldots,4,
\]
the four vectors $v_a$ are linearly dependent. Then
$\dim_{\HH} E\le3$. Indeed, for each $\varepsilon>0$ and $x\in E$
there is $\rho>0$ such that
$E\cap B_r(x)\cap\{x':d(f(x'),f(x))<\rho\}$ lies within
$\varepsilon r$ of a three-plane through $x$ whenever $0<r<\rho$.
Otherwise, for some $\rho_i\downarrow0$ there are radii $0<r_i<\rho_i$
at which no such three-plane exists. At each radius choose four points
$x_{i,a}\in E\cap B_{r_i}(x)$ with $d(f(x_{i,a}),f(x))<\rho_i$,
each displacement at distance at least $\varepsilon r_i$ from the
span of its predecessors. Increase $r_i$ to the next dyadic radius.
The normalized displacements then have successive distances at least
$\varepsilon/2$ from the preceding spans. A common subsequence gives
four independent limiting vectors.
For each positive integer $k$, cover $Y_0$ by countably many sets
of diameter less than $1/k$. Restrict to points with $\rho>1/k$
whose images lie in one of these sets. On each resulting
piece, every ball of radius $r<1/k$ centred in the piece meets it
within $\varepsilon r$ of a three-plane. A maximal
$4\varepsilon r$-separated subset of this intersection contains
at most $C_{428}\varepsilon^{-3}$ points by projection onto the
plane. The balls of radius $4\varepsilon r$ about these points cover
the intersection. Iteration gives zero $\beta$-dimensional Hausdorff
measure for any prescribed $\beta>3$ on choosing $\varepsilon$ so
that $C_{428}\varepsilon^{-3}(4\varepsilon)^\beta<1$.

\begin{proposition}\label{prop:failed-four}
The set of parameters $\pi_t(\mathcal F)$ has Lebesgue measure zero.
\end{proposition}
\begin{proof}
Restrict the spatial centres and parameters to compact subsets of
$B_1$ and $I$, respectively. On each piece fix a common dyadic radius
$r_0$ small enough that $B_{4r_0}(x)\subset B_1$ at every centre $x$.
Use $r_j=2^{-j}r_0$ at all these centres.
The uniqueness of the singular parameter at a spatial point permits
us to assign to each spatial point the data of its pair. Let
$c_0$ be the space of real sequences tending to zero with the
supremum norm. This space is separable, since finitely supported
rational sequences are dense. If $a^{(i)}\to a$ in $c_0$ and
$j_i\to\infty$, then
$|a^{(i)}_{j_i}|\le\|a^{(i)}-a\|_\infty+|a_{j_i}|\to0$.

First restrict to pairs with $\dim S\le3$. Let $f$ consist of
the coefficients of $P$ and the sequence
$(r_j^{-4}\|w\|_{L^\infty(B_{4r_j})})_{j\ge0}$ in $c_0$.
For every sequence in the preceding dimension criterion the
numbers $e$ in Lemma~\ref{lem:failed-compare}
tend to zero. By \eqref{eq:failed-J} and \eqref{eq:failed-restriction},
each limiting displacement $v_a$ belongs to $L$ and satisfies
$\partial_{v_a}D\equiv0$ on $L$. As $\dim S\le3$, the four
vectors in $S$ are dependent. The criterion therefore gives
Hausdorff dimension at most three for the spatial projection.

For $\dim S=4$, the pairs with $w=O(r^{4+\alpha})$ for some
$\alpha>0$ in Lemma~\ref{lem:failed-dyadic}(i) have spatial
dimension at most four by \cite[Theorem 7.9]{FZ25}, since they
lie outside $\mathcal T_\infty$. For the pairs in alternative (ii),
fix one ambient orthonormal basis to express the centred polynomial
coefficients and the orthogonal projections. At each such pair
define $f$ by the coefficients of $P$, the orthogonal projection
onto $S$, and the following sequences in $c_0$, where $b$ ranges
over the positive integers.
\[
 F_j,\quad \frac{r_j}{F_j},\quad
 \left\|\frac{w(r_j\,\cdot)}{r_j^4 F_j}-q_j\right\|_{L^1(B_{2^b})},
 \quad\|\Pi_{\mathcal V_4(S)}q_j\|,\quad
 \langle q_j,\Psi\rangle+\tfrac1{12}.
\]
For each fixed $b$, set the approximation error in the third
sequence to zero at the finitely many indices $j$ for which
$B_{2^br_j}$ extends beyond the centred domain. Keep the indices
of all subsequent entries unchanged. Since $F_j$ is nonincreasing
and eventually positive by Lemma~\ref{lem:failed-dyadic}, every
$F_j$ is positive. Also $r_j/F_j\le E_j/F_j\to0$.
The approximation error on $B_{2^b}$ tends to zero by the proof
of Lemma~\ref{lem:failed-dyadic}, with $j-b$ in place of $j-3$
for fixed $b$. The two sequences involving the projection and the
pairing tend to zero by the last part of that proof.
The countable product of the resulting separable metric spaces
is separable and metrizable in the product topology.
Here $\Pi_{\mathcal V_4(S)}$ is spherical orthogonal
projection and the norm is the spherical $L^2$ norm.
For moving centres the spaces $\mathcal V_4(S)$ vary continuously
with $S$, by the action of orthogonal transformations close to
the identity. Also $\Psi$ depends continuously on the normal
projection determined by the quadratic part of $P$.

Fix a base pair $p$ and four sequences as in the criterion, using
$r=r_{j_i}$. Pass to a common subsequence on which the base quartics
$q_{j_i}$ converge to $q$. We consider one of the four sequences,
writing $p_i=(X_i,s_i)$ for its pairs in coordinates centred at $p$,
and $Y_*=\lim_i X_i/r$. Use primes for the data at $p_i$,
and abbreviate $F=F_{j_i}$ and $F'=F'_{j_i}$.
The quartics $q'_{j_i}$ have uniformly bounded coefficients by
the kernel bound used in \eqref{eq:failed-potential}.
Thus after extraction $q'_{j_i}\to q'$.
By convergence of the data $f$, both $q$ and $q'$ are nonzero and
orthogonal to $\mathcal V_4(S)$, and the corresponding scaled
remainders converge in $L^1_{\mathrm{loc}}(\mathbb R^6)$ to $q$ and $q'$.
In particular the normalized $L^1(B_8)$ norms are bounded.
Since the polynomial coefficients are bounded, the constant in
\eqref{eq:failed-P-lower} is uniform for the moving centres.
Applying the mean-value inequality on $B_{8r}$ to the subharmonic
truncations used in \eqref{eq:failed-sup} therefore bounds $e$
by $C_{429}(F+F'+r)$. Consequently $e\to0$ and $Y_*\in S$ by
Lemma~\ref{lem:failed-compare}.

Put $m_i=\max\{F,F'\}$. Since $r/m_i\to0$, equations
\eqref{eq:failed-J} and \eqref{eq:failed-pure} show that, on a
subsequence,
\[
 \frac{F}{m_i}\to a_0,\quad
 \frac{F'}{m_i}\to a_1,\quad
 \frac{J}{r^4m_i}\to J_*,\qquad J_*|_S=0,
\]
where convergence of polynomials is coefficientwise and
$\max\{a_0,a_1\}=1$. In the coordinates centred at $p=(0,s)$,
the quotient $[u^{s_i}(X_i+rX)-u^s(X_i+rX)]/(r^4m_i)$
converges in $L^1_{\mathrm{loc}}(\mathbb R^6)$ to
\[
 a_1q'(X)-a_0q(Y_*+X)-J_*(X).
\]
Pass to a subsequence on which either $s_i\ge s$ for all $i$ or
$s_i\le s$ for all $i$. By monotonicity, the limit has one sign
on $\mathbb R^6$. It is harmonic and therefore constant by
Liouville's theorem.

The degree-four part of $J_*$ belongs to $\mathcal V_4(S)$, so
orthogonal projection of the degree-four identity gives
$a_1q'=a_0q$. Nonvanishing and the normalization imply $a_0,a_1>0$.
Restriction to $S$ now shows that $q(Y_*+\cdot)-q$ is constant
on $S$. Its cubic part gives $\partial_{Y_*}(q|_S)=0$.
Since $q\in\mathcal V_4(S)^\perp\setminus\{0\}$, the restriction
$q|_S$ is a nonzero homogeneous quartic. The subspace of $S$ on which
its directional derivative vanishes identically has dimension at
most three. All four limiting displacements lie in this subspace
for the same base polynomial $q$. This proves the spatial bound
three by the criterion.

For pairs with $\dim S\le3$ and for those with $\dim S=4$ satisfying
alternative (ii) of Lemma~\ref{lem:failed-dyadic}, the spatial
projection has dimension at most three. Apply
Lemma~\ref{lem:failed-cone} with $\alpha=0$ and $\eta=1/2$.
For pairs with $\dim S=4$ satisfying alternative (i) of
Lemma~\ref{lem:failed-dyadic}, choose a rational $\alpha\in(0,1)$
such that $w=O(r^{4+\alpha})$ and take $\eta=\alpha/2$.
Partition by the exponent and by bounds on the constants and radii.
If $\rho_*>0$ is the common lower bound for $\rho_1$, subdivide
further into pieces of spatial diameter less than $\rho_*/3$.
For $(x,s),(x',t)$ on one piece with $s<t$, take $r=3|x'-x|$.
Since $x'\in B_{r/2}(x)$ and $u^t(x')=0$, Lemma~\ref{lem:failed-cone}
gives $t-s\le c_4r^{4+\alpha-\eta}$. On the pieces of spatial dimension at
most three treated with $\alpha=0$, the parameter exponent $7/2$
gives a parameter image of Hausdorff dimension at most $3/(7/2)=6/7$.
On the pieces treated with $\alpha>0$, the spatial dimension bound
four and the parameter exponent $4+\alpha/2$ give the upper bound
$4/(4+\alpha/2)<1$ for the dimension of the parameter image.
The countable union of these images has Lebesgue measure zero.
\end{proof}

\begin{proposition}\label{prop:rank-one-R4}
One has $\mathcal R_4=\{p\in\mathcal T_3:\lambda_3(p)\ge4\}$
and $\LL^1(\pi_t\mathcal R_4)=0$.
\end{proposition}
\begin{proof}
Fix $p=(x,s)\in\mathcal R_4$ and put $u(X)=u^s(x+X)$,
$K=\{u=0\}$ and $w=u-p_2-q$, with $p_2=P_p$ and $q$ as in
\eqref{eq:R4}. By \eqref{eq:obstacle} and $\Delta(p_2+q)=1$,
we have $-\Delta w=\ind_K$ in $B_1-x$. Testing against a smooth
cutoff supported in $B_{2r}$, equal to one in $B_r$ and with second derivatives bounded
by $C_{481}r^{-2}$, gives $|K\cap B_r|\le C_{482}r^8$.
Testing next against $w$ times the square of this cutoff yields,
for all sufficiently small $r>0$,
\[
 \int_{B_r}|\nabla w|^2
 \le C_{483}r^{-2}\int_{B_{2r}}w^2+
       C_{484}|K\cap B_{2r}|\sup_{B_{2r}}|w|
 \le C_{485}r^{12}.
\]
Thus $r^{-3}w(r\,\cdot)$ tends to zero locally uniformly and in
$H^1_{\rm loc}$, so $p\in\mathcal T_3$. By \eqref{eq:odd-square},
$u-P_3=O(|X|^4)$. If $\lambda_3<4$, take $0<\delta<4-\lambda_3$.
Then $h_{u-P_3}(r)=O(r^4)=o(r^{\lambda_3+\delta})$, contrary to
\eqref{eq:odd-low-growth}. Conversely, \eqref{eq:odd-growth} with $b=4$ and
\eqref{eq:odd-square} imply \eqref{eq:R4} whenever $\lambda_3\ge4$
on $\mathcal T_3$. Thus $\mathcal R_4\subset\mathcal T_4\cup\mathcal F$.
We proved $\LL^1(\pi_t\mathcal T_4)=0$ above, and
Proposition~\ref{prop:failed-four} gives $\LL^1(\pi_t\mathcal F)=0$.
\end{proof}

\section{Rank-one points with a nonharmonic cubic limit}

Following \cite[Sections 3.4--3.5]{Kim26}, we integrate against the
normal coordinate and subtract harmonic Taylor polynomials.
For the four-dimensional part of the spatial projection, we also
estimate $u$ on two smooth graphs whose distance from the tangent
plane is of quadratic order or smaller.

\subsection{The first remainder at a nonharmonic cubic}

Fix $(\bar x,\bar t)\in\mathcal N$ and write
$u(X)=u^{\bar t}(\bar x+X)$ in orthonormal coordinates
$X=(y,z)\in\R^5\times\R$ in which $p_2=z^2/2$. Thus $u\ge0$ and
$\Delta u=\ind_{\{u>0\}}$ in distributions in $B_1-\bar x$.
Put $L=\{z=0\}$, $K=\{X\in B_1-\bar x:u(X)=0\}$ and $G_0(y)=u(y,0)$.
For each symmetric $5\times5$ matrix $B$ put
\[
 H_B(y,z)=-|z|\left(y^{\mathsf T}By-\frac{\tr B}{3}z^2\right).
\]
Thus $H_B$ is harmonic in each open half-space, with distributional
Laplacian $-2y^{\mathsf T}By\,\mathcal H^5\lfloor L$.
By \cite[Lemma 5.2 and Proposition 5.4]{FRS20}, there are a
nonzero positive semidefinite matrix $A$ and a harmonic homogeneous
cubic $p$ odd in $z$ such that, on writing
\[
 R=u-p_2-p-H_A,\qquad F(r)=r^{-3}\sup_{B_r}|R|,
\]
we have $F(r)\to0$ as $r\downarrow0$. Equivalently,
$r^{-3}(u-p_2)(r\,\cdot)\to p+H_A$ locally uniformly in $\R^6$
as $r\downarrow0$, by \cite[Lemmas 3.6 and 3.8]{FRS20}.
By \cite[Proposition 3.10]{FRS20},
\begin{equation}\label{eq:nonh-slab}
 K\cap B_r\subset\{|z|\le C_{501}r^2\},\qquad
 |R|\le C_{502}r^4\quad\text{on } K\cap B_r
\end{equation}
for all sufficiently small $r$. In particular, both
$(R-C_{502}r^4)_+$ and $(-R-C_{502}r^4)_+$ are subharmonic
in $B_r$. Indeed,
\[
 \Delta R=-\mathbf1_K+2y^{\mathsf T}Ay\,\mathcal H^5\lfloor L .
\]
By \eqref{eq:nonh-slab}, $\{R>C_{502}r^4\}\cap B_r$ is disjoint
from $K$, so $\Delta R\ge0$ there. Since $R(y,0)=G_0(y)\ge0$,
$\{-R>C_{502}r^4\}$ is disjoint from $L$, so $\Delta(-R)\ge0$
there. Extending each positive truncation by zero gives the claimed
subharmonicity.

We estimate $G_0$ along a sequence of points where the quadratic
form $y^{\mathsf T}By$ is positive in the limit. The threshold
index may depend on $B$ and $Y$, whereas $C_{503}$ depends only
on $p$ and $A$.
\begin{lemma}\label{lem:nonh-trace-test}
Let $A_0=0$ or $A_0=A$, and let $B$ be symmetric.
Suppose that $r_i\downarrow0$, $0<\theta_i\le1$, $Y_i\to Y$ in
$\overline{B_1^5}$, $Y^{\mathsf T}BY>0$, and
\[
 \left\|r_i^{-2}u(r_i\,\cdot)-p_2-r_i(p+H_{A_0}+\theta_i H_B)
      \right\|_{L^\infty(B_2)}=o(r_i\theta_i).
\]
Then $G_0(r_iY_i)\le C_{503}r_i^4$ for all sufficiently large $i$,
where $C_{503}$ depends only on $p$ and $A$.
\end{lemma}
\begin{proof}
Choose $0<b<1/2$ and $c>0$ such that
$H_B(y,z)\le-c|z|$ on $B_b((Y_i,0))$ for all large $i$.
Here we used the formula for $H_B$, the convergence $Y_i\to Y$
and the strict inequality $Y^{\mathsf T}BY>0$. Choose $\kappa>0$
so small that $6\kappa b<c$. On $\partial B_b((Y_i,0))$ we have
\[
 \kappa(|y-Y_i|^2-5z^2)-H_B(y,z)
 \ge\kappa b^2-6\kappa z^2+c|z|\ge\kappa b^2 .
\]
Consequently
\[
 P_i=p_2+r_i(p+H_{A_0})+
        \kappa r_i\theta_i(|y-Y_i|^2-5z^2)+C_{503}r_i^2
\]
dominates $r_i^{-2}u(r_i\,\cdot)$ on the spherical boundary for
large $i$. For large $i$ we have $5\kappa r_i\theta_i\le1/4$. Since
$|p+H_{A_0}|\le C_{504}|z|$ on $B_2$, completion of the square
then gives $P_i\ge0$ throughout the ball with $C_{503}$ depending
only on $p$ and $A$.
Set $u_i(X)=r_i^{-2}u(r_iX)$. Since $A_0$ is positive semidefinite,
$\Delta P_i\le1$ in distributions. In $B_b((Y_i,0))\cap\{u_i>0\}$
we have $\Delta u_i=1$, so $u_i-P_i$ is subharmonic there.
On the spherical boundary $u_i\le P_i$ by construction, and
where $u_i=0$ we have $P_i\ge0$. Hence $u_i\le P_i$ throughout
the ball. Evaluation at $(Y_i,0)$ proves the estimate.
\end{proof}

Equip the space of symmetric matrices with the inner product
$\langle B,C\rangle_* =\int_{\mathbb S^5}H_B H_C$, and denote
its norm by $|\cdot|_*$. Indeed, $H_B$ determines the quadratic
form $y^{\mathsf T}By=-\partial_zH_B(y,0+)$, which determines the
symmetric matrix $B$. Define the matrix $M(r)$ and the scalar $D(r)$ by
\[
 \begin{aligned}
 \langle M(r),B\rangle_*
   &=r^{-3}\int_{\mathbb S^5} R(r\theta)H_B(\theta)\,dS_\theta,\\
 D(r)&=2\int_0^r s^{-11}\int_{B_s^5}G_0(y)|y|^2\,dy\,ds .
 \end{aligned}
\]
We initially allow $D(r)=+\infty$ and prove its finiteness below.
For each fixed symmetric $B$, Green's identity gives
\begin{equation}\label{eq:nonh-moment}
 \frac{d}{dr}\langle M(r),B\rangle_*
 =2r^{-11}\int_{B_r^5}G_0(y)y^{\mathsf T}By\,dy
      -r^{-11}\int_{K\cap B_r}H_B(X)\,dX .
\end{equation}
One may apply Green's identity in the two half-balls and add.
The boundary contribution of $\Delta R$ on $L$ vanishes because
$H_B|_L=0$. By \eqref{eq:nonh-slab}, $|K\cap B_r|\le C_{505}r^7$
and $|H_B|\le C_{506}|B|_*r^4$ there. Hence
$r^{-11}\big|\int_{K\cap B_r}H_B\big|\le C_{507}|B|_*$.
Take $B=I_5$ in \eqref{eq:nonh-moment} and integrate from $a$ to
$r$, where $0<a<r$. As $a\downarrow0$, $M(a)\to0$ and the integral
of the nonnegative term increases to $D(r)$. This proves that
$D(r)$ is finite. We obtain
\begin{equation}\label{eq:nonh-controls}
 D(r)\le C_{508}(|M(r)|_*+r),\qquad
 |M(r)|_*\le C_{509}(D(r)+r),\qquad
 |M(r)|_*\le C_{510} F(r).
\end{equation}
To bound $|M(r)|_*$ in terms of $D(r)$, integrate \eqref{eq:nonh-moment}
and use $|y^{\mathsf T}By|\le C_{511}|B|_*|y|^2$, then take the
supremum over $|B|_*=1$. Cauchy--Schwarz in the definition of $M(r)$
gives $|M(r)|_*\le C_{510}F(r)$.
Let $Q$ be a homogeneous harmonic cubic odd in $z$. In Green's
identity the terms on $L$ vanish since $Q|_L=0$ and $\Delta Q=0$.
Moreover, $Q=O(r^4)$ on $K\cap B_r$ by \eqref{eq:nonh-slab}.
Thus $r^{-11}\big|\int_{K\cap B_r}Q\big|=O(1)$. Since $F(r)\to0$,
integration of the moment derivative from zero gives
\begin{equation}\label{eq:nonh-odd}
 \left|r^{-3}\int_{\mathbb S^5}R(r\theta)Q(\theta)\,dS_\theta\right|
 \le C_{512}(Q) r .
\end{equation}

\begin{lemma}\label{lem:nonh-compactness}
Let $0<\beta<1$. Suppose $r_i\downarrow0$, $r_i/F(r_i)\to0$, and,
for fixed $r_0,C_{513}>0$,
\[
 F(s)\le C_{513}F(r_i)\max\{1,(s/r_i)^\beta\}
 \quad\text{for }0<s<r_0.
\]
After passing to a subsequence there is a symmetric matrix $B$ with
$\sup_{B_1}|H_B|=1$ such that
\[
 \frac{R(r_i\,\cdot)}{r_i^3 F(r_i)}\to H_B
 \quad\text{locally uniformly in }\mathbb R^6,\qquad
 \frac{M(r_i)}{F(r_i)}\to B.
\]
\end{lemma}
\begin{proof}
Write $v_i=R(r_i\,\cdot)/(r_i^3 F(r_i))$. On every fixed ball
$B_S$ these functions are bounded, and
$(\pm v_i-C_{502}S^4r_i/F(r_i))_+$ are nonnegative subharmonic
functions for large $i$. Testing the subharmonic inequality with
the product of the truncation and a squared cutoff gives uniform
interior $H^1$ bounds for the truncations. With
$\varepsilon_i=C_{502}S^4r_i/F(r_i)$, we have
$|v_i-(v_i-\varepsilon_i)_++(-v_i-\varepsilon_i)_+|\le\varepsilon_i$
in $B_S$. By weak $H^1$ compactness of the
truncated differences and local strong $L^2$ compactness, a diagonal
subsequence of $v_i$ converges in $L^2_{\rm loc}$ to some
$v\in H^1_{\rm loc}$. By \eqref{eq:nonh-slab}, every compact
subset of $\R^6\setminus L$ has a neighbourhood disjoint from
$r_i^{-1}K$ for all sufficiently large $i$. There $\Delta v_i=0$
by the equation for $R$. Interior estimates give smooth convergence
off $L$ and harmonicity of $v$ in both open half-spaces.

We show that $v|_L=0$. For fixed $y$ with $y^{\mathsf T}Ay>0$,
apply Lemma~\ref{lem:nonh-trace-test}
at radii $S r_i$ with $S>|y|+1$, $Y_i=y/S$, $A_0=0$,
$\theta_i=1$ and $B=A$. This gives
$G_0(r_i y)\le C_{503}S^4r_i^4$. Thus $v_i(y,0)\to0$
for almost every $y\in\mathbb R^5$, since $\ker A$ has measure zero.
On any compact disk in $L$, the traces of
$(v_i-\varepsilon_i)_+-(-v_i-\varepsilon_i)_+$ converge weakly
in $L^2$ to the trace of $v$ by the interior $H^1$ bounds.
They converge strongly to zero in $L^2$ by dominated convergence,
since $\varepsilon_i\to0$ and the $v_i$ are locally uniformly
bounded. Thus $v|_L=0$.

The odd reflection of the restriction of $v$ to either half-space
is consequently an entire harmonic function. By the growth assumption,
\[
 \sup_{B_S}|v|\le C_{513}S^3\max\{1,S^\beta\}
 \quad\text{for }S>0.
\]
Since $3+\beta<4$, the interior estimates for fourth derivatives
on expanding balls imply that each reflection is a polynomial of
degree at most three. The bound $O(S^3)$ at zero eliminates all
lower degrees.
Consequently the even part of $v$ is $H_B$ for a symmetric matrix
$B$, and its odd part is a harmonic homogeneous cubic.
The convergence is locally uniform also across $L$. Indeed, near
a fixed compact disk of $L$ the absolute value of $v$ is at most a
constant times $|z|$. For fixed small $b>0$, take balls of radius
$b$ centred within distance $b$ of the disk. All lie in a fixed
ball $B_S$. On each of them the mean of $|v_i-v|$ is at most
$|B_b|^{-1/2}\|v_i-v\|_{L^2(B_S)}$, which tends to zero uniformly
in the centre. Since $|z|\le2b$ there, the submean inequality
for both truncations bounds the upper limit of $|v_i|$ at these
centres by $C_{514}b$. Letting $b\downarrow0$ and using smooth
convergence away from $L$
gives local uniform convergence on $\R^6$. By \eqref{eq:nonh-odd}
and $r_i/F(r_i)\to0$, the odd part of $v$ vanishes. Hence $v=H_B$,
and $\sup_{B_1}|H_B|=1$ by the normalization of $v_i$.
Testing the convergence on $\mathbb S^5$ against $H_{B'}$ for each
symmetric matrix $B'$ gives $M(r_i)/F(r_i)\to B$.
\end{proof}

\begin{proposition}\label{prop:nonh-initial}
For every $0<\beta<1$ there exist $C_{515},r_0>0$ such that
\[
 \sup_{B_r}|u-p_2-p-H_A|\le C_{515} r^{3+\beta}
 \quad\text{for }0<r<r_0 .
\]
\end{proposition}
\begin{proof}
Suppose that $F(r)/r^\beta$ is unbounded as $r\downarrow0$.
Choose $s_i\downarrow0$ so that $F(s_i)/s_i^\beta\to\infty$ and
this quotient is maximal on $[s_i,r_0]$. Such scales are obtained
by maximizing on closed intervals with left endpoints tending to
zero. Extend $F$ by $F(0)=0$ and choose $r_i\in(0,s_i]$ where
$F$ attains its maximum on $[0,s_i]$. Then
\[
 F(t)\le F(r_i)\max\{1,(t/r_i)^\beta\}
 \quad\text{for }0<t\le r_0,\qquad
 \frac{F(r_i)}{r_i^\beta}\to\infty .
\]
In particular, $r_i/F(r_i)=r_i^{1-\beta}/(F(r_i)/r_i^\beta)\to0$.
By Lemma~\ref{lem:nonh-compactness} and \eqref{eq:nonh-controls},
after passing to a subsequence we have
\begin{equation}\label{eq:nonh-size}
 c_1 F(r_i)\le |M(r_i)|_*\le C_{516}F(r_i),\qquad
 c_2 F(r_i)\le D(r_i)\le C_{517}F(r_i)
\end{equation}
with $c_1,c_2>0$.

Fix $0<\eta<1$ and choose $a_i\in(0,r_i)$ with
$D(a_i)=\eta D(r_i)$. This is possible by continuity and $D(0)=0$.
For $a_i\le t\le r_i$, monotonicity of $D$ and
\eqref{eq:nonh-controls} give
\begin{equation}\label{eq:nonh-comparability}
 c_3(\eta)F(r_i)\le |M(t)|_*\le C_{510}F(t)
               \le C_{510}F(r_i)
\end{equation}
for all sufficiently large $i$, since $r_i=o(F(r_i))$.
For $a_i\le t\le r_i$ put $\widehat M(t)=M(t)/|M(t)|_*$.
The denominator is positive by \eqref{eq:nonh-comparability}.
We claim that for each $\delta>0$ and $0<\sigma<1$, for all sufficiently large $i$,
\begin{equation}\label{eq:nonh-annular}
 G_0(y)\le C_{503}t^4
 \quad\text{if }a_i\le t\le r_i,\quad
 \sigma t\le|y|\le t,\quad y^{\mathsf T}\widehat M(t)y>\delta|y|^2.
\end{equation}
Otherwise choose $t_i,y_i$ violating \eqref{eq:nonh-annular}, with
$y_i/t_i\to Y$ along a subsequence. By \eqref{eq:nonh-comparability},
$F(t_i)\ge c_3(\eta)F(r_i)/C_{510}$. Since $t_i\le r_i$,
$t_i/F(t_i)\to0$ and
\[
 F(s)\le\frac{C_{510}}{c_3(\eta)}F(t_i)
 \max\{1,(s/t_i)^\beta\}\quad\text{for }0<s\le r_0.
\]
By Lemma~\ref{lem:nonh-compactness}, after a further extraction
$M(t_i)/F(t_i)\to B$ for some $B\ne0$ and
$R(t_i\,\cdot)/(t_i^3 F(t_i))\to H_B$ locally uniformly.
Thus $\widehat M(t_i)\to B/|B|_*$. Passing to the limit in the
quadratic form inequality gives $Y^{\mathsf T}BY\ge\delta|Y|^2|B|_*>0$
since $|Y|\ge\sigma$.
Lemma~\ref{lem:nonh-trace-test} at radii $t_i$, with $A_0=A$,
$\theta_i=F(t_i)$ and $Y_i=y_i/t_i$, gives $G_0(y_i)\le C_{503}t_i^4$.
This contradicts the choice of $y_i$ and proves \eqref{eq:nonh-annular}.

By \eqref{eq:nonh-comparability},
$\frac{d}{dt}|M(t)|_*=\langle M'(t),\widehat M(t)\rangle_*$
for almost every $t\in[a_i,r_i]$. Apply \eqref{eq:nonh-moment}
first to a fixed basis of symmetric matrices. On the resulting
common set of full measure we can take $\widehat M(t)$ as the
test matrix. On the annulus in \eqref{eq:nonh-annular}, the part
where $y^{\mathsf T}\widehat M(t)y\le\delta|y|^2$ contributes at
most $\delta D'(t)$ since $G_0\ge0$. The complementary part is
bounded by a constant by \eqref{eq:nonh-annular}. On $B_{\sigma t}^5$
we use $|y^{\mathsf T}\widehat M(t)y|\le C_{511}|y|^2$. Hence
\[
 \frac{d}{dt}|M(t)|_*\le
 \delta D'(t)+C_{511}\sigma^{11}D'(\sigma t)+C_{518}
 \quad\text{for a.e. }t\in[a_i,r_i].
\]
Since $\int_{a_i}^{r_i}\sigma^{11}D'(\sigma t)\,dt
\le\sigma^{10}D(r_i)$ and $D(a_i)=\eta D(r_i)$, integration
and \eqref{eq:nonh-controls} yield
\[
 |M(r_i)|_*\le
 (C_{509}\eta+\delta+C_{511}\sigma^{10})D(r_i)+C_{519}r_i .
\]
Choose $\eta,\delta,\sigma$ so that the coefficient of $D(r_i)$
is less than $c_1/(2C_{517})$. In view of \eqref{eq:nonh-size},
$c_1 F(r_i)\le |M(r_i)|_*\le c_1F(r_i)/2+C_{519}r_i$,
contrary to $r_i=o(F(r_i))$.
\end{proof}

\subsection{Approximation on the two sides of the tangent plane}

At the fixed singular pair use centred coordinates
$x=(y,z)\in\R^5\times\R$. For the matrix $A$ of the preceding
subsection put $g(y)=y^{\mathsf T}Ay$ and write
$H_g=H_A=-|z|g(y)+|z|^3\Delta_y g/6$. By
Proposition~\ref{prop:nonh-initial}, for any fixed $0<\delta<1$,
\begin{equation}\label{eq:branches-cubic}
 u(x)=\tfrac12 z^2+p(x)+H_g(x)+O(|x|^{3+\delta})
 \quad\text{as }x\to0,
\end{equation}
where $p$ is the homogeneous harmonic cubic odd in $z$ in the
expansion of $u$ at this pair. For each sign $\sigma\in\{1,-1\}$ let
\[
 p^\sigma(y,z)=p(y,z)+\sigma(-zg(y)+z^3\Delta_y g/6).
\]
For each $\sigma$ take $p_3=p^\sigma$ in the recursion
\eqref{eq:odd-square} and write $A^\sigma=A_3$, $P^\sigma=P_3$
for this choice.
Define
\begin{equation}\label{eq:branches-model}
 b_\sigma(x)=\sigma A^\sigma(x)-C_{601}|x|^4,\qquad
 U(x)=\tfrac12\sum_{\sigma=\pm1}(b_\sigma(x))_+^2,
 \qquad W=u-U.
\end{equation}
We choose $C_{601}$ so that $D_+=\{b_+>0\}$ and $D_-=\{b_->0\}$
are disjoint near zero. At a point of intersection we would have
$A^+>0>A^-$. Since $\partial_z A^\sigma(0)=1$ and
$A^\sigma(y,0)=O(|y|^2)$, for each sign the equation
$A^\sigma(y,z)=0$ has a unique root near zero for small $y$.
Both roots satisfy $|z|\le C_{602}|y|^2/2$. Thus any intersection
would lie in the strip $|z|\le C_{602}|y|^2$, where
\[
 A^\sigma(y,z)=z+\partial_zp(y,0)-\sigma g(y)+O(|y|^4).
\]
Indeed, $p^\sigma/z$ is even in $z$ and $zR_2=O(|y|^4)$
in this strip. Thus $b_++b_-\le-2g(y)$ there once $C_{601}$
dominates the two error constants. This excludes an intersection.
After fixing $C_{601}$ we shrink the neighbourhood of zero.
For each $\sigma$, the implicit function theorem now gives a smooth
graph $z=h_\sigma(y)$ satisfying $b_\sigma(y,h_\sigma(y))=0$ and
\begin{equation}\label{eq:branches-width}
 |h_\sigma(y)|\le C_{602}|y|^2,\qquad
 h_+(y)-h_-(y)\ge g(y).
\end{equation}
Indeed, $b_+(y,h_-(y))\le-2g(y)$, whereas $b_+(y,h_+(y))=0$.
Since $1/2\le\partial_z b_+\le2$, the mean value theorem gives
$h_+(y)-h_-(y)\ge g(y)$. Locally we have
$G=\{U=0\}=\{h_-(y)\le z\le h_+(y)\}$. The approximation $U$
in \eqref{eq:branches-model} is $C^{1,1}$ near zero.
By \eqref{eq:odd-square}, its Laplacian satisfies the first
relation below almost everywhere, and the second holds pointwise.
\begin{equation}\label{eq:branches-lap}
 \Delta U=\ind_{\{U>0\}}+O(|x|^3),\qquad
 |U-z^2/2-p-H_g|\le C_{603}|x|^4.
\end{equation}
For the bound on $|U-z^2/2-p-H_g|$, use the cubic expansion when
$|z|>C_{602}|y|^2$ and bound the terms separately when
$|z|\le C_{602}|y|^2$. By \eqref{eq:obstacle} and
\eqref{eq:branches-lap}, $\Delta W=\ind_{\{u>0\}}-\ind_{\{U>0\}}
+O(|x|^3)$ in distributions near zero. Since
$W(\ind_{\{u>0\}}-\ind_{\{U>0\}})\ge0$, the distributional
inequality for the positive part gives
$\Delta W_\pm\ge-C_{604}r^3$ in $B_{4r}$ for small $r$.

For the estimates on the two graphs, fix a small radius $r>0$.
In the rest of this subsection $M$ and $D$ denote scalars depending
on $r$, and $F$ denotes a function on $[r,3r]$. Set
\[
 M=\sup_{B_{4r}}|W|+C_{619}r^5,\qquad D=M/r,\qquad
 F(t)=\sup_{G\cap B_t}u\quad\text{for }r\le t\le 3r.
\]
Here $C_{619}\ge2$ is a fixed constant chosen from the bounds on the
graphs. By \eqref{eq:branches-cubic} and \eqref{eq:branches-lap},
$M=o(r^3)$. Choose a unit vector $e\in\R^5$ and $a>0$ such that
$g(y)\ge a(e\cdot y)^2$, and put $s=e\cdot y$.

\begin{lemma}\label{lem:branches-trace}
For all sufficiently small $r$,
\begin{equation}\label{eq:branches-trace}
 \begin{aligned}
 F(2r)&\le C_{605}D^{3/2},\\
 \fint_{B_r^5}|W(y,0)|\,dy&\le C_{606}(D^2/r+r^2D),\\
 \int_{B_r}|\ind_{\{u>0\}}-\ind_{\{U>0\}}|\,dx&\le C_{607}r^5D .
 \end{aligned}
\end{equation}
The two indicators in the last line agree outside $|z|\le C_{608}r^2$
in $B_r$.
\end{lemma}
\begin{proof}
Let $B_l(a_0)\subset B_{4r}$ with $0<l\le r$ and let $F_0\ge0$
satisfy $W\le F_0$ on $B_l(a_0)\cap\{b_\sigma=0\}$.
We claim that on $B_{l/4}(a_0)\cap D_\sigma$,
\begin{equation}\label{eq:branches-boundary}
 -C_{609}(M/l)b_\sigma\le W
 \le F_0+C_{609}(M/l)b_\sigma .
\end{equation}
On the graph $b_\sigma=0$ we have $W=u\ge0$. For
$x\in B_{l/4}(a_0)\cap D_\sigma$ at distance less than $l/8$
from the graph, let $x_*$ be a nearest point on it.
The uniform $C^2$ bound gives an exterior ball of radius $l/8$
tangent at $x_*$. If $a_*$ is its centre, then
$|a_*-a_0|\le l/2$. In the annulus
$B_{l/4}(a_*)\setminus\overline B_{l/8}(a_*)$
let $v$ be the radial solution of $-\Delta v=C_{604}r^3$ with
$v=0$ at radius $l/8$ and $v=M$ at radius $l/4$.
By the minimum principle $v\ge0$. In the intersection of the
annulus with $D_\sigma$, both $W_+-F_0-v$ and $W_--v$ are
subharmonic. They are nonpositive on the graph and on the outer
sphere, and the inner ball is exterior to $D_\sigma$. Thus
$W_+-F_0\le v$ and $W_-\le v$ there. Scaling bounds the radial derivative of $v$ by
$C_{610}(M/l+r^3l)\le C_{611}M/l$. Since distance
to the graph is comparable to $b_\sigma$, this proves
\eqref{eq:branches-boundary}. At larger distances the assertion
follows from $|W|\le M$.
More generally, if $M_l$ bounds $|W|$ on the ball of radius $l$,
the same proof gives \eqref{eq:branches-boundary} with $M/l$
replaced by $M_l/l+r^3l$. We use this local form twice below.

Fix $3r/2\le t<t'\le3r$. Write
\[
 h=t'-t,\qquad D_0=M/h,\qquad F_0=F(t'),\qquad
 w=\sqrt{D_0}+F_0^{1/3}.
\]
We will prove that there are constants $0<\kappa<1$ and $C_{612}$
independent of $t,t',r$ such that
\begin{equation}\label{eq:branches-iteration}
 F(t)\le\kappa F(t')+C_{612}(M/h)^{3/2}.
\end{equation}
Throughout the proof we may assume $h\ge C_{613}M^{1/3}$ for a
sufficiently large fixed $C_{613}$, since otherwise
$F(t)\le M\le C_{613}^{3/2}D_0^{3/2}$.
Since $F_0\le M$, we have
$w/h\le(M/h^3)^{1/2}+(M/h^3)^{1/3}\le C_{613}^{-3/2}+C_{613}^{-1}$.
We choose $C_{619}$ first, then $c_8$ small, $C_{616}$ large and
$K_0$ large in the comparison below. We choose $C_{613}$ last.
On $B_{t+h/2}$ estimate \eqref{eq:branches-boundary} yields
\begin{equation}\label{eq:branches-global}
 W\le F_0+C_{614}D_0\big((b_+)_++(b_-)_+\big).
\end{equation}
Indeed, $W=u\le F_0$ in $G\cap B_{t'}$. For a point in
$D_\sigma\cap B_{t+h/2}$ apply \eqref{eq:branches-boundary} in the
ball of radius $h/2\le r$ about that point, with $F_0=F(t')\ge0$.

We claim that for a fixed sufficiently large constant $K_0$,
\begin{equation}\label{eq:branches-outer-gap}
 u(x_0)\le C_{615}(D_0+F_0/w)^2
 \quad\text{for }x_0\in G\cap B_{t+h/4},\quad |s_0|\ge K_0 w,
\end{equation}
where $x_0=(y_0,z_0)$ and $s_0=e\cdot y_0$.
Indeed, let $d=C_{616}(D_0+F_0/w)$ and $\mu=c_8 d/w$,
where $c_8>0$ is a sufficiently small fixed constant and
$C_{616}$ is then taken sufficiently large. In $B_w(x_0)$,
\eqref{eq:branches-width} gives
$h_+(y)-h_-(y)\ge a(K_0-1)^2w^2$. Since
$\sigma\partial_zb_\sigma\ge1/2$, replacing $b_\sigma$ by
$b_\sigma+d$ moves each graph by at most $2d$ in the $z$ direction.
Choose $a(K_0-1)^2>8C_{616}$. As $d\le2C_{616}w^2$, the two
sets $\{b_\sigma+d>0\}$ are disjoint in $B_w(x_0)$.
Consider
\[
 \phi(x)=\frac{1-\mu}{2}\sum_{\sigma=\pm1}(b_\sigma(x)+d)_+^2
             +\frac{\mu}{24}|y-y_0|^2
 \quad\text{for }x\in B_w(x_0).
\]
The definition of $b_\sigma$ gives
$\Delta((b_\sigma+d)^2/2)=1+O(r^3+d)$.
Since $w\le r$, $D_0\ge(2/3)C_{619}r^4$ and $\mu=c_8d/w$, we have
$C_{617}(r^3+d)\le\mu/4$ by choosing $C_{616}$ large and $r$
small. Thus $\Delta\phi\le1$ almost everywhere and $\phi\ge0$.

On $\partial B_w(x_0)$, each positive $b_\sigma$ is at most $2w$
after decreasing the radius, since $b_\sigma(x_0)\le0$ and
$|\nabla b_\sigma|\le2$. Consequently,
\[
 \phi-U\ge\tfrac14 d\big((b_+)_++(b_-)_+\big)
                     +\frac{\mu}{24}|y-y_0|^2
 \quad\text{on }\partial B_w(x_0)
\]
by taking $c_8$ small. If $|y-y_0|\ge w/2$, then
$\mu|y-y_0|^2/24\ge c_8dw/96$. Otherwise
$|z-z_0|\ge\sqrt3w/2$ and at least one $b_\sigma$ is at least
$w/2$, so the term multiplied by $d/4$ is at least $dw/8$.
Indeed, $|z_0|\le C_{618}r^2$, $b_\sigma=\sigma z+O(r^2)$ and
$w\ge\sqrt{2C_{619}/3}\,r^2$ with $C_{619}$ sufficiently large.
Since $dw=C_{616}(D_0w+F_0)$, \eqref{eq:branches-global} gives
$\phi\ge u$ on the sphere for the chosen $C_{616}$.
On $B_w(x_0)\cap\{u>\phi\}$ we have $u>0$ since $\phi\ge0$.
Hence $\Delta(u-\phi)=1-\Delta\phi\ge0$ there. The maximum
principle gives $u\le\phi$ in $B_w(x_0)$. Evaluation at $x_0$ proves
\eqref{eq:branches-outer-gap}.

We now estimate $u$ at $x_0\in G\cap B_t$ with $|s_0|<K_0w$.
Choose $R=(4K_0+10)w$, which is smaller than $h/8$ with the
preceding choice of $C_{613}$. The upper bound
\eqref{eq:branches-global} gives $W_+\le F_0+C_{620}D_0w$
on $B_R(x_0)$. Set $y_*=y_0+(2K_0+3)we$ and
$x_*=(y_*,h_+(y_*))$. By \eqref{eq:branches-width} and the choice
of $C_{619}$, $B_w(x_*)\subset B_R(x_0)$. In $B_w(x_*)$,
$|s|\ge(K_0+2)w$, so \eqref{eq:branches-outer-gap} applies on
$G\cap B_w(x_*)$. The lower bound in \eqref{eq:branches-boundary}
and the bound for $W_+$ give $|W|\le F_0+C_{621}D_0w$ on this ball.
Apply the local form of \eqref{eq:branches-boundary} with $l=w$,
$M_l=F_0+C_{621}D_0w$ and graph bound $C_{615}(D_0+F_0/w)^2$.
In $B_{\tau w}(x_*)$ with $0<\tau<1/8$, we obtain
\[
 W_+\le C_{615}(D_0+F_0/w)^2
        +C_{622}\tau(F_0+D_0w)+C_{623}r^3 w^2.
\]
Indeed $b_\sigma\le 2\tau w$ whenever positive in this smaller
ball, and on $G$ we already have \eqref{eq:branches-outer-gap}.
Choose $\tau$ so small that $C_{622}\tau<1/4$.
Since $F_0^2/w^2\le F_0^{4/3}$ and $r^3w^2\le D_0w$,
the last bound is at most $F_0/2+C_{624}D_0w$ for all small $r$.
The subball $B_{\tau w}(x_*)\subset B_R(x_0)$ has relative
volume $(\tau w/R)^6$, independent of $r$. Using the improved bound
there and $W_+\le F_0+C_{620}D_0w$ elsewhere in $B_R(x_0)$,
the submean inequality for $W_+$ with error $C_{625}r^3R^2$ gives
\[
 u(x_0)=W_+(x_0)\le(1-c_9)F_0+C_{626}D_0w
\]
for a fixed $c_9>0$. On the set in \eqref{eq:branches-outer-gap},
the same bound follows after reducing $c_9$, since
$D_0^2\le D_0w$ and $F_0^2/w^2\le F_0^{4/3}$ with $F_0\le M=o(r^3)$.
Use $D_0w=D_0^{3/2}+D_0F_0^{1/3}$ and
$D_0F_0^{1/3}\le\epsilon F_0+C_{627}(\epsilon)D_0^{3/2}$
with $C_{626}\epsilon<c_9/2$.
Taking the supremum over $x_0\in G\cap B_t$ proves \eqref{eq:branches-iteration}.
Apply \eqref{eq:branches-iteration} at $t_j=3r-r\theta^j$ and
$t_{j+1}$ for $j\ge0$, with $\kappa^{2/3}<\theta<1$.
Since $t_{j+1}-t_j=r(1-\theta)\theta^j$, the series has ratio
$\kappa\theta^{-3/2}<1$ and $\kappa^jF(t_j)\le\kappa^j M\to0$.
This gives $F(2r)\le C_{605}D^{3/2}$.

Apply \eqref{eq:branches-outer-gap} with $t'=2r$ and $t=3r/2$.
Since $F(2r)\le C_{605}D^{3/2}$ and $w$ is then comparable to
$\sqrt D$, we obtain $u\le C_{628}D^2$ throughout $G\cap B_{3r/2}$
where $|s|\ge C_{629}\sqrt D$, including both graphs.
Fix $|y|<r$ with $|s|\ge(C_{629}+2)\sqrt D$. As $\sqrt D=o(r)$,
the ball of radius $\sqrt D$ centred at $(y,0)$ lies in $B_{3r/2}$
and the preceding bound holds on its intersection with $G$.
On this ball $|W|\le C_{630}D^{3/2}$ by
\eqref{eq:branches-boundary} applied at a radius comparable to $r$,
since $r^2\le\sqrt D$. If $(y,0)\in G$, then $W(y,0)=u(y,0)\le C_{628}D^2$.
Otherwise apply the local form of \eqref{eq:branches-boundary}
with $l=\sqrt D$ and $M_l=C_{630}D^{3/2}$.
Since $M_l/l+r^3l=O(D)$ and $b_\sigma(y,0)=O(r^2)$, we obtain
$|W(y,0)|\le C_{631}(D^2+r^2D)$. On the strip
$|s|<(C_{629}+2)\sqrt D$ we have $|W(y,0)|\le C_{632}D^{3/2}$.
Its relative measure in $B_r^5$ is at most $C_{633}\sqrt D/r$,
so the strip contributes $O(D^2/r)$ to the mean. This proves the
trace bound in \eqref{eq:branches-trace}.

Finally \eqref{eq:branches-boundary} gives $W\ge-C_{634}Db_\sigma$
in $D_\sigma\cap B_{2r}$. At points where $u=0<U$ this implies
$b_\sigma\le C_{635}D$. Hence these points occupy volume at most
$C_{636}r^5D$. Test \eqref{eq:branches-lap} and the equation for
$u$ against a cutoff $0\le\chi\le1$ supported in $B_{2r}$, equal to
one on $B_r$, with $|\Delta\chi|\le C_1r^{-2}$. Then
\[
 \begin{aligned}
 |\{u>0=U\}\cap B_r|
 &\le\left|\int_{B_{2r}} W\Delta\chi\right|+C_2r^9+
 |\{u=0<U\}\cap B_{2r}|\\
 &\le C_{637}(r^4M+r^9+r^5D)\le C_{638}r^5D.
 \end{aligned}
\]
We have $\{u>0=U\}\subset G$. On $\{u=0<U\}\cap D_\sigma$ the
bound $b_\sigma\le C_{635}D=o(r^2)$ places each point within
$O(r^2)$ of $z=h_\sigma(y)$. By \eqref{eq:branches-width}, both
sets in $B_r$ lie in $|z|\le C_{608}r^2$.
\end{proof}

For $\sigma=\pm1$ let $B_r^\sigma=B_r\cap\{\sigma z>0\}$.
We shall use the approximation \eqref{eq:branches-cubic} with
$\delta=3/4$.

\begin{lemma}\label{lem:branch-quartics}
There are homogeneous harmonic quartics $Q^\sigma$ odd in $z$ such
that
\begin{equation}\label{eq:branches-quartics}
 \fint_{B_r^\sigma}|u-P^\sigma-Q^\sigma|
 \le C_{639}r^5\ell(r)
 \quad\text{for all small }r>0,\quad \sigma=\pm1.
\end{equation}
\end{lemma}
\begin{proof}
We work in a sufficiently small upper half-ball and obtain the
lower half-ball estimate by reflection. Write $f(y)=W(y,0)$
on the flat boundary. In the upper half-ball the distribution
$\mu=-\Delta W$ has bounded density
$\ind_{\{U>0\}}-\ind_{\{u>0\}}+O(|x|^3)$, also denoted by $\mu$.
Taking $\delta=3/4$ in \eqref{eq:branches-cubic}
and using the pointwise bound in \eqref{eq:branches-lap} gives
$M=O(r^{15/4})$ and hence $D=O(r^{11/4})$.
By \eqref{eq:branches-lap} and Lemma~\ref{lem:branches-trace},
\begin{equation}\label{eq:branches-data}
 \int_{B_r^5}|f|\le C_{640}r^{5+b},\qquad
 \int_{B_r^+}z|\mu|\le C_{640}r^{5+b},
 \qquad b=9/2 .
\end{equation}
Indeed, the trace average is bounded by
$C_{641}(D^2/r+r^2D)$. The volume bound after multiplication
by $z$ is at most $C_{642}(r^7D+r^{10})$, since the difference
of the indicators lies in $|z|\le C_{608}r^2$.

Let $\xi=(\eta,\zeta)$ and $\bar\xi=(\eta,-\zeta)$.
For $x=(y,z)$ with $z>0$ use the Poisson and Green kernels
\[
 K_{\rm P}(x,\eta)=c_{10}z(|y-\eta|^2+z^2)^{-3},\qquad
 J(x,\xi)=\Gamma(x-\xi)-\Gamma(x-\bar\xi),
\]
where $c_{10}$ normalizes the Poisson integral to preserve constants
and $\Gamma$ is the fundamental solution of $-\Delta$ in $\R^6$.
Choose a smooth radial cutoff $\chi$ supported in the ball of
definition of $W$ and equal to one near zero. Extend the cut-off
data by zero. Let $H$ be the Poisson integral of $(\chi|_L)f$
and $V$ the Dirichlet Green potential of $(\chi|_{\{z>0\}})\mu$.
In $\{z>0\}$ we have $\Delta H=0$ and $-\Delta V=\chi\mu$,
with $H=(\chi|_L)f$ and $V=0$ on $L$. These formulas apply since
$f$ is continuous and $\mu$ is locally bounded. Thus $W-H-V$ is
harmonic near zero in the upper half-ball and has zero trace on
the flat boundary. Its odd reflection is harmonic near zero.

For the Poisson kernel take $s=|\eta|$ and for the Green kernel
take $s=|\xi|$. If $|x|<s/2$, the $j$th derivatives in $x$ satisfy
\[
 |D_x^jK_{\rm P}(x,\eta)|\le C_{643}(j)s^{-5-j},\qquad
 |D_x^jJ(x,\xi)|\le C_{643}(j)\zeta s^{-5-j}.
\]
The second estimate follows by scaling and reflection, using
the mean value theorem in $\zeta$ when $\zeta<s/4$.
Thus all integrated Taylor coefficients through degree four
converge absolutely by \eqref{eq:branches-data}. Their homogeneous
terms are harmonic and odd in $z$. For $|\xi|<2r$ and $|\eta|<2r$,
respectively, we also have
\[
 \int_{B_r^+}J(x,\xi)\,dx\le C_{644}r\zeta,\qquad
 \int_{B_r^+}K_{\rm P}(x,\eta)\,dx\le r .
\]
Indeed the absolute integral over $B_r^+$ of the gradient of
$\Gamma$ with pole anywhere in $B_{2r}$ is at most $C_{645}r$,
and the Poisson kernel has integral one on each horizontal plane.

In view of these estimates the source points at distance less than
$2r$ contribute at most $C_{646}r^b$ to the averaged absolute error
after Taylor subtraction through degree four. For their Taylor terms
of degree $j\le4$, sum the bounds $C_{647}r^js^{b-j}$ over dyadic
shells of radii $s\le2r$. The remaining shells of radii $s>2r$
contribute at most $C_{648}r^5s^{b-5}$ each by Taylor's formula.
For $b=9/2$, summing $r^5s^{-1/2}$ gives $O(r^{9/2})$.
For $b=5$, each of the $O(\ell(r))$ shells contributes $O(r^5)$.
Including the analytic harmonic remainder gives an odd harmonic
polynomial $Q$ of degree at most four such that
\[
 \fint_{B_r^+}|W-Q|
 \le C_{649}
 \begin{cases}
 r^{9/2}&\text{if } b=9/2,\\
 r^5\ell(r)&\text{if } b=5.
 \end{cases}
\]
Here the bound for $b=5$ requires \eqref{eq:branches-data} with that
exponent. We first use $b=9/2$. Since $W=o(r^3)$, every term of
degree at most three in $Q$ vanishes. Combining the upper and lower
half-ball estimates gives $\fint_{B_r}|W|\le C_{650}r^4$.
By the bounds $\Delta W_\pm\ge-C_{604}(2r)^3$ on $B_{2r}$
following \eqref{eq:branches-lap}, the submean inequality gives
$\sup_{B_r}|W|\le C_{651}r^4$. Thus $M=O(r^4)$ and $D=O(r^3)$.
It follows that $D^2/r+r^2D=O(r^5)$ and $r^7D+r^{10}=O(r^{10})$,
which proves \eqref{eq:branches-data} with $b=5$.
On the upper half-ball the quartics obtained with $b=9/2$ and
$b=5$ coincide. Indeed, the mean absolute value of their difference
on $B_r^+$ is $o(r^4)$, so homogeneity forces the difference to
vanish. Applying this argument on $B_r^-$ identifies the two
approximations on the lower half-ball as well.
Finally $U-P^\sigma=O(r^5)$ on $B_r^\sigma$ outside the slab
$|z|\le C_{652}r^2$, by the definition of $b_\sigma$ and
\eqref{eq:odd-square}. On the slab, $|U|+|P^\sigma|\le C_{653}r^4$.
The slab occupies a fraction $O(r)$ of $B_r$, so its contribution
to the mean error is $O(r^5)$. This proves
\eqref{eq:branches-quartics}.
\end{proof}

\subsection{Parameter comparison for a nonharmonic cubic}

Recall that $\mathcal N$ consists of the rank-one singular pairs
with a nonharmonic cubic limit. By Proposition~\ref{prop:nonh-initial},
we may fix $\delta=3/4$ in \eqref{eq:branches-cubic}. Restrict the
centres and parameters to compact subsets of $B_1$ and $I$. On
each of countably many pieces, impose upper bounds on the coefficients
of $p^\sigma,P^\sigma,Q^\sigma$ and on the error constants in
\eqref{eq:branches-cubic} and \eqref{eq:branches-quartics}, and
positive lower bounds on the radii of validity of these two estimates.
For a pair in $\mathcal N$, put
\[
 T^\sigma=P^\sigma+Q^\sigma,\qquad
 S=\{v\in L:g(v)=0\},\qquad
 f(y)=\partial_z\left(\frac{T^+-T^-}{2}\right)(y,0)+g(y).
\]
The polynomial $f$ is homogeneous of degree three and $S$ is the
kernel of the quadratic form $g$. Reversing the normal interchanges
$T^+$ and $T^-$ and changes the sign of $\partial_z$.
Thus the polynomial $f$ on $L$ is independent of the choice of normal.

\begin{proposition}\label{prop:nonh-projection}
In dimension six, $\LL^1(\pi_t\mathcal N)=0$.
\end{proposition}
\begin{proof}
Take two pairs in a fixed piece. Translate the whole family so
that the later pair is $(0,t_0)$, retaining the notation $u^t$
for the translated functions. Write $(x_1,t_1)$ for the earlier
pair, with $r=|x_1|>0$ small and $t_1\le t_0$. The indices $0,1$
on the polynomials refer to their respective centres.
Use coordinates adapted to the later normal $e_6$ and write
$x_1/r=(Y,Z)$. By the quadratic comparison in the proof of
\cite[Proposition 8.1(c)]{FRS20}, or directly by the following
argument, the earlier normal $\nu_1$ can be oriented so that
\begin{equation}\label{eq:branches-center}
 |Z|+|\nu_1-e_6|\le C_{654}r.
\end{equation}
Indeed $p_{2,0}(x_1+rX)-p_{2,1}(rX)$ is harmonic, bounded below
by $-C_{655}r^3$ on $B_3$ by ordering and cubic approximation,
and nonpositive at $-x_1/r$. Harnack's inequality bounds its
absolute value on $B_2$ by $C_{656}r^3$. Comparing the linear and
quadratic coefficients proves \eqref{eq:branches-center}.

For $X=(y,z)$ put $\bar X=(y,-z)$ and define
\[
 \begin{aligned}
 T(X)&=u^{t_0}(x_1+rX)-u^{t_1}(x_1+rX)\ge0,\\
 J^\sigma(X)&=T_0^\sigma(x_1+rX)-T_1^\sigma(rX),\qquad
 J(X)=\tfrac12(J^+(X)+J^-(\bar X)).
 \end{aligned}
\]
All three polynomials $J^+,J^-,J$ are harmonic of degree at most
four. For each fixed $R\ge1$, Lemma~\ref{lem:branch-quartics}
and \eqref{eq:branches-center} give
\begin{equation}\label{eq:branch-J-approx}
 \int_{B_R^\sigma}|T-J^\sigma|\le C_{657}(R)r^5\ell(r)
 \quad\text{for }\sigma=\pm1 .
\end{equation}
In fact the signs of the translated and rotated normal coordinates
agree with the sign of $z$ except in a slab $|z|\le C_{658}(R)r$.
Within that slab the two polynomial choices at each centre differ
by $O_R(r^4)$, since the cubic difference contains a normal factor.
The slab has volume $O_R(r)$ in $B_R$, so switching the sign
there changes the integral estimate by at most $O_R(r^5)$.

For a homogeneous polynomial $A$ on $\R^6$, let $A_{\rm odd}$
denote its part odd in $z$, and use this notation also for sums of
homogeneous terms. The spherical orthogonality of harmonic
polynomials of different degrees gives
\begin{equation}\label{eq:branch-weight}
 \int_{B_1^+}zJ_{\rm odd}\,dX=c_{11}\partial_zJ(0),
 \qquad c_{11}=\int_{B_1^+}z^2\,dX>0.
\end{equation}
Since a harmonic polynomial even in $z$ is determined by its trace,
its norm on $B_1$ is bounded by a dimensional multiple of the
supremum norm of its trace on $B_1\cap L$ for degrees at most four.
By \eqref{eq:branches-center}, each normal coordinate at $X\in L\cap B_1$
is $O(r^2)$ in physical variables, so $J^\sigma|_{L\cap B_1}=O(r^4)$.
Moreover, by definition of $f_0$ and homogeneity,
\begin{equation}\label{eq:branches-z-deriv}
 \partial_zJ(0)=-r^3g_0(Y)+r^4f_0(Y)+O(r^5).
\end{equation}
Indeed $\partial_zJ(0)=r\partial_z[(T_0^+-T_0^-)/2](x_1)$,
since both polynomials at the earlier centre have zero gradient
at zero. The normal cubic term $z^3\Delta g_0/6$ contributes
$O(r^3 Z^2)$, and replacing $Z$ by zero in the quartic derivative
costs $O(r^4|Z|)$.

By $g_0\ge0$, \eqref{eq:branch-weight} and
\eqref{eq:branches-z-deriv}, we have $\int_{B_1^+}zJ\le C_{659}r^4$.
By reflection and \eqref{eq:branch-J-approx},
\[
 \int_{B_1}|z|T\,dX
 =2\int_{B_1^+}zJ\,dX+O(r^5\ell(r)).
\]
Since $T\ge0$, we deduce
\begin{equation}\label{eq:branches-T}
 \int_{B_1}|z|T\,dX\le C_{660}r^4,\qquad
 \|J^\sigma\|_{C^4(B_2)}\le C_{661}r^4.
\end{equation}
For the $C^4$ bound in \eqref{eq:branches-T}, use equivalence of
norms on polynomials of degree at most four, taking
$\int_{B_1^\sigma}|z|\,|J^\sigma|$ as one of the norms.
Since $D^2T_1^+(0)=D^2T_1^-(0)$ at the earlier centre,
the tangential derivative in the computation of
\eqref{eq:branches-z-deriv} gives
\begin{equation}\label{eq:branches-mixed}
 \partial_v\partial_z J(0)
 =-r^3\partial_v g_0(Y)+r^4\partial_v f_0(Y)+O(r^5)
 \quad\text{for }v\in L,\ |v|=1.
\end{equation}
Consequently $|\nabla g_0(Y)|\le C_{662}r$. In particular, all
limiting secants at a fixed later base pair lie in $S_0$.

The second estimate in \eqref{eq:branches-T} improves the flat trace
bound to
\begin{equation}\label{eq:branches-J-trace}
 \sup_{L\cap B_1}|J^\sigma|\le C_{663}r^5.
\end{equation}
To verify it, fix $X\in L\cap B_1$, write $x=x_1+rX$ and $x'=rX$,
and take one sign $\sigma$. The two normal coordinates are $O(r^2)$.
By \eqref{eq:odd-square} and the oddness of the correcting quartics,
\[
 T_0^\sigma(x)=\tfrac12 A_0^\sigma(x)^2+O(r^5),\qquad
 \nabla T_0^\sigma(x)=A_0^\sigma(x)e_6+O(r^3).
\]
At $x'$ the analogous formulas use $T_1^\sigma,A_1^\sigma$ and
$\nu_1$. Since $\nabla_X J^\sigma=r(\nabla T_0^\sigma(x)-
\nabla T_1^\sigma(x'))$, the derivative bound for $J^\sigma$
gives a gradient difference of order $r^3$. Both $A_0^\sigma(x)$
and $A_1^\sigma(x')$ are $O(r^2)$ and $|\nu_1-e_6|=O(r)$.
Thus $|A_0^\sigma(x)-A_1^\sigma(x')|\le C_{664}r^3$.
Multiplying by the sum of the two factors gives an $O(r^5)$
difference of squares, proving \eqref{eq:branches-J-trace}.

We now show that a limiting secant $(Y_*,0)$ at a fixed later
base pair satisfies $f_0(Y_*)=0$. Along any sequence yielding
this secant, take a subsequence for which $r^{-4}J$ converges
coefficientwise to a harmonic polynomial $J_*$. By
\eqref{eq:branches-J-trace} this polynomial vanishes on $L$, and
\eqref{eq:branch-J-approx} shows that $r^{-4}J$ differs from
$r^{-4}(T(X)+T(\bar X))/2$ by $O_R(r\ell(r))$ in $L^1(B_R^+)$.
Thus $J_*\ge0$ in the upper half-space. If $J_*\ne0$, its highest
homogeneous part is nonnegative there by dilation and odd in $z$
by harmonicity and the zero trace on $L$. Its spherical inner
product with $z$ is strictly positive, so orthogonality of spherical
harmonics forces its degree to be one. Hence $J_*=c_{12}z$
for some $c_{12}\ge0$, including the case $J_*=0$.
For any unit $v\in S_0$, $\partial_v g_0\equiv0$.
Divide \eqref{eq:branches-mixed} by $r^4$ and use
$\partial_v\partial_z J_*(0)=0$ to obtain $\partial_v f_0(Y_*)=0$.
Since $Y_*\in S_0$, Euler's identity gives
$3f_0(Y_*)=\partial_{Y_*}f_0(Y_*)=0$.

To bound the weighted integral in \eqref{eq:branches-T} from below,
we use the transverse comparison of \cite[Lemma 9.2(b)]{FRS20} at
the earlier centre. By \eqref{eq:nonh-slab}, we can choose $a>0$
so small that
$B_a(x_1+a\nu_1)\subset\{u^{t_1}>0\}$. Indeed, in coordinates
centred at $x_1$, points $Y'$ of this ball satisfy
$Y'\cdot\nu_1>|Y'|^2/(2a)$, whereas contact points satisfy
$|Y'\cdot\nu_1|\le 4C_{501}|Y'|^2$ for small $|Y'|$.
We take $a$ so that $8aC_{501}<1$.
Both $u^{t_0}$ and $u^{t_1}$ are positive in this ball. By
\eqref{eq:obstacle} their difference is harmonic there. On the
concentric sphere of radius $a/2$, the comparison following
Theorem~\ref{thm:main} gives $u^{t_0}-u^{t_1}\ge c(t_0-t_1)$
for some $c>0$ depending on the earlier pair. The radial harmonic
function $((a/d)^4-1)/15$ equals one at $d=a/2$ and zero at $d=a$.
Comparison in the annulus, evaluated at $x_1+rX$ with
$d=|rX-a\nu_1|$, gives $T(X)\ge c(t_0-t_1)((a/d)^4-1)/15$
for $a/2<d<a$.

On the set $\{1/2<|X|<1,\ X\cdot\nu_1\ge1/4\}$ we have
$|z|\ge1/8$ for small $r$ by \eqref{eq:branches-center}. For
$r<a/4$ we also have $d>a/2$ and $d^2\le a^2-ar/4$.
Thus $((a/d)^4-1)/15\ge r/(30a)$. Integration over this set,
whose volume is independent of $\nu_1$, gives
$c_{13}r(t_0-t_1)\le\int_{B_1}|z|T\,dX\le C_{660}r^4$ by
\eqref{eq:branches-T}. At each earlier pair take the smaller of the
two lower bounds for the two choices of normal, and the smaller
admissible radius. Subdivide by positive lower bounds for $c_{13}$
and this radius. On each piece of sufficiently small diameter we
obtain $t_0-t_1\le C_{665}r^3$.

When $\dim S_0\le3$, the limiting secants are contained in a
three-plane. When $\dim S_0=4$ and $f_0|_{S_0}\not\equiv0$,
choose a unit vector $v\in S_0$ with $f_0(v)\ne0$. The compact
set of limiting unit secants avoids the three-plane
$S_0^\perp+\R v$ since it is contained in $S_0$ and avoids
$\pm v$. In both cases the symmetric cone argument used in the
proof of \eqref{eq:odd-T4minusT5}, based at the later pair,
gives countably many three-dimensional Lipschitz graphs covering
the spatial projection. Pulling the cubic parameter modulus back
to these graphs gives a null image by \cite[Theorem 2]{AC25}.

Finally, suppose that $\dim S_0=4$ and $f_0|_{S_0}=0$.
After localizing by a positive lower bound for the nonzero
eigenvalue of $g_0$, one has
$|f_0(Y)|\le C_{666}\sqrt{g_0(Y)}$ for $|Y|\le1$,
by the mean value theorem along the projection onto $S_0$.
For $q=\sqrt{g_0(Y)}$, the two leading terms in
\eqref{eq:branches-z-deriv} are bounded above by
$-r^3q^2+C_{666}r^4q\le C_{666}^2r^5/4$.
Thus $\partial_zJ(0)\le C_{667}r^5$.
Using \eqref{eq:branches-J-trace} to bound the even part of $J$,
we obtain from \eqref{eq:branch-weight} and
\eqref{eq:branch-J-approx} the improved inequality
\[
 c_{13}r(t_0-t_1)\le\int_{B_1}|z|T\,dX
 \le C_{668}r^5\ell(r).
\]
Here $\dim S_0=4$ and $f_0|_{S_0}=0$. Since all limiting unit
secants lie in $S_0$, sufficiently short secants from the later
pair avoid a cone about $S_0^\perp$. As in the proof of
\eqref{eq:odd-T4minusT5}, localize by the aperture and radius,
then project each piece onto a fixed four-plane close to $S_0$.
The inverses give countably many Lipschitz graphs after extension.
Let $\delta$ denote the distance between the projected points.
On each piece $\delta\le r\le\operatorname{Lip}(X)\delta$ for
the inverse projection $X$. Since $\ell(r)\le\ell(\delta)$, the
parameter increment is at most $C_{669}\delta^4\ell(\delta)$.
Since $\int_0^{r_0}dr/(r\ell(r)^{1/4})=\infty$,
\cite[Theorem 2]{AC25} gives a null parameter image on each graph.
\end{proof}

\section{Two-dimensional limits of frequency \texorpdfstring{$7/2$}{7/2}}
\label{sec:slit-sharp}

Fix $p=(x,t_0)\in\mathcal T_3$ with $\lambda_3(p)=7/2$ in
dimension six. Put $U(X)=u^{t_0}(x+X)$ for $X\in B_1-x$.
By \eqref{eq:obstacle}, $U\ge0$ and $\Delta U=\ind_{\{U>0\}}$
in $B_1-x$. Let $L=L_p$ and choose a unit normal $\mathbf n$ to $L$.
Put $z=X\cdot \mathbf{n}$ and let $e\in L$
be a unit vector. Write $s=X\cdot e$, $y=X-se-z\mathbf{n}$ and
$\rho=(s^2+z^2)^{1/2}$. We identify the space of the $y$ variables
with $\R^4$. For $\kappa>0$ put
\[
 Q_{\kappa,e}(X)=\rho^\kappa\cos(\kappa\theta),
 \qquad \theta=\arg(s+i|z|)\in[0,\pi]\quad\text{for }\rho>0,
\]
and set $Q_{\kappa,e}=0$ at $\rho=0$. When $e$ is fixed we write
$Q_\kappa=Q_{\kappa,e}$. Let $\lambda=7/2$ and $q=Q_\lambda$.
For a function $f$, its even part with respect to $L$ is
$f^{\rm ev}(X)=(f(X)+f(X-2z\mathbf{n}))/2$.

Take $P=P_3$ and $A=A_3$ from \eqref{eq:odd-square}, so that
\begin{equation}\label{eq:slit-A}
 \Delta P=1,\qquad A=z+O(|X|^2),\qquad
 P=A^2/2+O(|X|^5).
\end{equation}
Put $w=U-P$, $K=\{U=0\}$ and
$h(r)=\|w(r\,\cdot)\|_{L^2(\mathbb S^5)}$. By \eqref{eq:slit-A},
$-\Delta w=\ind_K$ in $B_1-x$.
At residual frequency $\lambda$, the height and gradient estimates of
\cite[Lemmas 4.1, 4.7 and 4.9, Proposition 4.12(a)]{FRS20} give
\begin{equation}\label{eq:slit-basic}
 \begin{aligned}
 \sup_{B_r}|w|+r\sup_{B_r}|\nabla w|&\le C_{330}r^\lambda,\\
 h(r)&\ge c_\gamma r^{\lambda+\gamma}
             &&\text{for every }\gamma>0
 \end{aligned}
\end{equation}
for $0<r<r_\gamma$. The lower bound for $h(r)$ also follows from
\eqref{eq:odd-low-growth}. To apply the gradient estimate to $w$,
we compare the quartic terms in $P_3$ and in \cite[(4.10)]{FRS20}.
Both are harmonic and even in $z$. For $P_3$, this parity follows
from the evenness of $p_3/z$ and the uniqueness of the quadratic
term $R_2$ in the recursion for $A_3$. Both quartics have trace
$\tfrac12(\partial_zp_3)^2$ and zero normal derivative on $L$.
Their difference $J$ satisfies $\partial_z^2J=-\Delta_L J$,
where $\Delta_L$ is the tangential Laplacian. Differentiating
in $z$ shows successively that all normal derivatives of $J$
vanish on $L$. Thus $J=0$.

Let $\mathcal P$ consist of the pairs $p\in\mathcal T_3$ with
$\lambda_3(p)=7/2$ for which one can choose a unit vector $e\in L$
and constants $\beta,c_0,C_{331}>0$ as follows. With $q=Q_{\lambda,e}$,
for each sufficiently small $r>0$ there is a number $b(r)>0$ such that
\begin{equation}\label{eq:slit-initial}
 c_0 h(r)\le b(r)\le C_{331}h(r),\qquad
 \|w^{\rm ev}(r\,\cdot)-b(r)q\|_{L^2(B_1)}
       \le C_{331}r^{\lambda+\beta}.
\end{equation}
In \eqref{eq:slit-initial} we may replace $P$ by $p_2+p_3$ in
both $w$ and $h$. Indeed, $P-p_2-p_3=O(r^4)$ on $B_r$.
Taking $\gamma=1/4$ in \eqref{eq:slit-basic} gives
$r^4/h(r)=O(r^{1/4})$. Thus the ratio of the two heights tends
to one and the error in \eqref{eq:slit-initial} still has the
stated form with $\min\{\beta,1/4\}$ in place of $\beta$.
At each $p\in\mathcal P$ fix any $e$ satisfying
\eqref{eq:slit-initial} and use $q=Q_{7/2,e}$ for that choice.
We shall bound $w^{\rm ev}-a q$ on $B_r$
by a multiple of $r^{9/2}\log(1/r)$ for a fixed $a>0$ at each such pair.
Following \cite[Section 4]{Kim26}, we compare $w^{\rm ev}$ with
a solution of the thin obstacle problem in $B_{4r}$ with zero
obstacle on $B_{4r}\cap L$. We use \eqref{eq:slit-A} to control
the error at order $9/2$.

\subsection{Comparison on a fixed slit}

Let $B$ be a ball centred on $L$. Given a trace $g$ on $\partial B$,
minimize $\int_B|\nabla F|^2$ over $F\in H^1(B)$ with trace $g$
on $\partial B$ and nonnegative trace on $B\cap L$.
If the admissible class is nonempty, the direct method and strict
convexity for fixed boundary values give a unique minimizer $V$.
We call $V$ the solution of the thin obstacle problem in $B$
with zero obstacle on $B\cap L$ and boundary values $g$.
For a local minimizer we require this property on every interior
ball centred on $L$, with the function's own spherical trace.

We take the continuous representative of $V$ in $B$.
Nonnegative variations give $-\Delta V\ge0$ there. Variations of
either sign give $\Delta V=0$ in $B\setminus(L\cap\{V=0\})$.
Thus $V$ satisfies the Signorini conditions of
Section~\ref{sec:odd-rank-one}. Since $V-V^{\rm ev}$ has zero trace
on $B\cap L$ and the gradients of the even and odd parts are
orthogonal in $L^2(B)$, the two parts minimize their energies
separately. Thus $V^{\rm ev}$ solves the same thin obstacle
problem with data $g^{\rm ev}$ on $\partial B$, and
$V-V^{\rm ev}$ is the harmonic extension of $g-g^{\rm ev}$.

\begin{lemma}\label{lem:slit-replacement}
For every sufficiently small $r>0$ there is an even thin obstacle
solution $V_r$ in $B_{4r}$ such that
\begin{equation}\label{eq:slit-replacement}
 \|V_r-w^{\rm ev}\|_{L^\infty(B_{4r})}\le C_{332}r^{\lambda+1}.
\end{equation}
\end{lemma}
\begin{proof}
By \eqref{eq:slit-A} and \eqref{eq:slit-basic}, on $K\cap B_{5r}$
we have $|A|\le C_{333}r^{5/2}$, since $\nabla U=0$,
$\partial_zA=1+O(r)$ and $\partial_zP=A\partial_zA+O(r^4)$.
Consequently $|z|\le C_{334}r^2$ and $|w|\le C_{335}r^5$ there.
For $X\in L\cap\overline{B}_{4r}$ the graph $A=0$ contains a point on
$X+\R \mathbf{n}$ at distance at most $C_{336}r^2$ from $X$.
At that point $w\ge-C_{337}r^5$. The gradient estimate in
\eqref{eq:slit-basic} therefore gives
$w\ge-C_{338}r^{9/2}$ on $L\cap\overline{B}_{4r}$.

Set $W=w+C_{338}r^{9/2}$. Since $W\ge0$ on $B_{4r}\cap L$,
$W$ is admissible for the thin obstacle problem in $B_{4r}$
with boundary trace $W|_{\partial B_{4r}}$. Let $V$ denote
its minimizer. Since $-\Delta W=\ind_K$ in $B_{4r}$ and
$\eta=(V-W)_+\in H^1_0(B_{4r})$, we can test the equation for
$W$ with $\eta$ and use $V-\eta=\min\{V,W\}$ as a competitor for $V$.
It follows that
$\int\nabla V\cdot\nabla\eta\le0\le\int\nabla W\cdot\nabla\eta$
in $B_{4r}$. Subtracting gives $\int_{B_{4r}}|\nabla\eta|^2=0$,
so $V\le W$. Also,
$W\ge-C_{339}r^{5/2}|z|$ throughout $B_{4r}$ by
\eqref{eq:slit-basic}. On each half-ball, $V$ is harmonic and
dominates $-C_{339}r^{5/2}|z|$ on the boundary. By comparison and
the bounds for $|z|$ and $|w|$ on $K\cap B_{4r}$, we obtain
$W-V\le C_{340}r^{9/2}$ on $K\cap B_{4r}$.
Set $\psi=(W-V-C_{340}r^{9/2})_+$. Since $\psi$ has zero boundary
values and vanishes on $K$, we have
$\int_{B_{4r}}\nabla W\cdot\nabla\psi=\int_{K\cap B_{4r}}\psi=0$.
Superharmonicity of $V$ gives $\int_{B_{4r}}|\nabla\psi|^2\le0$,
so $0\le W-V\le C_{340}r^{9/2}$ throughout $B_{4r}$.
Set $V_r=V^{\rm ev}$. Its boundary trace on $\partial B_{4r}$
is $w^{\rm ev}+C_{338}r^{9/2}$. Taking even parts in the bound
for $W-V$ gives \eqref{eq:slit-replacement}.
\end{proof}

Let $\mathcal D=\{z=0,\ s\le0\}$. In $B_1\cap\{z>0\}$ we consider
harmonic functions with zero Dirichlet data on $B_1\cap\mathcal D$
and zero Neumann data on $B_1\cap\{z=0,\ s>0\}$.
More precisely, a solution of the mixed problem is a function
$M\in H^1(B_1)$ that is even in $z$, has zero trace on
$B_1\cap\mathcal D$ and satisfies
\[
 \int_{B_1}\nabla M\cdot\nabla\phi=0
 \quad\text{for }\phi\in H^1_0(B_1)
       \text{ with zero trace on }\mathcal D.
\]

\begin{lemma}\label{lem:slit-modes}
Every solution of the mixed problem has an orthogonal expansion in
$L^2(B_1)$ into homogeneous solutions of degrees
$1/2,3/2,5/2,\ldots$. Each degree has finite multiplicity.
In particular, the sum $M_>$ of the terms of degree greater than
$7/2$ satisfies
\[
 \|M_>(\,\cdot/2)\|_{L^2(B_1)}
       \le2^{-9/2}\|M_>\|_{L^2(B_1)} .
\]
\end{lemma}
\begin{proof}
Here are details of the separation of variables on this slit.
On the upper unit hemisphere the coordinates $(y,\theta)$ range
over $B_1^4\times(0,\pi)$ and surface measure is $dy\,d\theta$,
since $\rho=(1-|y|^2)^{1/2}$. For
$\kappa=j+1/2$ with $j$ a nonnegative integer consider
$Q_\kappa$ multiplied by polynomials in $y$ and $\rho^2$.
Each homogeneous product of degree $a$ is a sum of terms
$|X|^{2l}H_{a-2l}$, where $l$ is a nonnegative integer and
$H_{a-2l}$ is harmonic off $\mathcal D$ and belongs to the same
class of products. For the induction we compute both Laplacians
below on $\R^6\setminus\mathcal D$. First,
\[
 \Delta(\rho^{2i}Q_\kappa)
   =4i(i+\kappa)\rho^{2i-2}Q_\kappa
 \quad\text{for }\rho>0,\ i\ge1.
\]
Decompose the Laplacian of the product using the induction hypothesis.
For a homogeneous harmonic term $H_b$ of degree $b$,
\[
 \Delta(|X|^{2l+2}H_b)
  =(2l+2)(2b+2l+6)|X|^{2l}H_b .
\]
For each term $|X|^{2l}H_b$ in the Laplacian, subtract
$|X|^{2l+2}H_b/((2l+2)(2b+2l+6))$ from the original product.
The remainder is harmonic off $\mathcal D$. Each harmonic term has
zero trace on $\mathcal D$ and zero upper
normal derivative on $\{z=0,s>0\}$. Its gradient is locally square
integrable, since it is $O(\rho^{\kappa-1})$ near the edge on
bounded sets. The weak equation up to the edge follows by first
testing away from it and then using a cutoff linear in $\log\rho$
between $\delta^2$ and $\delta$. The integral of the squared gradient
of the cutoff on bounded sets is $O(1/|\log\delta|)$. This first
gives the identity for bounded $H^1_0$ test functions with zero trace
on $\mathcal D$, and then for all such tests by truncation.

The spherical restrictions are mixed eigenfunctions with eigenvalues
$b(b+4)$ by the polar formula for the Laplacian. They span a dense
subspace of the even spherical $L^2$ space. Indeed the functions
$\cos((j+1/2)\theta)$ form a complete orthogonal family on
$(0,\pi)$ by the one-dimensional mixed Fourier expansion. For each
$j$, the functions $(1-|y|^2)^{\kappa/2}$ times polynomials in $y$
are dense in $L^2(B_1^4)$ by polynomial density and positivity of
the weight almost everywhere. On the unit sphere each factor
$|X|^{2l}$ in the decomposition equals one, so the restrictions
of the harmonic terms span a dense subspace. The weak mixed identity
gives orthogonality for distinct eigenvalues. Choose an orthonormal
basis in each degree.

For a spherical eigenfunction $\phi$ of degree $b$ extended evenly across $L$, put
$m(r)=\int_{\mathbb S^5}M(r\theta)\phi(\theta)\,dS_\theta$.
Testing with $\eta(|X|)\phi(X/|X|)$ for $\eta\in C_c^\infty((0,1))$ gives
$m''+5m'/r-b(b+4)m/r^2=0$ on $(0,1)$.
The term $r^{-4-b}$ is excluded since
$\int_0^1r^5(r^{-4-b})^2\,dr=\infty$ and $M\in L^2(B_1)$.
Thus $m(r)$ is a multiple of $r^b$. Parseval's identity and
radial integration give the expansion. The dilation $X\mapsto X/2$
multiplies each term of degree $b>7/2$ by $2^{-b}\le2^{-9/2}$,
which gives the contraction by orthogonality.
\end{proof}

\begin{lemma}\label{lem:slit-approx}
Let $V$ be an even thin obstacle solution on $B_2$, let $a>0$,
and assume $\|V-aq\|_{L^\infty(B_2)}\le d$ for sufficiently
small $d>0$. Then there is a solution $M$ of the mixed problem
in $B_1$ satisfying
\[
 \|V-aq-M\|_{L^2(B_1)}\le C_{341}(a)d^{1+1/14}.
\]
\end{lemma}
\begin{proof}
Put $Z=V-aq$ and $\delta=C_{342}(a)d^{2/7}$.
Since $q|_L=s_+^{7/2}$, we have $V>0$ on
$B_1\cap\{z=0,s>\delta\}$ for $C_{342}(a)$ sufficiently large.
We claim that $V=0$ on $B_1\cap\{z=0,s<-\delta\}$.
Fix $Y=(y_0,-b,0)$ with $b>\delta$ and $|Y|<1$. Since
$\partial_z q(y,-b,0+)=-\lambda b^{5/2}$, homogeneity and
one-sided smoothness give a fixed $0<c<1/4$ such that
$q\le-c_1b^{5/2}|z|$ in $B_{cb}(Y)$. On this ball use the
harmonic polynomial
\[
 \phi(X)=c_2 b^{3/2}
       \left(|y-y_0|^2+(s+b)^2-5z^2\right)
\]
with $c_2>0$ small depending on $a$. On its boundary
$\phi-aq\ge c_3 b^{7/2}$, because the negative term
$6c_2 b^{3/2}z^2$ there is dominated by $a c_1 b^{5/2}|z|$.
Taking $C_{342}(a)$ sufficiently large gives $V\le\phi$ on
this sphere. The trace of $\phi$ is nonnegative on the thin plane.
Thus $\min\{V,\phi\}$ is admissible in $B_{cb}(Y)$.
Testing the variational inequality with this competitor and using
$\Delta\phi=0$ yields $V\le\phi$. In particular $V(Y)=0$.

Choose a smooth cutoff $\chi(\rho)$ which vanishes for
$\rho\le\delta$ and is one for $\rho\ge2\delta$, with
$0\le\chi\le1$. Among even functions in $H^1(B_1)$ with trace
$\chi Z$ on $\partial B_1$ and zero trace on $B_1\cap\mathcal D$,
let $M$ minimize the Dirichlet integral. The trace conditions on
$V$ and $q$ imply that $\chi Z$ is admissible. Truncation gives
$|M|\le d$. In $B_1\cap\{z>0,\rho>2\delta\}$ the difference $Z-M$
is harmonic. It vanishes on the spherical boundary of this region
and on $B_1\cap\{z=0,s<-2\delta\}$. On $B_1\cap\{z=0,s>2\delta\}$
we have $\partial_z(Z-M)=0$, since $V>0$ there and both $V$ and
$q$ are even and harmonic across that part of $L$.
For $z\ge0$ use the positive harmonic function
\[
 B(X)=C_{343}d(\delta/\rho)^{1/4}\cos(\theta/4)
 \quad\text{for }\rho>2\delta.
\]
On $\{z=0,s>0\}$ we have $\partial_zB=0$, and on the negative
slit $B>0$. Since $\cos(\theta/4)\ge1/\sqrt2$ for $0\le\theta\le\pi$,
we can take $C_{343}$ so that $B\ge2d\ge|Z-M|$ at $\rho=2\delta$.
Comparison for both signs of $Z-M$ in the upper half-ball
outside this tube gives $|Z-M|\le B$.
Outside the tube the integral of $B^2$ is bounded by a constant
times $d^2\delta^{1/2}\int_{2\delta}^1\rho^{1/2}\,d\rho$.
Inside the tube, $|Z-M|\le2d$ and the volume is at most
$C_{344}\delta^2$. Thus $\|Z-M\|_{L^2(B_1)}\le C_{345}d\delta^{1/4}$.
Substituting $\delta=C_{342}(a)d^{2/7}$ gives
$\|V-aq-M\|_{L^2(B_1)}\le C_{341}(a)d^{1+1/14}$.
\end{proof}

\begin{proposition}\label{prop:slit-sharp}
At every pair in $\mathcal P$ there exists $a>0$ such that
\begin{equation}\label{eq:slit-sharp}
 \sup_{B_r}|w^{\rm ev}-a q|
 \le C_{346} r^{9/2}\ell(r)
 \quad\text{for all sufficiently small }r>0 .
\end{equation}
\end{proposition}
\begin{proof}
Fix $p\in\mathcal P$ and a direction $e$ for which
\eqref{eq:slit-initial} holds. Decrease $\beta$ so that
$0<\beta<1$ and put $E_r=w^{\rm ev}(r\,\cdot)-b(r)q$.
For $r/2\le t\le r$, a change of variables gives
$\|E_r((t/r)\,\cdot)\|_{L^2(B_1)}\le(r/t)^3\|E_r\|_{L^2(B_1)}$.
Since $E_r((t/r)\,\cdot)-E_t=(b(t)-(t/r)^\lambda b(r))q$,
\eqref{eq:slit-initial} yields
\[
 \left|\frac{b(r)}{r^\lambda}-\frac{b(t)}{t^\lambda}\right|
 \le C_{347}r^\beta\quad\text{for }r/2\le t\le r.
\]
Along the radii $2^{-j}r$ the successive differences of the
quotients are bounded by $C_{347}2^{-j\beta}r^\beta$.
The series converges, and comparison with the intervening radii
gives a common limit $a\ge0$ with $b(r)/r^\lambda=a+O(r^\beta)$.
If $a=0$, then $h(r)=O(r^{\lambda+\beta})$, contradicting
\eqref{eq:slit-basic} with $\gamma=\beta/2$. Thus $a>0$.

Set $F=w^{\rm ev}-a q$ and
$B(r)=\|F(r\,\cdot)\|_{L^2(B_1)}$.
By \eqref{eq:slit-initial} and the estimate for $b(r)/r^\lambda-a$,
we have $B(r)\le C_{348}r^{\lambda+\beta}$. Let $V_r$ be as in
Lemma~\ref{lem:slit-replacement}. The identities $q|_L=s_+^{7/2}$
and $\partial_z q(y,s,0+)=-\tfrac72(-s)_+^{5/2}$ give
$-\Delta q=7(-s)_+^{5/2}\HH^5\lfloor L$ by even reflection.
For any competitor $F$ with the spherical trace of $aq$ in $B_{4r}$,
we have $F-aq\ge0$ on $B_{4r}\cap L\cap\{s\le0\}$ in the trace sense.
Integrating against the above density gives
$\int_{B_{4r}}\nabla(aq)\cdot\nabla(F-aq)\ge0$.
Thus $aq$ and $V_r$ both minimize the Dirichlet integral in $B_{4r}$
with zero thin obstacle on $L$, each with its own spherical trace.
The nonnegative measures $-\Delta V_r$ and $-\Delta(aq)$ are
supported on $L\cap\{V_r=0\}$ and $L\cap\{q=0\}$, respectively. Thus
$(V_r-aq)\Delta(V_r-aq)\ge0$. The weak product rule gives
$\Delta (V_r-aq)^2=2|\nabla(V_r-aq)|^2+
2(V_r-aq)\Delta(V_r-aq)\ge0$ in distributions.
The submean inequality and \eqref{eq:slit-replacement} give
\begin{equation}\label{eq:slit-sup}
 \sup_{B_{2r}} |V_r-aq|+\sup_{B_{2r}} |F|
 \le C_{349}\bigl(B(4r)+r^{\lambda+1}\bigr).
\end{equation}

Suppose $B(r)=O(r^{\lambda+\beta})$ for some $0<\beta<1$ and
put $\beta'=\min\{1,15\beta/14\}$.
Apply Lemma~\ref{lem:slit-approx} to $r^{-\lambda}V_r(r\,\cdot)$
with $d=C_{350}r^\beta$ by \eqref{eq:slit-sup}. Multiplication
by $r^\lambda$ gives an approximation error of order
$r^{\lambda+15\beta/14}$. Replacing $V_r$ by $w^{\rm ev}$ costs
$O(r^{\lambda+1})$ by \eqref{eq:slit-replacement}. If $M$ denotes
the solution of the mixed problem in $B_1$ furnished by
Lemma~\ref{lem:slit-approx} at scale $r$, then $M_r=r^\lambda M$
solves the same mixed problem and satisfies
\begin{equation}\label{eq:slit-linear}
 \|F(r\,\cdot)-M_r\|_{L^2(B_1)}
       \le C_{351}r^{\lambda+\beta'}.
\end{equation}
Thus $\|M_r\|_{L^2(B_1)}\le C_{352}r^{\lambda+\beta}$ and
\[
 \|M_{r/2}-M_r(\,\cdot/2)\|_{L^2(B_1)}
       \le C_{353}r^{\lambda+\beta'} .
\]
Let $M_{r,b}$ denote the orthogonal projection of $M_r$ onto the
space of solutions of degree $b$ in Lemma~\ref{lem:slit-modes}.
For $b\le\lambda$, the bound for $\|M_r\|_{L^2(B_1)}$ gives
$r^{-b}M_{r,b}\to0$ in $L^2(B_1)$ as $r\downarrow0$. Projecting the
estimate for $M_{r/2}-M_r(\,\cdot/2)$ onto the same space gives
\[
 \|(r/2)^{-b}M_{r/2,b}-r^{-b}M_{r,b}\|_{L^2(B_1)}
       \le C_{354} r^{\lambda+\beta'-b}.
\]
Since $\lambda+\beta'-b>0$, the bounds at the radii $2^{-j}r$
are summable. The normalized projections tend to zero, so
telescoping and multiplying by $r^b$ gives
$\|M_{r,b}\|_{L^2(B_1)}\le C_{355}r^{\lambda+\beta'}$.
Let $M_{r,>}$ be the sum of the terms of $M_r$ of degree greater
than $\lambda$. By the contraction in Lemma~\ref{lem:slit-modes},
\[
 \|M_{r/2,>}\|_{L^2(B_1)}
 \le 2^{-9/2}\|M_{r,>}\|_{L^2(B_1)}
       +C_{353}r^{\lambda+\beta'} .
\]
After division by $(r/2)^{\lambda+\beta'}$, the coefficient of
$r^{-\lambda-\beta'}\|M_{r,>}\|_{L^2(B_1)}$ is $2^{\beta'-1}$.
Iterate from outer radii in a fixed interval $[r_*,2r_*]$ with
$r_*>0$ sufficiently small. If $\beta'<1$, summing the geometric
series gives $\|M_{r,>}\|_{L^2(B_1)}\le C_{356}r^{\lambda+\beta'}$.
If $\beta'=1$, each of the $O(\ell(r))$ scales contributes a bounded
amount after normalization, giving
$\|M_{r,>}\|_{L^2(B_1)}\le C_{357}r^{9/2}\ell(r)$.
Adding the bounds for $b\le\lambda$ and the error in
\eqref{eq:slit-linear}, we obtain $B(r)=O(r^{\lambda+\beta'})$
if $\beta'<1$ and $B(r)=O(r^{9/2}\ell(r))$ if $\beta'=1$.
The iteration $\beta\mapsto\min\{1,15\beta/14\}$ reaches $1$
in finitely many steps. Applying \eqref{eq:slit-sup} at this
last step gives \eqref{eq:slit-sharp}.
\end{proof}

\subsection{The parameter estimate}

\begin{lemma}\label{lem:slit-barrier}
At a pair in $\mathcal P$, for each $0<\chi<1$ there are
$c_\chi,r_0>0$ such that
\begin{equation}\label{eq:slit-cap}
 u^t(x+X)-u^{t_0}(x+X)\ge c_\chi (t-t_0)r^{1/2}
 \quad\text{for } |X|=r<r_0,\ |z|\ge\chi r,\ t>t_0 .
\end{equation}
\end{lemma}
\begin{proof}
We adapt the slit comparison from the proof of
\cite[Proposition 4.3]{Kim26} to dimension six. For $X\in K$ with $r=|X|$
small, the proof of Lemma~\ref{lem:slit-replacement} gives
$|z|\le C_{358}r^2$ and $|w(X)|\le C_{359}r^5$.
By \eqref{eq:slit-basic}, reflection across $L$ changes $w(X)$
by at most $C_{360}r^{9/2}$. Since $|\nabla q|\le C_{361}r^{5/2}$
in either half of $B_{2r}$ and $q(s,0)=s_+^{7/2}$,
\eqref{eq:slit-sharp} yields
\[
 s_+^{7/2}\le C_{362}r^{9/2}\ell(r)
 \quad\text{on }K.
\]
For $H=Q_{1/2}$ we have $H^2=(\rho+s)/2\le s_++|z|/2$.
On $K$ this gives $H=O(r^{9/14}\ell(r)^{1/7}+r)$, so
$H\le C_{363}r^\alpha$ with $\alpha=3/5<9/14$.

For positive constants $B,C,D$ consider the function
\[
 \Psi=H-B r^\alpha+C r^{\alpha-1/2}H+D r^{\alpha-1}H^2
 \quad\text{for } r>0,
\]
extended by zero at the origin. Fix $B>C_{363}$. Off the slit,
$H$ is harmonic, $|\nabla H|^2=1/(4\rho)$ and $H\le r^{1/2}$.
The product rule and homogeneity give
\[
 \begin{aligned}
 r^{2-\alpha}\Delta\Psi
 &=-B\alpha(\alpha+4)
   +C(\alpha-1/2)(\alpha+9/2)\frac{H}{\sqrt r}\\
 &\quad+D\left(\frac{r}{2\rho}
         +(\alpha-1)(\alpha+5)\frac{H^2}{r}\right).
 \end{aligned}
\]
First take $D>2B\alpha(\alpha+4)$, and then choose $C$ so that
$C(\alpha-1/2)(\alpha+9/2)>D(1-\alpha)(\alpha+5)$.
Since $\rho\le r$, the term $Dr/(2\rho)$ dominates
$B\alpha(\alpha+4)$. Also $H^2/r\le H/\sqrt r$, so the terms
involving $H$ have nonnegative sum. Thus $\Delta\Psi\ge0$.
On $K\setminus\{0\}$, $H\le C_{363}r^\alpha$ and $\alpha>1/2$
give $\Psi\le(C_{363}-B)r^\alpha+o(r^\alpha)<0$ near zero.
On the slit $\Psi=-Br^\alpha$. Hence $\{\Psi>0\}$ lies in
$\{U>0\}$ near zero.
Fix a sufficiently small $R>0$. The set
$\partial B_R\cap\{\Psi\ge0\}$ is a compact subset of $\{U>0\}$.
By the comparison following Theorem~\ref{thm:main}, as in
\cite[Lemma 9.2]{FRS20}, the quotient $(u^t(x+\cdot)-U)/(t-t_0)$
has a positive lower bound on this compact set, uniform in $t>t_0$.
The quotient is harmonic in $B_R\cap\{\Psi>0\}$ and nonnegative
on $B_R\cap\{\Psi=0\}$. Since $\Psi$ is bounded on $\partial B_R$,
comparison in $B_R\cap\{\Psi>0\}$ gives a lower bound for the quotient
by a fixed positive multiple of $\Psi$. On $|z|\ge\chi r$ we have
$H\ge c'_\chi\sqrt r$ and $\Psi\ge H-Br^\alpha$, proving
\eqref{eq:slit-cap} after decreasing $r_0$.
\end{proof}

We use one elementary consequence of the signs of the slit profiles.
In the next lemma the normal $\mathbf{n}$ is fixed. We write $Q_\lambda(s+b,z)$
for the profile with the first variable shifted by $b$.

\begin{lemma}\label{lem:slit-signed}
Fix $0<a_0<a_1$. There are $b_0,c>0$ such that for any unit
$e,e'\in L$, $a,a'\in[a_0,a_1]$ and $|b|\le b_0$, the function
\[
 G(X)=a'Q_{\lambda,e'}(X)-aQ_\lambda(e\cdot X+b,z)
\]
satisfies
\[
 \sup_{B_1}G_-\ge c\bigl(|a'-a|+|e'-e|+|b|\bigr).
\]
\end{lemma}
\begin{proof}
Otherwise, along a sequence with $b\to0$ we have
$d=|a'-a|+|e'-e|+|b|>0$ and $\sup_{B_1}G_-/d\to0$.
Pass to a subsequence on which the amplitudes and directions converge.
The limit of $G$ is nonnegative on $B_1$. Restriction to $L$ gives
inclusion of the open positive
half-space for $e$ in that for $e'$, hence equality of the limiting
directions. Since $Q_\lambda$ changes sign, the limiting amplitudes
also agree. Denote the common limits by $e$ and $a$.
Thus $d\to0$. Pass to a further subsequence with
$((a'-a)/d,(e'-e)/d,b/d)\to(A_0,V,B_0)$. Since
$(e'-e)\cdot(e'+e)=0$, we have $V\perp e$. The limit of $G/d$ is
the nonnegative function
\[
 A_0 Q_{\lambda,e}(X)+a\lambda(V\cdot X-B_0)Q_{\lambda-1,e}(X)
 \quad\text{in }B_1,
\]
where $V\in L\cap e^\perp$ and $|A_0|+|V|+|B_0|=1$.
Indeed $\partial_sQ_\lambda=\lambda Q_{\lambda-1}$ continuously
on the closed upper half-plane and we use even reflection.
The term homogeneous of degree $5/2$ changes sign unless $B_0=0$,
as seen by shrinking towards zero. With $B_0=0$, restriction to
$X\in\operatorname{span}\{e,\mathbf{n}\}$ and the change of sign of
$Q_\lambda$ give $A_0=0$. Varying the sign of the component along
$V$ while keeping $s>0$ and $z=0$ fixed then gives $V=0$.
Thus $|A_0|+|V|+|B_0|=0$, contrary to the normalization
$|A_0|+|V|+|B_0|=1$.
\end{proof}

\begin{proposition}\label{prop:slit-time}
The spatial projection of $\mathcal P$ is contained in countably
many four-dimensional Lipschitz graphs. On countably many pieces of
$\mathcal P$ there are $C_{364},r_0>0$ such that
\[
 |t-t_0|\le C_{364} r^4\ell(r)
 \quad\text{for } (x,t_0),(x',t)\text{ in the piece},
 \quad 0<r=|x'-x|<r_0.
\]
Consequently $\LL^1(\pi_t\mathcal P)=0$.
\end{proposition}
\begin{proof}
At each pair choose one direction $e$ satisfying \eqref{eq:slit-initial}.
Localize by upper bounds on the polynomial coefficients and on the
constants in the first inequality of \eqref{eq:slit-basic} and in
\eqref{eq:slit-sharp}. Impose positive lower bounds on the radii
for these two estimates and on $c_{1/4},r_0$ in \eqref{eq:slit-cap}.
Finally, restrict $a$ to $[a_0,a_1]\subset(0,\infty)$. These restrictions require
only countably many choices. Fix two pairs $(x,t_0),(x',t)$ in one
piece, ordered so that $t_0\le t$. Use primes for the data at $(x',t)$
and put $d=x'-x$, $r=|d|>0$. For the comparison take $R=Dr$, where
$D>2$ is fixed so that $1/D<b_0$ in Lemma~\ref{lem:slit-signed}.
In common ambient coordinates define
\[
 J(X)=P'(X)-P(d+X)\quad\text{for }X\in\R^6 .
\]
Monotonicity gives $J\ge-C_{365}R^\lambda$ on $B_{4R}$.
Also $J(0)=-P(d)\le C_{366}R^5$ by \eqref{eq:slit-A}.
Since $J$ is harmonic, the Harnack inequality gives
$\|J\|_{L^\infty(B_{2R})}\le C_{367}R^\lambda$.
Comparing quadratic coefficients on this scale yields
$\|\mathbf{n}'\otimes \mathbf{n}'-\mathbf{n}\otimes \mathbf{n}\|\le C_{368}R$, since translating
the cubic and quartic terms changes the quadratic coefficients by
$O(R)$. Choose the sign of $\mathbf{n}'$ such that $|\mathbf{n}'-\mathbf{n}|\le C_{369}R$,
also changing the sign of $A'$ if necessary. Moreover, $d\in K$
by monotonicity, so $|d\cdot \mathbf{n}|\le C_{370}R^2$.

On the cap $X\in B_R$, $X\cdot \mathbf{n}\ge R/2$, the sum
$A'(X)+A(d+X)$ is bounded below by $R/2$ for small $R$.
By factoring the difference of squares in \eqref{eq:slit-A},
we obtain $|A'(X)-A(d+X)|\le C_{371}R^{\lambda-1}$ on this cap,
hence on $B_R$ by finite-dimensional norm equivalence for the
rescaled polynomials. On $L\cap B_R$ the sum is $O(R^2)$.
Consequently $|J|\le C_{372}R^{\lambda+1}$ on $L\cap B_R$.
The even part of a harmonic polynomial is uniquely determined by
its trace on $L$, by harmonicity and its zero normal derivative
there. Norm equivalence gives
\begin{equation}\label{eq:slit-even-J}
 \|J^{\rm ev}\|_{L^\infty(B_R)}\le C_{373}R^{\lambda+1}.
\end{equation}

Choose an orthogonal map $O$ with $O\mathbf{n}=\mathbf{n}'$ and
$\|O-I\|\le C_{374}R$, and put $e''=O^{-1}e'\in L$.
Let $f(X)=u^t(x'+X)-u^{t_0}(x'+X)\ge0$.
Write $f(X)=J(X)+w'(X)-w(d+X)$. For $X\in B_R$, both $|OX-X|$
and $|d-\Pi_Ld|$ are $O(R^2)$. By \eqref{eq:slit-basic}, replacing
$w'(X)$ by $w'(OX)$ and $w(d+X)$ by $w(\Pi_Ld+X)$ changes $f$
by at most $C_{375}R^{\lambda+1}$. Taking the even part relative to
$L$ and setting $b=e\cdot d/R$, we see from
\eqref{eq:slit-sharp} and \eqref{eq:slit-even-J} that
\[
 R^{-\lambda} f^{\rm ev}(RX)
 =a'Q_{\lambda,e''}(X)-a Q_\lambda(e\cdot X+b,z)
          +O(R\ell(R))\quad\text{for }X\in B_1.
\]
By nonnegativity and Lemma~\ref{lem:slit-signed},
\[
 |b|+|e''-e|+|a'-a|\le C_{376}R\ell(R).
\]
The profiles on $B_1$ depend locally Lipschitz continuously on
the shift, direction and amplitude. Since $e\cdot d=Rb$ and
$0\le f\le2f^{\rm ev}$, we obtain
\[
 |e\cdot d|\le C_{377}r^2\ell(r),\qquad
 \sup_{B_R}f\le C_{378}R^{9/2}\ell(R).
\]
Since $D>2$, the ball $B_R(x')$ contains the caps
$|X|=R/2$, $|X\cdot\mathbf{n}|\ge R/8$ about $x$.
By \eqref{eq:slit-cap},
$c_{1/4}(t-t_0)(R/2)^{1/2}\le C_{378}R^{9/2}\ell(R)$
when $t>t_0$. Substituting $R=Dr$ proves the parameter estimate.

The bounds for $|d\cdot\mathbf{n}|$ and $|d\cdot e|$ give
$\operatorname{dist}(d,L\cap e^\perp)\le C_{379}r^2\ell(r)$,
where $L$ and $e$ are taken at $(x,t_0)$. Subdivide each piece according
to a finite cover of the Grassmannian by balls of radius $1/8$
in the norm of the orthogonal projections. Restrict further to
cubes of sufficiently small diameter. Then for all displacements
on a piece, the projection onto one fixed four-plane has length
at least $|d|/2$. The inverse projection is $2$-Lipschitz on
its image. Extending its two normal components gives a Lipschitz
graph. By \cite[Lemma 6.2(c)]{FRS20} and strict boundary increase,
each spatial point determines at most one singular parameter.
If $\delta$ is the distance between two graph coordinates on
the piece, then $\delta\le r\le2\delta$. Hence
$r^4\ell(r)\le16\delta^4\ell(\delta)$, so the parameter in graph
coordinates has modulus bounded by a constant times $\delta^4\ell(\delta)$.
By \cite[Theorem 2]{AC25} its image has measure zero since
\[
 \int_0^{r_0}\frac{dr}{r\ell(r)^{1/4}}=\infty.
\]
Taking the countable union gives $\LL^1(\pi_t\mathcal P)=0$.
\end{proof}

\section{Two-point estimates at nonintegral frequencies}
\label{sec:nonintegral}

\subsection{Tangential derivatives and differences at nonintegral frequencies}
\label{sec:mixed-transfer}

Let $\mathcal B=\{p\in\mathcal T_3:3<\lambda_3(p)<4\}$.
For $p=(x,t_0)\in\mathcal B$ put $\lambda(p)=\lambda_3(p)$ and
$U_p(X)=u^{t_0}(x+X)$ for $X\in B_1-x$. Thus $U_p\ge0$ and
$\Delta U_p=\ind_{\{U_p>0\}}$ in $B_1-x$ by \eqref{eq:obstacle}.
Let $L_p$ be the kernel of the quadratic blow-up of $U_p$ at zero.
Write $P_{3,p}$ and $A_{3,p}$ for the polynomials in
\eqref{eq:odd-square} at this point. In this section we set
\[
 w_p=U_p-P_{3,p},\qquad H_p(r)=\|w_p(r\,\cdot)\|_{L^2(\mathbb S^5)} .
\]
A superscript $\mathrm{ev}$ denotes the even part relative to $L_p$.

Fix $3<\lambda_0<\lambda_1<\lambda_2<4$.
We work on pieces where $\lambda_0\le\lambda(p)\le\lambda_1$,
the centres and parameters stay in compact subsets, the coefficients
of the polynomials are bounded, and
\begin{equation}\label{eq:mixed-basic}
 \sup_{B_r}|w_p|+r\sup_{B_r}|\nabla w_p|\le C_{801}r^{\lambda_0},
 \qquad H_p(r)\ge c_{10} r^{\lambda_2}
 \quad\text{for }0<r<r_0 .
\end{equation}
Taking rational $\lambda_0,\lambda_1,\lambda_2$, compact exhaustions
and integer bounds for $C_{801},c_{10}^{-1},r_0^{-1}$ and the
coefficients gives a countable cover, by
\cite[Lemmas 4.1, 4.7, 4.9 and Proposition 4.12(a)]{FRS20}.
Here $P_{3,p}$ is the polynomial in \cite[(4.10)]{FRS20}, as verified
after \eqref{eq:slit-basic}. Since $\lambda(p)<4<9/2<5$, the
truncation at $9/2$ gives $\lambda(p)$ by \cite[Lemma 5.6]{FZ25}
and the argument following \eqref{eq:odd-growth}.

For all sufficiently small $r>0$, let $\widetilde V_{p,r}$ minimize
the Dirichlet integral in $B_{4r}$ among functions in $H^1(B_{4r})$
with trace $w_p+C_{806}r^{\lambda_0+1}$ on $\partial B_{4r}$ and
nonnegative trace on $B_{4r}\cap L_p$. We choose $C_{806}$ large
enough for the whole piece, as justified below. By the decomposition
in Section~\ref{sec:slit-sharp}, $V_{p,r}=\widetilde V_{p,r}^{\rm ev}$
solves the zero thin obstacle problem in $B_{4r}$ with thin space
$L_p$ and spherical trace $w_p^{\rm ev}+C_{806}r^{\lambda_0+1}$.
We claim that
\begin{equation}\label{eq:mixed-replacement}
 \|V_{p,r}-w_p^{\rm ev}\|_{L^\infty(B_{4r})}
 \le C_{802}r^{\lambda_0+1}.
\end{equation}
To obtain \eqref{eq:mixed-replacement}, apply the proof of
Lemma~\ref{lem:slit-replacement} with $\lambda_0$ in place of $7/2$.
In coordinates $X=(y,z)$ with $L_p=\{z=0\}$, on $\{U_p=0\}\cap B_{5r}$ we have
$|A_{3,p}|\le C_{803}r^{\lambda_0-1}$ by \eqref{eq:mixed-basic}
and $\nabla U_p=0$. Hence $|z|\le C_{804}r^2$ and
$|w_p|\le C_{805}r^{\lambda_0+1}$ there, since both
$2\lambda_0-2$ and $5$ exceed $\lambda_0+1$. On the graph
$A_{3,p}=0$ in $B_{5r}$ we have $w_p\ge -C_{807}r^5$ by
\eqref{eq:odd-square} and $U_p\ge0$. Every point of
$L_p\cap\overline{B}_{4r}$ lies within normal distance $O(r^2)$
of this graph, so \eqref{eq:mixed-basic} bounds the change in
$w_p$ along the connecting segment by $O(r^{\lambda_0+1})$.
Thus $w_p+C_{806}r^{\lambda_0+1}$ is admissible for a uniform
choice of $C_{806}$. Since $-\Delta w_p=\ind_{\{U_p=0\}}$, the
comparison in the proof of Lemma~\ref{lem:slit-replacement} gives
$\|\widetilde V_{p,r}-w_p\|_{L^\infty(B_{4r})}\le C_{802}r^{\lambda_0+1}$.
Taking even parts proves \eqref{eq:mixed-replacement}.

Fix $p$ on one piece. Let $p_i$ belong to the same piece and assume
$p_i\to p$, $\lambda(p_i)\to\lambda(p)$ and $s_i\downarrow0$.
Choose rotations $O_i\to{\rm Id}$ with $O_iL_p=L_{p_i}$.
In the following compactness argument we suppress precomposition
by $O_i$ in the rescaled functions at $p_i$. Along a subsequence,
\begin{equation}\label{eq:mixed-compact}
 \frac{w_{p_i}(s_i\,\cdot)}{H_{p_i}(s_i)}\to q
 \quad\text{locally uniformly and strongly in }H^1_{\rm loc}(\R^6),
\end{equation}
where $q$ solves the zero thin obstacle problem in $\R^6$ with
thin space $L_p$. It is even across $L_p$, homogeneous of degree
$\lambda(p)$ and normalized by $\|q\|_{L^2(\mathbb S^5)}=1$.
Along the same subsequence,
$V_{p_i,s_i}(s_i\,\cdot)/H_{p_i}(s_i)$ converges to $q$ locally
uniformly in $B_4$ and strongly in $H^1_{\rm loc}(B_4)$.

In \eqref{eq:mixed-compact} we allow $s_i$ to be smaller than
the distance between the spatial centres of $p_i$ and $p$.
Write $p_i=(x_i,t_i)$ and $p=(x,t_0)$. By continuity of $u$ and
the uniform interior $C^{1,1}$ bound, $U_{p_i}\to U_p$ in $C^1$
on compact subsets of the common centred domain. Along any
subsequence on which the quadratic and cubic coefficients converge,
\eqref{eq:mixed-basic} gives an expansion of $U_p$ through degree
three. Its uniqueness identifies both limits with the coefficients
at $p$. Since the coefficients are bounded on the piece, the
recursion in \eqref{eq:odd-square} gives $P_{3,p_i}\to P_{3,p}$
coefficientwise along the full sequence.
Fix $\gamma=9/2$ and a common interior radius $\delta>0$ on the piece. Applying
the formula of \cite[Lemma 4.9]{FRS20} to
$\delta^{-2}U_{p_i}(\delta\,\cdot)$ introduces the coefficient
$\xi=\delta^{4-2\gamma}$ in the truncation at physical radius $s$.
For $v=w_{p_i}$, write
\[
 \Phi_i(s)=
 \frac{s^{-4}\int_{B_s}|\nabla v|^2+\gamma \xi s^{2\gamma}}
 {H_{p_i}(s)^2+\xi s^{2\gamma}} .
\]
Let $\Phi_p$ be the quotient obtained by replacing $w_{p_i}$ and
$H_{p_i}$ by $w_p$ and $H_p$, with the same $\gamma$ and $\xi$.
For each fixed small $s>0$, $\Phi_i(s)\to\Phi_p(s)$.
By \cite[Lemma 4.9]{FRS20},
$\Phi_i(s)+C_{811}\sqrt{s}$ is nondecreasing uniformly in $i$,
and $\Phi_i(0+)=\lambda(p_i)$. Indeed, multiplying the truncation
term by the fixed $\xi$ preserves the limit since
$\xi s^{2\gamma}/H_{p_i}(s)^2\le\xi c_{10}^{-2}s^{2(\gamma-\lambda_2)}$
by \eqref{eq:mixed-basic}. For fixed $b>0$ and small $s>0$, we have
\[
 \lambda(p_i)\le\Phi_i(bs_i)+C_{811}\sqrt{bs_i}
 \le\Phi_i(s)+C_{811}\sqrt s\quad\text{whenever }bs_i<s.
\]
Since $\lambda(p_i)\to\lambda(p)$ and the limiting quotient at $p$
tends to $\lambda(p)$ as $s\downarrow0$, we obtain
$\Phi_i(bs_i)\to\lambda(p)$ for each fixed $b>0$ by taking first
$i\to\infty$ and then $s\downarrow0$.

Write $H_i=H_{p_i}$. We compare $H_i$ at nearby radii by integration
along rays. For a related estimate for the squared height, see
\cite[Lemma 4.1]{FRS20}. The uniform
bound for $\Phi_i$ at a fixed small radius, the monotonicity of
$\Phi_i(t)+C_{811}\sqrt t$ and \eqref{eq:mixed-basic} give
$t^{-4}\int_{B_t}|\nabla w_{p_i}|^2\le C_1 H_i(t)^2$ for all
sufficiently small $t$, uniformly in $i$. For $s\le t\le2s$,
Cauchy--Schwarz along radii bounds $|H_i(t)-H_i(s)|$ by
$(\int_s^t \rho^{-5}\,d\rho)^{1/2}\|\nabla w_{p_i}\|_{L^2(B_t)}$,
hence by $C_2\sqrt{t/s-1}\,H_i(t)$. For $t/s\le1+(2C_2)^{-2}$
and $t\le2s$, this gives $H_i(t)/2\le H_i(s)\le3H_i(t)/2$.
For fixed $b>1$, a number of steps depending only on $b$ and
$C_2$ suffices to compare the heights throughout $[s_i/b,bs_i]$.
Thus $H_i(\tau s_i)\asymp_b H_i(s_i)$ for $b^{-1}\le\tau\le b$
and all large $i$. Integrating in $\tau$
bounds $\|w_{p_i}(s_i\,\cdot)\|_{L^2(B_b\setminus B_{1/b})}$
by $C_{812}(b)H_i(s_i)$. For fixed $R\ge1$, apply the gradient
estimate of \cite[Lemma 4.7]{FRS20} at radius $2Rs_i$,
using the annular bound with $b=10R$. The error
$(2Rs_i)^5/H_i(s_i)$ tends to zero by \eqref{eq:mixed-basic}.
This gives a uniform Lipschitz bound on $B_R$ for the normalized
remainders, which vanish at zero.
Put $v_i=w_{p_i}(s_i\,\cdot)/H_{p_i}(s_i)$ and $\mu_i=-\Delta v_i$.
On each fixed ball and for all large $i$, the equation for $w_{p_i}$
gives $d\mu_i=s_i^2 H_{p_i}(s_i)^{-1}
\ind_{\{U_{p_i}(s_i\,\cdot)=0\}}\,dX$.
For a compact set $E$ choose $0\le\chi\in C_c^\infty(\R^6)$ equal
to one near $E$. Since $\mu_i\ge0$,
$\mu_i(E)\le-\int v_i\Delta\chi$ for large $i$. The local uniform
bound on $v_i$ makes the right-hand side bounded independently
of $i$. For a smooth cutoff $\eta$ supported in a
fixed ball $B$, testing with $\eta^2(v_i-v_j)$ gives
\[
 \int_B\eta^2|\nabla(v_i-v_j)|^2
 \le 2\|\eta\|_\infty^2\|v_i-v_j\|_{L^\infty(B)}(\mu_i+\mu_j)(B)
 +4\int_B|\nabla\eta|^2|v_i-v_j|^2 .
\]
The local Lipschitz bounds give a subsequence converging locally
uniformly to $q$. The last estimate makes this subsequence Cauchy
in $H^1$ on compactly contained balls, so $v_i\to q$ strongly in
$H^1_{\rm loc}$ along it. By normalization,
$\|q\|_{L^2(\mathbb S^5)}=1$. Fix $b>0$. By the estimate for
$\widetilde V_{p,r}$ preceding \eqref{eq:mixed-compact} and the
lower bound in \eqref{eq:mixed-basic}, the functions
$Q_i=\widetilde V_{p_i,bs_i}(s_i\,\cdot)/H_{p_i}(s_i)$ differ from
$v_i$ by $O_b(s_i^{\lambda_0+1-\lambda_2})=o(1)$ on $B_{4b}$.
After rotation, $Q_i$ minimizes the Dirichlet integral in $B_{4b}$
with zero thin obstacle on $L_p$ and its own spherical trace.
In particular, $-\Delta Q_i$ is a nonnegative measure.
Since $Q_i\to q$ locally uniformly, the cutoff argument for $\mu_i$
bounds the masses of $-\Delta Q_i$ on compact subsets of $B_{4b}$.
The same energy estimate for differences now gives $Q_i\to q$
strongly in $H^1_{\rm loc}(B_{4b})$.

Let $F\in H^1(B_b)$ have trace $q$ on $\partial B_b$ and
nonnegative trace on $B_b\cap L_p$. Extend $F$ by $q$ outside $B_b$.
Choose $\chi\in C_c^\infty(B_{4b})$ with $0\le\chi\le1$ and
$\chi=1$ on $B_b$. Since $q\ge0$ on $L_p$ by local uniform
convergence, $Q_i+\chi(F-Q_i)$ is admissible. Passing to the
limit in $\int_{B_{4b}}\nabla Q_i\cdot\nabla[\chi(F-Q_i)]\ge0$
gives $\int_{B_b}\nabla q\cdot\nabla(F-q)\ge0$. Hence $q$ minimizes
the Dirichlet integral in every $B_b$ with thin space $L_p$ and
its own trace. By Section~\ref{sec:slit-sharp}, $q-q^{\rm ev}$
is harmonic in $\R^6$.

For every $b>0$, $\|q\|_{L^2(\partial B_b)}>0$. Indeed, if $q$
vanished on $\partial B_b$, then $q$ would have zero boundary
values on every component of $B_b\cap\{q\ne0\}$. Since $q$ is
harmonic on each such component, the maximum principle would
give $q=0$ in $B_b$. Unique continuation in each half-space
would then contradict $\|q\|_{L^2(\mathbb S^5)}=1$.
By \eqref{eq:mixed-basic}, $\xi(bs_i)^{2\gamma}/H_{p_i}(s_i)^2\to0$.
Thus the strong $H^1_{\rm loc}$ and locally uniform convergence in
\eqref{eq:mixed-compact} give
$b\int_{B_b}|\nabla q|^2/\int_{\partial B_b}q^2
=\lim_{i\to\infty}\Phi_i(bs_i)=\lambda(p)$ for every $b>0$.
For the equality case of the Almgren frequency formula
\cite{ACS08,GP09}, we use two variations that preserve the thin
obstacle for $q$ itself.
Write $E(b)=\int_{B_b}|\nabla q|^2$, $S(b)=\int_{\partial B_b}q^2$
and $N(b)=bE(b)/S(b)$ for $b>0$. Put $\rho=|X|$ and take
a smooth radial cutoff $\eta(\rho)$ supported in a ball $B$ centred
at zero. Both $(1+\tau\eta)q$ and $X\mapsto q((1+\tau\eta)X)$
are admissible in $B$ for small $|\tau|$. Differentiating the
energies at $\tau=0$, after a change of variables in the second
integral, gives
\[
 \int_B\bigl(\eta|\nabla q|^2+\eta' q\,\partial_\rho q\bigr)=0,
 \quad
 \int_B\bigl((4\eta+\rho\eta')|\nabla q|^2
       -2\rho\eta'|\partial_\rho q|^2\bigr)=0.
\]
Approximating the indicator of $[0,b]$ by radial cutoffs gives
$E(b)=\int_{\partial B_b}q\,\partial_\rho q$ and
$bE'(b)=4E(b)+2b\int_{\partial B_b}|\partial_\rho q|^2$
for almost every $b>0$. Since $S'(b)=5S(b)/b+2E(b)$ and
$N(b)=\lambda(p)$, we obtain
\[
 0=N'(b)=\frac{2b}{S(b)}\int_{\partial B_b}
 \left|\partial_\rho q-\frac{\lambda(p)}{b}q\right|^2
 \quad\text{for almost every }b>0.
\]
Integration along rays and continuity give homogeneity of degree
$\lambda(p)$.
The entire harmonic function $q-q^{\rm ev}$ is analytic at zero
and homogeneous of nonintegral degree $\lambda(p)$, so it vanishes.
Taking $b=1$ in the convergence of $Q_i$ and projecting onto
the even part therefore gives
$V_{p_i,s_i}(s_i\,\cdot)/H_{p_i}(s_i)\to q$ locally uniformly
and strongly in $H^1_{\rm loc}(B_4)$.

\subsubsection*{The mixed boundary condition}

Write $L=\{z=0\}$ and let $q$ be a limit in
\eqref{eq:mixed-compact} with $L_p=L$. Put
\[
 K(q)=\{X\in L:q(X)=0\},\qquad
 K^-(q)=\{X=(y,0)\in L:\partial_z q(y,0+)<0\},
\]
where the derivative is taken from the upper half-space.
For a ball $B$ centred at zero, a solution of the mixed problem
associated with $q$ is a function $Z\in H^1_{\rm loc}(B)$ that
is even in $z$, has zero trace on $B\cap K(q)$ and satisfies
\begin{equation}\label{eq:mixed-weak}
 \int_B\nabla Z\cdot\nabla\phi=0
 \quad\text{for every compactly supported }\phi\in H^1(B)
 \text{ with zero trace on }K(q).
\end{equation}
The two relatively open sets $K^-(q)$ and $L\setminus K(q)$ are
nonempty. Indeed, the upper normal derivative is continuous by
\cite{AC06}. If it vanished throughout $L$, even reflection would
give a harmonic function. If the trace vanished throughout $L$,
odd reflection from above would give a harmonic function. Either
conclusion contradicts nonintegral homogeneity.

The set $K(q)\setminus K^-(q)$ has locally zero $H^1$ capacity.
In fact, the relative free boundary of $K(q)$ has locally finite
$\HH^4$ measure by \cite[Theorem 1.1]{FoSp18}.
On the relative interior of $K(q)$, odd reflection from above
makes $y\mapsto\partial_z q(y,0+)$ real analytic. Vanishing on
an open set would give zero Cauchy data there and force $q=0$.
At a zero of order $m$, some derivative of order $m-1$ vanishes
with nonzero gradient. For each such derivative, its regular zero
set is covered by countably many smooth hypersurface patches in
$L$ by the implicit function theorem.
For completeness, a bounded set of finite $\HH^4$ measure admits
covers by balls of arbitrarily small radii with bounded sum of fourth
powers of the radii. Take cutoffs equal to one on these balls,
supported on the doubled balls, with gradients bounded by a fixed
multiple of the reciprocal radius. Their maximum has bounded $H^1$
norm and tends to zero in $L^2$ as the largest radius tends to zero.
The maxima thus converge weakly to zero in $H^1$. By Mazur's lemma,
convex combinations of tails converge strongly to zero in $H^1$
and remain at least one near the covered set. Apply this argument
to bounded portions of the relative free boundary and to compact
patches of the hypersurfaces in the relative interior. Countable
subadditivity gives locally zero $H^1$ capacity for $K(q)\setminus K^-(q)$.

Let $V_i$ and $\widehat V_i$ be even solutions of the zero thin
obstacle problem in $B$ with common thin space $L$, each with
its own boundary data. Suppose both sequences converge locally
uniformly in $B$ to $q$. Let $Z_i$ be scalar multiples of
$V_i-\widehat V_i$ or of $\partial_{e_i}V_i$ for unit vectors
$e_i\in L$. If $Z_i$ are locally bounded in $L^2(B)$, a subsequence
converges strongly in $L^2_{\rm loc}(B)$ and weakly in
$H^1_{\rm loc}(B)$ to a solution of \eqref{eq:mixed-weak}.

For any two solutions $V_i,\widehat V_i$ of the zero thin obstacle
problem in $B$ with the same thin space $L$, the signs and supports
of their Laplacians give $Z_i\Delta Z_i\ge0$ for any scalar
multiple $Z_i$ of $V_i-\widehat V_i$. Testing with $\eta^2 Z_i$ and applying
Cauchy--Schwarz gives, for every $\eta\in C_c^\infty(B)$,
\begin{equation}\label{eq:mixed-cacc}
 \int \eta^2 |\nabla Z_i|^2\le4\int |\nabla\eta|^2 Z_i^2 .
\end{equation}
For tangential derivatives, apply \eqref{eq:mixed-cacc} to
difference quotients. On interior balls these converge strongly
in $L^2$ to the derivative and their gradients are bounded in
$L^2$ by the estimate. Weak lower semicontinuity gives
\eqref{eq:mixed-cacc} for the derivative.
On compact subsets of $B\cap(L\setminus K(q))$ the traces of $V_i$
and $\widehat V_i$ are eventually positive. Thus $Z_i$ is harmonic
across each such compact set for all large $i$. On the upper side,
the local estimates of \cite{AC06} give $C^1$ compactness up to
the plane. Local uniform convergence identifies the limits of
$\partial_zV_i(\cdot,0+)$ and $\partial_z\widehat V_i(\cdot,0+)$
with $\partial_z q(\cdot,0+)$. On each compact
subset of $B\cap K^-(q)$ the two derivatives are therefore strictly
negative for large $i$. Complementarity forces both traces to
vanish there, hence also the trace of $Z_i$ in the relative
interior. The weak limit $Z$ thus has zero trace on $B\cap K^-(q)$.
Near each point of $B\cap K^-(q)$, pass to the
weak $H^1$ limit separately in the two half-balls with test
functions of zero trace on the flat boundary. Together with
harmonicity across $L\setminus K(q)$, this proves
\eqref{eq:mixed-weak} for tests supported away from
$K(q)\setminus K^-(q)$. Cutoffs of arbitrarily small $H^1$ norm
near this exceptional set give the identity for bounded tests.
Truncation then gives it for all tests in \eqref{eq:mixed-weak}.

\begin{lemma}\label{lem:mixed-spectrum}
A solution $Z$ of \eqref{eq:mixed-weak} on $B_1$ with finite
$L^2(B_1)$ norm has an orthogonal expansion in homogeneous solutions
of positive nonintegral degrees. In particular
$N_Z(s)=\|Z(s\,\cdot)\|_{L^2(B_1)}$ satisfies
\[
 N_Z(1/2)^2\le N_Z(1)N_Z(1/4).
\]
For nonzero $Z$, equality implies homogeneity of a single degree.
\end{lemma}
\begin{proof}
On the upper unit hemisphere $\mathbb S^5\cap\{z>0\}$ consider
the negative Laplace--Beltrami operator with zero Dirichlet data
on $K(q)\cap\mathbb S^5$ and zero Neumann data on the rest of
the equator. Its Dirichlet form acts on the $H^1$ functions on
the hemisphere with zero trace on $K(q)\cap\mathbb S^5$.
Compactness of the embedding into $L^2$ gives an orthonormal
eigenbasis. Counting multiplicities, the $j$th mixed eigenvalue
lies strictly between the $j$th eigenvalues for pure Neumann
and pure Dirichlet data on the equator.
Indeed, inclusion of form domains gives the weak inequalities.
For equality with the Neumann eigenvalue, take a nonzero combination
of the first $j$ mixed eigenfunctions orthogonal to the first $j-1$
Neumann eigenfunctions. Both Rayleigh bounds must be equalities.
The combination is then a Neumann eigenfunction vanishing on the open
patch $K^-(q)\cap\mathbb S^5$, contrary to uniqueness for the Cauchy
problem. For the upper bound take a nonzero combination of the
first $j$ Dirichlet eigenfunctions orthogonal to the first $j-1$
mixed eigenfunctions. Equality would give a mixed eigenfunction
with both trace and normal derivative zero on the relatively open
set $(L\setminus K(q))\cap\mathbb S^5$, again a contradiction.

By even and odd reflection the two comparison spectra consist of
spherical harmonics. For each integer $k\ge0$, the multiplicity of
degree $k$ in the Neumann problem and of degree $k+1$ in the
Dirichlet problem is $\binom{k+4}{4}$ in both cases. In fact, the
even harmonic polynomials are specified by their traces of degree
$k$ on $L$, and the odd ones by their normal derivatives of degree
$k$. Every such datum has a unique polynomial extension by the
harmonic equation. Thus each mixed eigenvalue is $b(b+4)$ with
$k<b<k+1$ for some integer $k\ge0$.

Testing \eqref{eq:mixed-weak} against a radial cutoff times each
eigenfunction gives the radial equation
$m''+5m'/s-b(b+4)m/s^2=0$ for its coefficient $m$.
Local square integrability excludes $s^{-4-b}$, so the coefficient
is a multiple of $s^b$. Denote by $a_b$ the squared $L^2(B_1)$
norm of the component of degree $b$. Parseval's identity and radial
integration give $N_Z(s)^2=\sum_b a_b s^{2b}$.
Apply Cauchy--Schwarz to $(\sqrt{a_b})_b$ and
$(2^{-2b}\sqrt{a_b})_b$. For $Z\ne0$ the two sequences are
proportional only if exactly one $a_b$ is positive.
\end{proof}

\subsubsection*{Estimates at consecutive radii}

For a unit vector $e\in L_p$ define
\[
 h_{p,e}(r)=\|\partial_e[V_{p,r}(r\,\cdot)]\|_{L^2(B_1)} .
\]
Thus the factor $r$ from differentiation is included in $h_{p,e}$.
For a pair $p'$ close to $p$ take the rotation $O$ of least angle
taking $L_p$ to $L_{p'}$, equal to the identity on the intersection
when the planes are distinct, and put
\[
 h_{p,p'}(r)=
 \|V_{p',r}(rO\,\cdot)-V_{p,r}(r\,\cdot)\|_{L^2(B_1)} .
\]

\begin{lemma}\label{lem:mixed-transfer}
After a further countable subdivision, each piece admits constants
$r_1,C_{813}>0$ and $0<\sigma<1/2$ with the following properties.
For either $h=h_{p,e}$ or $h=h_{p,p'}$ one has
\begin{equation}\label{eq:mixed-inward}
 h(r/2)\le 2^{-3}h(r)+r^4
 \quad\text{for }0<r<r_1.
\end{equation}
In addition, for every unit vector $e\in L_p$,
\begin{equation}\label{eq:mixed-outward}
 h_{p,e}(R)\le C_{813}\bigl((R/r)^{4-\sigma}h_{p,e}(r)+R^4\bigr)
 \quad\text{for }0<r\le R<r_1,\ R/r\in\{2^j:j=0,1,\ldots\}.
\end{equation}
\end{lemma}

\begin{proof}
We first describe the limits that enter both inequalities. Fix $p$ on
the original piece. For $s_i\downarrow0$ take either unit directions
$e_i\in L_p$, or pairs $p_i'\to p$ on the piece with
$\lambda(p_i')\to\lambda(p)$. For derivatives put $k=1$,
$h_i=h_{p,e_i}$ and $Z_i=\partial_{e_i}[V_{p,s_i}(s_i\,\cdot)]$.
For differences put $k=0$, $h_i=h_{p,p_i'}$ and
$Z_i=V_{p_i',s_i}(s_i O_i\,\cdot)-V_{p,s_i}(s_i\,\cdot)$,
where $O_i$ is the rotation specified above. In both cases
$\|Z_i\|_{L^2(B_1)}=h_i(s_i)$. For $b=1/2,1/4$ we have
\begin{equation}\label{eq:mixed-rescale}
 \left|h_i(b s_i)-b^k\|Z_i(b\,\cdot)\|_{L^2(B_1)}\right|
 \le C_{814}s_i^{\lambda_0+1}.
\end{equation}
At each centre $p_*$ under consideration,
\eqref{eq:mixed-replacement} bounds $V_{p_*,bs_i}-V_{p_*,s_i}$ by
$O(s_i^{\lambda_0+1})$ on $B_{4bs_i}$, since both approximate
$w_{p_*}^{\rm ev}$. This gives \eqref{eq:mixed-rescale} for $k=0$.
For $k=1$ apply \eqref{eq:mixed-cacc} to the difference at $p$,
estimate its gradient on $B_{bs_i}$ and include the factor $bs_i$
from differentiation.

Suppose $a_i\ge c_{11}s_i^4$ for a fixed $c_{11}>0$ and
$h_i(s_i)\le C_{815}a_i$. By \eqref{eq:mixed-cacc}, after taking
a subsequence, $Z_i/a_i$ converges weakly in $L^2(B_1)$ and strongly
in $L^2_{\rm loc}(B_1)$ to a function $Z$. We claim that
$Z$ is either a solution of \eqref{eq:mixed-weak} for a limit
$q$ at $p$ or a homogeneous function of degree $\lambda(p)$.
For derivatives this follows from \eqref{eq:mixed-compact} and
the compactness argument preceding Lemma~\ref{lem:mixed-spectrum}.
For differences put
$J_i=\max\{H_p(s_i),H_{p_i'}(s_i)\}$. If $J_i/a_i$ is bounded,
pass to a subsequence on which $H_p(s_i)/a_i$ and $H_{p_i'}(s_i)/a_i$
both converge. By \eqref{eq:mixed-compact} at the two centres,
$Z$ is a linear combination of functions homogeneous of degree
$\lambda(p)$. Otherwise, choose a subsequence with $J_i/a_i\to\infty$
along which both $H_p(s_i)/J_i$ and $H_{p_i'}(s_i)/J_i$ converge.
By \eqref{eq:mixed-compact}, after further extraction the functions
$V_{p,s_i}(s_i\,\cdot)/J_i$ and $V_{p_i',s_i}(s_i O_i\,\cdot)/J_i$
converge locally uniformly in $B_4$ to functions homogeneous of
degree $\lambda(p)$. Their $L^2(B_1)$ distance is at most
$C_{815}a_i/J_i\to0$, so the limits agree on $B_1$ and hence on
$B_4$ by homogeneity. Since the larger of the two height ratios
equals one, the common limit has unit spherical norm.
The compactness argument for differences now gives
\eqref{eq:mixed-weak} for $Z$.

We now show that for some $\rho_p>0$ and all $0<s<\rho_p$,
\begin{equation}\label{eq:mixed-propagation}
 h(s/2)>2^{-3}h(s)+s^4
 \quad\Longrightarrow\quad
 h(s/4)>2^{-3}h(s/2)+(s/2)^4
\end{equation}
for all directions at $p$ and all $p'$ on the original piece with
$|p'-p|+|\lambda(p')-\lambda(p)|<\rho_p$.
If the implication failed at arbitrarily small scales, we could
choose $s_i\downarrow0$ and admissible functions $h_i$ for which
the premise of \eqref{eq:mixed-propagation} holds and the conclusion
fails. In the difference case choose the second pairs $p_i'$ so
that $|p_i'-p|+|\lambda(p_i')-\lambda(p)|\to0$. Put
$a_i=h_i(s_i/2)$. The strict inequality at $s_i$ gives
$a_i>s_i^4$ and $h_i(s_i)<8(a_i-s_i^4)$, so the preceding
compactness argument applies. Pass to a subsequence with
$s_i^4/a_i\to\eta\in[0,1]$. After division by $a_i$ the error
in \eqref{eq:mixed-rescale} is $O(s_i^{\lambda_0-3})=o(1)$.
Using weak lower semicontinuity on $B_1$ and strong $L^2$ convergence
on $B_{1/2}$ and $B_{1/4}$, we obtain
\[
 N_Z(1)\le8(1-\eta),\qquad
 2^{-k} N_Z(1/2)=1,\qquad
 4^{-k} N_Z(1/4)\le 1/8+\eta/16 .
\]
If $Z$ solves \eqref{eq:mixed-weak} in $B_1$, then
Lemma~\ref{lem:mixed-spectrum} gives
$N_Z(1/2)^2\le N_Z(1)N_Z(1/4)$. If $Z$ is homogeneous
of degree $\lambda(p)$, equality follows by scaling. In either
case the three bounds give
\[
 1\le(1-\eta)(1+\eta/2)\le1 .
\]
Thus $\eta=0$, $N_Z(1)=8$ and $N_Z(1/2)=2^k$, with equality
in the norm inequality. When $Z$ satisfies \eqref{eq:mixed-weak},
Lemma~\ref{lem:mixed-spectrum} now gives homogeneity of nonintegral
degree. In the other case $Z$ has degree $\lambda(p)\in(3,4)$.
For degree $b$ the ratio $N_Z(1/2)/N_Z(1)$ equals $2^{-b}$.
Here it equals $2^{k-3}$, forcing $b=3-k\in\{2,3\}$.
This contradiction proves \eqref{eq:mixed-propagation}.

By \eqref{eq:mixed-basic} and \eqref{eq:mixed-replacement},
$\|V_{p,s}\|_{L^\infty(B_{4s})}\le C_1s^{\lambda_0}$, with the
same bound at $p'$. This gives $h_{p,p'}(s)\le C_{816}s^{\lambda_0}$.
For $h_{p,e}$, apply \eqref{eq:mixed-cacc} to $V_{p,s}$ and the
identically zero function in $B_{4s}$. Taking a cutoff supported
in $B_{2s}$ and equal to one on $B_s$ gives
$h_{p,e}(s)\le C_{816}s^{\lambda_0}$ after rescaling.
If the premise of \eqref{eq:mixed-propagation} held, iteration
at fixed centres or in the same direction would give
$h(2^{-j}s)\ge c_{12}2^{-3j}$ for every $j\ge1$. The upper bound
would then imply $c_{12}\le C_{816}s^{\lambda_0}2^{-j(\lambda_0-3)}$,
which tends to zero as $j\to\infty$. This proves
\eqref{eq:mixed-inward} for both choices of $h$.

For the outward estimate we show that, after decreasing $\rho_p$,
there are $C_{817}>0$ and $0<\sigma<1/2$ such that
\begin{equation}\label{eq:mixed-out-step}
 h_{p,e}(2s)\le2^{4-\sigma}h_{p,e}(s)+C_{817}s^4
 \quad\text{for }0<2s<\rho_p
\end{equation}
uniformly in $e$. If this fails, take $t_i\downarrow0$ and $e_i$
such that for $h_i=h_{p,e_i}$,
\[
 h_i(2t_i)>2^{4-1/i}h_i(t_i)+ i t_i^4.
\]
Choose $u_i$ maximizing $h_i(u)/u^4$ over $u=2^jt_i$, $j\ge1$,
up to a fixed small outer radius. At $u=2t_i$ the quotient exceeds
$i/16$, whereas $h_i(u)/u^4\le C_{816}u^{\lambda_0-4}$ is uniformly
bounded for $u$ away from zero. Thus $u_i\to0$, and $2u_i$ belongs
to the same range for large $i$. Also
\[
 h_i(2u_i)\le16h_i(u_i),\qquad
 h_i(u_i/2)\le 2^{1/i}h_i(u_i)/16 .
\]
If $u_i=2t_i$, the strict inequality at $t_i$ gives the bound
for $h_i(u_i/2)$. Otherwise maximality gives the stronger bound
$h_i(u_i/2)\le h_i(u_i)/16$. Take $s_i=2u_i$, $a_i=h_i(u_i)$
and $k=1$. Since $a_i/s_i^4>i/256$ and $h_i(s_i)\le16a_i$,
we can apply the compactness argument above.
By \eqref{eq:mixed-rescale},
\[
 N_Z(1)\le16,\qquad 2^{-1}N_Z(1/2)=1,\qquad
 4^{-1}N_Z(1/4)\le 1/16 .
\]
By Lemma~\ref{lem:mixed-spectrum},
$4=N_Z(1/2)^2\le N_Z(1)N_Z(1/4)\le16/4=4$.
Equality forces $Z$ to be homogeneous of degree three. Since $k=1$,
$Z$ solves \eqref{eq:mixed-weak}, and Lemma~\ref{lem:mixed-spectrum}
excludes this degree. This proves \eqref{eq:mixed-out-step}. Dividing by $(2s)^4$
gives a factor $2^{-\sigma}$ on $h_{p,e}(s)/s^4$ and an error
$C_{817}/16$. The sum of the errors is at most
$C_{817}/(16(1-2^{-\sigma}))$, proving \eqref{eq:mixed-outward}.

Finally, cover the piece by countably many sets on which $\rho_p$
and $\sigma$ have positive lower bounds and $C_{817}$ has a finite
upper bound. Subdivide each set so that
$|p'-p|+|\lambda(p')-\lambda(p)|$ is smaller than the common lower
bound for $\rho_p$ for any two pairs in the subset. This is precisely
the proximity condition for \eqref{eq:mixed-propagation}. Hence
\eqref{eq:mixed-inward} and \eqref{eq:mixed-outward} hold with
uniform constants on each subset.
\end{proof}

\subsection{The parameter increment at nonintegral frequencies}
\label{sec:mixed-pairs}

We continue on a piece supplied by Lemma~\ref{lem:mixed-transfer}.
For two pairs $p=(x,s)$ and $p'=(x',t)$ with $s\le t$, set
\[
 d=x'-x,\qquad r=|d|,\qquad
 T(X)=u^t(x+X)-u^s(x+X),\qquad
 M(R)=\sup_{B_R}T
\]
for $R$ small. Write $L=L_p$, choose a unit normal $\mathbf{n}$ to $L$,
and write $X=(y,z)$ with $z=X\cdot \mathbf{n}$. The superscript
$\mathrm{ev}$ denotes the even part across $L$.
Let $d_L$ and $d_{L'}$ be the orthogonal projections of $d$
onto $L$ and $L'=L_{p'}$, respectively. For all sufficiently
small $r>0$ these projections are nonzero, as shown below. Put
\[
 e=d_L/|d_L|,\qquad e'=-d_{L'}/|d_{L'}|.
\]
For a function $f$ put
\[
 [f]_R=\left(\fint_{B_R}|f|^2\right)^{1/2}.
\]

\begin{proposition}\label{prop:mixed-pairs}
On each such piece there are constants $C_{901},r_0>0$ such that
\begin{equation}\label{eq:mixed-fourth}
 M(r)+h_{p,e}(r)+h_{p',e'}(r)\le C_{901}r^4
 \quad\text{for }0<r<r_0 .
\end{equation}
\end{proposition}

\begin{proof}
We first compare $M$ at two radii. Uniformly on the piece we have
\begin{equation}\label{eq:mixed-M}
 M(R)\le C_{902}(R/r)^{3/2}M(r)+C_{903}R^5
 \quad\text{for }0<r\le R<R_0
\end{equation}
for a fixed small $R_0>0$. Indeed, $T$ is nonnegative and subharmonic,
and is harmonic where $u^s(x+\cdot)>0$. The quadratic approximation
with a uniform cubic error places the contact set inside
$|z|\le C_{904}|X|^{3/2}$. In particular, the two cones
$\{\pm z>\eta |X|\}$ lie in the positive phase at small radii for each
fixed $\eta>0$. Choose $\eta$ small enough that the first Dirichlet
eigenfunction of the spherical section of each cone has homogeneous
harmonic extension of degree less than $3/2$. This follows from
the Rayleigh principle by exhaustion of a hemisphere.
For each choice of sign, apply Harnack's inequality in a slightly wider cone
and compare $T$ with the homogeneous extension in
$\{\pm z>\eta|X|\}$. Taking the larger of the two axial values gives
\[
 \max_{\pm}T(\pm R\mathbf{n})\le C_{905}(R/r)^{3/2}M(r).
\]
In fact, on the spherical section at radius $R$, $T$ is bounded
below by a fixed multiple of its value on the corresponding axis.
Normalize the angular eigenfunction to have value one on the axis and
evaluate the lower comparison at radius $r/2$.

For $0<\epsilon<1/4$, Harnack's inequality also controls $T$ on
$B_{2R}\cap\{|z|\ge\epsilon R\}$ by
$C_{906}(\epsilon)\max_{\pm}T(\pm R\mathbf{n})$ at sufficiently small radii.
The submean inequality on balls of radius $R/2$ centred in $B_R$
therefore gives
\[
 M(R)\le C_{907}(\epsilon)(R/r)^{3/2}M(r)
                  +C_{908}\epsilon M(2R),
\]
where $C_{908}$ is dimensional, by the relative volume of the slab.
Choose $\epsilon$ so that $\theta=C_{908}\epsilon<2^{-5}$.
Iterate until $2^jR$ lies in a fixed compact interval of admissible
outer radii. The terms multiplying $(R/r)^{3/2}M(r)$ form a series
of ratio $2^{3/2}\theta<1$. Local boundedness of the family gives
$\theta^j M(2^jR)=O(R^5)$, proving \eqref{eq:mixed-M}.

Choose a unit normal $\mathbf{n}'$ to $L_{p'}$ with
$\mathbf{n}'\cdot\mathbf{n}\ge0$. For the rotation $O$ of least
angle taking $\mathbf{n}$ to $\mathbf{n}'$ we have
\begin{equation}\label{eq:mixed-align}
 |d\cdot \mathbf{n}|\le C_{909}r^2,\qquad
 |\mathbf{n}'-\mathbf{n}|+\|O-I\|\le C_{910}r.
\end{equation}
For the first bound, ordering gives $u^s(x+d)=0$, whence
$\nabla U_p(d)=0$. By \eqref{eq:mixed-basic} and the expansion of
$P_{3,p}$, $0=(d\cdot\mathbf{n})\mathbf{n}+O(r^2)$.
For the second bound, use the quadratic blow-ups $P_{p'}$ and $P_p$.
The harmonic polynomial $P_{p'}(X)-P_p(d+X)$ is bounded below by
$-C_{911}r^3$
on $B_{3r}$ and is nonpositive at zero. Harnack's inequality
after adding $C_{911}r^3$ bounds its absolute value by $C_{912}r^3$
on $B_{2r}$. Comparing quadratic coefficients gives
$\|\mathbf{n}'\otimes\mathbf{n}'-\mathbf{n}\otimes\mathbf{n}\|=O(r)$.
Since $\mathbf{n}'\cdot\mathbf{n}\ge0$ and $O$ has least angle,
this gives the second estimate in \eqref{eq:mixed-align}.

In view of \eqref{eq:mixed-align}, $|d_L|/r\to1$ and
$|d_{L'}|/r\to1$. Suppose that $(M(r)+h_{p,e}(r))/r^4$ is unbounded
as $r\downarrow0$ on this piece. Choose a sequence of pairs $p,p'$
on the piece such that $r\downarrow0$ and the quotient tends to
infinity. We suppress the sequence index. For a fixed dyadic number
$A\ge1$ set $R=Ar$ and define
\[
 \begin{aligned}
 W_R(X)&=V_{p',R}(OX)-V_{p,R}(X),\\
 F_R(X)&=V_{p,R}(X+d_L)-V_{p,R}(X),\\
 G(X)&=\bigl[T(d+\cdot)\bigr]^{\rm ev}(X).
 \end{aligned}
\]
Here $V_{p,R}$ and $V_{p',R}$ are the even solutions in
\eqref{eq:mixed-replacement} at scale $R$. Both solve the zero
thin obstacle problem in $B_{4R}$, with thin spaces $L$ and $L'$,
respectively. On $B_R$ we have
\begin{equation}\label{eq:mixed-compare}
 W_R=F_R+G+O_A(r^4).
\end{equation}
To prove \eqref{eq:mixed-compare}, evaluate $u^t$ and $u^s$
at $x'+X=x+d+X$. By the definitions of $w_{p'}$ and $w_p$,
\[
 T(d+X)=P_{3,p'}(X)-P_{3,p}(d+X)+w_{p'}(X)-w_p(d+X)
 \quad\text{for }X\in B_R.
\]
The polynomial
$P_{3,p'}(X)-P_{3,p}(d+X)$ is harmonic, and on $L\cap B_R$ it
is $O_A(r^4)$, since each normal coordinate is $O_A(r^2)$
by \eqref{eq:mixed-align} and each cubic vanishes on its own
tangent plane. Take the even part of this polynomial difference
across $L$. Its trace is unchanged. After scaling to $B_1$,
injectivity of the trace on even harmonic polynomials of degree
at most four and equivalence of norms give an $O_A(r^4)$ bound
on $B_R$ for the even part. By \eqref{eq:mixed-align},
$|OX-X|+|d-d_L|=O_A(r^2)$ on $B_R$. Thus \eqref{eq:mixed-basic}
bounds the error in replacing $w_{p'}(X)-w_p(d+X)$ by
$w_{p'}(OX)-w_p(d_L+X)$ by $O_A(r^{\lambda_0+1})$.
Since $O$ maps $L$ to $L'$ and $d_L\in L$, taking even parts across
$L$ gives $w_{p'}^{\rm ev}(OX)-w_p^{\rm ev}(d_L+X)$, where $w_{p'}^{\rm ev}$ denotes the even part across $L'$. Now \eqref{eq:mixed-replacement}
and $\lambda_0>3$ give \eqref{eq:mixed-compare}.

Define
\[
 m=\max\{M(r),h_{p,e}(r)\}.
\]
Then $r^4=o(m)$. Since $d+B_{Ar}\subset B_{(A+1)r}$,
$[G]_{Ar}\le M((A+1)r)$. Thus \eqref{eq:mixed-M} gives
\begin{equation}\label{eq:mixed-G}
 \limsup_{r\downarrow0}\frac{[G]_{Ar}}m\le C_{913}A^{3/2}
 \quad\text{for each fixed dyadic }A\ge1 .
\end{equation}
All limits in this proof are along the chosen sequence. At both
arguments of $F_R$ we may replace $V_{p,R}$ by $V_{p,2R}$ at a cost
of $O_A(r^{\lambda_0+1})$ by \eqref{eq:mixed-replacement} for
$w_p^{\rm ev}$. Integrating $\partial_e V_{p,2R}$ from $X$ to
$X+d_L$ and using $B_R+[0,1]d_L\subset B_{2R}$ gives
\[
 [F_R]_R\le C_{914}A^{-1}h_{p,e}(2R)+O_A(r^{\lambda_0+1}).
\]
Consequently, by \eqref{eq:mixed-outward},
\eqref{eq:mixed-compare} and \eqref{eq:mixed-G},
\[
 \limsup_{r\downarrow0}\frac{h_{p,p'}(Ar)}m
 \le C_{915}\bigl(A^{3-\sigma}+A^{3/2}\bigr).
\]
For fixed dyadic $B\ge A$, use the bound for $h_{p,p'}(Br)/m$
and iterate \eqref{eq:mixed-inward} from $Br$ to $Ar$.
For fixed $A,B$, the accumulated error divided by $m$ is
$O_B(r^4/m)=o(1)$. Taking the upper limit as $r\downarrow0$ gives
\[
 \limsup_{r\downarrow0}\frac{h_{p,p'}(Ar)}m
 \le C_{915}(A/B)^3\bigl(B^{3-\sigma}+B^{3/2}\bigr).
\]
Since $h_{p,p'}(Ar)=|B_1|^{1/2}[W_{Ar}]_{Ar}$, letting $B\to\infty$
with $A$ fixed gives
\begin{equation}\label{eq:mixed-Wzero}
 [W_{Ar}]_{Ar}=o_A(m)\qquad\text{for every fixed dyadic }A\ge1 .
\end{equation}

It remains to recover the derivative from the finite differences
in \eqref{eq:mixed-compare}. For dyadic $A\ge1$ put
\[
 D(A)=\limsup_{r\downarrow0}\frac{h_{p,e}(Ar)}{Am}.
\]
By \eqref{eq:mixed-outward}, $D(A)\le C_{916}A^{3-\sigma}$.
For $A\ge4$ we claim
\begin{equation}\label{eq:mixed-derivative}
 D(A)\le C_{917}A^{3/2}+C_{918}A^{-1}D(2A).
\end{equation}
Let $V$ be an even solution of the zero thin obstacle problem
in $B_{4R}$ with thin space $L$. For a unit vector $e\in L$ and
$0<|\tau|<R$, both $V(\cdot+\tau e)$ and $V$ solve this problem
in $B_{3R}$. Apply \eqref{eq:mixed-cacc} to their difference
quotient with a cutoff equal to one on $B_{3R/2}$, supported in
$B_{2R}$ and with gradient bounded by $C_1/R$. As $\tau\to0$
the quotients converge to $\partial_e V$ strongly in $L^2(B_{2R})$
and, along a subsequence, weakly in $H^1(B_{3R/2})$. Hence
\[
 [\nabla\partial_e V]_{3R/2}
 \le C_{919}R^{-1}[\partial_e V]_{2R}
 \quad\text{for }e\in L,\quad |e|=1.
\]
Apply \eqref{eq:mixed-cacc} to $V_{p,R}-V_{p,2R}$ with a cutoff
equal to one on $B_{2R}$, supported in $B_{3R}$ and with gradient
bounded by $2/R$. We obtain
\[
 [\nabla(V_{p,R}-V_{p,2R})]_{2R}
      \le C_{920}R^{\lambda_0},
\]
since both functions differ from $w_p^{\rm ev}$ by
$O(R^{\lambda_0+1})$ on $B_{3R}$. For $A\ge4$ we have $|d_L|\le R/4$.
Integrating along the segment from $X$ to $X+d_L$ and using the
bounds for $\nabla\partial_e V_{p,R}$ and $\nabla(V_{p,R}-V_{p,2R})$ gives
\[
 \begin{aligned}
 [F_R-|d_L|\partial_e V_{p,R}]_R
 &\le C_{921}r^2[\nabla\partial_e V_{p,R}]_{3R/2}\\
 &\le C_{922}A^{-2}h_{p,e}(2R)+O_A(r^{\lambda_0+1}).
 \end{aligned}
\]
By definition,
$[\partial_eV_{p,R}]_R=h_{p,e}(R)/(R|B_1|^{1/2})$.
To bound $[F_R]_R/m$, use \eqref{eq:mixed-compare} with
\eqref{eq:mixed-G} and \eqref{eq:mixed-Wzero}. We obtain
$\limsup_{r\downarrow0}[F_R]_R/m\le C_{913}A^{3/2}$.
The error involving $h_{p,e}(2R)$ contributes at most
$2C_{922}A^{-1}D(2A)$ after division by $m$ and passage to the
upper limit. Since $|d_L|/r\to1$, the triangle inequality gives
\eqref{eq:mixed-derivative}. Applying it at $A$ and $2A$ and using
$D(4A)\le C_{916}(4A)^{3-\sigma}$ yields
\[
 D(A)\le C_1\bigl(A^{3/2}+A^{1/2}+A^{1-\sigma}\bigr)
 \le C_{923}A^{3/2}\quad\text{for dyadic }A\ge4.
\]

For any fixed dyadic $A_0\ge1$, iteration of
\eqref{eq:mixed-inward} from $Ar$ to $A_0r$ gives
\[
 D(A_0)\le (A_0/A)^2D(A)
 \quad\text{for dyadic }A\ge\max\{A_0,4\}.
\]
The bound $D(A)\le C_{923}A^{3/2}$ gives $D(A_0)=0$ as $A\to\infty$.
Thus $D(1)=0$ implies $h_{p,e}(r)=o(m)$ and hence $M(r)=m$
eventually. The estimate for $[F_R]_R$ with $R=4r$ involves
$h_{p,e}(8r)$, so $D(8)=0$ gives $[F_{4r}]_{4r}=o(m)$.
By \eqref{eq:mixed-compare} and \eqref{eq:mixed-Wzero} we conclude
that $[G]_{4r}=o(m)$. Since $0\le T(d+X)\le2G(X)$,
the submean inequality on balls of radius $r$ with centres in $B_r$
gives $M(r)\le C_{924}[G]_{4r}=o(m)$. This contradiction gives
$M(r)+h_{p,e}(r)\le C_{925}r^4$.

Finally interchange the centres, replace $d$ by $-d$ and $O$
by $O^{-1}$, and take even parts with respect to $L'$.
The term corresponding to $G$ in \eqref{eq:mixed-compare} is now
the even part of $-T(X)$ across $L'$. Its quadratic mean on $B_R$
is at most $M(R)$, still taken at the original earlier centre,
so \eqref{eq:mixed-M} applies. If $h_{p',e'}(r)/r^4\to\infty$
along a sequence, use $m=\max\{M(r),h_{p',e'}(r)\}$.
All the estimates through \eqref{eq:mixed-derivative} hold in the
interchanged coordinates since they use only absolute values
of the increment. Hence $h_{p',e'}(r)=o(m)$. Since
$M(r)\le C_{925}r^4$ and $h_{p',e'}(r)/r^4\to\infty$, we have
$m=h_{p',e'}(r)$ for all sufficiently small radii in the sequence.
This contradicts $h_{p',e'}(r)/m\to0$ and proves \eqref{eq:mixed-fourth}.
\end{proof}

\subsection{Reduction to two variables}
\label{sec:two-dimensional-reduction}

Fix a piece of Proposition~\ref{prop:mixed-pairs}. Choose
$R_0>0$ smaller than the radii $r_1$ of Lemma~\ref{lem:mixed-transfer}
and $r_0$ of Proposition~\ref{prop:mixed-pairs}, and sufficiently
small for \eqref{eq:mixed-basic} and \eqref{eq:mixed-replacement}.
For a pair $p$ on this piece define
\[
 \widehat T_p=\left\{v\in L_p:
    \sup_{0<R<R_0}R^{-3}[\partial_v V_{p,R}]_R<\infty\right\}.
\]
Linearity of differentiation and the triangle inequality show that
$\widehat T_p$ is a vector space. Consider a limit $q$ in
\eqref{eq:mixed-compact} with $p_i=p$ for every $i$. For each
$v\in\widehat T_p$ the quadratic mean on $B_1$ of
$\partial_v[V_{p,R}(R\,\cdot)/H_p(R)]$ is bounded by
$C_{951}(v)R^4/H_p(R)$, which tends to zero by \eqref{eq:mixed-basic}.
Along the radii defining $q$, the strong $H^1(B_1)$ convergence
of $V_{p,R}(R\,\cdot)/H_p(R)$ to $q$ gives $\partial_v q=0$ in $B_1$.
Homogeneity gives $\partial_vq=0$ throughout $\R^6$, so $q$
is invariant under translation by $\widehat T_p$. If
$\widehat T_p=L_p$, the trace of $q$ on $L_p$ would be identically
$q(0)=0$, contrary to the nonempty opening $L_p\setminus K(q)$.
Hence $\dim\widehat T_p\le4$.

Fix $p=(x,t)$ and let $x'\to x$ with $p'=(x',t')$ on the same
piece and $r=|x'-x|>0$. Put $e=\Pi_{L_p}(x'-x)/|\Pi_{L_p}(x'-x)|$.
By \eqref{eq:mixed-align}, $e-(x'-x)/r\to0$ for either ordering of
the parameters. We claim that every limit of $e$ belongs to
$\widehat T_p$. Indeed, Proposition~\ref{prop:mixed-pairs} bounds
$h_{p,e}(r)$ by $C_{952}r^4$ also when $p$ is the later pair.
Hence \eqref{eq:mixed-outward}
bounds $h_{p,e}(2^j r)$ by $C_{953}(2^j r)^4$ for every $j\ge0$
with $2^j r<R_0$. For fixed $0<R<R_0/2$ choose $j$ so that
$R\le2^j r<2R$. By \eqref{eq:mixed-replacement} and
\eqref{eq:mixed-cacc},
$[\nabla(V_{p,2^jr}-V_{p,R})]_R\le C_{954}R^{\lambda_0}$.
Since $\lambda_0>3$, we obtain $[\partial_e V_{p,R}]_R\le C_{955}R^3$.
Along any subsequence with $e\to v$, keep $R$ fixed and pass to the
limit in the direction of differentiation. This yields
$[\partial_v V_{p,R}]_R\le C_{955}R^3$ for every $0<R<R_0/2$.
For $R_0/2\le R<R_0$ the bound follows from \eqref{eq:mixed-cacc}
and the uniform bounds on the replacements. Thus $v\in\widehat T_p$.
For pairs with $\dim\widehat T_p\le3$, the spatial projection
is covered by countably many three-dimensional Lipschitz graphs.
Indeed, choose a three-plane containing $\widehat T_p$. Since
all limiting unit secants lie in $\widehat T_p$, compactness of
the unit sphere allows us to choose the radius so that
each secant has distance at most one quarter of its length from this
plane. Partition according to lower bounds on the radius and a finite
cover of the Grassmannian by balls of radius $1/8$ in projection
norm. On cubes of sufficiently small diameter, projection onto the
fixed centre plane of each ball then has a Lipschitz inverse.
Extending its normal components gives the graphs.

Suppose now that $\dim\widehat T_p=4$. Every limit $q$ in
\eqref{eq:mixed-compact} with $p_i=p$ for all $i$ depends only
on the two coordinates orthogonal to $\widehat T_p$.
Since $3<\lambda(p)<4$, the classification in \cite[Lemma A.2]{FRS20}
gives $\lambda(p)=7/2$. Choose a unit vector $e\in L_p\cap\widehat T_p^\perp$
and write $X=(y,s,z)\in \widehat T_p\times\R^2$, where $s=e\cdot X$
and $z$ is the normal coordinate to $L_p$.
Let $D_a=\{(s,z):s^2+z^2<a^2\}$ for $a>0$.

\begin{lemma}\label{lem:two-dimensional-reduction}
After possibly reversing $e$, there is a constant $b>0$ such that
\[
 \sup_{B_r}\left|w_p^{\rm ev}
       -b\operatorname{Re}(s+{\rm i}|z|)^{7/2}\right|
       \le C_{956}r^{15/4}
 \quad\text{for all sufficiently small }r>0,
\]
where the argument of $s+{\rm i}|z|$ is taken in $[0,\pi]$.
\end{lemma}
\begin{proof}
Take $V=V_{p,4r}$, the even solution in \eqref{eq:mixed-replacement}
of the zero thin obstacle problem in $B_{16r}$ with thin space
$L_p$. By complementarity the square of each tangential difference
quotient of $V$ is subharmonic on interior balls for sufficiently
small increments. Applying the submean inequality and passing to
the derivative gives
\[
 \sup_{B_{3r}}|\nabla_y V|\le C_{957}r^3
\]
by the definition of $\widehat T_p$ at radius $4r$, applied to
an orthonormal basis of $\widehat T_p$.
Take a nonnegative smooth function $\eta$ of integral one and
compact support in $B_1^4$, set $\eta_r(y)=r^{-4}\eta(y/r)$ and put
\[
 F_r(s,z)=\int_{\R^4}\eta_r(y)V(y,s,z)\,dy
 \quad\text{for }(s,z)\in D_{2r}.
\]
For $|y|\le r$ and $(s,z)\in D_{2r}$ the gradient bound gives
$|F_r(s,z)-V(y,s,z)|\le C_{958}r^4$. The function $F_r$ is even
in $z$ and nonnegative on the diameter $z=0$.
Let $\mu_r$ be the pushforward of $\eta_r(y)(-\Delta V)$ on
$B_r^4\times D_{2r}$ under $(y,s,z)\mapsto(s,z)$. Then
\[
 \Delta_{s,z}F_r=-\mu_r+f_r,\qquad
 f_r(s,z)=-\int_{\R^4}\Delta_y\eta_r(y)V(y,s,z)\,dy .
\]
Subtract $V(0,s,z)$ inside the integral for $f_r$.
Since $\int\Delta_y\eta_r=0$ and
$\|\Delta_y\eta_r\|_{L^1}=r^{-2}\|\Delta_y\eta\|_{L^1}$,
we obtain $|f_r|\le C_{959}r^2$. At each point of
$\operatorname{supp}(-\Delta V)$ with $|y|\le r$ and
$(s,z)\in D_{2r}$, we have $z=0$ and $V(y,s,0)=0$. Thus
$\mu_r$ is nonnegative and supported on
$\{z=0,\ F_r\le C_{958}r^4\}$.

Let $W_r$ minimize $\int_{D_{2r}}|\nabla W|^2$ among $W$ in
$H^1(D_{2r})$ with trace $F_r$ on $\partial D_{2r}$ and nonnegative
trace on the diameter $\{z=0\}\cap D_{2r}$. The function $F_r$
is admissible. Uniqueness and the symmetry of $F_r$ imply that
$W_r$ is even in $z$. Choose
$C_{960}>\max\{C_{958},C_{959}/4\}$ and set
$\Psi=C_{960}r^2(5r^2-s^2-z^2)$. Since
$\Delta\Psi=-4C_{960}r^2$, $F_r+\Psi$ is superharmonic with
nonnegative trace on the diameter. Put $\phi=(W_r-F_r-\Psi)_+$.
Since $\phi\in H^1_0(D_{2r})$ and $W_r-\phi=\min\{W_r,F_r+\Psi\}$
is admissible, the variational inequality and superharmonicity
give $\int_{D_{2r}}|\nabla\phi|^2\le0$. Thus $W_r\le F_r+\Psi$.
On $\operatorname{supp}\mu_r$,
$F_r-\Psi\le(C_{958}-C_{960})r^4<0\le W_r$.
Thus $F_r-\Psi$ is subharmonic on $\{F_r-\Psi>W_r\}$.
As $F_r=W_r$ on $\partial D_{2r}$ and $W_r$ is superharmonic,
comparison gives $F_r-\Psi\le W_r$. Consequently
\begin{equation}\label{eq:two-disk}
 |W_r(s,z)-w_p^{\rm ev}(y,s,z)|\le C_{961}r^4
 \quad\text{for } |y|\le r,\ (s,z)\in D_{2r},
\end{equation}
by \eqref{eq:mixed-replacement}. In particular
$|W_r(0)|\le C_{961}r^4$ and $\sup_{D_{2r}}|W_r|\le C_{962}r^{7/2}$
by \eqref{eq:odd-growth}.

Use the complex variable $\zeta=s+{\rm i}z$. Since $W_r$ is
harmonic in $D_{2r}\cap\{z>0\}$, the functions
$g_r=\partial_sW_r-{\rm i}\partial_zW_r$ and $G_r=g_r^2$ are
holomorphic there. The continuous boundary values of $G_r$
on the diameter are real, since at each point either the
thin trace vanishes and $\partial_sW_r=0$, or
$\partial_zW_r=0$ by complementarity. Here we use the one-sided
$C^1$ regularity in \cite{AC06}. Schwarz reflection extends $G_r$
holomorphically to $D_{2r}$. We claim that
\begin{equation}\label{eq:two-hol}
 \sup_{D_r}|G_r|\le C_{963} r^5,\qquad
 \sup_{D_{r/2}}|G_r-G_{r/2}|\le C_{964}r^{11/2}.
\end{equation}
In fact, $W_r$ and the identically zero function solve the thin
obstacle problem in $D_{2r}$ with zero obstacle on the diameter.
By \eqref{eq:mixed-cacc} applied to their difference and the
bound for $\sup_{D_{2r}}|W_r|$, the quadratic mean of
$\nabla W_r$ on $D_{3r/2}$ is at most $C_{965}r^{5/2}$.
By \eqref{eq:two-disk} at $y=0$ we have
$|W_r-W_{r/2}|\le C_{966}r^4$ on $D_r$. Applying
\eqref{eq:mixed-cacc} to $W_r-W_{r/2}$ bounds the quadratic mean of
its gradient on $D_{3r/4}$ by $C_{967}r^3$. Factor
$G_r-G_{r/2}=(g_r-g_{r/2})(g_r+g_{r/2})$ in the upper half-disk.
By Cauchy--Schwarz and reflection, the mean of $|G_r-G_{r/2}|$ on
$D_{3r/4}$ is at most $C_{968}r^{11/2}$. The submean inequality
for $|G_r|$ and $|G_r-G_{r/2}|$ gives \eqref{eq:two-hol}.

Fix a sufficiently small radius $r_*$ and take $r=2^{-j}r_*$
for $j\ge0$. Write $a_k(r)$ for the coefficient of $\zeta^k$
in $G_r$. By Cauchy's estimates and \eqref{eq:two-hol},
$|a_k(r)-a_k(r/2)|=O(r^{11/2-k})$ for $0\le k\le5$.
Summing the geometric series gives a limit for each coefficient
with error at most $C_{969}r^{11/2-k}$.
The first inequality in \eqref{eq:two-hol} gives
$|a_k(r)|=O(r^{5-k})$, so the limits vanish for $k<5$.
Schwarz reflection makes the coefficients real. Put $c=\lim_{r\downarrow0}a_5(r)$
along these dyadic radii.
On $D_{r/4}$ the Taylor remainder after
degree five of $G_a-G_{a/2}$ for a dyadic $a\ge r$ is bounded by
$C_{970}r^6a^{-1/2}$, by the second bound in \eqref{eq:two-hol}.
Summing these bounds and adding the $O(r^6)$ Taylor remainder
of $G_{r_*}$ on $D_{r/4}$ gives
\[
 \sup_{D_{r/4}}|G_r-c\zeta^5|\le C_{971}r^{11/2}.
\]
If $c=0$, then $|\nabla W_r|^2=|G_r|\le C_{971}r^{11/2}$ in
the upper half-disk of radius $r/4$. By even reflection,
$|\nabla W_r|\le C_{972}r^{11/4}$ in both half-disks.
Integrating from zero and using $|W_r(0)|\le C_{961}r^4$ and
\eqref{eq:two-disk} gives $\sup_{B_{r/4}}|w_p^{\rm ev}|\le C_{973}r^{15/4}$.
At $\rho=r/4$, \eqref{eq:slit-basic} gives
$H_p(\rho)\ge c_{16}\rho^{7/2+1/8}$. Thus
$\|w_p^{\rm ev}(\rho\,\cdot)\|_{L^2(\mathbb S^5)}/H_p(\rho)
=O(\rho^{1/8})$. This contradicts \eqref{eq:mixed-compact}, since
the limit is even and has unit spherical norm.

Reversing $e$ replaces $G_r(\zeta)$ by $G_r(-\zeta)$ under
Schwarz reflection, so we may take $c>0$. On the upper half-annulus
$C_{974}r^{11/10}\le|\zeta|\le r/4$, choose $C_{974}$ large enough
that $|G_r/(c\zeta^5)-1|\le1/2$. By connectedness a single sign
$\epsilon_r\in\{-1,1\}$ satisfies
\[
 |g_r-\epsilon_r\sqrt c\,\zeta^{5/2}|\le C_{975}r^{11/4}.
\]
Indeed the ratio $g_r/(\sqrt c\,\zeta^{5/2})$ stays in one of
the two components where its square is within $1/2$ of one.
Hence $|g_r+\epsilon_r\sqrt c\,\zeta^{5/2}|$ is bounded below by a
positive multiple of $|\zeta|^{5/2}$. Factoring the difference of
squares gives an error of order at most
$r^{11/2}(r^{11/10})^{-5/2}=r^{11/4}$.
For $|\zeta|<C_{974}r^{11/10}$, the bound $|G_r|\le C_1r^{11/2}$
gives $|g_r|\le C_{976}r^{11/4}$, and the same bound holds for
$\sqrt c\,|\zeta|^{5/2}$ after increasing $C_{976}$.
Integration from zero, the bound on $W_r(0)$ and even reflection give
\[
 \left|W_r(s,z)-\epsilon_r\frac{2\sqrt c}{7}
                 \operatorname{Re}(s+{\rm i}|z|)^{7/2}\right|
 \le C_{977}r^{15/4}\quad\text{for }(s,z)\in D_{r/4}.
\]
At $(s,z)=(r/8,0)$ the leading term has magnitude
$(2\sqrt c/7)(r/8)^{7/2}$, which exceeds $C_{977}r^{15/4}$
for small $r$. Since $W_r(r/8,0)\ge0$, we have $\epsilon_r=1$.
Put $b=2\sqrt c/7$. For small $\rho>0$ choose a dyadic $r$ with
$4\rho\le r<8\rho$. By \eqref{eq:two-disk} we get
$\sup_{B_\rho}|w_p^{\rm ev}-b Q_{7/2,e}|=O(\rho^{15/4})$.
\end{proof}

\begin{proposition}\label{prop:mixed-null}
The set $\mathcal B$ of rank-one pairs with $3<\lambda_3<4$
satisfies $\LL^1(\pi_t\mathcal B)=0$.
\end{proposition}
\begin{proof}
On each of the countably many pieces above consider first the pairs
with $\dim \widehat T_p=4$. Lemma~\ref{lem:two-dimensional-reduction} gives
the approximation in \eqref{eq:slit-initial} with $b(r)=b r^{7/2}$
and $\beta=1/4$. Indeed, the even projection is contractive on
$L^2(\mathbb S^5)$ and $b Q_{7/2,e}$ has strictly positive
spherical norm. Thus $H_p(r)\ge\|w_p^{\rm ev}(r\,\cdot)\|_{L^2(\mathbb S^5)}
\ge c_{17}r^{7/2}$ for small $r$, while \eqref{eq:slit-basic}
gives the upper bound. Thus the pairs with
$\dim\widehat T_p=4$ belong to $\mathcal P$, whose parameter image
has measure zero by Proposition~\ref{prop:slit-time}.

For the pairs with $\dim\widehat T_p\le3$ use the three-dimensional
Lipschitz graphs constructed in Section~\ref{sec:two-dimensional-reduction}.
At each such pair $p=(x,s)$ the transverse comparison in
\cite[Lemma 9.2(b)]{FRS20} gives $c_p,\rho_p>0$ such that
\[
 \sup_{B_R(x)}(u^t-u^s)\ge c_p(t-s)R
 \quad\text{for }0<R<\rho_p,\ t>s .
\]
For a direct verification, use $|z|\le C_{804}|X|^2$ on the
contact set near the origin, increasing $C_{804}$ if necessary.
Choose a unit normal $\mathbf{n}$ to $L_p$ and take $a>0$ so
small that $2aC_{804}<1$ and the contact estimate holds on $B_{2a}$.
In centred coordinates $B_a(a\mathbf{n})\subset\{U_p>0\}$ since
$z>|X|^2/(2a)$ there. On the concentric sphere of radius $a/2$,
the increment has a lower bound $c'_p(t-s)$ by the compact-set
comparison of Section~\ref{sec:intro}. In the annulus compare it with
\[
 c'_p(t-s)\frac{|X-a\mathbf{n}|^{-4}-a^{-4}}{(a/2)^{-4}-a^{-4}}
 \quad\text{for } a/2<|X-a\mathbf{n}|<a .
\]
At $X=R\mathbf{n}/2$ with $0<R<a$ the fraction is
$((1-R/(2a))^{-4}-1)/15\ge 2R/(15a)$, as required.
Subdivide the piece into countably many sets on which $c_p$ and
$\rho_p$ have positive lower bounds. Take the spatial diameters
smaller than the common lower bound for $\rho_p$ and the radius
in Proposition~\ref{prop:mixed-pairs}. For $(x,s),(x',t)$ in one
set with $s<t$ and $R=|x'-x|>0$, combine the lower bound for
$\sup_{B_R(x)}(u^t-u^s)$ with \eqref{eq:mixed-fourth} to obtain
\[
 t-s\le C_{978}|x'-x|^3 .
\]
At a common spatial point the parameter is unique by
\cite[Lemma 6.2(c)]{FRS20} and the same transverse comparison.
In a chart $x=X(y)$ let $T(y)$ be the singular parameter at $X(y)$.
On the coordinate subset belonging to one piece we have
$|T(y')-T(y)|\le C_{978}\operatorname{Lip}(X)^3|y'-y|^3$.
Since $\int_0^1 dr/r=\infty$, \cite[Theorem 2]{AC25} gives
a null parameter image for each piece. Taking the countable
union gives $\LL^1(\pi_t\mathcal B)=0$.
\end{proof}

\subsection{Proof of the main theorem}

\begin{proof}[Proof of Theorem~\ref{thm:main}]
By Proposition~\ref{prop:all-high}, the parameters of singular
points of rank at least two form a null set. Fix a rank-one singular
pair $p=(x,t)$. For $X\in B_1-x$ put $u(X)=u^t(x+X)$. Then
$u\ge0$ and $\Delta u=\ind_{\{u>0\}}$ in $B_1-x$ by
\eqref{eq:obstacle}. Write $p_2$ for the quadratic blow-up of $u$
at zero and $L_p=\ker D^2p_2$. Use the coordinates and polynomials
of Section~\ref{sec:odd-rank-one}. Put $w=u-p_2$ and $K=\{u=0\}$.

If $w=0$ near zero, then $p\in\mathcal R_4$ with zero cubic.
Otherwise let $h_w$ and $D_w$ be the spherical height and energy
of $w$ as in Section~\ref{sec:odd-rank-one}. Since $w\Delta w=p_2\ind_K\ge0$,
the function $w^2$ is subharmonic.
Hence $h_w$ is nondecreasing and $h_w(r)>0$ at every small radius.
The frequency $\Phi_w(r)=D_w(r)/h_w(r)^2$ is nondecreasing
by the monotonicity formula for the difference between a solution
of \eqref{eq:obstacle} and its quadratic blow-up, recalled before
Lemma~\ref{lem:pair-compactness}. Put
$\nu=\lim_{r\downarrow0}\Phi_w(r)$.
To see that a normalized second blow-up exists, put
$v_r=w(r\,\cdot)/h_w(r)$. Since $D_w(t)\le C_1 h_w(t)^2$ for small
$t$, integration along rays as in the proof of
\eqref{eq:mixed-compact} gives
$|h_w(t)-h_w(s)|\le C_2\sqrt{t/s-1}\,h_w(t)$ for $s\le t\le2s$.
For each fixed $b>1$, iteration over finitely many steps with
$C_2\sqrt{t/s-1}\le1/2$ gives $h_w(br)\le C_3(b)h_w(r)$ for
small $r$. As $h_w$ is nondecreasing, polar integration bounds
$\|v_r\|_{L^2(B_b)}$, and
$\int_{B_b}|\nabla v_r|^2=b^4D_w(br)/h_w(r)^2$ is bounded as well.
A diagonal subsequence therefore converges weakly in
$H^1_{\rm loc}(\R^6)$ to a function $Q$. Compactness of the trace
from $H^1(B_1)$ to $L^2(\mathbb S^5)$ gives
$\|Q\|_{L^2(\mathbb S^5)}=1$.

By \cite[Proposition 3.9(b)]{FRS20}, $\nu>2$ and every such $Q$
is a homogeneous solution of degree $\nu$ of the Signorini
problem in $\R^6$ with thin space $L_p$. The odd part of $Q$
across $L_p$ is harmonic by reflection, so it vanishes if $\nu$
is nonintegral. The gap in \cite[Theorem 1]{FSgap} thus excludes
$\nu\in(2,3)$.

If $\nu>3$, then
$w\Delta w=p_2\ind_K\ge0$ and monotonicity give
$r h_w'(r)/h_w(r)\ge\Phi_w(r)\ge\nu$ at small radii.
Thus $h_w(r)=O(r^\nu)$ and
$D_w(r)=\Phi_w(r)h_w(r)^2=O(r^{2\nu})$. Integration in the
radial variable and rescaling give
$r^{-3}w(r\,\cdot)\to0$ strongly in $H^1_{\rm loc}$.

Suppose that for some sequence $r_i\downarrow0$,
$r_i^{-3}(u-p_2)(r_i\,\cdot)$ converges weakly in $H^1_{\rm loc}$
to a homogeneous harmonic cubic vanishing on $L_p$, possibly the
zero polynomial. This includes the case $\nu>3$.
The stated convergence is the third-order condition of
\cite[Definition 3.11]{FRS20}. By \cite[Lemma 5.7]{FZ25} with
$k=3$, we obtain the full locally uniform and strong $H^1_{\rm loc}$
convergence required for $p\in\mathcal T_3$. If no such sequence
exists, \cite[Proposition 5.4]{FRS20} gives a nonharmonic homogeneous
limit of degree three. By \cite[Lemmas 3.6 and 3.8]{FRS20},
$r^{-3}w(r\,\cdot)$ converges locally uniformly to this limit
as $r\downarrow0$, so $p\in\mathcal N$. Thus $p\in\mathcal T_3\cup\mathcal N$.

For $p\in\mathcal T_3$ put $v=u-P_3$ and
$\widetilde v=u-p_2-p_3$. Suppose $\lambda_3=3$. By
\eqref{eq:odd-low-growth} with $\delta=1/2$,
$r^{7/2}=o(h_v(r))$. For $\gamma=9/2$ the quotient defining
$\lambda_3$ tends to three by \cite[Lemma 5.6]{FZ25}.
Since $r^9=o(h_v(r)^2)$, also $D_v(r)/h_v(r)^2\to3$.
The difference $\widetilde v-v=P_3-p_2-p_3$ is homogeneous of
degree four, so the triangle inequality gives
\[
 |h_{\widetilde v}(r)-h_v(r)|+
 \big|\sqrt{D_{\widetilde v}(r)}-\sqrt{D_v(r)}\big|
 \le C_1r^4=o(h_v(r)).
\]
Dividing by $h_v(r)$ gives $h_{\widetilde v}(r)/h_v(r)\to1$
and $\sqrt{D_{\widetilde v}(r)}/h_v(r)\to\sqrt3$. Hence
$D_{\widetilde v}(r)/h_{\widetilde v}(r)^2\to3$,
contrary to \cite[Proposition 5.8]{FRS20}.
The bound $\lambda_j\ge j$ proved after \eqref{eq:odd-growth}
applies with $j=3$, since the expansion at $p\in\mathcal T_3$
and \eqref{eq:odd-square} give $h_v(r)=o(r^3)$.
Having excluded equality, we conclude that $\lambda_3>3$.

For $p\in\mathcal T_3$ with $3<\lambda_3<4$ we have $p\in\mathcal B$
by definition. For $\lambda_3\ge4$,
Proposition~\ref{prop:rank-one-R4} gives $p\in\mathcal R_4$.
Combining the rank-one cases with the higher ranks, we obtain
\[
 \{t\in I:\Sigma^t\ne\varnothing\}
 \subset \pi_t(\mathcal S)\cup\pi_t(\mathcal N)
          \cup\pi_t(\mathcal R_4)\cup\pi_t(\mathcal B).
\]
The four sets on the right have Lebesgue outer measure zero by
Propositions~\ref{prop:all-high}, \ref{prop:nonh-projection},
\ref{prop:rank-one-R4} and \ref{prop:mixed-null}, respectively.
Outside this union, every interior free boundary point is regular
by the free boundary dichotomy. Local analyticity at regular points
then gives the conclusion \cite{Caf77,KN77}.
\end{proof}

\phantomsection

\end{document}